\documentclass[a4paper,11pt]{article}
\usepackage[a4paper,margin=1in,top=1.05in,bottom=1.05in]{geometry}
\usepackage[T1]{fontenc}
\usepackage{amsmath,amsthm,amssymb,mathtools,mathrsfs}
\usepackage{newtxtext,newtxmath,microtype,enumitem}
\DeclareFontFamily{U}{rsfs}{\skewchar\font127}
\DeclareFontShape{U}{rsfs}{m}{n}{<5-7>rsfs5<7-10>rsfs7<10->rsfs10}{}
\usepackage{xcolor}
\definecolor{linkblue}{RGB}{20,67,128}
\usepackage[colorlinks=true,allcolors=linkblue,bookmarksnumbered=true]{hyperref}
\usepackage{bookmark}
\usepackage[capitalize,nameinlink,noabbrev]{cleveref}
\hypersetup{pdftitle={Symmetry and uniqueness of four-dimensional steady Ricci solitons},pdfauthor={Hanbing Fang}}
\setlist{itemsep=.25em,topsep=.45em,parsep=0pt}
\allowdisplaybreaks[2]
\numberwithin{equation}{section}
\theoremstyle{plain}
\newtheorem{thm}{Theorem}[section]
\newtheorem{prop}[thm]{Proposition}
\newtheorem{lem}[thm]{Lemma}
\newtheorem{cor}[thm]{Corollary}
\theoremstyle{definition}

\theoremstyle{remark}
\newtheorem{rem}[thm]{Remark}
\crefname{thm}{Theorem}{Theorems}\Crefname{thm}{Theorem}{Theorems}
\crefname{lem}{Lemma}{Lemmas}\Crefname{lem}{Lemma}{Lemmas}
\crefname{prop}{Proposition}{Propositions}\Crefname{prop}{Proposition}{Propositions}
\crefname{cor}{Corollary}{Corollaries}\Crefname{cor}{Corollary}{Corollaries}
\crefname{defn}{Definition}{Definitions}\Crefname{defn}{Definition}{Definitions}
\DeclareMathOperator{\Ric}{Ric}\DeclareMathOperator{\Rm}{Rm}
\newcommand{\Hess}{\nabla^2}\DeclareMathOperator{\Fix}{Fix}

\DeclareMathOperator{\tr}{tr}
\newcommand{\Lie}{\mathcal L}
\newcommand{\R}{\mathbb R}\newcommand{\Id}{\mathrm{Id}}
\newcommand{\fax}{f_{\mathrm{ax}}}
\newcommand{\qax}{q_{\mathrm{ax}}}
\newcommand{\Bryn}{B}
\newcommand{\ddnu}{\,\mathrm{d}\nu}\newcommand{\He}{H_{\mathrm{ev}}}
\newcommand{\Deq}{D_{\mathrm{eq}}}
\newcommand{\calB}{\mathcal B}\newcommand{\calP}{\mathcal P}
\title{Symmetry and uniqueness of four-dimensional steady Ricci solitons}
\author{Hanbing Fang}
\date{\today}
\usepackage{tikz}
\usetikzlibrary{arrows.meta,positioning}
\usepackage{float}
\usepackage{caption}
\begin{document}
\maketitle
\begin{abstract}
Let $(M^4,g,f)$ be a complete noncollapsed gradient steady Ricci
soliton with positive curvature operator. In \cite{FangO3}, we obtained
an effective isometric $O(3)$ action preserving the potential function and having principal orbits diffeomorphic to $S^2$; moreover, the potential function has a unique critical point. In this paper, we prove that the metric admits an effective
isometric $\mathbb Z_2\times O(3)$ action preserving the potential.
The additional involution reverses the fixed axis of the angular action.
After normalizing $\mathrm R+|\nabla f|^2=1$, we show that the axial
Ricci eigenvalue at the unique critical point lies in $(0,1/4]$,
with equality precisely for the four-dimensional Bryant soliton.
For every non-Bryant soliton, we construct a finite intrinsic phase
from the equatorial orbit radius and prove that two normalized
solitons are isometric if and only if their phases agree. For each real phase, we obtain the corresponding soliton as a pointed smooth
limit along Lai's expander paths.
\end{abstract}
\tableofcontents
\section{Introduction}
\subsection{Main theorems}
Steady Ricci solitons are self-similar solutions to the Ricci flow.
Their evolution is generated by diffeomorphisms, so they exist for
all time and provide models for singularity formation. A complete Riemannian manifold $(M,g)$ is called
a \textbf{gradient steady Ricci soliton} if there is a smooth potential $f$ such that
\begin{equation}
 \Ric_g=\nabla_g^2f.
\end{equation}
Here $\Ric_g$ is the Ricci tensor and $\nabla_g^2f$ is the Hessian
of the potential; we write $\mathrm R_g$ for scalar curvature and $\Rm_g$ for
the full curvature tensor. The canonical Ricci flow is
$g(t)=\Phi_t^*g$, where
$\frac{\mathrm{d}}{\mathrm{d}t}\Phi_t=-\nabla f\circ\Phi_t$.
In the preceding paper \cite[Theorem~1.1]{FangO3}, we proved that every
complete connected four-dimensional gradient steady Ricci soliton with
positive curvature operator and $\kappa$-noncollapsing at all scales
admits an effective isometric $O(3)$ action preserving $f$, with
principal orbits diffeomorphic to $S^2$. We also proved that $f$ is
proper and has a unique critical point, which is its global minimum.
Our questions in this paper are whether the angular symmetry extends to an axial
reflection, and which intrinsic data determine the resulting soliton
up to scaling and isometry.

Hamilton's analysis of singularity models \cite{Hamilton95} and
Perelman's theory of ancient $\kappa$-solutions \cite{Perelman} motivate
the classification of noncollapsed steady solitons arising as blow-up
limits of Ricci flow. In dimension three, Brendle \cite{Brendle13}
proved that every complete nonflat noncollapsed gradient steady soliton
is Bryant, up to scaling. For compact ancient $\kappa$-solutions on
$S^3$, Brendle--Daskalopoulos--\v Se\v sum \cite{BDS} proved uniqueness
of the shrinking round sphere and Perelman's ancient oval, up to the
natural normalizations. Their comparison of cylindrical and tip
regions provides a useful precedent for the uniqueness argument here.

In dimensions $n\ge4$, Brendle \cite{Brendle14} proved that an
asymptotically cylindrical steady gradient Ricci soliton with positive
sectional curvature is rotationally symmetric and hence isometric to the
Bryant soliton up to scaling. Deng--Zhu \cite{DengZhu} proved rotational symmetry for
noncompact $\kappa$-noncollapsed steady gradient Ricci solitons with
nonnegative curvature operator and $\mathrm R(x)\le C/r$ outside a compact
set, where $r=d_g(o,x)$ for a fixed point $o$. In dimension four, they
also proved rotational symmetry under nonnegative sectional curvature
and the two-sided bound $C^{-1}/r\le\mathrm R(x)\le C/r$ at infinity,
again assuming $\kappa$-noncollapsing. In either case, every nonflat
soliton is isometric to the Bryant soliton up to scaling. For asymptotically cylindrical steady
solitons, Law \cite[Theorem~1.4]{Law} bounded the loss of symmetry from
the asymptotic link in terms of the weighted $L^2$ kernel of the stability
operator. For a round spherical link, suitable kernel bounds give Bryant
rigidity \cite[Theorem~1.5]{Law}. More recently, Chan--Lai \cite{ChanLai} proved that in
every dimension $n\ge4$, asymptotic cylindricality with round cross
section $S^{n-1}$ suffices to characterize the Bryant soliton up to
scaling among complete noncompact steady gradient Ricci solitons.

Lai \cite{Lai} constructed positively curved noncollapsed steady solitons
with $\mathbb Z_2\times O(n-1)$ symmetry and prescribed ratios of Ricci
eigenvalues at the critical point for $n\ge4$. In dimension four, her
nonrotational examples have two-sphere principal orbits and an axial
reflection. Appleton \cite{Appleton} constructed noncollapsed steady
solitons on complex line bundles, including four-dimensional
$U(2)$-invariant examples. Lavoyer--Peachey
\cite[Theorem~1.1]{LavoyerPeachey} constructed steady solitons with
positive curvature operator and $O(p)\times O(q)$ symmetry in dimension
$p+q$ for all integers $p,q\ge2$. Haslhofer's classification conjecture for
four-dimensional $\kappa$-solutions \cite{Haslhofer} includes the
Bryant soliton, $B^3\times\mathbb R$, and Lai's family among the steady
models. The product has zero mixed sectional curvature and hence lies
outside the positive curvature operator hypothesis of our main theorem.

Chow--Deng--Ma \cite{CDM} studied four-dimensional steady solitons
under dimension-reduction hypotheses, and Chan--Ma--Zhang \cite{CMZ}
established the relevant Bryant-versus-$S^2\times\mathbb R^2$
tangent-flow alternative. In the non-Bryant branch, shrinking
$S^2\times\mathbb R^2$ cylinders describe the necks and
$B^3\times\mathbb R$ describes the cap regions, where $B^3$ is the
three-dimensional Bryant soliton. Under $O(3)$ symmetry and an
additional polynomial scalar-decay hypothesis,
Ma--Mahmoudian--\v Se\v sum \cite{MMS} derived detailed central,
intermediate, and tip asymptotics. Hebbar--\v Se\v sum \cite{HS}
described the two distinguished edges and obtained a scalar-curvature
bound in terms of distance to them.

Starting from the angular action in \cite{FangO3}, we first prove uniform scalar
curvature decay and deduce that the metric blow-down is a ray. We then
construct the axial reflection by comparing the two caps and the
intervening neck on compact potential levels.
The leading cylindrical profile is universal and
we extract a finite constant from the equatorial-radius expansion
and prove that this constant determines the soliton.

\paragraph{Main results.}
We say that the canonical flow is \textbf{$\kappa$-noncollapsed at all scales}
if every parabolic ball of radius $r$ on which $|\Rm|\le r^{-2}$
has spatial volume at least $\kappa r^4$ at its final time. The \textbf{Hamilton constant} $H:=\mathrm R_g+|\nabla f|_g^2$ is positive.
Replacing $g$ by $Hg$ and $f$ by $f-f(p)$, we normalize by
\begin{equation}\label{eq:normalization}
 \Ric_g=\Hess_gf,\qquad \mathrm R_g+|\nabla f|_g^2=1,\qquad f(p)=0,
\end{equation}
where $p$ is the unique critical point of $f$ by \cite[Theorem~1.1, Lemma~7.25 and Proposition~7.26]{FangO3}.

We first determine the asymptotic maximum of the scalar curvature on the potential levels of a non-Bryant soliton and identify the blow-down limit.

\begin{thm}[Scalar curvature decay and ray blow-down]\label{thm:scalar-decay}
Let $(M^4,g,f)$ be a complete connected gradient steady Ricci soliton
with positive curvature operator, and suppose its canonical Ricci flow
is $\kappa$-noncollapsed at all scales for some $\kappa>0$.
If the soliton is non-Bryant and normalized by $\mathrm R_g+|\nabla f|^2=1$
and $\min_M f=0$, then
\begin{equation}\label{eq:main-scalar-decay}
 \max_{\{f=c\}}\mathrm R_g=(1+o(1))\frac{\log c}{c}
 \qquad(c\to\infty).
\end{equation}
For every fixed $p\in M$,
\begin{equation}\label{eq:main-ray-blowdown}
 (M,\lambda g,p)\longrightarrow([0,\infty),0)
 \qquad\text{as }\lambda\downarrow0
\end{equation}
in the pointed Gromov--Hausdorff sense along the full family of scales.
\end{thm}

Writing $r=d_g(p,x)$ for the distance from the critical point $p$, we have
$f(x)=(1+o(1))r$ by Lemma~\ref{lem:coarse-length-scalar-decay}, so
\eqref{eq:main-scalar-decay} gives $\mathrm R_g(x)\le(1+o(1))(\log r)/r$ as $r\to\infty$. Recently, Han--Hebbar--\v Se\v sum \cite[Theorems~1.1 and~1.2]{HHS} proved uniform
scalar curvature decay for complete connected four-dimensional gradient
steady solitons with positive Ricci curvature, nonnegative sectional
curvature, $\kappa$-noncollapsing at all scales, a critical point of the
potential, and $\mathbb Z_2\times O(3)$ symmetry. In the normalized non-Bryant case, they
obtained $\limsup_{x\to\infty} r\mathrm R_g(x)/\log r=1$ and the ray
blow-down. For complete four-dimensional $\kappa$-noncollapsed gradient
steady solitons with positive curvature operator, Deng
\cite[Theorem~1.1 and Corollary~1.2]{DengClassification} proved uniform
scalar curvature decay and the ray blow-down. In the normalized
non-Bryant case, he obtained the asymptotic
\eqref{eq:main-scalar-decay} in the proof of Corollary~1.2 and stated
the corresponding asymptotic for the maximum on distance spheres.

We next show that the angular action of \cite[Theorem~1.1]{FangO3} extends to an isometric action that includes reflection across the equator.

\begin{thm}[Axial reflection]\label{thm:symmetry}
Let $(M^4,g,f)$ be a complete connected gradient steady Ricci soliton
with positive curvature operator, and suppose its canonical Ricci flow
is $\kappa$-noncollapsed on all scales for some $\kappa>0$.
Then $(M,g)$ admits an effective isometric $\mathbb Z_2\times O(3)$
action preserving $f$.
\end{thm}

Deng \cite[Theorem~1.3]{DengClassification} also proved that the
$O(3)$ action extends to an effective isometric $\mathbb Z_2\times O(3)$
action preserving the potential for complete four-dimensional
$\kappa$-noncollapsed gradient steady solitons with positive curvature
operator.

With the axial reflection of Theorem~\ref{thm:symmetry} in hand, we first
characterize the Bryant soliton by the Ricci eigenvalue in the axial
direction at the critical point of $f$. For each remaining soliton, the
area of the two-sphere fixed by the reflection on $\{f=c\}$ determines
an asymptotic phase, which in turn determines the normalized soliton up
to isometry.

\begin{thm}[Endpoint and phase classification]\label{thm:classification}
Let $(M^4,g,f)$ be a complete connected gradient steady Ricci soliton
with positive curvature operator, and suppose its canonical Ricci flow
is $\kappa$-noncollapsed on all scales for some $\kappa>0$.
Assume \eqref{eq:normalization}.
\begin{enumerate}[label=\textup{(\roman*)}]
\item  If $v$ is a unit tangent to the fixed
axis of the $O(3)$ factor at $p$, then
\[
 0<\eta:=\Ric(v,v)\le\tfrac14,\qquad
 \operatorname{spec}\Ric_p=
 \left(\eta,\frac{1-\eta}{3},\frac{1-\eta}{3},\frac{1-\eta}{3}\right).
\]
Here $\operatorname{spec}\Ric_p$ denotes the eigenvalues, counted with
multiplicity, of the self-adjoint endomorphism $g_p^{-1}\Ric_p$ of
$T_pM$.
Equality $\eta=1/4$ holds exactly for the normalized four-dimensional
Bryant soliton.
\item If the soliton is not Bryant, the axial reflection $\iota$ is
intrinsic to the metric. Set
\[
 U(c)^2:=\frac1{4\pi}\operatorname{Area}_g
       \bigl(\Fix(\iota)\cap\{f=c\}\bigr),\qquad c>0.
\]
Then $U(c)^2-2c>0$ for all sufficiently large $c$, and the \textbf{phase}
\begin{equation}\label{eq:classification-phase}
 \Deq(g):=\lim_{c\to\infty}
 \left(\frac{c}{U(c)^2-2c}-\log c-\frac32\log\log c\right)
 \in\mathbb R
\end{equation}
exists.
\item Two normalized non-Bryant solitons satisfying these hypotheses
are isometric if and only if their phases $D_{\mathrm{eq}}$ agree. The isometry preserves
the normalized potentials.
\end{enumerate}
\end{thm}

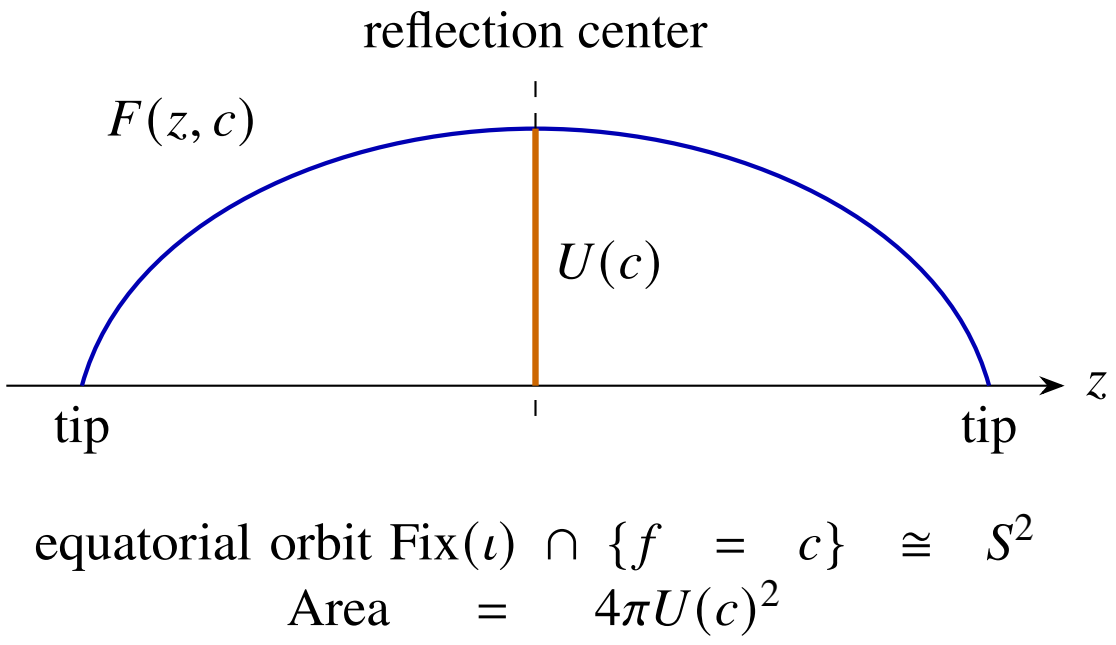
\begin{figure}[htbp]
\centering
\begin{tikzpicture}[font=\small,>=Stealth]
 \draw[->] (-3.5,0)--(3.5,0) node[right] {$z$};
 \draw[thick,blue!70!black] (-3,0) .. controls (-2.7,1.1) and (-1.3,1.7) .. (0,1.7)
 .. controls (1.3,1.7) and (2.7,1.1) .. (3,0);
 \draw[dashed] (0,-.2)--(0,2.1);
 \draw[very thick,orange!80!black] (0,0)--(0,1.7);
 \node[above] at (0,2.1) {reflection center};
 \node[above left] at (-1.7,1.45) {$F(z,c)$};
 \node[right] at (0,.8) {$U(c)$};
 \node[below] at (-3,0) {tip};\node[below] at (3,0) {tip};
 \node[align=center,text width=10cm] at (0,-1.25)
 {equatorial orbit $\Fix(\iota)\cap\{f=c\}\cong S^2$\\
 $\operatorname{Area}=4\pi U(c)^2$};
\end{tikzpicture}
\caption{The graph shows the radius of its $O(3)$ orbits. Reflection fixes the central two-sphere, whose
area defines $U(c)$ and hence the phase in
\eqref{eq:classification-phase}.}
\label{fig:equatorial-phase}
\end{figure}

Figure~\ref{fig:equatorial-phase} shows the equatorial orbit.

For each critical Ricci ratio $\alpha\in(0,1)$, the four-dimensional example
of \cite[Theorem~1.1 and Corollary~3.5]{Lai} has normalized axial eigenvalue
$\eta=\alpha/(\alpha+3)<1/4$ and hence a finite phase.
Remark~\ref{rem:lai-phase} shows that any choice of one example for
each $\alpha$ has an injective phase map.

We determine the full range of the phase by taking steady limits along Lai's expander paths.

\begin{prop}[Range of asymptotic phases]\label{prop:phase-range}
Under the hypotheses and normalization of Theorem~\ref{thm:classification},
every $d\in\R$ is the phase of a unique non-Bryant soliton $g_d$ up to
isometry. Each $g_d$ is a pointed smooth limit of tip-normalized expanders
from the paths in \cite[proof of Theorem~1.1]{Lai}.
The phase map is a homeomorphism from the non-Bryant isometry classes,
with the pointed smooth topology at the tip, onto $\R$. In this topology,
\[
 g_d\longrightarrow\Bryn^4\quad(d\to-\infty),\qquad
 g_d\longrightarrow\Bryn^3\times\R\quad(d\to+\infty),
\]
where the Bryant solitons have tip scalar curvature one.
\end{prop}

Recently, Deng \cite[Theorem~1.4 and Propositions~7.6 and~11.2]{DengClassification}
also obtained a classification by an equatorial phase. His phase
$\Theta(g)$ is defined from the ratio of meridional to orbital sectional
curvatures in the induced metric on the potential level. He also proved
that equality of this phase gives a potential-preserving isometry and
that every real phase is realized by a limit along Lai's expander paths.

\subsection{Strategy and organization}
Now we discuss the strategy. Under the normalization \eqref{eq:normalization}, Part~\ref{part:symmetry}
determines the levelwise scalar-curvature asymptotic in the non-Bryant case
and constructs the axial reflection. Part~\ref{part:uniqueness} characterizes
the Bryant soliton by its axial Ricci eigenvalue and classifies the remaining
solitons by the phase of the equatorial orbit. Both the reflection and the
equal-phase rigidity arguments require control of the full metric error,
including its normal and mixed components, to order $o((f\log f)^{-1})$.

\paragraph{(A) Neutral asymptotics and scalar decay.}
On $\Sigma_c=\{f=c\}$, write
$\gamma_c=\mathrm{d}z^2+F(z,c)^2g_{S^2}$, where $z$ is signed
meridian arclength from a fixed normal reference orbit. Set
$T=\log c$ and $\xi=z/\sqrt c$. Section~\ref{sec:compact-levels}
retains the geometric error in \eqref{reflgeom:level-evolution} and
analyzes the rescaled equation \eqref{reflgeom:rescaled-profile}.
The reference orbit is transported by the normal-potential flow.
At this stage the profile may be asymmetric, and the positive
spectral space contains both the constant and the odd linear mode.
Positive-mode dominance would give a positive-power bound for
$\max F^2-2c$. Lemmas~\ref{reflgeom:power-improvement}
and~\ref{reflgeom:ambient-barrier} would then imply
$|\nabla(u^2)|\le C$, contradicting Lemma~\ref{reflgeom:no-gradient}.
The remaining neutral mode gives \eqref{reflgeom:zero-eigenvalue-profile}:
\[
 \frac{F(\sqrt c\,\xi,c)}{\sqrt c}
 =\sqrt2-\frac{\xi^2-2}{4\sqrt2\,T}
     +o_{C^\infty_{\rm loc}}(T^{-1}).
\]
Let $D_\pm(c)$ be the meridian distances from the reference orbit to
the two poles. Concavity and the slopes at $\xi=\pm1$ give
\eqref{eq:neutral-coarse-length}. The convexity argument in
Lemma~\ref{lem:coarse-length-scalar-decay} then yields
\[
 D_+(c)+D_-(c)\le C\sqrt c\log c,
 \qquad
 \sup_{\Sigma_c}\mathrm R\le C\frac{\log c}{\sqrt c}.
\]
This preliminary decay permits the intermediate and tip analysis of
\cite{MMS}. The first variation of each meridian length gives ambient
scalar curvature asymptotic to $T/c$ at the corresponding pole.
The scalar Gauss equation then gives the intrinsic tip asymptotics in
\eqref{reflgeom:tip-asymptotics}. On each fixed
tip-scale cap the rescaled level converges to Bryant, whose scalar curvature
is maximal at the tip. Between the caps, concavity of $F$ and the bound
$\mathrm R F^2\le C$ give a smaller upper bound once the rescaled caps
are sufficiently large. Hence
\[
 \max_{\Sigma_c}\mathrm R_g=(1+o(1))\frac{\log c}{c}.
\]
Uniform scalar decay and \cite[Theorem~1.3]{FangO3} give the ray blow-down
in Theorem~\ref{thm:scalar-decay}.

\paragraph{(B) Sharp end exchange and axial reflection.}
Section~\ref{sec:axial-reflection} compares $F(z,c)$ with $F(-z,c)$.
The odd Gaussian equation has a translation mode; calibrating the
reference orbit removes its leading coefficient
(Lemmas~\ref{reflsharp:operator-column} and~\ref{reflsharp:odd-decay}).
The signed cap estimate of Lemma~\ref{reflsharp:cap-weighted-integral}
and the reconstruction estimates \eqref{reflsharp:raw} and
\eqref{reflsharp:wide-source} transfer the improved profile comparison
to one fixed end-exchanging involution $\mathcal P$. The iteration chooses its central rectangles backwards to include the characteristics from $c/2$ to $c$ at each stage.
Proposition~\ref{reflsharp:exchange} gives, for some $\epsilon>0$,
\[
 f\circ\mathcal P=f,\qquad
 \sup_{\Sigma_c}|\mathcal P^*g-g|_g
 \le C(\log c)^Nc^{-1-\epsilon}
 =o((c\log c)^{-1}).
\]
Lemma~\ref{reflgeom:ricci} supplies the corresponding lower bound for
the sum of the two smallest Ricci eigenvalues. After inward
modification, Lemma~\ref{lem:reflection-comparison-flow} evolves the
comparison map equivariantly while preserving the two-contraction
bound. Proposition~\ref{prop:terminal-reflection} uses the limiting
isometry to obtain an exact axial involution. This proves
Theorem~\ref{thm:symmetry}.

\paragraph{(C) The critical eigenvalue and Bryant rigidity.}
Section~\ref{sec:endpoint} uses the Weyl scalar $\mathsf W$ defined in
\eqref{end:eq:weyl-scalars}; its vanishing is equivalent to
$\mathrm{Weyl}_g=0$ by \eqref{end:eq:weyl-components}.
Lemma~\ref{end:lem:orbit-radius-bound} bounds $\mathrm R u^2$ uniformly on the branch with tangent flow $S^2\times\R^2$. Together with dimension reduction, this gives $\liminf_{x\to\infty}u^2\mathsf W\ge0$. A negative minimum
of $V=u^2\mathsf W$ contradicts the coefficient inequality
\eqref{detail:weighted-minimum-chain}, proving $\mathsf W\ge0$
(Proposition~\ref{end:prop:sign}). In normal distance $\rho$ from the
axis through $p$, \eqref{end:eq:criticalcoefficient} gives
\[
 \mathsf W(\rho,0)
 =\frac{(1-\eta)(1-4\eta)}{90}\rho^2+O(\rho^4)\ge0,
 \qquad \eta\le\frac14.
\]
At equality, axial reflection controls the coefficients of the
radially lifted equation for $\mathsf Z=\mathsf W/u^2$.
Lemma~\ref{end:lem:reflected-endpoint} proves, on a ball about the
lifted critical point,
\[
 (\widetilde{\mathscr A}-C_1)\widetilde{\mathsf Z}\le0,
 \qquad \widetilde{\mathsf Z}\ge0,
 \qquad \widetilde{\mathsf Z}(0)=0.
\]
The strong minimum principle gives local Weyl vanishing. Analytic
continuation and \cite[Theorem~1.2]{CaoChen} give the Bryant soliton,
giving the equality case in Theorem~\ref{thm:classification}(i).

\paragraph{(D) Higher-order neutral expansion and the phase.}
Section~\ref{sec:phase-comparison} centers $z$ at the reflection-fixed
equator, whose area is $4\pi U(c)^2$ with $U(c)=F(0,c)$. The Gaussian projection onto
$h_2(\xi)=(\xi^2-2)/(2\sqrt2)$ defines the negative coefficient
$a(T)$ in Lemma~\ref{lem:neutral-phase-data}.
The second-order expansion \eqref{eq:second-slaving} and the moments
\eqref{detail:neutral-projection-moments} give \eqref{eq:a-ode} and
\eqref{eq:trace}:
\[
\begin{aligned}
 \frac{\mathrm{d}a}{\mathrm{d}T}&=2a^2-6a^3+O(a^4),\\
 \frac{U(c)}{\sqrt c}-\sqrt2
 &=-\frac a{\sqrt2}+\frac{3a^2}{4\sqrt2}+O(|a|^3).
\end{aligned}
\]
For $b=-1/(2a)$, these identities imply
\[
\begin{aligned}
 \frac{\mathrm{d}b}{\mathrm{d}T}&=1+\frac{3}{2b}+O(b^{-2}),\\
 \frac{c}{U(c)^2-2c}&=b-\frac12+O(b^{-1}).
\end{aligned}
\]
The integrable remainder in \eqref{detail:phase-integrable-tail}
yields \eqref{eq:bexp}:
\[
 b=T+\frac32\log T+C_N+O\left(\frac{\log T}{T}\right),
 \qquad \Deq=C_N-\frac12.
\]
Thus Proposition~\ref{prop:phase} and Corollary~\ref{cor:phase-existence}
establish the finite intrinsic limit \eqref{eq:classification-phase}.

\paragraph{(E) Equal-phase comparison and global uniqueness.}
Section~\ref{sec:global-rigidity} starts with two solitons of equal
phase in the setting \eqref{eq:phase-comparison-setting}.
Lemma~\ref{lem:assembly-initialization} gives agreement at every
inverse logarithmic order for the full metric norm $m_\beta$ in
\eqref{eq:mnorm}, with bounded potential shift $\beta$.
On fixed central rectangles we interpolate the Gaussian profile bound
with the individual higher derivative bounds. On the caps, interpolation
in common-radius coordinates gives the signed curvature estimates with
an arbitrarily small loss in the decay exponent.
The forcing estimate \eqref{eq:forcingbound}, trace estimate
\eqref{eq:tracebound}, and cap transfer \eqref{eq:captransfer} improve
the exponent by Proposition~\ref{prop:bootstrap}:
\[
 a\longmapsto\frac{a+\min\{1,a+\gamma\}}2,
 \qquad 0<\gamma<\min\{\gamma_0,1/4\},
\]
where $m_\beta(T)\le CT^Ne^{-aT}$ and $\gamma_0$ is the positive
cutoff exponent in \eqref{eq:forcingbound}.
Once the forcing decays faster than $e^{-T}$, the Gaussian adjoint
of Lemma~\ref{lem:adjoint} defines the coefficient $L_\beta$ in
\eqref{eq:L}. Lemma~\ref{lem:assembly-translation} gives
\[
 L_\beta=L_0-2\beta,
 \qquad \beta=L_0/2\ \Longrightarrow\ L_\beta=0.
\]
Corollary~\ref{cor:assembly-comparison} gives
\[
 f_1\circ P_{\mathrm{rad},\beta}=f_0-\beta,\qquad
 \sup_{\{f_0=c\}}|P_{\mathrm{rad},\beta}^*g_1-g_0|_{g_0}
 \le C(\log c)^Nc^{-1-\delta}
\]
for some $\delta>0$. Subsection~\ref{sec:completion} extends this
comparison across the compact cores. Theorem~\ref{raw:theorem}, using
scalar comparison in both directions, forces $\beta=0$ and gives a
potential-preserving isometry. Conversely, an isometry preserves the
normalized potential, axial reflection, and phase. This proves
Theorem~\ref{thm:classification}.

\paragraph{(F) Range of phases.}
In Section~\ref{sec:phase-range} we use the equatorial area coordinate
$x=U^2/2$, so the equatorial orbit has area $8\pi x$. We set
$s=\log x$ and use the equatorial curvature ratio $n=-U\partial_z^2 F(0,c)$.
The uniform bound of Lemma~\ref{end:lem:orbit-radius-bound} controls the level errors on the thick part. On a tail where $n$ is small, the even Hermite expansion of the
squared radius gives the quadratic and cubic terms in the equation for $n$.
A blow-up at a crossing of $n=\delta$ reduces the crossing sign to that
of the three-dimensional ancient oval. This gives the uniform estimate
\[
 \left|\frac{\mathrm{d}n}{\mathrm{d}s}+2n^2+6n^3\right|\le Cn^4\qquad (1/3\le sn\le3/4).
\]
Integration recovers $\Deq$ from $n(S)$ with error $O(S^{-1})$.
On the compact connected set of steady limits from Lai's expander paths,
this approximation gives continuity at each finite phase. At the first
entrance into the band, \eqref{range:eq:entrance-phase} gives phase limits
$-\infty$ at $\Bryn^4$ and $+\infty$ at $\Bryn^3\times\R$.
The extended phase therefore takes every value in $[-\infty,+\infty]$.
Theorem~\ref{thm:classification}(iii) gives injectivity, and compactness
gives the homeomorphism in Proposition~\ref{prop:phase-range}.

\paragraph{Organization.}
Section~\ref{sec:compact-levels} develops the neck and cap estimates on compact
potential levels. Section~\ref{sec:axial-reflection} compares the two ends and
constructs the axial reflection. Section~\ref{sec:endpoint} treats the critical
Ricci eigenvalue and the Bryant equality case. Section~\ref{sec:phase-comparison}
constructs the phase from the equatorial radius. Section~\ref{sec:global-rigidity}
compares solitons of equal phase and extends the comparison to a global isometry.
Section~\ref{sec:phase-range} determines the range of the phase and identifies
the two endpoint limits.

Theorem~\ref{thm:scalar-decay} is proved in Subsection~\ref{sec:neutral-caps}.
Theorem~\ref{thm:symmetry} follows from Proposition~\ref{prop:terminal-reflection}
in Subsection~\ref{sec:global-reflection}. The proof of Theorem~\ref{thm:classification}
is completed in Subsection~\ref{sec:completion}, using the endpoint rigidity
of Section~\ref{sec:endpoint} and the phase expansion of Section~\ref{sec:phase-comparison}.
Proposition~\ref{prop:phase-range} is proved in Section~\ref{sec:phase-range}.

\paragraph{Acknowledgement.} Hanbing Fang is supported by Hong Kong RGC grants No. 14300623
and No. 14304225.

\paragraph{AI disclosure.}
The author proposed the research question, outlined the general research direction, and provided the relevant references. The main technical parts of the manuscript were developed with the assistance of ChatGPT-6 Astra and the Danus system, which produced an initial draft. The author then read, revised, and improved the draft. The author takes full
responsibility for the content and mathematical correctness of the paper.

\part{\texorpdfstring{$\mathbb Z_2\times O(3)$}{Z2 x O(3)}-symmetry of steady solitons}\label{part:symmetry}

\section{Quantitative geometry of compact potential levels}\label{sec:compact-levels}
For preliminaries of steady solitons, we refer to \cite[Section 2]{FangO3}.
The barrier localization,
Gaussian spectral decomposition, and neutral-profile analysis follow the idea of
\cite[Sections~3--5]{ABDS} and their steady-level adaptation in
\cite[Sections~3--5]{MMS}. We retain the geometric error in the level
evolution and exclude the positive spectral alternative by a gradient
barrier and the sector-ridge obstruction from \cite{FangO3}; this
establishes scalar decay before the decay-dependent tip analysis of
\cite[Proposition~5.18]{MMS}. The approximate-concavity argument also
adapts \cite[Lemmas~4.5--4.6 and Proposition~4.7]{BDS} to that error.

Throughout, $(M^4,g,f)$ satisfies the hypotheses of Theorem~\ref{thm:scalar-decay} and is
not the four-dimensional Bryant soliton. The angular symmetry theorem
\cite[Theorem~1.1 and Proposition~7.6]{FangO3} supplies the standard
potential-preserving $O(3)$ action on $\mathbb R\oplus\mathbb R^3$.
By \cite[Proposition~7.26 and Lemma~7.25]{FangO3}, the potential has
a unique critical point $p$, is proper, and grows at least linearly
with distance from $p$. We normalize $f(p)=0$ and
$\mathrm R+|\nabla f|^2=1$.

\paragraph{Notation.}
We follow the geometric conventions of \cite{FangO3}:
$\Ric=\nabla^2f$, $X:=\nabla f$, $q:=|\nabla f|$, and
$\mathrm R+q^2=1$. On regular levels, set
$n_f:=X/q$ and $X_f:=q^{-2}X$. Normal-potential transport is generated
by $X_f$; in adapted coordinates, $D=\nabla_{X_f}$ on scalar fields. The Laplacian is
$\Delta:=\nabla^i\nabla_i$, acting as the rough connection Laplacian
on tensors, and $\Rm(v,w,v,w)=\sec(v\wedge w)$ for orthonormal
$v,w$. The exact curvature action on a symmetric two-tensor is
$\Rm(T)_{ij}:=R_{ikjl}T^{kl}$; a star is reserved for a schematic
contraction. We write $g_{S^2}$ for the round metric of sectional
curvature one and $g_{\rm cyl}=2g_{S^2}+\mathrm{d}z_1^2+\mathrm{d}z_2^2$
for the scalar-one cylinder. The ambient orbit radius is $u$, the
quotient metric is $h$, and $W=u^2$ when the squared ambient radius
is used. As in \cite{FangO3}, $\Sigma_c=\{f=c\}$, with $c=f$ throughout.
The restriction of $u$ to a potential level is denoted by $F(z,c)$;
its square $\mathscr U=F^2$ is the level representation of $W=u^2$.
We write $\gamma_c=g|_{T\Sigma_c}$ for the induced level metric.
In a level-arclength chart, $z$ is signed distance along the meridian
from the chosen origin on that level, measured with $\gamma_c$.
We write $T_z:=\partial_z$ for the unit meridian vector and $e$ for
an orbital unit vector. In comparisons, each metric supplies its own
arclength coordinate.

We write $\mathrm{d}/\mathrm{d}s$ for ordinary derivatives and
$\partial_s$ for partial derivatives. For normalized profiles,
$\partial_T$ keeps the normalized spatial coordinate fixed unless
otherwise specified.
We use $\mathcal L_G=\partial_x^2-(x/2)\partial_x$ for the
Gaussian drift operator and $\mathcal L=\mathcal L_G+1$.
The Gaussian measure, Hilbert space, and inner product are
\begin{equation}\label{eq:gaussian-space}
\begin{aligned}
 \mathrm{d}\nu(x)&:=(4\pi)^{-1/2}e^{-x^2/4}\,\mathrm{d}x,\\
 \mathcal H_G&:=L^2(\mathbb R,\mathrm{d}\nu),\\
 \langle v_1,v_2\rangle_{\mathcal H_G}
 &:=\int_{\mathbb R}v_1v_2\,\mathrm{d}\nu.
\end{aligned}
\end{equation}
We use the same measure with the spatial variable denoted by $\xi$;
unqualified Gaussian norms and inner products refer to
\eqref{eq:gaussian-space}.

\subsection{Potential levels, curvature estimates and radius barriers}
We estimate the curvature of the potential levels and use barriers for the orbit radius to control its slope.

On the principal region, we write $g=h+u^2g_{S^2}$. The warped-product
soliton equations and nonnegative sectional curvature give
\begin{equation}
 \Ric_h-\Hess_h f=2u^{-1}\Hess_hu,\qquad
 \Delta_hu+\langle df,du\rangle_h=\frac{1-|du|_h^2}{u},\qquad
 \Hess_hu\le0,\quad |du|_h\le1.
\end{equation}
On a level we write
\[
 \gamma_c=\mathrm{d}z^2+F(z,c)^2g_{S^2},\qquad U(c):=\max F(\cdot,c).
\]

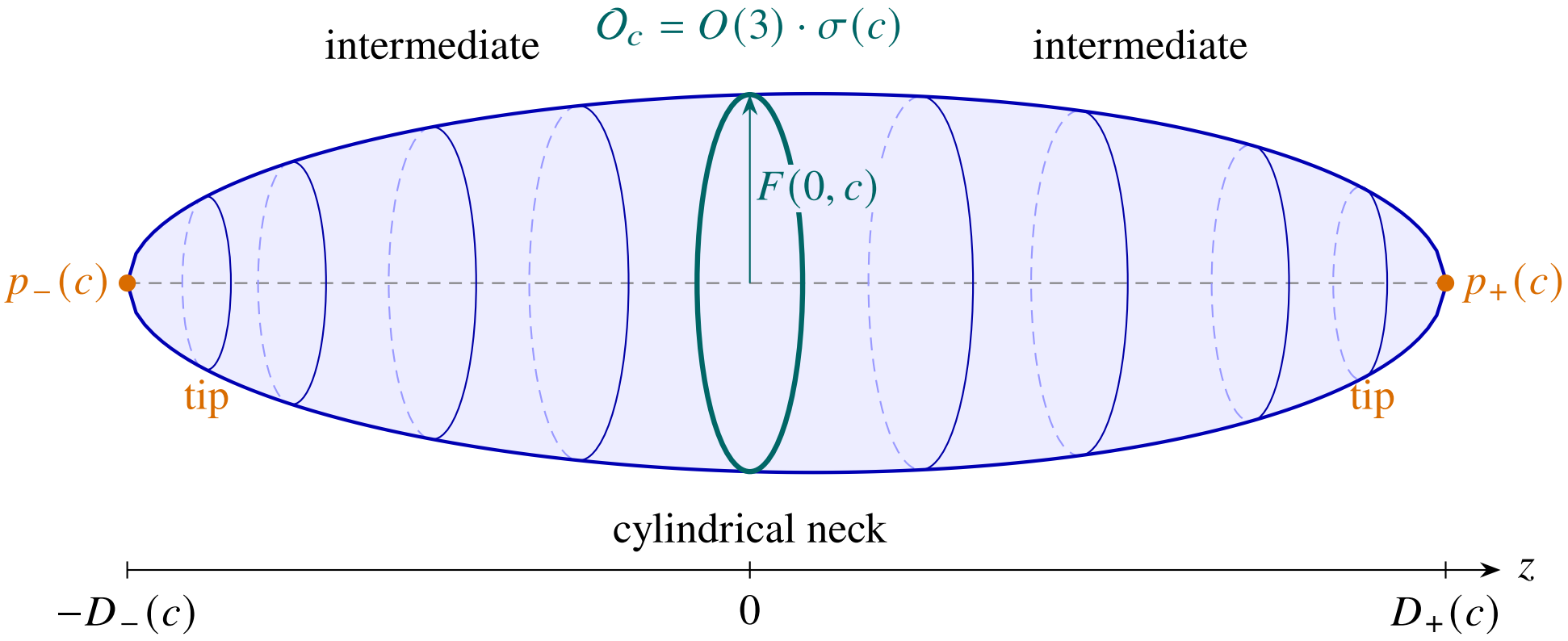
Figure~\ref{fig:reflection-level-regions} shows the neck, intermediate,
and tip regions.

\begin{figure}[H]
\centering
\begin{tikzpicture}[font=\small,>=Stealth]
 \fill[blue!7]
  plot[domain=0:10.8,samples=101]
   (\x,{1.55*sqrt(max(0,1-((\x-5.4)/5.4)^2))*(1+.04*(\x-5.4)/5.4)})
  -- plot[domain=10.8:0,samples=101]
   (\x,{-1.55*sqrt(max(0,1-((\x-5.4)/5.4)^2))*(1+.04*(\x-5.4)/5.4)}) -- cycle;
 \draw[gray,densely dashed] (0,0)--(10.8,0);
 \foreach \x in {.65,1.35,2.5,3.7,5.1,6.5,7.8,9.2,10.1} {
  \pgfmathsetmacro{\r}{1.55*sqrt(1-((\x-5.4)/5.4)^2)*(1+.04*(\x-5.4)/5.4)}
  \draw[blue!40,densely dashed]
   (\x,\r) arc[start angle=90,end angle=270,x radius={.28*\r},y radius=\r];
  \draw[blue!65!black]
   (\x,-\r) arc[start angle=-90,end angle=90,x radius={.28*\r},y radius=\r];
 }
 \draw[thick,blue!70!black]
  plot[domain=0:10.8,samples=151]
   (\x,{1.55*sqrt(max(0,1-((\x-5.4)/5.4)^2))*(1+.04*(\x-5.4)/5.4)});
 \draw[thick,blue!70!black]
  plot[domain=0:10.8,samples=151]
   (\x,{-1.55*sqrt(max(0,1-((\x-5.4)/5.4)^2))*(1+.04*(\x-5.4)/5.4)});
 \pgfmathsetmacro{\rref}{1.55*sqrt(1-((5.1-5.4)/5.4)^2)*(1+.04*(5.1-5.4)/5.4)}
 \draw[very thick,teal!80!black] (5.1,0) ellipse[x radius={.28*\rref},y radius=\rref];
 \draw[->,teal!80!black] (5.1,0)--(5.1,\rref)
  node[midway,right,fill=blue!7,inner sep=1pt] {$F(0,c)$};
 \node[above,teal!80!black] at (5.1,1.8) {$\mathcal O_c=O(3)\cdot\sigma(c)$};
 \node[above] at (2.5,1.7) {intermediate};
 \node[above] at (8.3,1.7) {intermediate};
 \fill[orange!85!black] (0,0) circle (2pt) node[left] {$p_-(c)$};
 \fill[orange!85!black] (10.8,0) circle (2pt) node[right] {$p_+(c)$};
 \node[orange!85!black] at (.65,-.95) {tip};
 \node[orange!85!black] at (10.2,-.95) {tip};
 \node[below] at (5.1,-1.75) {cylindrical neck};
 \draw[->] (0,-2.35)--(11.25,-2.35) node[right] {$z$};
 \foreach \x/\lab in {0/{-D_-(c)},5.1/{0},10.8/{D_+(c)}} {
  \draw (\x,-2.28)--(\x,-2.42);
  \node[below] at (\x,-2.42) {$\lab$};
 }
 \node[below,align=center,text width=12cm] at (5.4,-3.05)
  {$c=f$, $T=\log c$, $\xi=z/\sqrt c$\\[3pt]
   neck: $\displaystyle\frac{F(\sqrt c\,\xi,c)}{\sqrt c}
    =\sqrt2-\frac{\xi^2-2}{4\sqrt2\,T}+o(T^{-1})$ for bounded $\xi$\\[3pt]
   each tip: $D_\pm(c)=(2+o(1))\sqrt{cT}$,
   $r_c^\pm=(1+o(1))T/c$; length scale $\sqrt{c/T}$};
\end{tikzpicture}
\caption{Three-dimensional schematic of a compact potential level,
with the asymptotics of Proposition~\ref{reflgeom:asymptotics}.}
\label{fig:reflection-level-regions}
\end{figure}

We first use the Gauss equation to relate the radial sectional curvature of a potential level to the ambient Ricci eigenvalues.

\begin{lem}
\label{lem:reflection-level-ricci}
Let $(M^4,g,f)$ be a normalized steady gradient soliton with
nonnegative sectional curvature and an isometric $O(3)$ action
preserving $f$, with principal orbits $S^2$. On a regular level,
we write the induced metric as
\[
 \gamma=\mathrm{d}z^2+F(z)^2g_{S^2},\qquad
 q=|\nabla f|,\qquad k_{\rm rad}=-{\partial_z^2 F}/F.
\]
If $\kappa_1\le\kappa_2$ are the two smallest ambient Ricci
eigenvalues, then
\begin{equation}
                 \kappa_1+\kappa_2\ge q^2k_{\rm rad}.
\end{equation}
The inequality extends continuously to every smooth pole of the
level. In particular, if $q\ge q_*>0$ and
$k_{\rm rad}\ge b/(c\log c)$ on every sufficiently late level
$\{f=c\}$, then for some $b'>0$ and sufficiently large $c_1$,
\[
 \kappa_1+\kappa_2\ge\frac{b'}{(1+f)\log(2+f)}
 \quad\text{on }\{f\ge c_1\}.
\]
\end{lem}
\begin{proof}
Set $n_f:=\nabla f/q$ and let ${\mathsf R_\top}$ be the restriction of ambient
Ricci to the tangent space of the level, viewed as an endomorphism
using $\gamma$. The second fundamental form is
$\mathrm{II}:={\mathsf R_\top}/q$.
Set $N:=\Rm(n_f,\cdot,n_f,\cdot)|_{T\Sigma}$.
The contracted Gauss equation and \eqref{eq:normalization} give
\begin{align}
 \Ric_\gamma
 &=\mathsf R_\top-N+(\tr_\gamma\mathrm{II})\mathrm{II}
                                      -\mathrm{II}^2\notag\\
 &=\mathsf R_\top-N
    +q^{-2}\{(\mathrm R-\Ric(n_f,n_f))\mathsf R_\top
                                      -\mathsf R_\top^2\},\notag\\
 q^{-2}\mathsf R_\top-\Ric_\gamma
 &=N+q^{-2}\{(1-q^2-\mathrm R+\Ric(n_f,n_f))
                            \mathsf R_\top+\mathsf R_\top^2\}\notag\\
 &=N+q^{-2}\Ric(n_f,n_f)\mathsf R_\top
                            +q^{-2}\mathsf R_\top^2.
\end{align}
Here $\mathrm{II}^2$ and $\mathsf R_\top^2$ use the induced metric.
Hence
\begin{equation}\label{eq:reflection-positive-level-error}
\begin{aligned}
 q^{-2}{\mathsf R_\top}&=\Ric_\gamma+E,\\
 E&=\Rm(n_f,\cdot,n_f,\cdot)
        +q^{-2}\Ric(n_f,n_f){\mathsf R_\top}+q^{-2}{\mathsf R_\top}^2\ge0.
\end{aligned}
\end{equation}
All three terms in $E$ are nonnegative quadratic forms. The Gauss
equation also gives nonnegative sectional curvature for $\gamma$;
in particular, $k_{\rm orb}=(1-(\partial_z F)^2)/F^2\ge0$.

Let $e_0:=\partial_z$ be the unit level meridian and let
$e_1,e_2$ be orthonormal orbital vectors. Rotational invariance
gives a repeated orbital Ricci eigenvalue $\rho$, with no mixed
terms between the orbital plane and $\operatorname{span}\{n_f,e_0\}$.
Equation \eqref{eq:reflection-positive-level-error} implies
\[
 \Ric(e_0,e_0)\ge2q^2k_{\rm rad},\qquad
 \rho\ge q^2(k_{\rm rad}+k_{\rm orb})\ge q^2k_{\rm rad}.
\]
We write $\eta_1,\eta_2\ge0$ for the eigenvalues of the remaining
two-dimensional Ricci block. Its trace satisfies
\[
 \eta_1+\eta_2
 =\Ric(n_f,n_f)+\Ric(e_0,e_0)
 \ge\Ric(e_0,e_0)\ge2q^2k_{\rm rad}.
\]
The ambient spectrum is $\{\eta_1,\eta_2,\rho,\rho\}$.
Writing $k=k_{\rm rad}\ge0$, the three possible pairs satisfy
\begin{equation}
 \kappa_1+\kappa_2\ge
 \begin{cases}
 \eta_1+\eta_2\ge2q^2k,&\text{both entries are in the quotient block},\\
 \min(\eta_1,\eta_2)+\rho\ge\rho\ge q^2k,
                         &\text{one entry is orbital},\\
 2\rho\ge2q^2k,&\text{both entries are orbital}.
 \end{cases}
\end{equation}
The pair bound extends to the poles by smoothness.
Since $c\log c\le (1+c)\log(2+c)$, this proves the level Ricci estimate.
\end{proof}

In the non-Bryant case, we next describe the cylindrical limit on the thick part and estimate the error in the Ricci evolution of the level metrics.

\begin{lem}\label{reflgeom:thick}
In the non-Bryant branch above, the following assertions hold.
\begin{enumerate}[label=\textup{(\roman*)},ref=\textup{(\roman*)}]
\item There are constants $b,C>0$ such that
\[
 \mathrm R\ge\frac b{1+f},\qquad \mathrm R u^2\le C
 \qquad\text{on }M.
\]
On each end of the fixed axis, $f\mathrm R\to\infty$.
\item For every $\delta>0$ and every sequence $x_i$ with
$f(x_i)\to\infty$ and $u(x_i)\ge\delta\sqrt{f(x_i)}$, we put
$\lambda_i:=\mathrm R(x_i)$. Then $\lambda_i\to0$ and
\[
 (M,\lambda_i g,x_i)\longrightarrow
 (S^2\times\mathbb R^2,g_{\rm cyl},(\vartheta_0,0))
\]
in the pointed smooth equivariant sense. Explicitly, after passing to
a subsequence and identifying the rotation groups, there are pointed
$O(3)$-equivariant embeddings from an exhaustion of the limit by compact
domains into $M$ whose pullback metrics converge to $g_{\rm cyl}$
in $C^k$ for every $k$. The limiting action is the standard action
on $S^2$ and is trivial on $\mathbb R^2$; $\vartheta_0\in S^2$ is any chosen basepoint.
Uniformly on $\{f\ge a,\ u\ge\delta\sqrt f\}$ as $a\to\infty$, we obtain
\[
 \mathrm R u^2\to2,\qquad |\nabla_hu|_h\to0,\qquad X(u^2)\to2.
\]
\item We fix any $a_0>0$. On the exterior $\{f\ge a_0\}$,
$q\ge q_0(a_0)>0$. We identify its levels by the flow of $X/q^2$,
parametrized by $c=f$. With $\Ric_{\rm orb}$ denoting the
ambient Ricci eigenvalue in a unit orbit direction, set
\[
 E:=q^{-2}\Ric_g|_{T\{f=c\}}-\Ric_{\gamma_c}.
\]
Then, on every level with $c\ge a_0$, we obtain
\begin{equation}\label{reflgeom:level-evolution}
 \partial_c\gamma_c=2\Ric_{\gamma_c}+2E,
 \qquad E\ge0,\qquad
 |(\nabla^{\gamma_c})^j E|_{\gamma_c}\le C_j\mathrm R^{2+j/2}
 \quad(j\ge0).
\end{equation}
Here $\partial_c$ uses the identification by the flow of $X/q^2$.
In signed level arclength $z$, away from the poles, we obtain
\begin{equation}\label{reflgeom:error-components}
\begin{aligned}
 E&=E_{\rm rad}\mathrm{d}z^2+E_{\rm orb}g_{S^2},\\
 |\partial_z^jE_{\rm rad}|&\le C_jF^{-4-j},\\
 |\partial_z^jE_{\rm orb}|&\le C_jF^{-2-j}
 \quad(j\ge0).
\end{aligned}
\end{equation}
The constants in these exterior estimates may depend on $a_0$ and $j$.
\end{enumerate}
\end{lem}
\begin{proof}
The generator estimate \cite[equation~(7.6)]{FangO3} gives $\mathrm R u^2\le C$. The soliton identities and
the scale-invariant curvature estimates
\begin{equation}\label{reflgeom:curvature-derivatives}
                 |\nabla^j\Rm|\le C_j \mathrm R^{1+j/2}
\end{equation}
hold throughout this normalized noncollapsed ancient-flow class
\cite[Corollary~A.9]{CMZ}. To check that this result applies, the
canonical flow has bounded curvature on compact time intervals,
Hamilton's trace Harnack inequality, nonnegative Ricci curvature,
$|\Rm|\le C \mathrm R$, and a lower Nash entropy bound supplied by
noncollapsing; these are the hypotheses of the class in \cite[Appendix A]{CMZ}.

We fix a positive regular level. Along every outward normal trajectory
$\mathrm R$ is nonincreasing, so $q$ is bounded below by its positive minimum
on the starting level. Every point of a later level lies on one of
these trajectories, by properness and absence of further critical
points. Since $|\Delta \mathrm R|\le C \mathrm R^2$, the scalar soliton equation gives
\[
 0\le-X\mathrm R=\Delta \mathrm R+2|\Ric|^2\le C \mathrm R^2,
 \qquad 0\le \frac{\mathrm{d}}{\mathrm{d}f}(\mathrm R^{-1})\le C.
\]
Let $a>0$ be the starting level and
$M_a:=\max_{\{f=a\}}\mathrm R^{-1}$. Along each normal trajectory,
\begin{equation}
 \mathrm R(x)^{-1}
 =\mathrm R(x_a)^{-1}
    +\int_a^{f(x)}\frac{2\Ric(n_f,n_f)}{\mathrm R^2}\,\mathrm{d}\zeta
 \le M_a+C(f(x)-a)\le C_a(1+f(x)).
\end{equation}
The minimum of $(1+f)\mathrm R$ on $\{f\le a\}$ is positive;
decreasing $b$ proves the scalar lower bound in assertion~(i).

At a point on the axis, the isotropy representation is
$\mathbb R\oplus\mathbb R^3$. Scalar-normalized compactness and
dimension reduction \cite[Theorems~1.2--1.3]{CMZ} give a
$B^3\times\mathbb R$ product or a round $S^2\times\mathbb R^2$ limit.
The shrinking $S^3\times\mathbb R$ alternative is excluded by
\cite[Theorem~5.2]{CMZ}, since the soliton is not Bryant.
The normalized infinitesimal rotations vanish at the base point and
retain their standard, nonzero first derivatives. Their Jacobi
equations give convergent fields on every fixed limit ball. Thus, the
limit has a nontrivial $SO(3)$ action fixing its base point. The round
product has no such action: $SO(3)$ acts trivially on its Euclidean
factor and transitively on its spherical factor. The limit is therefore
$B^3\times\mathbb R$, based at its tip.
On an outward axis ray let $e$ be its unit tangent. If $\mathrm R$ tends to a
positive limit, $f\mathrm R\to\infty$ immediately. Otherwise $q\to1$, and
the scalar time derivative at the tip of the limiting Bryant flow is
zero. Smooth canonical flow convergence yields
\[
 \frac{2q^2\Ric(e,e)}{\mathrm R^2}\longrightarrow0,
 \qquad \frac{\mathrm{d}}{\mathrm{d}f}(\mathrm R^{-1})=\frac{2\Ric(e,e)}{\mathrm R^2}\longrightarrow0.
\]
For every $\varepsilon>0$, we choose $a_\varepsilon$ beyond which
$\frac{\mathrm{d}}{\mathrm{d}f}(\mathrm R^{-1})\le\varepsilon$. Along either axis end,
\[
 0\le\frac1{f\mathrm R}
 \le\frac{\mathrm R(a_\varepsilon)^{-1}
                    +\varepsilon(f-a_\varepsilon)}f,
 \qquad \limsup_{f\to\infty}\frac1{f\mathrm R}\le\varepsilon.
\]
Letting $\varepsilon\downarrow0$ proves $f\mathrm R\to\infty$ on each end.

We consider a thick sequence $x_i$, and set $\lambda_i:=\mathrm R(x_i)$.
The bounds in assertion (i) imply
\[
 0<b_\delta\le\lambda_i f(x_i)\le C_\delta,
 \qquad 0<b'_\delta\le\lambda_i u(x_i)^2\le C,
 \qquad \lambda_i\to0.
\]
The rotation fields retain a two-dimensional orbit in every pointed
limit. If the limit were a Bryant product, its fixed line would yield
nearby actual fixed points $y_i$ at bounded scalar-normalized distance.
We choose a small strongly
convex ball about a fixed point in the limit; the corresponding
$SO(3)$ orbit has diameter tending to zero. The unique minimizer of
the Haar-averaged squared distance to that orbit is fixed by the group.
It lies on the actual axis. Smooth convergence and the Lipschitz bound
for $f$ then give
\[
 \mathrm R(y_i)/\lambda_i\asymp1,\qquad
 |f(y_i)-f(x_i)|=O(\lambda_i^{-1/2})=O(\sqrt{f(x_i)}).
\]
Consequently,
\[
 f(y_i)\mathrm R(y_i)
 =\frac{f(y_i)}{f(x_i)}\,
   \frac{\mathrm R(y_i)}{\lambda_i}\,
   \lambda_i f(x_i)\le C,
\]
contradicting $f\mathrm R\to\infty$ on the axis. Thus every limit is the
round product. Its orbit radius is $\sqrt2$ and its orbit Ricci
eigenvalue is $1/2$, proving the three uniform limits in assertion~(ii).
The rescaled functions $\sqrt{\lambda_i}(f-f(x_i))$ have gradient
converging to a unit parallel field, because their Hessians are
$\sqrt{\lambda_i}\Ric_{\lambda_i g}$. Therefore the potential
levels converge to $S^2\times\mathbb R$ as well.

The exact positive formula for $E$ is
\eqref{eq:reflection-positive-level-error}. The improvement from
linear to quadratic curvature size follows from the full-index identity
\begin{equation}\label{reflgeom:normal-curvature}
 \Rm(X,\cdot,X,\cdot)
 =-\tfrac12\Hess \mathrm R-\Ric^2+\Delta\Ric+2\Rm(\Ric),
\end{equation}
where $\Rm(\Ric)_{ij}:=\sum_{a,b}\Rm(e_i,e_a,e_j,e_b)\Ric_{ab}$
in an ambient orthonormal frame and $(\Ric^2)_{ij}:=\sum_a\Ric_{ia}\Ric_{aj}$.
It follows by differentiating $\mathrm{d}\mathrm R=-2\Ric(X,\cdot)$ and using
the steady Ricci equation. We differentiate this identity before
restricting its slots to the level. Writing $\mathfrak R_X=\Rm(X,\cdot,X,\cdot)$, differentiation of
\eqref{reflgeom:normal-curvature} gives
\begin{align*}
 |\nabla^j\mathfrak R_X|
 &\le C_j\left(|\nabla^{j+2}\Rm|
       +\sum_{a=0}^j|\nabla^a\Rm|\,|\nabla^{j-a}\Rm|\right)
 \le C_j\mathrm R^{2+j/2},\\
 E&=q^{-2}\mathfrak R_X|_{T\Sigma}
    +q^{-2}\Ric(n_f,n_f)\mathsf R_\top+q^{-2}\mathsf R_\top^2.
\end{align*}
When differentiating this expression, $\nabla X=\Ric^\sharp$,
$q\ge q_0>0$, and $\nabla q=q^{-1}\Ric(X,\cdot)$ control the normal
and lapse factors. Conversion to intrinsic derivatives adds
$\mathrm{II}=q^{-1}\Ric|_{T\Sigma}$ and its derivatives. Thus
\[
 |(\nabla^{\gamma_c})^jE|
 \le C_j\left(\mathrm R^{2+j/2}
    +\sum_{a=0}^j\mathrm R^{1+a/2}\mathrm R^{1+(j-a)/2}\right)
 \le C_j\mathrm R^{2+j/2},
\]
which proves \eqref{reflgeom:level-evolution}.
Along a meridian choose unit orbital fields by parallel transport.
Since $\mathrm R u^2\le C$, $|{\partial_z F}|\le1$, and the Gauss equation bounds
$|{\partial_z^2 F}|\le C \mathrm R F$, differentiation of
$E_{\rm orb}=F^2E(e,e)$ gives \eqref{reflgeom:error-components}.
Higher derivatives follow by the same finite induction and
\eqref{reflgeom:curvature-derivatives}.
\end{proof}

Strict concavity makes the maximum of $F(\cdot,c)$ unique and nondegenerate;
hence its location and $U(c)$ are smooth for $c>0$. At the maximizing
point $z=z_*(c)$, we have ${\partial_z F}=0$, so
\eqref{reflgeom:level-evolution} and
\eqref{eq:reflection-positive-level-error} give
\begin{equation}\label{eq:normalized-maximum-derivative}
 \frac12\frac{\mathrm{d}}{\mathrm{d}c}U(c)^2
 =U(c)(\partial_c F)(z_*(c),c)
 =1-U(c)(\partial_z^2 F)(z_*(c),c)+E_{\rm orb}(z_*(c),c)
 \ge1.
\end{equation}
For $0<a<c$, we integrate \eqref{eq:normalized-maximum-derivative} to obtain
\[
 U(c)^2-2c\ge U(a)^2-2a\ge-2a.
\]
All positive levels exist because $f$ is proper with unique minimum
$f(p)=0$. Let $a\downarrow0$ and obtain
\begin{equation}\label{eq:normalized-maximum-lower-bound}
 U(c)^2\ge2c,\qquad c=f>0.
\end{equation}

The next lemma improves a positive-power envelope for the maximum
radius. We center its heat rectangle at a transported orbit which
is a maximum only at the terminal level.

\begin{lem}\label{reflgeom:power-improvement}
If there are
$\alpha_0>0$, $C_0<\infty$, and $c_0>0$ such that for every
$c\ge c_0$,
\[
       2c\le U(c)^2\le2c+C_0 c^{1-\alpha_0},
\]
then there are $c_1\ge c_0$ and $C'<\infty$ such that for all $c\ge c_1$,
\[
 0\le U(c)^2-2c\le C'c^{2/5}.
\]
The constants may depend on the soliton, $\alpha_0,C_0,c_0$.
\end{lem}
\begin{proof}

Let
\[
 Q_r(v)=v{\partial_r^2 v}-\tfrac12(\partial_r v)^2+r^{-2}(1-v)(r{\partial_r v}+2v).
\]
The singular Bryant barriers of \cite[Section~2]{BrendleAncient},
with the quantitative residual in \cite[Proposition~2.19 and
Corollary~2.21]{MMS}, are positive $C^1$, piecewise $C^2$ functions
$\psi_a$ on $[r_*/a,1+a^{-2}/100]$ such that
\begin{gather}
 \psi_a(r_*/a)\ge3/2,\quad \psi_a\ge a^{-4}/32,
 \quad \psi_a(x)\le2a^{-2}x^{-2}\quad(x\ge N/a),
 \label{reflgeom:barrier-size}\\
 Q_x(\psi_a)-x\frac{\mathrm{d} \psi_a}{\mathrm{d}x}\le
 \begin{cases}-d a^{-4}x^{-5},&x\ge N/a,\\-d a,&x\le N/a.
 \end{cases}\label{reflgeom:barrier-defect}
\end{gather}
The constants $r_*,N,d>0$ are fixed.

Suppose the envelope holds with $0<\alpha\le3/5$, and put
\[
 \upsilon:=\min\{\alpha/(1-\alpha),2/3\},\qquad
 \varepsilon=\alpha^2/100.
\]
For fixed large $a$ set $d_a:=K a^{2/\upsilon}$ and use
$\psi_a(r/\sqrt{2c+d_a})$ separately on the two monotone halves.
For $c\ge K^2a^{2/\upsilon}$ its outer endpoint exceeds $U(c)$.
Indeed, for $Y=U(c)^2$, weighted arithmetic--geometric mean gives
\[
 \frac{d_a}{Y}+\delta a^{-2}
 \ge C_\delta K^\alpha Y^{-\alpha}
       a^{2\alpha/\upsilon-2(1-\alpha)}.
\]
The last exponent is nonnegative. We fix $\delta>0$ sufficiently small
and then take $K$ large, depending on this choice, to dominate $(Y-2c)/Y$.

In the orbit radius coordinate $r=F$, we put $v:=(\partial_z F)^2$.
Equation \eqref{reflgeom:level-evolution} gives the exact equation
\begin{equation}
 -{\partial_c v}=Q_r(v)+2vE_{\rm rad}+r^{-1}(\partial_r v)E_{\rm orb}
                        -2v{\partial_r(E_{\rm orb}/r)}.
\end{equation}
Here ${\partial_r v}=2{\partial_z^2 F}<0$. By \eqref{reflgeom:error-components} and
$E\ge0$, its error is bounded above by $C\sqrt v\,r^{-4}$.
At a contact with the barrier this is dominated by its strict
residual whenever $c+d_a/2\ge D a^3$. This follows by multiplying
both quantities by $r^4$: in the outer region their relevant sizes
are $(c+d_a/2)a^{-4}x^{-1}$ and $Ca^{-1}x^{-1}$; in the inner
region the positive quantity is at least a constant times
$(c+d_a/2)a^{-3}$. Since $2/\upsilon\ge3$, the chosen threshold suffices.
For each fixed $a$, thick-band cylindricality initializes the
comparison as $c\to\infty$. The inner boundary has barrier value
at least $3/2>v$, and the maximum has $v=0$. A last-contact
argument in the reversed time $-c$ proves the comparison on both
halves. Only afterwards choose $a$ by $c=K^2a^{2/\upsilon}$. We obtain
\begin{equation}\label{reflgeom:slope-gain}
                    (\partial_z F)^2\le Cc^{-\upsilon}\quad(F\ge\sqrt c).
\end{equation}

We fix a terminal level $c_0$ and transport its maximum by $X/q^2$;
we measure $z$ from that trajectory. The orbital evolution at $z=0$ is
\[
 \tfrac12{\partial_c(F(0,c)^2)}=1-(\partial_z F)(0,c)^2-F(\partial_z^2 F)(0,c)+E_{\rm orb}(0,c).
\]
A first-crossing argument using \eqref{reflgeom:slope-gain} gives
$F(0,c)^2\ge2c-Cc^{1-\alpha}$ for all $c\ge c_0$.
Integrating the square-root slope estimate, as long as $F\ge\sqrt c$,
gives, for $|z|\le c^{(1+\varepsilon)/2}$,
\[
 F(z,c)^2\ge2c-Cc^{1-\alpha}
                 -Cc^{1+(\varepsilon-\upsilon)/2}
             \ge2c(1-Cc^{-\alpha/8}).
\]
This lower bound itself rules out the first crossing of $F=\sqrt c$.
Therefore the full rectangle
\[
 |z|\le\ell_0:=c_0^{(1+\varepsilon)/2},\qquad
 c_0\le c\le c_0+\ell_0^2
\]
exists and is thick.

Set $H:=F^2/2-c$ and
$B:=({\partial_z F}/F)(0,c)-\int_0^z {\partial_\zeta F}(\zeta,c)^2/F(\zeta,c)^2\,\mathrm{d}\zeta$.
The arclength shift satisfies
${\partial_z \beta}=-2{\partial_z^2 F}/F+E_{\rm rad}$ and $\beta(c,0)=0$.
Consequently
\begin{align}
 -{\partial_c F}&={\partial_z^2 F}-(1+(\partial_z F)^2)/F+2(\partial_z F)B-E_{\rm orb}/F
                  +(\partial_z F)\int_0^zE_{\rm rad}(\zeta,c)\,\mathrm{d}\zeta,\label{reflgeom:profile}\\
 -{\partial_c H}-{\partial_z^2 H}&=-S,\qquad
 S=2(\partial_z F)^2-2F(\partial_z F)B+E_{\rm orb}-F(\partial_z F)\int_0^zE_{\rm rad}(\zeta,c)\,\mathrm{d}\zeta.
\end{align}
On the rectangle, $|S|\le Cc_0^{-\upsilon}$: the primitive terms have
sizes at most $Cc^{-3\upsilon/2+\varepsilon/2}$ and
$Cc^{-1-\upsilon/2+\varepsilon/2}$, and $E_{\rm orb}=O(c^{-1})$.
On the smaller region $|z|\le2\sqrt{c_0}$, $c_0\le c\le2c_0$,
thick-band smooth geometry gives $|\partial_z^mS|\le C_mc_0^{-m/2}$.
On a smaller interval, scaled spatial interpolation gives
\begin{align}\label{detail:barrier-source-interpolation}
 \|\partial_zS\|_\infty
 &\le C\|S\|_\infty^{1-1/m}
                 \|\partial_z^mS\|_\infty^{1/m}
       +Cc_0^{-1/2}\|S\|_\infty\notag\\
 &\le Cc_0^{-1/2-\upsilon+\upsilon/m}
 \le Cc_0^{-1/2-\upsilon+\varepsilon/2},
\end{align}
where we choose $m\ge2\upsilon/\varepsilon$.

In time $t=-c$, we solve ${\partial_t w}-{\partial_z^2 w}=S$ with zero parabolic boundary
values on the long rectangle. Thus
\begin{equation}\label{detail:rectangle-heat}
 \|w\|_\infty\le Cc_0^{1+\varepsilon-\upsilon},\qquad
 |(\partial_z^2 w)(0,-c_0)|\le Cc_0^{-\upsilon+\varepsilon}.
\end{equation}
For the second derivative estimate in \eqref{detail:rectangle-heat}, let $K_t$ be the Euclidean heat kernel
on $\mathbb R$ and split the time lag at $c_0$.
For long lags, $\|\partial_z^2K_t\|_{L^1}\le C/t$ gives
\[
 C\|S\|_\infty\int_{c_0}^{\ell_0^2}\frac{\mathrm{d}t}t
 \le Cc_0^{-\upsilon}\log(\ell_0^2/c_0)
 \le Cc_0^{-\upsilon+\varepsilon}.
\]
For short lags, we subtract $S(0,-c_0-t)$. The kernel cancellation,
\eqref{detail:barrier-source-interpolation}, and
$\int_{\mathbb R}|\partial_z^2K_t(0,y)||y|\,\mathrm{d}y\le Ct^{-1/2}$ give
\[
 Cc_0^{-1/2-\upsilon+\varepsilon/2}\int_0^{c_0}t^{-1/2}\,\mathrm{d}t
 \le Cc_0^{-\upsilon+\varepsilon/2}.
\]
For $|y|>\sqrt{c_0}$, the Gaussian kernel bound gives the remaining
short-lag contribution
\[
 Cc_0^{-\upsilon}\int_0^{c_0}t^{-1}
             e^{-c_0/(Ct)}\,\mathrm{d}t
 \le Cc_0^{-\upsilon}.
\]
The Dirichlet boundary correction has the same bound with $c_0$
in the exponential replaced by $\ell_0^2\ge c_0$.

We take $C_0=Cc_0^{(1+\varepsilon)(1-\alpha)}$ above
$\sup H+\|w\|_\infty$ on this rectangle. This is possible since
$1+\varepsilon-\upsilon<(1+\varepsilon)(1-\alpha)$. The function $V=C_0-H-w$ is nonnegative and caloric.
At its terminal center, $V\le CC_0$; on its lateral boundary,
$V\le Cc_0^{(1+\varepsilon)(1-\alpha/8)}$.
The positive-caloric estimate of \cite[Proposition~A.2]{ABDS}
on a unit rectangle is
\[
 |(\partial_x^2 v)(0,0)|\le C\mu^{-2}v(0,0)
       +Ce^{-1/(8\mu)}\sup_{\{\pm1\}\times[-1,0]}v,
 \qquad0<\mu<1.
\]
We apply the unit-rectangle estimate to the parabolically rescaled caloric function
\[
 \widetilde V(x,s):=V(\ell_0x,-c_0+\ell_0^2s),
 \qquad |x|\le1,\quad -1\le s\le0,
\]
where $V$ is expressed in the time variable $t=-c$. Since
${\partial_x^2\widetilde V}(0,0)=\ell_0^2(\partial_z^2 V)(0,-c_0)$, we take
$\mu=c_0^{-\varepsilon^2}$ and obtain
\[
 |(\partial_z^2 H)(0,c_0)|\le
Cc_0^{-(1+\varepsilon)\alpha+2\varepsilon^2}
       +Cc_0^{-\upsilon+\varepsilon}
 \le Cc_0^{-\alpha-\alpha^3/200}.
\]
At this terminal point ${\partial_z F}=0$, so differentiating the actual maximum
gives
\[
 \frac{\mathrm{d}}{\mathrm{d}c}(U^2)/2=1-U{\partial_z^2 F}+E_{\rm orb}
        \le1+Cc^{-\alpha-\alpha^3/200}+Cc^{-1}.
\]
Integration improves the envelope exponent to
$\min\{3/5,\alpha+\alpha^3/400\}$. Starting at any positive
$\alpha_0$, finitely many iterations reach $3/5$.
\end{proof}

\begin{lem}
\label{reflgeom:ambient-barrier}
If there are $E_0,c_0>0$ such that
$U(c)^2-2c\le E_0U(c)$ for every $c\ge c_0$, then there is $C<\infty$ such that
\[
 |\nabla (u^2)|_g\le C\qquad\mathrm{on}\quad M.
\]
The constant may depend on $E_0,c_0$, and the soliton.
\end{lem}
\begin{proof}
The quotient identities give $V:=|\nabla_hu|^2\le1$ and
$0<Xu\le C/u$. Lemma~\ref{reflgeom:thick} gives the required
uniform thick-band convergence $V\to0$ and a positive lapse on
late levels. The assumed maximum envelope implies
$u^2-2c\le E_0u$ at every smaller radius: $t^2-E_0t$ is increasing
for $t\ge E_0/2$, and is nonpositive below that threshold.
Properness makes the potential slabs compact. Thus \cite[Lemma~7.21(iii)]{FangO3} gives
$V\le\phi_B(u/\sqrt{K_0})$ for $u>r_*\sqrt{K_0}$.
Here $\phi_B$ is the singular Bryant squared-slope profile in
\cite[Lemma~7.21(iii)]{FangO3}, satisfying $\phi_B(t)=t^{-2}+O(t^{-4})$ as $t\to\infty$.
Writing $t=u/\sqrt{K_0}$, we obtain
\[
 u^2V\le
 \begin{cases}
 K_0t^2\phi_B(t)\le K_0\sup_{s\ge r_*}s^2\phi_B(s),&u>r_*\sqrt{K_0},\\
 u^2\le r_*^2K_0,&u\le r_*\sqrt{K_0}.
 \end{cases}
\] On the exterior principal region,
rotational invariance and the quotient metric therefore give
\[
 |\nabla_g(u^2)|_g^2
 =4u^2|\nabla_hu|_h^2
 =4u^2V\le C.
\]
Smoothness of $u^2$ extends the exterior bound across the axis.
Increasing $C$ on the compact sublevel proves the global gradient bound.
\end{proof}

The gradient barrier and the sector-ridge obstruction of
\cite[Lemmas~7.17, 7.19 and Corollary~7.20]{FangO3} exclude the
positive spectral alternative before scalar decay is known.

\begin{lem}
\label{reflgeom:no-gradient}
Under the preceding hypotheses,
\[
 \sup_M|\nabla (u^2)|_g=\infty.
\]
Consequently no eventual envelope
$2c\le U(c)^2\le2c+Cc^{1-\alpha}$ with $\alpha>0$ is possible.
\end{lem}
\begin{proof}
Set $W:=u^2$ and suppose $|\nabla W|\le C_0$. On each outward axis end, we use a unit-speed parametrization $\gamma(s)$ and write
$\frac{\mathrm{d}}{\mathrm{d}s}(f\circ\gamma)=b_\pm+o(1)$, where $b_\pm>0$, and
$\mathrm R\to L_\pm=1-b_\pm^2$. Neither scalar limit can vanish.
Indeed, suppose $\mathrm R(x_i)\to0$ along one axis end. For fixed
$A<\infty$, the bound $|\nabla(\mathrm R^{-1/2})|\le C$ gives
\[
 \sup_{B(x_i,A)}\mathrm R
 \le\bigl(\mathrm R(x_i)^{-1/2}-CA\bigr)^{-2}\longrightarrow0.
\]
Along a unit geodesic normal to the axis at $x_i$, the rotational
Jacobi field has scalar length $u_i$ with
\[
 u_i(0)=0,\quad \frac{\mathrm{d}u_i}{\mathrm{d}r}(0)=1,\qquad
 u_i(r)=r-\int_0^r(r-s)K_i(s)u_i(s)\,\mathrm{d}s.
\]
Since $|K_i|\le C\sup_{B(x_i,A)}\mathrm R\to0$, this identity and its
first derivative give $u_i(r)\to r$ and
$\frac{\mathrm{d}u_i}{\mathrm{d}r}(r)\to1$ on each fixed interval. Hence
\[
 C_0\ge|\nabla W|
 \ge2u_i(r)\frac{\mathrm{d}u_i}{\mathrm{d}r}(r)\longrightarrow2r,
\]
contradicting the choice of fixed $r>C_0/2$.

The quotient sector therefore has positive angle by
\cite[Theorem~7.10]{FangO3}. Its axis ends give distinct
boundary rays. Their arclength speed is one. Indeed, convexity and $f(p)=0$ give
\[
 \frac{f(\gamma(s))/s}{\frac{\mathrm{d}}{\mathrm{d}s}(f\circ\gamma)(s)}
 \le\frac{d(p,\gamma(s))}{s}\le1,
 \qquad
 \frac{f(\gamma(s))/s}{\frac{\mathrm{d}}{\mathrm{d}s}(f\circ\gamma)(s)}
 \longrightarrow\frac{b_\pm}{b_\pm}=1.
\] We apply
\cite[Lemma~7.17]{FangO3} with $a_-=-b_-$ and $a_+=b_+$.
The limiting squared radius is
\[
 W_\infty(x,y)=
 \begin{cases}2x-2b_-y/\sqrt{L_-},&y\ge0,\\
               2x+2b_+y/\sqrt{L_+},&y\le0.
 \end{cases}
\]
Its two slopes at $(1,0)$ are distinct.

We use the exact-level projection and pairwise-distance argument in the
proof of \cite[Corollary~7.20]{FangO3}: we choose samples approaching
$(1,j\delta)$, $j=-2,-1,0,1,2$, and project by $X/|X|^2$ to one
potential level. That argument uses only interior positivity of
$W_\infty$, $\mathrm R W\le C$, and the metric variation
$2|X|^{-2}\Ric$; it applies to a compact meridian interval as well
as to a one-tip ray. Orient the interval increasingly in $y$.
The two outer sample intervals give a positive left slope
$2b_+/\sqrt{L_+}$ and a negative right slope
$-2b_-/\sqrt{L_-}$ in the limit. Taking $\delta\downarrow0$
slowly along the blowdown sequence makes the sample distances
$o(c_i)$, while the central values satisfy $W(p_i)\sim2c_i$.
\cite[Lemma~7.17]{FangO3} also supplies $XW\to2$ as
$u\to\infty$. The quotient has finite total curvature by the meridian conclusion
of \cite[Theorem~7.10]{FangO3}. Together with the global gradient
bound, $\mathrm R W\le C$, and smooth poles of the compact levels,
this verifies alternative (i) of \cite[Lemma~7.19]{FangO3}.
That lemma excludes this alternative.

Finally a positive-power envelope improves by
Lemma~\ref{reflgeom:power-improvement} to
$U(c)^2-2c\le Cc^{2/5}\le E_0U(c)$.
Lemma~\ref{reflgeom:ambient-barrier} would give the excluded global
gradient bound.
\end{proof}

\subsection{Neutral asymptotics and the two caps}\label{sec:neutral-caps}
We pass from the radius estimates to the neutral asymptotics in the neck and the geometry of the two caps.

The following convexity argument converts a coarse bound for both
intrinsic tip distances into ambient scalar decay, without assuming
tip convergence.

\begin{lem}\label{lem:coarse-length-scalar-decay}
We work in the compact-level setting of Lemma~\ref{reflgeom:thick}, with
$f(p)=0$ and $\mathrm R+|\nabla f|^2=1$. We fix a
normal trajectory $\sigma(c)$ with
\[
 f(\sigma(c))=c,\qquad
 \frac{\mathrm{d} \sigma}{\mathrm{d}c}(c)=\frac{\nabla f}{|\nabla f|^2}(\sigma(c)),\qquad
 \mathrm R(\sigma(c))\le C/c.
\]
On $\{f=c\}$, let $D_\pm(c)$ be the meridian distances from
$O(3)\cdot\sigma(c)$ to the two poles. Suppose that, for all large $c$,
\begin{equation}
 D_+(c)+D_-(c)\le C\sqrt c\log c.
\end{equation}
Then, uniformly on $\{f=c\}$ for all large $c$,
\[
 c\le d(p,x)\le c+C\sqrt c\log c,\qquad
 \mathrm R(x)\le C\frac{\log c}{\sqrt c}.
\]
In particular, for each $0<\eta<1/2$ there is $C_\eta$ such that
\begin{equation}\label{reflgeom:weak-decay}
 \mathrm R(x)\le C_\eta(1+d(p,x))^{-\eta}\qquad(x\in M).
\end{equation}
\end{lem}
\begin{proof}
Fix a starting level $c_0$. Along the reference trajectory,
\begin{equation}
\begin{aligned}
 |\partial_c\sigma(c)|
 &=q(\sigma(c))^{-1}
   =(1-\mathrm R(\sigma(c)))^{-1/2}\le1+C/c,\\
 d(p,\sigma(c))
 &\le d(p,\sigma(c_0))+
       \int_{c_0}^c(1+C/s)\,\mathrm{d}s
 \le c+C\log c.
\end{aligned}
\end{equation}
The rotation group fixes $p$, so this distance bound holds on the whole
reference orbit. Every point of $\Sigma_c$ can be joined to that orbit
by a meridian of length at most $\max(D_+,D_-)$. Hence
\begin{equation}
 r_x:=d(p,x)\le c+C\log c+\max(D_+,D_-)
                  \le c+C\sqrt c\log c.
\end{equation}
For a unit-speed minimizing geodesic $\gamma:[0,r_x]\to M$ from
$p$ to $x$, the identity $\nabla^2f=\Ric\ge0$ gives
\begin{equation}
\begin{aligned}
 c&=\int_0^{r_x}\langle\nabla f(\gamma(s)),\frac{\mathrm{d}\gamma}{\mathrm{d}s}(s)\rangle
                  \,\mathrm{d}s
 \le r_x\langle\nabla f(x),\frac{\mathrm{d}\gamma}{\mathrm{d}s}(r_x)\rangle
 \le r_xq(x)\le r_x,\\
 \mathrm R(x)&=1-q(x)^2
 \le1-\frac{c^2}{r_x^2}
 =\frac{(r_x-c)(r_x+c)}{r_x^2}
 \le\frac{2(r_x-c)}{r_x}
 \le C\frac{\log c}{\sqrt c}.
\end{aligned}
\end{equation}
For $0<\eta<1/2$, the distance bounds and
$\log c\le C_\eta c^{1/2-\eta}$ give
\begin{equation}
 \mathrm R(x)\le C\frac{\log c}{\sqrt c}
 \le C_\eta c^{-\eta}
 \le C_\eta'(1+d(p,x))^{-\eta},\qquad c=f(x)\gg1.
\end{equation}
Properness makes the omitted sublevel compact. Increasing $C_\eta'$
completes the proof of \eqref{reflgeom:weak-decay}.
\end{proof}

The neutral profile gives the meridian length bound needed for Lemma~\ref{lem:coarse-length-scalar-decay}, whose preliminary decay estimate then allows us to derive the tip asymptotics and the sharp levelwise scalar-curvature estimate.

\begin{prop}
\label{reflgeom:asymptotics}
There are a level value $c_1>0$ and a smooth
curve $\sigma:[c_1,\infty)\to M$ satisfying
\[
 f(\sigma(c))=c,\qquad
 \frac{\mathrm{d} \sigma}{\mathrm{d}c}(c)=\frac{\nabla f}{|\nabla f|^2}(\sigma(c)),
\]
such that the following assertions hold. The initial point $\sigma(c_1)$
is chosen where $u$ attains its maximum on $\{f=c_1\}$.
We write $c=f$, $T:=\log c$, and $\xi=z/\sqrt c$, where $z$ is
signed level arclength with $z=0$ on the reference orbit
$\mathcal O_c:=O(3)\cdot\sigma(c)$,
and $E=q^{-2}\Ric_g|_{T\{f=c\}}-\Ric_{\gamma_c}$ as in
\eqref{reflgeom:level-evolution}. \begin{enumerate}[label=\textup{(\roman*)},ref=\textup{(\roman*)}]
\item As $c\to\infty$,
\begin{equation}\label{reflgeom:zero-eigenvalue-profile}
 \frac{F(\sqrt c\,\xi,c)}{\sqrt c}
 =\sqrt2-\frac{\xi^2-2}{4\sqrt2\,T}+o_{C^\infty_{\rm loc}}(T^{-1}).
\end{equation}
For every $R<\infty$ and integer $k\ge0$, the remainder has
$C^k([-R,R])$ norm $o(T^{-1})$ in $\xi$.
\item For each fixed $0<\theta<1/2$ there
is $M_0(\theta)$ such that every fixed $M\ge M_0(\theta)$ admits
$c_0(\theta,M)$ with the following estimate for $c\ge c_0$, at all
points where $|z|\ge M\sqrt c$ and $F\ge\theta\sqrt{2c}$:
\begin{equation}\label{reflgeom:intermediate}
 2c-\frac{M^2+C(\theta)}{M^2-2}\frac{z^2}{2T}
 \le F^2\le
 2c-\frac{M^2-C(\theta)}{M^2}\frac{z^2}{2T}.
\end{equation}
\item Let $p_\pm(c)$ be the two poles of $\{f=c\}$ and let
$D_\pm(c)$ be their intrinsic level distances from $\mathcal O_c$, so the poles have signed coordinates
$z=-D_-(c)$ and $z=D_+(c)$, respectively.
Let $r_c^\pm$ denote the scalar curvatures of $\gamma_c$ at these
poles. Separately for each sign,
\begin{equation}\label{reflgeom:tip-asymptotics}
 D_\pm(c)=(2+o(1))\sqrt{cT},\qquad
 r_c^\pm=(1+o(1))T/c.
\end{equation}
The pointed level metrics $(\{f=c\},r_c^\pm\gamma_c,p_\pm(c))$
converge smoothly and
equivariantly to the Bryant three-soliton.
\item On each whole level, for every fixed integer $j\ge0$,
\begin{equation}\label{reflgeom:whole-level-bounds}
\begin{aligned}
 \max F^2&\le Cc,\\
 \max_{\{f=c\}}\mathrm R&=(1+o(1))T/c,\\
 |(\nabla^{\gamma_c})^j E|&\le C_j\mathrm R^{2+j/2}.
\end{aligned}
\end{equation}
\end{enumerate}
\end{prop}
\begin{proof}

The bound \eqref{eq:normalized-maximum-lower-bound} places the radius
maximum in a fixed thick band. Equations~\eqref{eq:normalized-maximum-derivative}
and~\eqref{reflgeom:error-components}, together with Lemma~\ref{reflgeom:thick},
give $\frac{\mathrm{d}}{\mathrm{d}c}(U^2)\to2$.
We choose $c_1$ sufficiently large and a maximum point $\sigma(c_1)$ of
$u$ on $\{f=c_1\}$. Let $\sigma$ solve
$\frac{\mathrm{d} \sigma}{\mathrm{d}c}=X/q^2$ with this initial point. Properness and $q>0$ on
$\{f\ge c_1\}$ ensure that it exists for every $c\ge c_1$.
For fixed $a<2$, thick-band convergence gives, on $u^2=ac$ at late $c$,
\[
 \frac{\mathrm{d}}{\mathrm{d}c}\bigl(u(\sigma(c))^2-ac\bigr)
 =(X/q^2)(u^2)-a=2-a+o(1)>0.
\]
Thus a first crossing cannot occur. Along this trajectory,
\[
 \frac{u(\sigma(c))^2}{c}
 =\frac{u(\sigma(c_1))^2}{c}
   +\frac1c\int_{c_1}^c(2+o(1))\,\mathrm{d}s\longrightarrow2.
\]
This defines a fixed reference with smooth cylindrical geometry on
every bounded $\xi$ interval.

Set $\tau:=-\log c$, $r:=\sqrt2+G=F/\sqrt c$ and
$d:=(\partial_{\xi} G)(0,\tau)$. Equation \eqref{reflgeom:profile} becomes
\begin{align}
 {\partial_{\tau} G}={}&\mathcal LG-\frac{G^2}{2r}-\frac{(\partial_{\xi} G)^2}{r}
       +\frac{2(\partial_{\xi} G) d}{r(0)}
       -2(\partial_{\xi} G)\int_0^\xi\frac{{\partial_\eta G}(\eta,\tau)^2}{r(\eta,\tau)^2}\,\mathrm{d}\eta+\mathcal S,
 \label{reflgeom:rescaled-profile}\\
 \mathcal L={}&\partial_\xi^2-\tfrac\xi2\partial_\xi+1,
 \qquad
 \mathcal S=-E_{\rm orb}(\sqrt c\,\xi,c)/r+(\partial_{\xi} G)\int_0^\xi cE_{\rm rad}(\sqrt c\,\eta,c)\,\mathrm{d}\eta.
 \notag
\end{align}
We adapt the analytic argument of
\cite[Lemma~3.39 and Proposition~3.41]{MMS}, replacing the geometric
estimates derived there under the standing decay assumption of
\cite[Section~2.2]{MMS}.
For the reference trajectory in \cite[Section~3.1]{MMS}, we use the normal
trajectory constructed above. It remains in a fixed thick band, where
Lemma~\ref{reflgeom:thick}(ii) gives the smooth cylindrical convergence
of \cite[Proposition~2.18]{MMS}. For the level error estimates of
\cite[Lemmas~3.12 and~3.15]{MMS}, Lemma~\ref{reflgeom:thick}(iii) gives
$E\ge0$ and \eqref{reflgeom:error-components}.

The Gauss equation gives strict concavity of the radius profile, and
cylindrical convergence gives the scaled derivative bounds of
\cite[Lemma~3.17]{MMS} wherever $F\ge\delta\sqrt c$ for fixed $\delta>0$.
For the maximum radius estimate of \cite[Lemma~3.18]{MMS},
\eqref{eq:normalized-maximum-lower-bound} gives $U^2\ge2c$, and
cylindrical convergence at a maximum gives $U^2/(2c)\to1$.
The thick limit initializes the slope barrier of
\cite[Proposition~3.19]{MMS} and supplies the derivative bound used
at the maximum in \cite[Lemma~3.35]{MMS}. The cutoff and spectral
estimates of \cite[Lemmas~3.26--3.40]{MMS} then apply to
\eqref{reflgeom:rescaled-profile} with the residual bounds below.
These analytic
steps require neither global scalar decay nor reflection. They give the
alternative of dominance by the positive space
$\operatorname{span}\{1,\xi\}$ or by the zero-eigenvalue quadratic eigenfunction.

Choose an even $\chi_0\in C_c^\infty((-1,1))$, equal to one on
$[-1/2,1/2]$ and nonincreasing on $[0,\infty)$. Set
\begin{equation}\label{eq:nonreflected-cutoff}
\begin{gathered}
 m(\tau):=\max_\xi G(\xi,\tau),\qquad
 \rho(\tau):=e^{\tau/4}+m(\tau),\\
 \delta(\tau):=\sup_{\sigma\le\tau}\rho(\sigma)
                  +\sup_{\sigma\le\tau}|G(0,\sigma)|,\qquad
 \chi(\xi,\tau):=\chi_0(\delta(\tau)^{1/100}\xi).
\end{gathered}
\end{equation}
In $L^2(\mathbb R,\mathrm{d}\nu)$, let $P_+,P_0,P_-$ be the spectral
projections of $\mathcal L$ onto
$\operatorname{span}\{h_0,h_1\}$, $\operatorname{span}\{h_2\}$,
and the negative spectrum, respectively, where
\[
 h_0=1,\qquad h_1=\xi/\sqrt2,\qquad
 h_2=(\xi^2-2)/(2\sqrt2).
\]
Define
\begin{equation}\label{eq:nonreflected-energies}
\begin{gathered}
 \gamma(\tau):=\|\chi G\|_2^2,\qquad
 \gamma^j(\tau):=\|P_j(\chi G)\|_2^2\quad(j=+,0,-),\qquad
 p_*:=8-1/200,\\
 \Gamma(\tau):=\sup_{\sigma\le\tau}
                  \bigl(\gamma(\sigma)+\rho(\sigma)^{p_*}\bigr),\\
 \Gamma^+(\tau):=\sup_{\sigma\le\tau}
                  \bigl(\gamma^+(\sigma)+\rho(\sigma)^{p_*}\bigr),\qquad
 \Gamma^j(\tau):=\sup_{\sigma\le\tau}\gamma^j(\sigma)\quad(j=0,-).
\end{gathered}
\end{equation}
Here $\|\cdot\|_2$ denotes the Gaussian $L^2(\mathrm{d}\nu)$ norm.
The fixed-parameter barriers
\eqref{reflgeom:barrier-size}--\eqref{reflgeom:barrier-defect}
give on the larger neck
\[
 |G|\le C\delta^{1/4},\quad |{\partial_{\xi} G}|\le C\delta^{1/2},\quad
 |{\partial_{\xi}^2 G}|\le C\delta^{1/8}.
\]
Let $I=[-1,0]$ if $d\ge0$ and $I=[0,1]$ otherwise.
Concavity implies $|G(x)-G(y)|\ge|d|\,|x-y|$ for $x,y\in I$.
Since $\chi=1$ on $I$ at late times,
\[
 \frac{|d|^2}{12}
 \le\frac12\int_I\int_I|G(x)-G(y)|^2\,\mathrm{d}x\,\mathrm{d}y
 =\int_I|G-\overline G_I|^2\,\mathrm{d}x
 \le\int_I|G|^2\,\mathrm{d}x
 \le C\|\chi G\|_{L^2(\mathrm{d}\nu)}^2,
\]
where $\mathrm{d}\nu=(4\pi)^{-1/2}e^{-x^2/4}\mathrm{d}x$ and
$\overline G_I=\int_I G\,\mathrm{d}x$.
For the quartic gradient term, set
$J=\int\chi^2(\partial_\xi G)^4\,\mathrm{d}\nu$. Integration by parts gives
\[
 J=-\int\chi^2G(\partial_\xi G)^2
       \left(3\partial_\xi^2G-\frac{\xi}{2}\partial_\xi G\right)
       \,\mathrm{d}\nu
   -2\int\chi(\partial_\xi\chi)G(\partial_\xi G)^3\,\mathrm{d}\nu.
\]
On the cutoff support, the factor in parentheses is $O(\delta^{1/8})$.
The first term is therefore bounded by
$C\delta^{1/8}\gamma^{1/2}J^{1/2}$. The second is exponentially small
in $\delta^{-1/50}$ by its support. Young's inequality gives
$J\le C\delta^{1/4}\gamma+C\exp(-b\delta^{-1/50})$ for some $b>0$.
Together with $|d|^2\le C\gamma$, this bounds the squared Gaussian norm
of the origin-slope term by $C\delta\gamma$. On the cutoff support,
\eqref{reflgeom:error-components} gives $E_{\rm orb},cE_{\rm rad}=O(e^\tau)$,
so $|\mathcal S|\le Ce^\tau(1+|\xi|)$ and
$\|\chi\mathcal S\|_2\le Ce^\tau$.

The bound \eqref{eq:normalized-maximum-lower-bound} gives $m\ge0$, and thick cylindrical
convergence gives $m\to0$. Strict concavity makes the maximum unique
and smooth in time. The maximum curvature estimate in
\cite[Lemma~3.35]{MMS}, whose hypothesis is cylindricality on the thick region,
gives $-(\partial_{\xi}^2 G)(\xi_\tau^*,\tau)\le C\gamma(\tau)^{1/4}$.
At this point ${\partial_{\xi} G}=0$, so every origin-slope and primitive term
in \eqref{reflgeom:rescaled-profile} vanishes. Its remaining equation
therefore gives, for sufficiently negative $\tau$,
\begin{equation}\label{detail:running-radius}
 \frac{\mathrm{d} m}{\mathrm{d}\tau}\ge m-Cm^2-C\gamma^{1/4}-Ce^\tau
       \ge\tfrac12m-C\gamma^{1/4}-Ce^\tau,
 \qquad
 \frac{\mathrm{d} \rho}{\mathrm{d}\tau}\ge\tfrac15\rho-C\gamma^{1/4}.
\end{equation}
In the inequality for $\rho$ in \eqref{detail:running-radius}, $Ce^\tau=o(e^{\tau/4})$ was absorbed into
$\tfrac14e^{\tau/4}$; the derivative of the artificial term is
exactly $\tfrac14e^{\tau/4}$.
Integrating over a unit interval gives
\[
 \rho(\tau-1)\le e^{-1/5}\rho(\tau)
             +C\Big(\sup_{[\tau-1,\tau]}\gamma\Big)^{1/4}.
\]
Set $M_\tau:=\sup_{[\tau-1,\tau]}\gamma$.
Since $p_*/5>1$, the inequality
$(a+b)^{p_*}\le(1+\varepsilon)a^{p_*}+C_\varepsilon b^{p_*}$,
with one fixed sufficiently small $\varepsilon>0$, implies
\[
 \rho(\tau-1)^{p_*}\le e^{-1}\rho(\tau)^{p_*}
                                  +C M_\tau^{p_*/4}.
\]
The rough cutoff bound gives $M_\tau\le C\delta(\tau)^{1/2}$.
Consequently
$M_\tau^{p_*/4}\le C\delta(\tau)^{1/200}M_\tau$.
Adding $\rho^{p_*}$ to the squared norm of the positive-eigenvalue component thus gives exactly
the maximum contribution needed for the cited running-supremum
recurrence. In the notation \eqref{eq:nonreflected-energies},
\cite[Lemma~3.39]{MMS}, with the source estimates for \eqref{reflgeom:rescaled-profile}, gives
\begin{equation}
\begin{aligned}
 \Gamma^+(\tau-1)&\le e^{-1}\Gamma^+(\tau)
                                +\epsilon(\tau)\Gamma(\tau),\\
 |\Gamma^0(\tau)-\Gamma^0(\tau-1)|
                    &\le\epsilon(\tau)\Gamma(\tau),\\
 \Gamma^-(\tau-1)&\ge e\Gamma^-(\tau)
                                -\epsilon(\tau)\Gamma(\tau),
 \qquad \epsilon(\tau)\longrightarrow0.
\end{aligned}
\end{equation}
The origin interpolation estimate and \eqref{eq:nonreflected-cutoff}
give $\delta^{p_*}\le C\Gamma$. Thus
$e^{2\tau}\le\delta^8\le C\delta^{1/200}\Gamma$;
the Gaussian cutoff tails satisfy the same bound.

Under positive dominance that recurrence gives
$\Gamma^+(\tau-1)\le e^{-1/2}\Gamma^+(\tau)$ at sufficiently
negative times, hence $\Gamma^+=O(e^{\tau/2})$.
Its maximum-control inequality gives, after weakening the estimate,
$\max G\le Ce^{\tau/32}$. Thus
$2c\le U(c)^2\le2c+Cc^{1-1/32}$, contradicting
Lemma~\ref{reflgeom:no-gradient}. Only the zero-eigenvalue alternative remains.
For the zero-eigenvalue alternative, set $h_2=(\xi^2-2)/(2\sqrt2)$,
$\alpha(\tau)=\langle\chi G,h_2\rangle$, and
$A(\tau)=\sup_{\sigma\le\tau}|\alpha(\sigma)|$.
The weighted estimates and the origin estimate of
\cite[Lemmas~5.2--5.3]{MMS} give
\[
 |d|=o(A),\qquad
 \|(1+|\xi|)^2\chi\partial_\xi G\|_2=O(A).
\]
Hence the origin term in the quadratic projection satisfies
\[
 \left|\left\langle\frac{2d\chi\partial_\xi G}{r(0)},h_2
                      \right\rangle_{L^2(\mathrm{d}\nu)}\right|
 \le C|d|\|(1+|\xi|)^2\chi\partial_\xi G\|_2=o(A^2).
\]
The level-error source $\mathcal S$ has Gaussian pairing $O(e^\tau)$,
and the zero-eigenvalue recurrence gives $e^\tau=o(A^2)$ as in
\cite[Corollary~5.5]{MMS}. Thus the projection calculation of
\cite[Proposition~5.4]{MMS} gives
\[
 \frac{\mathrm{d}\alpha}{\mathrm{d}\tau}=-2\alpha^2+o(A^2).
\]
By \cite[Corollary~5.6 and Proposition~5.7]{MMS},
$\alpha=-(1+o(1))/(2T)$ and \eqref{reflgeom:zero-eigenvalue-profile}
holds for the fixed normal reference.

Equation~\eqref{reflgeom:zero-eigenvalue-profile} gives
\[
 (\partial_z F)(-\sqrt c,c)\ge b/T,\qquad
 (\partial_z F)(\sqrt c,c)\le-b/T,\qquad
 F(\pm\sqrt c,c)\le C\sqrt c.
\]
The tangent-line inequality for the concave function $F$, evaluated
at each pole, gives
\begin{equation}\label{eq:neutral-coarse-length}
 D_+(c)+D_-(c)\le 2\sqrt c+
 \frac{F(-\sqrt c,c)}{(\partial_z F)(-\sqrt c,c)}+
 \frac{F(\sqrt c,c)}{-(\partial_z F)(\sqrt c,c)}
 \le C\sqrt c\log c.
\end{equation}
On the fixed reference trajectory, thick-region convergence gives
$c\mathrm R\to1$. Lemma~\ref{lem:coarse-length-scalar-decay}
therefore applies and proves \eqref{reflgeom:weak-decay} without
using the intermediate or tip asymptotics.

For (ii) and (iii), apply \cite[Propositions~5.12--5.13 and 5.16]{MMS}
separately on the two sides, with $|z|$ in the intermediate inequalities.
This gives \eqref{reflgeom:intermediate} and
$D_\pm(c)\sim2\sqrt{c\log c}$. We verify the tip-scalar estimate
directly for the perturbed level evolution. Fix a pole, let $\lambda(c)$
be its ambient scalar curvature, and write $y$ for arclength from
that pole to the reference orbit, with $D=D_\pm(c)$. Both endpoints
follow normal potential transport, so \eqref{reflgeom:level-evolution}
gives
\[
 \frac{\mathrm{d}D}{\mathrm{d}c}
 =\int_0^D(-2F_{yy}/F+E_{\rm rad})\,\mathrm{d}y .
\]
By Lemma~\ref{reflgeom:thick} and uniform scalar decay, the
scalar-normalized level at the pole converges to a Bryant slice.
For fixed $L$, the integral of $-2F_{yy}/F$ up to $L/\sqrt\lambda$,
divided by $\sqrt\lambda$, converges to the derivative of the
Bryant potential at meridian distance $L$. That derivative tends
to one as $L\to\infty$. On the rest of the meridian segment,
concavity bounds the total variation of $F_y$ by two and bounds
$F$ below by the smaller endpoint radius. Since
$\sqrt\lambda F(D,c)\to\infty$ by $c\lambda\to\infty$, the normalized
radial curvature integral on this segment has limsup at most
$4/F_B(L)$, where $F_B(L)$ is the Bryant radius at meridian distance $L$.

The integral of $E_{\rm rad}$ on the initial segment is
$O_L(\lambda^{3/2})$. On the rest, concavity gives
$F(y,c)\ge yF(D,c)/D\ge b y/\sqrt{\log c}$. The bounds
$E_{\rm rad}\le C\mathrm R^2$ and $\mathrm R F^2\le C$ imply
\[
 \int_{L/\sqrt\lambda}^D E_{\rm rad}\,\mathrm{d}y
 \le C(\log c)^2\lambda^{3/2}/L^3=o(\sqrt\lambda)
\]
for fixed $L$, by \eqref{reflgeom:weak-decay}. Sending $L\to\infty$
gives $\mathrm{d}D/\mathrm{d}c\sim\sqrt{\lambda(c)}$.
The scalar curvature $\lambda(c)$ is nonincreasing on the tip
trajectory. Consequently the difference quotients of $D$ on
$[c,ac]$ and $[c/a,c]$, for fixed $a>1$, bound $\sqrt{\lambda(c)}$
from below and above, respectively, up to factors $1+o(1)$.
Substituting $D(c)\sim2\sqrt{c\log c}$ and then taking $a\downarrow1$
gives $\lambda(c)\sim(\log c)/c$.

To pass to the intrinsic
scalar used here, contract the Gauss equation:
\[
 \mathrm R_{\gamma_c}=\mathrm R-2\Ric(n_f,n_f)
               +q^{-2}\bigl((\operatorname{tr}\mathsf R_\top)^2
                              -|\mathsf R_\top|^2\bigr).
\]
Here $\mathsf R_\top$ is the ambient Ricci tensor restricted to the
level tangent space, with trace and norm taken in $\gamma_c$.
The normal-curvature identity \eqref{reflgeom:normal-curvature} gives
$\Ric(n_f,n_f)=O(\mathrm R^2)$ on the late levels. Hence, uniformly on late levels,
\[
 |\mathrm R_{\gamma_c}-\mathrm R|\le C\mathrm R^2,
 \qquad
 \left|\frac{\mathrm R_{\gamma_c}}{\mathrm R}-1\right|
 \le C\mathrm R\longrightarrow0.
\]
At each tip,
ambient dimension reduction gives the Bryant product; the normalized
potential has unit parallel gradient along its line, so its levels
converge to Bryant slices. This proves the two stated intrinsic
smooth Bryant limits as well.

Put $r_c^*=\max\{r_c^+,r_c^-\}\sim T/c$ by \eqref{reflgeom:tip-asymptotics}.
At a pole realizing $r_c^*$, the scalar Gauss estimate above gives
$\mathrm R=(1+o(1))r_c^*$. Fix $L>0$ and let $I_c^\pm$ be the meridian
segments of length $L/\sqrt{r_c^\pm}$ from the respective poles.
They are disjoint for large $c$ by \eqref{reflgeom:tip-asymptotics}.
On the Bryant limit the scalar curvature attains its maximum $1$ at the tip.
Smooth convergence on each fixed rescaled segment and the uniform scalar
Gauss estimate therefore give
\[
 \sup_{I_c^\pm}\mathrm R\le(1+o_L(1))r_c^\pm,\qquad
 F_{\partial,\pm}=\frac{F_B(L)+o_L(1)}{\sqrt{r_c^\pm}},
\]
where $F_{\partial,\pm}$ is the radius at the inner boundary of each cap
and the errors tend to zero as $c\to\infty$ with $L$ fixed.
On the intervening segment $I_c$, concavity gives
$F\ge\min\{F_{\partial,+},F_{\partial,-}\}$.
Lemma~\ref{reflgeom:thick}(i) then gives
\[
 \limsup_{c\to\infty}\frac{\sup_{I_c}\mathrm R}{r_c^*}
 \le\frac{C}{F_B(L)^2}.
\]
Since $F_B(L)\to\infty$, choose $L$ with $F_B(L)^2>C$.
Combining the three segments with the pole lower bound gives
$\max_{\{f=c\}}\mathrm R=(1+o(1))r_c^*=(1+o(1))T/c$.

The maximum radius bound follows from the zero-eigenvalue profile and its
unique maximum, or directly from $U(c)^2/(2c)\to1$.
The error derivative estimate is \eqref{reflgeom:level-evolution}. This completes the proof.
\end{proof}

\begin{proof}[Proof of Theorem~\ref{thm:scalar-decay}]
For the normalized non-Bryant soliton, \eqref{reflgeom:whole-level-bounds}
with $T=\log c$ gives \eqref{eq:main-scalar-decay}. Since $f$ is proper,
$\mathrm R_g\to0$ at infinity. The same decay to zero holds on the Bryant
soliton by its rotational asymptotics and is preserved under constant rescaling.
By \cite[Theorem~1.3]{FangO3}, the unique sector blow-down therefore has
angle zero. Changing the basepoint by a fixed distance changes its rescaled
distance by $O(\sqrt\lambda)$, which proves \eqref{eq:main-ray-blowdown}
for every fixed $p\in M$. This completes the proof.
\end{proof}

The perturbed level evolution gives the following approximate
concavity estimate, with explicit error $CT^3/c$.

\begin{lem}
\label{reflgeom:J}
We use the soliton and reference trajectory of
Proposition~\ref{reflgeom:asymptotics}. Set $T:=\log c$ and
$\ell:=\sqrt{c/T}$. There are $L_0,C<\infty$ such that, for every
fixed $L\ge L_0$, there is $c_0(L)$ with
\[
 J(z,c):=(\partial_z F)(z,c)^2+F(z,c)(\partial_z^2 F)(z,c)\le CT^3/c
 \quad\text{for }c\ge c_0(L),\quad F(z,c)\ge L\ell.
\]
The constant $C$ is independent of $c$ and $L\ge L_0$.
\end{lem}
\begin{proof}
The Bryant slope $v_B(r)$ satisfies
$v_B=r^{-2}+2r^{-4}+O(r^{-6})$ and
$v_B+(r/2)\frac{\mathrm{d} v_B}{\mathrm{d}r}=-2r^{-4}+O(r^{-6})<0$ for sufficiently large $r$;
see \cite[Proposition~4.1 and Corollary~4.3]{BDS}.
We choose $L$ beyond that threshold. Both points $F=L\ell$ are retained
in fixed tip-scaled balls: we choose a finite Bryant meridian distance
where its radius exceeds $2L$. Smooth convergence makes the actual
slope positive along that compact segment, and the actual radius
there exceeds $3L/2$. Strict monotonicity from the tip puts the
point $F=L\ell$ before it. Hence $J<0$ at both moving endpoints.

We also have
\begin{equation}\label{reflgeom:J-ancient-data}
       \lim_{c\to\infty}\sup_{\{F\ge L\ell\}}J_+=0.
\end{equation}
Otherwise choose $J(x_i,c_i)\ge\epsilon>0$ and let $y_i$ be the
tip on the same side of the maximum. Concavity gives
$|(\partial_z F)(x_i)|\ge\sqrt\epsilon$ and
$F(x_i)\ge\sqrt\epsilon\,d_{\gamma_{c_i}}(x_i,y_i)$.
For $\lambda_i=\mathrm R(x_i)$, $\mathrm R F^2\le C$ therefore gives
\[
 \sqrt{\lambda_i}\,d_{\gamma_{c_i}}(x_i,y_i)
                  \le\sqrt{C/\epsilon}.
\]
Scalar-normalized ambient compactness bounds $\mathrm R(y_i)/\lambda_i$
above, and the whole-level estimate and tip asymptotics bound it
below. Thus $x_i$ lies in a fixed intrinsic ball in the tip-scaled
level geometry. Its Bryant limit has radius at least $L$ and
$J_B\ge\epsilon$, which is impossible. This proves \eqref{reflgeom:J-ancient-data}.

For the differential inequality, put $t:=-c$,
$\mathfrak i(z,c):=\int_0^z {\partial_\zeta^2 F}(\zeta,c)/F(\zeta,c)\,\mathrm{d}\zeta$, and $K_E(z,c):=\int_0^z E_{\rm rad}(\zeta,c)\,\mathrm{d}\zeta$.
Equation \eqref{reflgeom:profile}, including its origin-slope term,
is exactly
\[
 {\partial_t F}={\partial_z^2 F}-(1-(\partial_z F)^2)/F-2\mathfrak i {\partial_z F}-E_{\rm orb}/F+K_E{\partial_z F}.
\]
For $H=F^2/2+t$ this gives
${\partial_t H}-{\partial_z^2 H}=(-2\mathfrak i+K_E){\partial_z H}-E_{\rm orb}$.
We differentiate twice, noting ${\partial_z^2 H}=J$, to obtain
\begin{align}
 {\partial_t J}-{\partial_z^2 J}+(2\mathfrak i+2{\partial_z F}/F-K_E){\partial_z J}
  ={}&-4(\partial_z^2 F)^2+4F^{-1}(\partial_z F)^2{\partial_z^2 F}+2E_{\rm rad}J\notag\\
    &+F(\partial_z F){\partial_z E_{\rm rad}}-{\partial_z^2 E_{\rm orb}}.
\end{align}
The first two terms are nonpositive. Globally on the level,
\eqref{reflgeom:whole-level-bounds} gives
\begin{equation}\label{detail:cap-error-derivatives}
 E_{\rm rad}\le CT^2/c^2,\qquad
 |F(\partial_z F){\partial_z E_{\rm rad}}|+|{\partial_z^2 E_{\rm orb}}|\le CT^3/c^2.
\end{equation}
To verify the derivative estimate in \eqref{detail:cap-error-derivatives} near the cap scale, we write
$E_{\rm orb}=F^2e$ with $e=E(e_1,e_1)$ in a meridian-parallel
orbital unit field. Thus
\[
 {\partial_z^2 E_{\rm orb}}
  =2((\partial_z F)^2+F{\partial_z^2 F})e+4F(\partial_z F){\partial_z e}+F^2{\partial_z^2 e}.
\]
We use $|{\partial_z F}|\le1$, $|F{\partial_z^2 F}|\le C\mathrm R F^2\le C$, $F^2\le Cc$,
and $|\nabla^jE|\le C\mathrm R^{2+j/2}$.

On the moving interval $I_L(c)=\{F\ge L\ell\}$ we thus have
${\partial_t J}-{\partial_z^2 J}+B{\partial_z J}\le CT^2c^{-2}J_++CT^3c^{-2}$.
The barrier $b(c)=C_1T^3/c$ satisfies
$-\frac{\mathrm{d}b}{\mathrm{d}c}\ge CT^2c^{-2}b+CT^3c^{-2}$ for $C_1$ and then $c$ large.
On a finite cylinder $c_1\le c\le C_2$, the positive part of
$J-b$ is bounded by its ancient initial supremum multiplied by
\[
 \exp\left(C\int_{c_1}^{C_2}\frac{(\log s)^2}{s^2}\,\mathrm{d}s\right).
\]
The lateral values are negative. The multiplier stays bounded because
\[
 \int_{c_1}^\infty\frac{(\log s)^2}{s^2}\,\mathrm{d}s
 =\frac{(\log c_1)^2+2\log c_1+2}{c_1}<\infty,
\]
while the initial supremum tends to zero by
\eqref{reflgeom:J-ancient-data}. The moving endpoints are smooth,
and a midpoint translation only changes the continuous drift.
The finite-cylinder maximum principle completes the proof.
\end{proof}

\begin{lem}
\label{lem:reflection-whole-level-curvature}
Suppose a family of compact rotational three-spheres has metrics
$\gamma_c=\mathrm{d}z^2+F(z,c)^2g_{S^2}$, where $z$ ranges between two
smooth poles and ${\partial_z^2 F}<0$ in the interior. We put
\[
 T:=\log c,\qquad \xi=z/\sqrt c,\qquad
 V(\xi,c)=F(\sqrt c\,\xi,c)^2/c,
 \qquad \ell=\sqrt{c/T}.
\]
We assume the following uniform estimates for all sufficiently large $c$.
We write $z_-(c)<z_+(c)$ for the two pole coordinates and assume
\[
 [-\epsilon\sqrt{cT},\epsilon\sqrt{cT}]
       \subset (z_-(c),z_+(c)).
\]
Thus the band $|\xi|\le\epsilon\sqrt T$ lies strictly between the poles.
We assume $F^2\le Cc$ on the whole level and
\[
 -{\partial_{\xi}^2 V}\ge b/T\quad (|\xi|\le\epsilon\sqrt T),
 \qquad (\partial_{\xi} V)(0,c)=o(T^{-1}).
\]
For a fixed $L>0$, we assume also
\[
 (\partial_z F)^2+F{\partial_z^2 F}\le CT^3/c\quad\hbox{where }F\ge L\ell.
\]
Finally, at each pole separately suppose there are numbers
$r_c^\pm\asymp T/c$ such that the pointed metrics
$r_c^\pm\gamma_c$ converge smoothly to a rotational Bryant
three-soliton, with their orbit radius functions converging in
these charts. Then, for some $b'>0$ and all sufficiently large $c$,
\[
              -{\partial_z^2 F}/F\ge b'/(c\log c)
\]
holds on the entire level, including both poles.
\end{lem}
\begin{proof}
The exact identity
${\partial_{\xi}^2 V}=2((\partial_z F)^2+F{\partial_z^2 F})$ gives on the inner band
\[
 -F{\partial_z^2 F}=\tfrac12(-{\partial_{\xi}^2 V})+(\partial_z F)^2\ge b/(2T).
\]
Integrating ${\partial_{\xi}^2 V}\le-b/T$ from zero to the two band
edges, and retaining the possibly nonzero value $(\partial_{\xi} V)(0,c)$,
gives
\[
 (\partial_{\xi} V)(\epsilon\sqrt T,c)\le-b_1/\sqrt T,
 \qquad
 (\partial_{\xi} V)(-\epsilon\sqrt T,c)\ge b_1/\sqrt T
\]
for some $b_1>0$ and all sufficiently large $c$. Since
${\partial_{\xi} V}=2\sqrt V {\partial_z F}$ and $V\le C$, the outward slope at either
edge has magnitude at least $b_2/\sqrt T$. Strict concavity
propagates this lower bound for its magnitude toward the
corresponding pole. Thus outside the band, wherever $F\ge L\ell$, we obtain
\[
 -F{\partial_z^2 F}=(\partial_z F)^2-((\partial_z F)^2+F{\partial_z^2 F})
       \ge b_2^2/T-CT^3/c\ge b_2^2/(2T).
\]
Division by $F^2\le Cc$ proves the desired estimate except
possibly in the two regions $F\le L\ell$ adjoining the poles.

The upper comparison $r_c^\pm\le C_0T/c$ bounds its
scaled orbit radius by $L\sqrt{C_0}$. On the Bryant limit choose
a fixed finite meridian distance where the orbit radius exceeds
$2L\sqrt{C_0}$. Smooth convergence gives a corresponding point
on the actual meridian whose scaled radius exceeds
$\tfrac32L\sqrt{C_0}$. Since $F$ increases strictly from the pole
to its unique maximum, every point in that pole's region
$F\le L\ell$ occurs before this comparison point. Its scaled
distance from the pole is therefore bounded by the one fixed
comparison distance.  The strictly positive radial sectional
curvature of the Bryant metric has a positive minimum on a
slightly larger compact ball. Smooth convergence and
$r_c^\pm\ge c_0T/c$ consequently give
\[
                    -{\partial_z^2 F}/F\ge b_3T/c
\]
on that cap. We apply this argument independently at the other pole.
\end{proof}

\begin{lem}\label{reflgeom:ricci}
We use the normalized non-Bryant soliton of
Proposition~\ref{reflgeom:asymptotics}, with $\min_M f=0$.
If $\kappa_1\le\kappa_2$ are the two smallest ambient Ricci
eigenvalues, there is $b>0$ such that
\[
 \kappa_1(x)+\kappa_2(x)\ge
 \frac b{(1+f(x))\log(2+f(x))}\qquad(x\in M).
\]
\end{lem}
\begin{proof}
We prove the inner-band estimate for
Lemma~\ref{lem:reflection-whole-level-curvature}.
Set $V:=F^2/c$, $p_1:={\partial_{\xi} V}$, $W:=-{\partial_{\xi}^2 V}$ and $\tau:=-T$.
Writing $r:=\sqrt V$, $d:={\partial_\xi r}(0,\tau)$, the exact equation is
\begin{align*}
 {\partial_{\tau} V}={}&{\partial_{\xi}^2 V}-\tfrac\xi2{\partial_{\xi} V}+V-2-p_1^2/V
                 -\tfrac12p_1I+a_{\rm odd}p_1+\mathcal E,\\
 I={}&\int_0^\xi p_1(\eta,\tau)^2/V(\eta,\tau)^2\,\mathrm{d}\eta,
 \qquad a_{\rm odd}=2d/r(0),\\
 \mathcal E={}&-2E_{\rm orb}
       +\sqrt c\,p_1\int_0^{\sqrt c\xi}E_{\rm rad}(z,c)\,\mathrm{d}z.
\end{align*}
Twice differentiating gives
\begin{equation}\label{reflgeom:W-equation}
\begin{aligned}
 {\partial_{\tau} W}&={\partial_{\xi}^2 W}-B{\partial_{\xi} W}+2W^2/V+3p_1^2W/V^2+p_1^4/V^3
                           -{\partial_{\xi}^2 \mathcal E},\\
 B&=\xi/2+2p_1/V+I/2-a_{\rm odd}.
\end{aligned}
\end{equation}
We choose a small fixed $\epsilon>0$. The intermediate bounds and
a first-crossing argument give $V\ge v_0>0$ on
$|\xi|\le4\epsilon\sqrt T$. The asymptotic formula \eqref{reflgeom:zero-eigenvalue-profile} for bounded $\xi$ gives
$d=o(T^{-1})$. Since $\xi I\ge0$, on each interval $|\xi|\le R$ with fixed $R$
$\xi B\ge\xi^2/4-C/T^2$ by Young's inequality.
For $|\xi|\ge R$ with $R$ sufficiently large, we use $|{\partial_z F}|\le1$ and
$V\ge v_0$ to get $\xi B\ge\xi^2/2-C|\xi|\ge\xi^2/4$.
Thus
\begin{equation}\label{reflgeom:OU-differential-inequality}
                    \xi B\ge\xi^2/4-C/T^2
\end{equation}
on the whole retained band.

Equation \eqref{reflgeom:error-components} and fixed-thick-band
derivative bounds imply
$|{\partial_{\xi}^2 \mathcal E}|\le C\sqrt T e^{-T}$ there.
Lemma~\ref{reflgeom:J} gives $W\ge-CT^3e^{-T}$.
Write $P=\partial_\tau-\partial_\xi^2+B\partial_\xi$.
The bounds on $V,p_1$ and the lower bound on $W$ show that
$3p_1^2W/V^2\ge-CT^3e^{-T}$. The other reaction terms in
\eqref{reflgeom:W-equation} are nonnegative. Hence
$H=W+e^{-T/2}$ satisfies $H\ge0$ and $PH\ge0$ throughout
$|\xi|\le2\epsilon\sqrt T$ for sufficiently large $T$, since
$\partial_\tau e^{-T/2}=e^{-T/2}/2$.

Put $d=(4\epsilon^2)^{-1}$ and
$w=b/T-bd\xi^2/T^2$. Direct differentiation gives
\[
 Pw=\frac b{T^2}
 \left(1+2d-2d\xi B-2d\xi^2/T\right).
\]
By \eqref{reflgeom:OU-differential-inequality}, one can fix
$L$ large enough that $Pw\le0$ on
$L\le|\xi|\le2\epsilon\sqrt T$ for all large $T$.
On $|\xi|=L$ the fixed-interval expansion
\eqref{reflgeom:zero-eigenvalue-profile} gives $H\ge b/T$,
after choosing $b>0$ small. At $|\xi|=2\epsilon\sqrt T$,
$w=0$. Fix any sufficiently large target $T$ and start at
$\tau=-S$ for $S>T$. The subsolution $w-b/S$ is nonpositive
on the initial slice and bounded above by $H$ on both lateral
boundaries of each moving interval. Comparison up to $\tau=-T$
and then $S\to\infty$ give $H\ge w$. Therefore
$W\ge3b/(4T)-e^{-T/2}$ for $L\le|\xi|\le\epsilon\sqrt T$.
On $|\xi|\le L$ the same fixed-interval expansion gives the
required bound directly. Altogether
\[
 -\partial_\xi^2 V\ge b_0/T\qquad (|\xi|\le\epsilon\sqrt T)
\]
for a fixed $b_0>0$.

All hypotheses of Lemma~\ref{lem:reflection-whole-level-curvature}
now hold: the origin slope is $o(T^{-1})$ by
\eqref{reflgeom:zero-eigenvalue-profile}, the approximate concavity is
Lemma~\ref{reflgeom:J}, and the separate tip limits and scales are
\eqref{reflgeom:tip-asymptotics}. It follows that
$-{\partial_z^2 F}/F\ge b_1/(c\log c)$ on the whole level.
Equation \eqref{reflgeom:whole-level-bounds} gives $q^2\ge1/2$
there. Lemma~\ref{lem:reflection-level-ricci} therefore proves
the desired inequality on every sufficiently late level.
On the remaining compact sublevel, positive Ricci curvature gives
a positive minimum of $(\kappa_1+\kappa_2)(1+f)\log(2+f)$.
We decrease $b$ to include that sublevel.
\end{proof}

\section{Sharp axial comparison and global rigidity}\label{sec:axial-reflection}
In this section, we construct the axial reflection using the geometry
of Proposition~\ref{reflgeom:asymptotics} and the two-Ricci bound of
Lemma~\ref{reflgeom:ricci}. We compare the two ends at equal potential,
following the neck--tip coupling of \cite[Sections~5--10]{BDS} and
the Gaussian analysis of \cite[Sections~3 and~5]{ABDS} and
\cite[Sections~3 and~5.1]{MMS}. The odd comparison requires calibration
of only the linear translation mode, whose coefficient we determine
at infinity using a moving column and its adjoint. Weighted
inverse-slope estimates control the caps; the soliton equations and
interpolation in common-radius coordinates recover the ambient normal and mixed
metric components. These estimates give the full-metric error
$o((f\log f)^{-1})$ in Proposition~\ref{reflsharp:exchange}, and
Proposition~\ref{prop:terminal-reflection} then gives a global
isometric involution.

\subsection{Scalar comparison and axial calibration}
We write $c:=f$, $T:=\log c$, $\tau:=-T$, and use a
fixed trajectory of $\nabla f/|\nabla f|^2$ as the origin of the signed
level arclength $z$. On the principal region put
\begin{equation}\label{reflsharp:coordinates}
\begin{aligned}
 g&:=q^{-2}\mathrm{d}c^2+(\mathrm{d}z-w\,\mathrm{d}c)^2+F^2g_{S^2},\\
 D&:=\partial_c+w\partial_z,\\
 X&=\nabla f=q^2D.
\end{aligned}
\end{equation}
Here $q=|\nabla f|$, and $w$ is the coefficient recording how
the level arclength coordinate changes along the normal-potential flow;
$D$ differentiates along that flow. Thus $w(c,0)=0$. Set $x:=z/\sqrt c$, $\Phi:=F/\sqrt c$, $G:=\Phi-\sqrt2$,
and $H(x,T):=G(-x,T)-G(x,T)$. Derivatives $\partial_T$ of normalized
profiles are always taken at fixed $x$.
At level $c$, the signed arclength interval and its normalized
counterpart are
\begin{equation}\label{eq:reflection-profile-domains}
 I_c:=(-D_-(c),D_+(c)),\qquad
 I_T:=c^{-1/2}I_c,\qquad \mathcal I_T^{\rm sym}:=I_T\cap(-I_T).
\end{equation}
The function $F$ is defined on $I_c$ and $G$ on $I_T$;
$H(x,T)$ is used only for $x\in \mathcal I_T^{\rm sym}$, so that both $x$ and $-x$
are in the profile domain. The endpoints are the two poles. By
\eqref{reflgeom:tip-asymptotics}, for every fixed sufficiently small
$\varepsilon>0$ the wide interval
$|x|\le\varepsilon\sqrt T$ and the narrow interval
$|x|\le aT^{1/100}$ lie in $\mathcal I_T^{\rm sym}$ with positive margins for all
large $T$. Gaussian cutoffs are supported inside these intervals.

Let $E=q^{-2}\Ric_g|_{T\{c=\mathrm{const}\}}
-\Ric_{\{c=\mathrm{const}\}}$, and write
$E=E_r\mathrm{d}z^2+E_o g_{S^2}$, with $E_r=E_{\rm rad}$ and
$E_o=E_{\rm orb}$. In the cap comparison, $r$ denotes the orbit radius.
The level evolution and the arclength gauge give
\begin{align}\label{reflsharp:profile}
 {\partial_{\tau} G}&=\mathcal L G+\mathcal N(G)+S,\qquad
 \mathcal L=\partial_x^2-\tfrac x2\partial_x+1,\notag\\
 \mathcal N(G)&=-\frac{G^2}{2\Phi}-\frac{(\partial_x G)^2}{\Phi}
 +\frac{2(\partial_x G)(\partial_x G)(0)}{\Phi(0)}
 -2(\partial_x G)\int_0^x\frac{(\partial_y G)(y,T)^2}{\Phi(y,T)^2}\,\mathrm{d}y,\notag\\
 S&=-\frac{E_o}{\Phi}+(\partial_x G)\int_0^x cE_r(y,T)\,\mathrm{d}y.
\end{align}
All integrals are oriented integrals. In particular \eqref{reflsharp:profile} commutes
with coordinate reversal, without requiring reversal to be an isometry.
Equations~\eqref{reflgeom:error-components} and \eqref{reflgeom:whole-level-bounds} give $S=O(e^{-T}T^N)$ with every fixed
spatial derivative on each interval $|x|\le R$ with fixed $R$. On the intervals $|x|\le\varepsilon\sqrt T$ with fixed sufficiently small $\varepsilon>0$ the same statement holds with a finite
power of $T$ depending on the derivative order. Constants and such finite
powers may increase below. They never depend on a signed comparison
norm.

The odd difference has a translation mode and no quadratic neutral
mode. We first prove agreement to every inverse logarithmic order.

\begin{lem}\label{reflsharp:odd-log}
We use the soliton and coordinates of
Proposition~\ref{reflgeom:asymptotics} and
\eqref{reflsharp:coordinates}. Set $c:=e^T$ and, for $x\in \mathcal I_T^{\rm sym}$
of \eqref{eq:reflection-profile-domains}, we write
\[
 G(x,T):=\frac{F(\sqrt c\,x,c)}{\sqrt c}-\sqrt2,\qquad
 H(x,T):=G(-x,T)-G(x,T).
\]
For every fixed $L,N>0$ and integer $k\ge0$, for all sufficiently
large $T$,
\[
 \sup_{|x|\le L}|\partial_x^kH(x,T)|\le C_{L,k,N}T^{-N}.
\]
We fix an even $\chi\in C_c^\infty((-1,1))$ with $0\le\chi\le1$,
nonincreasing on $[0,\infty)$ and equal to one on $[-1/2,1/2]$, and set
$\chi_T(x):=\chi(x/(aT^{1/100}))$ for sufficiently small fixed
$a>0$. For every integer $k\ge0$, $1\le p<\infty$, and $N>0$,
\[
 \|\chi_TH\|_{W^{k,p}(\mathrm{d}\nu)}\le C_{k,p,N}T^{-N},\qquad
 \left\|\chi_T\frac{G(x,T)+G(-x,T)}2\right\|_{W^{k,p}(\mathrm{d}\nu)}
 \le C_{k,p}T^{-1}.
\]
\end{lem}
\begin{proof}
We use the Gaussian measure in \eqref{eq:gaussian-space}.
The expanding-neck estimates
underlying Proposition~\ref{reflgeom:asymptotics} give
$|G|\le CT^{-1/4}$, $|{\partial_x G}|\le CT^{-1/2}$ and bounded fixed higher
spatial derivatives on $|x|\le aT^{1/100}$. First cut off $H$ at radius
$T^{1/200}$ and denote the result by $u$. Subtracting
\eqref{reflsharp:profile} gives
\[
 {\partial_{\tau} u}=\mathcal Lu+\mathcal S_u,\qquad
 \|\mathcal S_u\|_2\le CT^{-1/4}
 (\|u\|_{H^1(\mathrm{d}\nu)}+|(\partial_x u)(0)|)+C e^{-bT^{1/100}}.
\]
An additional polynomial times $e^{-T}$ has been absorbed in the last
term. The origin term is an ordinary spatial derivative trace. Indeed, the
difference of the two origin terms is
$2\Phi(0)^{-1}\{(\partial_x G)(0){\partial_x H}+{\partial_x G_1}(\partial_x H)(0)\}$, with $G_1=G(-x)$.
For $x\ge0$, let $P_+(x)=\int_0^x|v(y)|\,\mathrm{d}y$ and
extend $P_+$ oddly to $\R$. We apply the variance-two Gaussian
Poincar\'e inequality first to the primitive stopped at $x=A$,
which is bounded and has derivative in $L^2(\mathrm{d}\nu)$.
Fatou's lemma as $A\to\infty$ gives
\[
 2\int_0^\infty P_+^2\,\mathrm{d}\nu
 =\|P_+\|_2^2
 \le2\|P_+'\|_2^2
 =4\int_0^\infty|v|^2\,\mathrm{d}\nu.
\]
We apply the same construction on the negative half-line. Thus
\begin{equation}\label{detail:anchored-gaussian-hardy}
 \left\|\int_0^xv(y)\,\mathrm{d}y\right\|_2^2
 \le2\|v\|_2^2.
\end{equation}
If $\chi$ is even and nonincreasing on $[0,\infty)$, then
$\chi(x)\int_0^{|x|}|v(\pm y)|\,\mathrm{d}y
\le\int_0^{|x|}\chi(y)|v(\pm y)|\,\mathrm{d}y$.
Equation~\eqref{detail:anchored-gaussian-hardy} therefore also
bounds the cutoff primitive.

For a solution ${\partial_{\tau} u}=\mathcal Lu+\mathcal S$ on fixed nested time intervals
$I\Subset I^*$, integration by parts and a local cutoff give
\begin{equation}\label{reflsharp:trace}
 \|u\|_{L^2(I;H^1(\mathrm{d}\nu))}+\|(\partial_x u)(0,\cdot)\|_{L^2(I)}
 \le C\{\sup_{I^*}\|u\|_2+\|\mathcal S\|_{L^2(I^*;L^2)}\}.
\end{equation}
To justify the trace, we multiply a spatial and temporal cutoff of the
equation, with zero initial cutoff value, by $-{\partial_x^2 u}$ in a fixed
Euclidean interval. On fixed intervals $J\Subset J^*$ about zero, this gives
\[
 \sup_{\tau\in I}\|\partial_xu(\tau)\|_{L^2(J)}^2
 +\int_I\|\partial_x^2u\|_{L^2(J)}^2\,\mathrm{d}\tau
 \le C\left(\sup_{I^*}\|u\|_2^2
                +\|\mathcal S\|_{L^2(I^*;L^2)}^2\right).
\]
The one-dimensional trace inequality then yields
\begin{align*}
 \int_I|(\partial_xu)(0,\tau)|^2\,\mathrm{d}\tau
 &\le C\int_I\left(
       \|\partial_xu\|_{L^2(J)}\|\partial_x^2u\|_{L^2(J)}
                  +\|\partial_xu\|_{L^2(J)}^2\right)\mathrm{d}\tau\\
 &\le C\left(\sup_{I^*}\|u\|_2^2
                +\|\mathcal S\|_{L^2(I^*;L^2)}^2\right),
\end{align*}
which proves \eqref{reflsharp:trace}.

If $\|u(T)\|_2=O(T^{-p})$, we absorb the $CT^{-1/4}$ feedback in
\eqref{reflsharp:trace} on overlapping fixed time intervals. This absorption is
legitimate without an a priori weighted bound: we use the bounded weights
$\min(T^p,M_0)$, take the block supremum, absorb with constants independent
of $M_0$, and then let $M_0\to\infty$. It follows that $\mathcal S_u$ has block
$L^2$ norm $O(T^{-p-1/4})$. On the odd Gaussian space the only positive
eigenvalue of $\mathcal L$ is $1/2$, and the remaining eigenvalues are
$-1/2,-3/2,\ldots$. We integrate the positive component backwards from one
fixed terminal $\tau$ and the negative components forwards from
$\tau=-\infty$. Their kernels decay exponentially. Summation over unit
intervals improves $p$ to $p+1/4$. Starting with boundedness proves every
inverse power after finitely many repetitions.

We differentiate the local equation spatially on nested fixed
cylinders.
Differentiating the origin-derivative coefficient leaves the same scalar $(\partial_x H)(0,\tau)$;
differentiating a primitive produces only its endpoint and lower
derivatives. Induction using the integral estimate and one-dimensional Sobolev
embedding bounds derivatives through every fixed spatial order.
To obtain Gaussian norms on the larger cutoff region, we split it
at $|x|=\sqrt{B\log T}$. On the inner part, local interpolation
between the arbitrarily small $L^2$ norm and the bounded higher
derivatives introduces only powers of $T$. On the outer part, the
Gaussian tail absorbs these powers. We choose $B$ after fixing
the requested norm and decay order.

We write $\mathcal L_G:=\partial_x^2-(x/2)\partial_x$, so that
$\mathcal L=\mathcal L_G+1$. On a fixed time interval we consider
\[
 {\partial_{\tau} v}=\mathcal L_G v+\beta {\partial_x v}+\gamma v+f_0.
\]
For each fixed integer $k\ge0$ and $2\le p<\infty$, suppose that
$\beta,\gamma$ have uniform spatial $C^{k+2}$ bounds.
There are $d_{k,p},C_{k,p}<\infty$, depending only on $k,p$ and these
coefficient bounds, such that
\begin{equation}\label{eq:reflection-gaussian-regularity}
 \|v(\tau)\|_{W^{k,p}(\mathrm{d}\nu)}
 \le C_{k,p}\left\{
 \sup_{\tau-d_{k,p}\le s\le\tau}\|v(s)\|_{L^2(\mathrm{d}\nu)}
 +\sup_{\tau-d_{k,p}\le s\le\tau}
          \|f_0(s)\|_{W^{k,p}(\mathrm{d}\nu)}\right\}.
\end{equation}
In particular the constants are independent of the location of the
time interval and of the radius of a growing spatial cutoff.
Here and below the estimate is applied on intervals with a fixed
positive time margin.

Gaussian integration by parts and time cutoffs,
on finitely many nested intervals, first give the $W^{k,2}$ estimate
from the $L^2$ norm and the $W^{k,2}$ forcing. Commuting $j$ spatial
derivatives uses
$[\partial_x^j,\mathcal L_G]=-(j/2)\partial_x^j$.
Writing $v_j=\partial_x^jv$, the commuted equations are
\begin{align*}
 \partial_\tau v_j
 &=\mathcal L_G v_j+\beta\partial_xv_j
                +(\gamma-j/2+j\partial_x\beta)v_j+\partial_x^jf_0\\
 &\quad+\sum_{a=2}^j\binom ja(\partial_x^a\beta)v_{j-a+1}
       +\sum_{a=1}^j\binom ja(\partial_x^a\gamma)v_{j-a}.
\end{align*}
Gaussian integration by parts and Young's inequality yield
\[
 \frac{\mathrm{d}}{\mathrm{d}\tau}\sum_{j=0}^k\|v_j\|_2^2
       +\sum_{j=0}^k\|\partial_xv_j\|_2^2
 \le C_k\sum_{j=0}^k\|v_j\|_2^2
       +C_k\sum_{j=0}^k\|\partial_x^jf_0\|_2^2.
\]
Nested time cutoffs give the asserted $W^{k,2}$ smoothing bound.
For the finite-exponent improvement, we use the Gaussian logarithmic
Sobolev inequality \cite{Gross}:
\[
 \operatorname{Ent}_{\nu}(w^2)
 :=\int_{\mathbb R} w^2\log\!\left(\frac{w^2}{\|w\|_2^2}\right)\mathrm{d}\nu
 \le4\int_{\mathbb R}|{\partial_x w}|^2\,\mathrm{d}\nu.
\]
For the exponent calculation put $t=\tau-\tau_0$, $W=v$, $b_0=\beta$,
$C=\gamma$, and $F=f_0$ in the following identities.
For a scalar solution first replace $|W|$ by
$(|W|^2+\delta^2)^{1/2}$ and let $\delta\downarrow0$ after integration.
Set $u=|W|^{p/2}$ and $M=\int_{\mathbb R} u^2\,\mathrm{d}\nu$.
Gaussian integration by parts gives
\begin{align}\label{detail:hypercontractive-energy}
 \frac{\mathrm{d}}{\mathrm{d}t}\log\|W\|_{p(t)}
 &\le\frac{\frac{\mathrm{d} p}{\mathrm{d}t}}{p^2M}\operatorname{Ent}_\nu(u^2)
      -\frac{4(p-1)}{p^2M}\int_{\mathbb R}|{\partial_x u}|^2\,\mathrm{d}\nu\notag\\
 &\quad+\frac2{pM}\int_{\mathbb R} b_0u{\partial_x u}\,\mathrm{d}\nu
       +\|C\|_\infty+\frac{\|F\|_p}{\|W\|_p},\notag\\
 \frac2p\left|\int_{\mathbb R} b_0u{\partial_x u}\,\mathrm{d}\nu\right|
 &\le\frac{p-1}{p^2}\int_{\mathbb R}|{\partial_x u}|^2\,\mathrm{d}\nu
       +C_p\|b_0\|_\infty^2 M.
\end{align}
We choose $p(0)=2$ and $\frac{\mathrm{d} p}{\mathrm{d}t}=(p-1)/2$. Since
$\operatorname{Ent}_\nu(u^2)\le4\int_{\mathbb R}|{\partial_x u}|^2\,\mathrm{d}\nu$,
the coefficient left on the gradient term in
\eqref{detail:hypercontractive-energy} is at most
$-(p-1)/(p^2M)$. Dropping that term gives
\begin{equation}\label{detail:hypercontractive-norm}
 \frac{\mathrm{d}}{\mathrm{d}t}\|W\|_{p(t)}
 \le C_{p(t)}\|W\|_{p(t)}+\|F\|_{p(t)}.
\end{equation}
For the finite vector of spatial derivatives, we apply the same
calculation to its regularized Euclidean norm. The triangular
zeroth-order terms are bounded by the matrix coefficient norm.
The solution of $\frac{\mathrm{d} p}{\mathrm{d}t}=(p-1)/2$, $p(0)=2$, is
$p(t)=1+e^{t/2}$. Thus every fixed finite exponent is reached in
time $2\log(p-1)$, with constants depending only on the coefficient
bounds and that exponent.
The bounded triangular terms change only $C_{k,p}$. Applying
\eqref{detail:hypercontractive-norm} to the commuted equations, with
$F=\partial_x^jf_0$, and using the initial $W^{k,2}$ smoothing
interval proves \eqref{eq:reflection-gaussian-regularity}.
The unperturbed hypercontractive estimate follows from
\cite[Section~5, Theorem~5.1]{LMP}, after the variance-two rescaling;
the energy estimate accounts for the additional drift
and zeroth-order coefficients. The case $1\le p<2$ follows from $p=2$ since $\nu$ is a probability measure.

Let $v:=\chi_TG$. On $|x|\le2aT^{1/100}$, define
\[
 \beta:=-\frac{{\partial_x G}}{\Phi}+\frac{2(\partial_x G)(0)}{\Phi(0)}
                -2\int_0^x\frac{(\partial_y G)(y,T)^2}{\Phi(y,T)^2}\,\mathrm{d}y,
 \qquad \gamma=1-\frac{G}{2\Phi}.
\]
The expanding-neck estimates give $\Phi\ge b>0$ and uniform
spatial $C^{k+2}$ bounds for these coefficients for each fixed $k$.
Indeed the primitive has length $O(T^{1/100})$ and integrand
$O(T^{-1})$, so its undifferentiated value is bounded; its
spatial derivatives are endpoint expressions. We extend the coefficients
smoothly to $\mathbb R$ with the same uniform bounds.
Since $\tau=-T$, the exact cutoff forcing is
\begin{equation}\label{eq:reflection-gaussian-cutoff}
 f_0=\chi_TS-2(\partial_x\chi_T){\partial_x G}
 +\left(\partial_\tau\chi_T-\partial_x^2\chi_T
       +\tfrac x2\partial_x\chi_T-\beta\partial_x\chi_T\right)G.
\end{equation}
All cutoff terms are supported where
$|x|\ge(a/2)T^{1/100}$. Spatial derivatives of $G$ and $S$
on $|x|\le2aT^{1/100}$ have at most fixed polynomial losses, while
$S$ and each fixed spatial derivative have the additional factor
$e^{-T}$. Consequently, for every fixed $k$ and $2\le p<\infty$,
there are $C_{k,p},M_{k,p}<\infty$ and $b_{k,p}>0$ such that
\begin{equation}\label{eq:reflection-gaussian-cutoff-bound}
 \|f_0\|_{W^{k,p}(\mathrm{d}\nu)}
 \le C_{k,p}T^{M_{k,p}}
              \left(e^{-T}+e^{-b_{k,p}T^{1/50}}\right).
\end{equation}
This includes spatial derivatives of every cutoff term in
\eqref{eq:reflection-gaussian-cutoff}; the same bound holds
throughout every fixed time interval used above. The constant in
the Gaussian-tail exponent may decrease when $p$ increases.

The central expansion \eqref{reflgeom:zero-eigenvalue-profile} and
the intermediate estimate \eqref{reflgeom:intermediate} give
$|G(x,T)|\le C(1+x^2)/T$ for $|x|\le aT^{1/100}$, by treating a fixed interval about $x=0$ and its complement separately. Thus
$\|\chi_TG\|_2\le C/T$, uniformly on the fixed preceding
$\tau$ intervals, which correspond to $T\le S\le T+d_{k,p}$.
Equations \eqref{eq:reflection-gaussian-regularity} and
\eqref{eq:reflection-gaussian-cutoff-bound} now give
$\|\chi_TG\|_{W^{k,p}(\mathrm{d}\nu)}\le C_{k,p}/T$.
Reflection preserves $\nu$ and commutes with the even cutoff;
taking the even part proves the final assertion. The earlier signed
interpolation argument includes derivatives of $\chi_T$ by the same
tail estimate, and hence gives its stated $W^{k,p}$ bound as well.
\end{proof}

On each half-level, we orient arclength $y_\pm$ from the tip towards the
unique maximal orbit. At common orbit radius $r$, let
$a_\pm:=\partial_{y_\pm}F>0$. Set $\rho:=r/\sqrt c$,
the \textbf{cap gap} $\mathfrak d:=2-\rho^2$, $d:=a_+a_-$, and
$\mathfrak z:=a_+^{-1}-a_-^{-1}$. These variables do not depend on the central
normal reference. For every sufficiently large fixed $K$,
$a_\pm\ge b_K/T$ on $\mathfrak d\ge K/T$, by the central zero-eigenvalue
expansion \eqref{reflgeom:zero-eigenvalue-profile} and the strict
concavity of the level profile established before
Lemma~\ref{reflgeom:thick}. Indeed, at $\rho^2=2-K/T$ the expansion
places $|x|$ near $\sqrt{2K+2}$ and gives $a_\pm\ge b_K/T$;
concavity preserves this lower bound towards the tips.
For each integer $m\ge0$ there are constants $C_{m,K},N_m,T_{m,K}$
such that, for every $T\ge T_{m,K}$,
\begin{equation}\label{eq:reflection-slope-polynomial-bounds}
 \sup_{0\le\rho\le\sqrt{2-K/T}}
 \sum_{j=0}^m\left(
 |\partial_\rho^j a_\pm|+|\partial_\rho^j(a_\pm^{-1})|\right)
 \le C_{m,K}T^{N_m}.
\end{equation}
The derivatives at $\rho=0$ use the smooth even polar extensions.
Near a tip this follows from its smooth Bryant convergence in
Cartesian orbit coordinates, with \eqref{reflgeom:tip-asymptotics}
converting its radial variable to $\rho\sqrt T$. Off the tips, we can use
\eqref{reflgeom:curvature-derivatives}, $a_\pm^{-1}\le C_KT$, and
$\partial_\rho=\sqrt c\,a_\pm^{-1}\partial_{y_\pm}$.

Set
$\ell:=\sqrt{c/T}$ and $\mathfrak p:=F {\partial_y F}$. The approximate-concavity estimate
Lemma~\ref{reflgeom:J} gives ${\partial_y \mathfrak p}\le CT^3/c$ for
$F\ge L\ell$. The cap length is $O(\sqrt{cT})$, so the total positive
variation of $\mathfrak p/\ell$ is at most $CT^4/c$. At $F=L\ell$, the Bryant
limit gives $\mathfrak p/\ell\to L\sqrt{\Phi_B(L)}\to1$ as $L\to\infty$,
where $\Phi_B(\omega(s))=\left(\frac{\mathrm{d}\omega}{\mathrm{d}s}(s)\right)^2$ is the regular
Bryant squared slope profile.
At $F=\theta\sqrt{2c}$, the intermediate profile and concavity give
$\mathfrak p/\ell\to\sqrt{1-\theta^2}$. Concavity permits passage from profile
convergence to derivatives by upper and lower secants. Consequently,
first choosing $L$ large and $\theta$ small, then $c$ large, gives
$\mathfrak p/\ell=1+o_{L,\theta}(1)$ throughout $L\ell\le F\le\theta\sqrt{2c}$,
separately on both caps. Together with the Bryant core and forward
secants in the intermediate region, this proves
\begin{equation}\label{reflsharp:product}
 0<d\le1,\quad
 1-d\ge b\frac{T\rho^2}{1+T\rho^2}\quad(\rho\le\theta),\qquad
 d\le C_\theta\frac{\mathfrak d}{T\rho^2}\quad(\rho\ge\theta).
\end{equation}
For the upper bound on $d$ in \eqref{reflsharp:product}, we compare the radii at outward meridian coordinates
$z$ and $(1+\delta)z$, with fixed $\delta>0$ small enough to stay in a
fixed thick band. The intermediate inequalities give
$a\le C_\theta x/T$ and $x^2\le CT\mathfrak d$; hence
$a^2\le C_\theta\mathfrak d/T$. Thus \eqref{reflsharp:product}
holds uniformly on both full cap domains $\mathfrak d\ge K/T$
for all sufficiently large $T$, including the overlap between the
Bryant and intermediate regions.

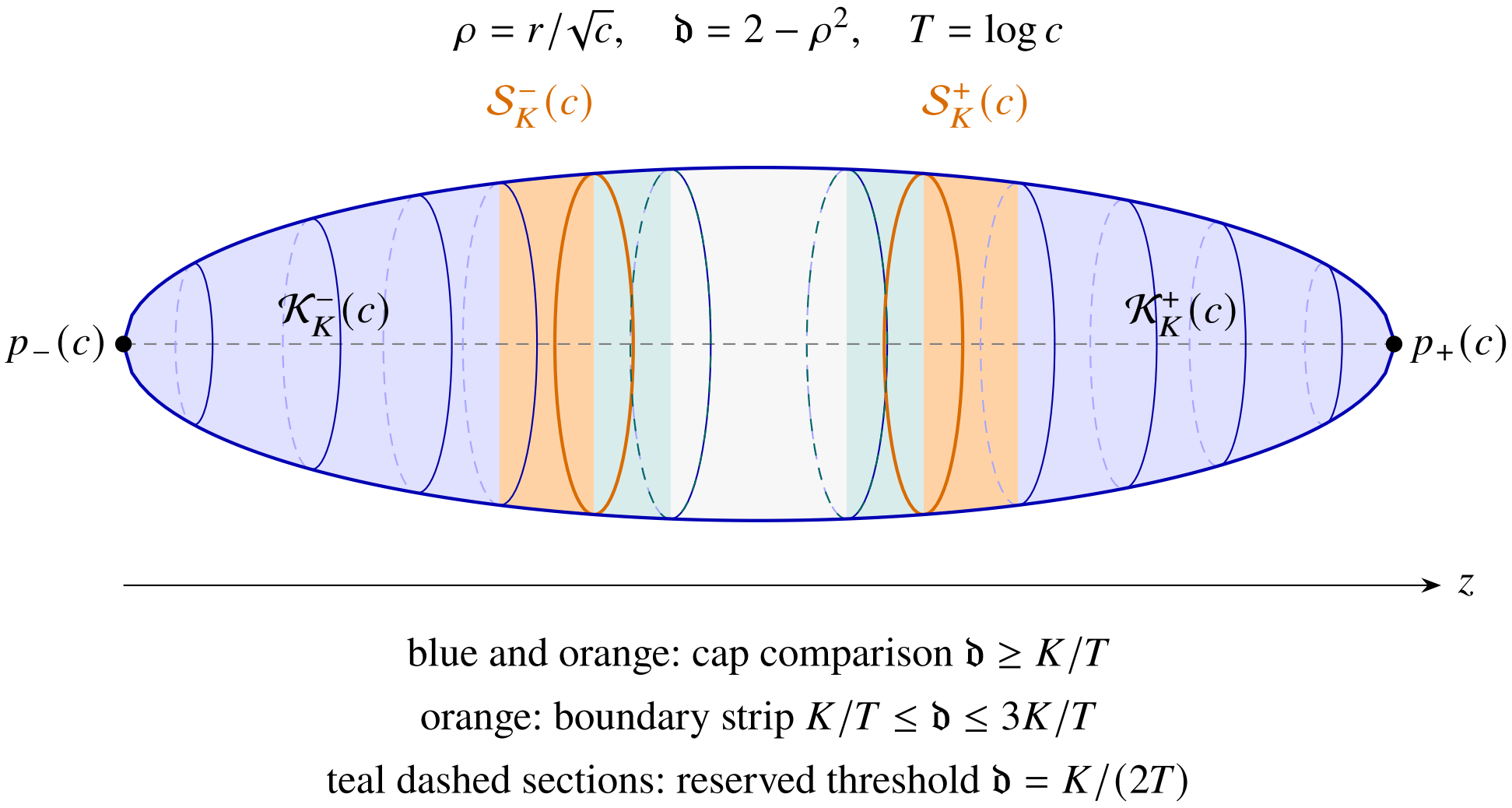
\begin{figure}[H]
\centering
\begin{tikzpicture}[font=\small,>=Stealth]
 \begin{scope}
  \clip plot[domain=0:10.8,samples=101]
   (\x,{1.5*sqrt(max(0,1-((\x-5.4)/5.4)^2))})
   -- plot[domain=10.8:0,samples=101]
   (\x,{-1.5*sqrt(max(0,1-((\x-5.4)/5.4)^2))}) -- cycle;
  \fill[gray!6] (0,-1.6) rectangle (10.8,1.6);
  \fill[blue!12] (0,-1.6) rectangle (4,1.6);
  \fill[blue!12] (6.8,-1.6) rectangle (10.8,1.6);
  \fill[orange!35] (3.2,-1.6) rectangle (4,1.6);
  \fill[orange!35] (6.8,-1.6) rectangle (7.6,1.6);
  \fill[teal!15] (4,-1.6) rectangle (4.65,1.6);
  \fill[teal!15] (6.15,-1.6) rectangle (6.8,1.6);
 \end{scope}
 \draw[gray,densely dashed] (0,0)--(10.8,0);
 \foreach \x in {.6,1.6,2.5,3.2,4,4.65,6.15,6.8,7.6,8.5,9.3,10.2} {
  \pgfmathsetmacro{\r}{1.5*sqrt(1-((\x-5.4)/5.4)^2)}
  \draw[blue!35,densely dashed] (\x,\r)
   arc[start angle=90,end angle=270,x radius={.23*\r},y radius=\r];
  \draw[blue!65!black] (\x,-\r)
   arc[start angle=-90,end angle=90,x radius={.23*\r},y radius=\r];
 }
 \foreach \x in {4,6.8} {
  \pgfmathsetmacro{\r}{1.5*sqrt(1-((\x-5.4)/5.4)^2)}
  \draw[thick,orange!85!black] (\x,0)
   ellipse[x radius={.23*\r},y radius=\r];
 }
 \foreach \x in {4.65,6.15} {
  \pgfmathsetmacro{\r}{1.5*sqrt(1-((\x-5.4)/5.4)^2)}
  \draw[teal!80!black,dashed] (\x,0)
   ellipse[x radius={.23*\r},y radius=\r];
 }
 \draw[thick,blue!70!black] plot[domain=0:10.8,samples=151]
  (\x,{1.5*sqrt(max(0,1-((\x-5.4)/5.4)^2))});
 \draw[thick,blue!70!black] plot[domain=0:10.8,samples=151]
  (\x,{-1.5*sqrt(max(0,1-((\x-5.4)/5.4)^2))});
 \fill (0,0) circle (2pt) node[left] {$p_-(c)$};
 \fill (10.8,0) circle (2pt) node[right] {$p_+(c)$};
 \node at (1.8,.25) {$\mathcal K_K^-(c)$};
 \node at (9,.25) {$\mathcal K_K^+(c)$};
 \node[above,orange!85!black] at (3.55,1.7) {$\mathcal S_K^-(c)$};
 \node[above,orange!85!black] at (7.25,1.7) {$\mathcal S_K^+(c)$};
 \node[above] at (5.4,2.35) {$\rho=r/\sqrt c,\quad\mathfrak d=2-\rho^2,\quad T=\log c$};
 \draw[->] (0,-2.05)--(11.2,-2.05) node[right] {$z$};
 \node[below,align=center] at (5.4,-2.35)
  {blue and orange: cap comparison $\mathfrak d\ge K/T$\\[3pt]
   orange: boundary strip $K/T\le\mathfrak d\le3K/T$\\[3pt]
   teal dashed sections: reserved threshold $\mathfrak d=K/(2T)$};
\end{tikzpicture}
\caption{Three-dimensional schematic of the two cap comparison domains.
The circular sections represent full $S^2$ orbits. The radius $r$
increases from zero at each tip towards the central maximal orbit,
so $\mathfrak d$ decreases towards the neck. The boundary data
$\mathcal B_{\rm cap}(T)$ are measured on the orange strips.
The larger regions $\mathfrak d\ge K/(2T)$ contain the short
spacetime sweeps of \eqref{reflsharp:sweep}, with the potential
interval specified there.}
\label{fig:reflection-cap-domains}
\end{figure}

For fixed $K>0$ and
$T=\log c$ define
\begin{equation}
 \begin{aligned}
 \mathcal K_K^\pm(c)
   &:=\{\text{points on the $\pm$ half}:\ 0\le r^2/c\le2-K/T\},\\
 \mathcal S_K^\pm(c)
   &:=\{\text{points on the $\pm$ half}:\ K/T\le2-r^2/c\le3K/T\}.
 \end{aligned}
\end{equation}
Each radial point here represents a whole spherical orbit; $r=0$
is the smooth pole. Figure~\ref{fig:reflection-cap-domains} distinguishes the cap
comparison region, the neck-side boundary strip, and the larger region
reserved for spacetime sweeps.

\begin{lem}\label{reflsharp:cap-weighted-integral}
We use the soliton and coordinates of
Proposition~\ref{reflgeom:asymptotics} and
\eqref{reflsharp:coordinates}, with $c=e^T$.
On the two monotone halves of a level, let $r$ be the common
orbit radius and $a_\pm$ its positive derivatives in arclength
from the respective tips. Set
\[
 \rho:=r/\sqrt c,\qquad \mathfrak d:=2-\rho^2,\qquad
 \mathfrak z:=a_+^{-1}-a_-^{-1}.
\]
We fix sufficiently large $K$.
We define, at each time $T$,
\[
 \begin{aligned}
 \mathcal B_{\rm cap}(T)&:=\sup_{K/T\le\mathfrak d\le3K/T}|\mathfrak z(\rho,T)|,\\
 \mathfrak F(T)&:=\sup_{0\le\rho\le\sqrt{2-K/T}}
                    |\mathcal F_-(\rho,T)-\mathcal F_+(\rho,T)|,\\
 \mathcal E(T)&:=\int_0^{\sqrt{2-K/T}}
 \frac{\rho^2\chi(T(2-\rho^2)/K)}{2-\rho^2}
                  |\mathfrak z(\rho,T)|\,\mathrm{d}\rho,
 \end{aligned}
\]
where $\mathcal F_\pm$ are defined in
\eqref{reflsharp:cap-source}, and the fixed smooth cutoff $\chi$
is zero on $(-\infty,1]$ and one on $[2,\infty)$.
Here $x_+:=\max\{x,0\}$.
\begin{enumerate}[label=\textup{(\roman*)},ref=\textup{(\roman*)}]
\item There are constants $C_K,T_K$ such that,
for every $T\ge T_K$,
\[
 0\le\mathcal E(T)\le C_KT\log(2+T)\le C_KT^2.
\]
\item For every $N>0$ there are $C_N,T_N$ such that, for every $T\ge T_N$,
\[
 \sup_{0\le\rho\le\sqrt{2-K/T}}|\mathfrak z(\rho,T)|\le C_NT^{-N}.
\]
\item There are finite $p_*,L$, $\lambda>0$, and
$\delta_T=O(T^{2-2L})\ge0$ such that, for $S\ge T+\delta_T$,
\begin{align}\label{reflsharp:cap-estimate}
 \sup_{0\le\rho\le\sqrt{2-K/T}}|\mathfrak z(\rho,T)|
 \le CT^{p_*}\bigg\{&\mathcal B_{\rm cap}(T)
 +e^{-\lambda(S-T-\delta_T)}\mathcal E(S)\notag\\
 &+\int_T^S e^{-\lambda(s-T-\delta_T)_+}s^{p_*}
           [\mathcal B_{\rm cap}(s)+\mathfrak F(s)]\,\mathrm{d}s\notag\\
 &+\delta_T\sup_{s\in[T,T+\delta_T]}\mathfrak F(s)\bigg\}.
\end{align}
\end{enumerate}

Assertions~(i) and~(iii) also apply to two positive cap slopes from
different solitons, or more generally to two solutions of the slope
equation used in the proof, if they satisfy
\eqref{reflsharp:product}, the polynomial bounds
\eqref{eq:reflection-slope-polynomial-bounds}, $a_\pm\ge b/T$,
the bound $|\partial_\tau(a_+a_-)|\le CT^N$, and the smooth
polar expansions of the slopes and individual sources at zero.
Assertion~(ii) additionally
uses the boundary agreement from Lemma~\ref{reflsharp:odd-log} and
is not asserted for an arbitrary pair.
\end{lem}
\begin{proof}
The exact square root slope equation, in $\tau:=-T$, is
\begin{equation}\label{reflsharp:slope-equation}
 a^{-2}({\partial_{\tau} a}+\tfrac\rho2{\partial_{\rho} a})
 ={\partial_{\rho}^2 a}+(a^{-2}-1){\partial_{\rho} a}/\rho+(a^{-1}-a)/\rho^2+\mathcal F.
\end{equation}
Writing $v=a^2$, its geometric inhomogeneous term is
\begin{equation}\label{reflsharp:cap-source}
 \mathcal F=\frac{c}{2a^3}
 \{2v(E_r-e)+r e {\partial_r v}-2rv {\partial_r e}\},\qquad e=E_o/r^2.
\end{equation}
The individual curvature bounds give $|\mathcal F|\le e^{-T}T^N$.
Smooth polar expansion $a=1+\alpha\rho^2+O(\rho^4)$ in the equation
shows that each $\mathcal F$ is smoothly divisible by $\rho^2$.
Subtracting the divergence-form equations for $-a^{-1}$ gives
\begin{equation}
 {\partial_\tau \mathfrak z}+\tfrac\rho2{\partial_\rho \mathfrak z}
 ={\partial_\rho^2(d\mathfrak z)}+\partial_\rho[(1-d)\mathfrak z/\rho]
 -2d\mathfrak z/\rho^2+(\mathcal F_--\mathcal F_+).
\end{equation}
We use $\psi=\rho^2\mathfrak d^{-1}$ and a cutoff
$\chi(T\mathfrak d/K)$ which vanishes below one and equals one above two.
Set $\mathcal E(T):=\int_0^{\sqrt{2-K/T}}\psi\chi|\mathfrak z|\,\mathrm{d}\rho$. Kato's inequality
gives the adjoint
\[
 \mathcal A^*\psi=\tfrac12\partial_\rho(\rho\psi)+d{\partial_\rho^2\psi}
 -(1-d){\partial_\rho\psi}/\rho-2d\psi/\rho^2.
\]
Direct differentiation gives
\[
 \frac{\mathcal A^*\psi}{\psi}
 =\frac12-\frac{2(1-d)}{\rho^2}
 +\frac{12d}{\mathfrak d}+\frac{8d\rho^2}{\mathfrak d^2}.
\]
On the small-radius region the negative term dominates by
\eqref{reflsharp:product}; on its complement it is at most
$-1/2+O(T^{-1})+O((T\mathfrak d)^{-1})$. We choose $K$ large.
In the cutoff commutator the first-order cutoff term cancels because
$\rho/2-1/\rho=-\mathfrak d/(2\rho)$; on its strip
$d\le CK/T^2$. Including the time derivative of the cutoff therefore
gives
\begin{equation}\label{reflsharp:weighted-integral-inequality}
 \frac{\mathrm{d}}{\mathrm{d}\tau}\mathcal E+\lambda\mathcal E
 \le CT^N \mathcal B_{\rm cap}(T)+CT^N\mathfrak F(T).
\end{equation}
The boundary term at the pole vanishes because $\mathfrak z=O(\rho^2)$ and $\psi=O(\rho^2)$.
Moreover,
\begin{align*}
 \mathcal E(T)
 &\le\|\mathfrak z\|_\infty
       \int_0^{\sqrt{2-K/T}}\frac{\rho^2}{2-\rho^2}\,\mathrm{d}\rho\\
 &\le C_KT\log(2+T).
\end{align*}
By \eqref{reflgeom:zero-eigenvalue-profile}, the inverse images of
$K\le T(2-\rho^2)\le3K$ lie in a fixed central annulus
\begin{equation}\label{eq:central-annulus}
 \mathcal I_{\rm ann}:=\{x:R_1\le|x|\le R_2\},\qquad 0<R_1<R_2,
\end{equation}
where $R_1,R_2$ depend on the fixed $K$.
Central inverse-radius differentiation gives
$\mathcal B_{\rm cap}(T)\le CT^N\|H\|_{C^1(\mathcal I_{\rm ann})}$:
the inverse displacement is bounded by $CT|H|$, and both
slope denominators are at least $b/T$. For every $M$, Lemma~\ref{reflsharp:odd-log} and the absolute source
bound give $T^N(\mathcal B_{\rm cap}+\mathfrak F)\le C_MT^{-M}$.
Integration of \eqref{reflsharp:weighted-integral-inequality} from
$\tau=-\infty$, using assertion~(i), therefore gives
\[
 \mathcal E(T)\le C_M\int_T^\infty
                  e^{-\lambda(s-T)}s^{-M}\,\mathrm{d}s
 \le C_MT^{-M}.
\]
To obtain (ii), set $L_T=1+\|\partial_\rho\mathfrak z\|_\infty\le CT^A$.
If $m=|\mathfrak z(\rho_0,T)|$ at a point with
$\mathfrak d(\rho_0)\ge3K/T$, the radial Lipschitz bound gives
$|\mathfrak z|\ge m/2$ on a one-sided interval of length
$b\min(m/L_T,T^{-1})$ where the cutoff equals one. Since
$\psi\ge\rho^2/2$, integration over that interval gives
\[
 \mathcal E(T)\ge b m\min(m/L_T,T^{-1})^3,
 \qquad
 m\le C\bigl(L_T^{3/4}\mathcal E(T)^{1/4}+T^3\mathcal E(T)\bigr).
\]
On $K/T\le\mathfrak d\le3K/T$, the definition of
$\mathcal B_{\rm cap}$ applies directly. Since $M$ is arbitrary,
these bounds prove (ii).

For (iii), set $v:=\mathfrak z/\rho^2$ and lift $v$ radially to $\mathbb R^5$. Thus
\[
 {\partial_{\tau} v}=d\Delta_5v+\big[2{\partial_{\rho} d}+(1-d)/\rho-\rho/2\big]{\partial_{\rho} v}
 +\big[{\partial_{\rho}^2 d}+3{\partial_{\rho} d}/\rho+(1-d)/\rho^2-1\big]v
 +\mathcal F_{\rm diff}/\rho^2.
\]
For $d=1+d_2\rho^2+O(\rho^4)$, the drift and potential coefficients are
\begin{align*}
 2\partial_\rho d+(1-d)/\rho-\rho/2
 &=(3d_2-1/2)\rho+O(\rho^3),\\
 \partial_\rho^2d+3\partial_\rho d/\rho+(1-d)/\rho^2-1
 &=7d_2-1+O(\rho^2).
\end{align*}
Thus they extend smoothly to the radial equation on $\mathbb R^5$.
Moreover, $d\ge bT^{-2}$, and their required spatial derivatives and
$\partial_\tau d$ have polynomial bounds. The estimate for $\partial_\tau d$ follows by solving the individual slope equation for ${\partial_{\tau} a}$, using
evenness for the quotients at zero. We choose a radius $r_T=T^{-L}$ after
these powers, and a time interval of length $\delta_T=CT^{2-2L}$.
We freeze and normalize $d$ on a local ball of radius $r_T$. Its oscillation
is $o(d)$, and all normalized drift and potential coefficients are bounded.

We fix the terminal $T$, freeze the centered spatial ball at
$\rho<\sqrt{2-K/T}$, and work on $\tau\in[-T-\delta_T,-T]$.
This ball stays inside both caps throughout the interval.
We solve the inhomogeneous lifted equation there with zero initial and outer
boundary data, and call its solution $v_{\rm in}$. The actual inhomogeneous term
is smoothly divisible by $\rho^2$, so radial parabolic approximation
gives this solution. Its estimate will use only the raw inhomogeneous term:
we apply the maximum principle to $z_{\rm in}=\rho^2v_{\rm in}$.
The zeroth coefficient of its equation is
\[
 {\partial_{\rho}^2 d}-{\partial_{\rho} d}/\rho-(1+d)/\rho^2.
\]
Since $d=1+O(\rho^2)$ at zero, its leading singular term is
$-2/\rho^2$; its positive part is bounded by a power of $T$.
We choose $L$ large enough that the positive part times $\delta_T$ is bounded.
If the positive part of the zeroth coefficient is at most $C T^A$,
the scalar maximum principle gives
\[
 \|z_{\rm in}\|_\infty
 \le\sup_{s\in[T,T+\delta_T]}\mathfrak F(s)
           \int_0^{\delta_T}e^{CT^Au}\,\mathrm{d}u
 \le C\delta_T\sup_{s\in[T,T+\delta_T]}\mathfrak F(s),
\]
where $L$ is chosen so that $T^A\delta_T\le C$.

The remainder $v-v_{\rm in}$ solves a homogeneous uniformly parabolic
equation after normalization. Interior $W^{1,2}_p$ estimates and
Sobolev iteration give its local $L^2$-to-$L^\infty$ estimate.
For the homogeneous remainder $u=v-v_{\rm in}$ on normalized cylinders,
write $M(r)=\|u\|_{L^\infty(Q_r)}$. For fixed $r<R$, the $L^2$ estimate gives
\begin{align*}
 M(r)&\le C(R-r)^{-a}\|u\|_{L^2(Q_R)}\\
 &\le C(R-r)^{-a}M(R)^{1/2}\|u\|_{L^1(Q_R)}^{1/2}\\
 &\le\varepsilon M(R)
          +C_\varepsilon(R-r)^{-2a}\|u\|_{L^1(Q_R)}.
\end{align*}
Choosing $\varepsilon$ sufficiently small and iterating on fixed nested
cylinders proves the $L^1$-to-$L^\infty$ estimate. Undoing the normalization costs only
powers of $T$. The spatial radial weighted integral of $v$ is exactly
\[
 \int_{B_R^5}|v|\,\mathrm{d} x=|S^4|\int_0^R\rho^2|\mathfrak z|\,\mathrm{d}\rho,
\]
and the radial weighted integral of $v_{\rm in}$ is bounded by its raw $z_{\rm in}$ estimate.
For terminal centers $\mathfrak d\ge3K/T$, the local cylinders remain
in the region where the weight is unchanged throughout the interval. The terminal distance
from its outer boundary is at least $bK/T$, the boundary moves only
$O(\delta_T/T^2)$, and $r_T=o(T^{-1})$. We increase $L$ after the
finite coefficient powers so these inequalities hold simultaneously.
Enlarging the spatial integration to the centered plateau ball
bounds the weighted integral by $C\mathcal E$.
The omitted strip is bounded by $\mathcal B_{\rm cap}(T)$. Integrating
\eqref{reflsharp:weighted-integral-inequality} from the finite time $-S$, and taking the
supremum on the short final interval, gives
\eqref{reflsharp:cap-estimate}.
\end{proof}

Let
\[
 \mathcal H:=\{v\in L^2(\mathrm{d}\nu):v(-x)=-v(x)
     \text{ for almost every }x\},\qquad
 \mathcal H_s:=D((3/2-\mathcal L)^s),
\]
with the graph norm and
$\mathrm{d}\nu=(4\pi)^{-1/2}e^{-x^2/4}\mathrm{d}x$.
The operator domains
are defined by spectral calculus.

We represent a change of normal reference by a moving translation
column, including its origin-derivative contribution.

\begin{lem}\label{reflsharp:operator-column}
We use the profiles and geometric error of \eqref{reflsharp:profile}.
We fix an even smooth function $\vartheta:\mathbb R\to[0,1]$,
nonincreasing on $[0,\infty)$, equal to one on $[-1/2,1/2]$,
and zero outside $(-1,1)$. For sufficiently small fixed $\varepsilon,a>0$,
we put
\[
\begin{aligned}
 \chi_{\rm w}(x,T)&:=\vartheta\!\left(\frac{x}{\varepsilon\sqrt T}\right),\\
 \zeta_T(x)&:=\vartheta\!\left(\frac{x}{2\varepsilon\sqrt T}\right),\\
 \chi_{\rm n}(x,T)&:=\vartheta\!\left(\frac{x}{aT^{1/100}}\right).
\end{aligned}
\]
For all sufficiently large $T$, their supports lie inside $\mathcal I_T^{\rm sym}$.
We extend $\widetilde G:=\zeta_TG$ by zero to $\mathbb R$, and set
\[
 \widetilde H:=\widetilde G(-x)-\widetilde G(x),\quad
 E_G:=\tfrac12(\widetilde G(x)+\widetilde G(-x)),\quad
 \mathcal W:=\chi_{\rm w}\widetilde H=\chi_{\rm w}H,\quad h_1:=x/\sqrt2.
\]
For $0\le t\le1$ define
\[
 g_t:=(1-t)\widetilde G(x)+t\widetilde G(-x),\quad
 r_t:=\sqrt2+g_t,\quad p_t:=\partial_xg_t,\quad
 I_t(x):=\int_0^x p_t(y)^2/r_t(y)^2\,\mathrm{d}y.
\]
\begin{enumerate}[label=\textup{(\roman*)},ref=\textup{(\roman*)}]
\item The linearized coefficients are defined as
\begin{align*}
 A_T(x)&:=\int_0^1\left(-\frac{2p_t(x)}{r_t(x)}
       +\frac{2p_t(0)}{r_t(0)}-2I_t(x)\right)\mathrm{d}t,\\
 C_T(x)&:=\int_0^1\left(-\frac{g_t(x)}{r_t(x)}
       +\frac{g_t(x)^2}{2r_t(x)^2}-\frac{3p_t(x)^2}{r_t(x)^2}\right)\mathrm{d}t,\\
 K_T(x,y)&:=4\int_0^1p_t(x)
       \left(\frac{\partial_yp_t(y)}{r_t(y)^2}
                     -\frac{p_t(y)^2}{r_t(y)^3}\right)\mathrm{d}t,\\
 \mathbf b_T(x)&:=\frac{2\partial_xE_G(x)}{\sqrt2+G(0,T)},\qquad
 \mathcal R_Tv:=A_T{\partial_x v}+C_Tv+\int_0^xK_T(x,y)v(y)\,\mathrm{d}y.
\end{align*}
Then
\begin{equation}\label{reflsharp:wide}
\begin{aligned}
 {\partial_T \mathcal W}&=-(\mathcal L+\mathcal B_T)\mathcal W+F_{\rm cut}+F_{\rm n},\\
 \mathcal B_T&:=\mathcal R_T+\mathbf b_TD_0,\quad D_0v:=(\partial_x v)(0),
\end{aligned}
\end{equation}
where time derivatives are taken at fixed $x$, and
\begin{align}\label{eq:reflection-wide-forcing}
 F_{\rm cut}(x,T)={}&(\partial_T\chi_{\rm w})\widetilde H
  +2(\partial_x\chi_{\rm w}){\partial_x \widetilde H}
  +(\partial_x^2\chi_{\rm w}-\tfrac x2\partial_x\chi_{\rm w})\widetilde H
  +A_T(\partial_x\chi_{\rm w})\widetilde H\notag\\
 &+\int_0^xK_T(x,y)[\chi_{\rm w}(y)-\chi_{\rm w}(x)]
                              \widetilde H(y)\,\mathrm{d}y
  +\mathbf b_T(x)[1-\chi_{\rm w}(x)](\partial_x \widetilde H)(0),\notag\\
 F_{\rm n}(x,T)={}&\chi_{\rm w}(x,T)[S(x,T)-S(-x,T)],\notag\\
 S(x,T)={}&-\frac{E_o(x,T)}{\Phi(x,T)}
       +(\partial_x G)(x,T)\int_0^x e^TE_r(y,T)\,\mathrm{d}y.
\end{align}
The last two expressions are extended by zero outside the support of
$\chi_{\rm w}$.
\item There is a constant $C$ such that
\begin{equation}\label{eq:reflection-operator-smallness}
 \|\mathcal R_T\|_{\mathcal H_{1/2}\to\mathcal H}
                  +\|\mathbf b_T\|_2\le CT^{-1/2}.
\end{equation}
For every $3/4<\sigma<1$, the functional $D_0$ is bounded on
$\mathcal H_\sigma$.

\item Let $j>0$ solve $\frac{\mathrm{d}j}{\mathrm{d}c}=\alpha_{\rm tr}(c,0)j$, where
$\alpha_{\rm tr}:={\partial_z w}$, and define
\begin{equation}
 b:=\langle\chi_{\rm n}{\partial_x E_G},h_1\rangle,\qquad
 \mathfrak r:=-2e^{-T/2}jb,\qquad Q:=\chi_{\rm n}{\partial_x E_G}/b.
\end{equation}
Then $b=-(1+o(1))/(2T)$, $Q\to h_1$ in every fixed
$\mathcal H_\sigma$ with $3/4<\sigma<1$, and
\begin{equation}\label{reflsharp:column-eq}
\begin{aligned}
 {\partial_T Q}+(\mathcal L+\mathcal B_T-\lambda)Q&=\mathfrak e,\\
 \lambda&:=-\partial_T\log\mathfrak r=\tfrac12+O(T^{-1}).
\end{aligned}
\end{equation}
For every $N>0$ there are $C_N,T_N$ such that
$\|\mathfrak e(T)\|_2\le C_NT^{-N}$ for every $T\ge T_N$.
\item For every fixed $3/4<\sigma<1$ there are $C,M,T_0$ such that
\[
 \|\mathcal W(T)\|_{\mathcal H_\sigma}+\|Q(T)\|_{\mathcal H_\sigma}
 \le CT^M\qquad\text{for every }T\ge T_0.
\]
Both functions are locally continuously differentiable into $\mathcal H$.
\end{enumerate}
\end{lem}
\begin{proof}
We apply the fundamental theorem of calculus to $t\mapsto\mathcal N(g_t)$.
For an odd variation $v$, $v(0)=0$. Integrating its primitive term
by parts gives
\begin{align*}
 \left.\partial_\epsilon\mathcal N(g_t+\epsilon v)\right|_{\epsilon=0}={}&
 \left(-2p_t/r_t+2p_t(0)/r_t(0)-2I_t\right){\partial_x v}\\
 &+\left(-g_t/r_t+g_t^2/(2r_t^2)-3p_t^2/r_t^2\right)v\\
 &+4p_t\int_0^x\left(\frac{\partial_yp_t}{r_t^2}
                   -\frac{p_t^2}{r_t^3}\right)v\,\mathrm{d}y
 +\frac{2p_t}{r_t(0)}(\partial_x v)(0).
\end{align*}
Integrating in $t$ gives $\mathcal B_Tv$, as defined in
\eqref{reflsharp:wide}.
Since $\zeta_T=1$ on the support of $\chi_{\rm w}$, subtracting
the two actual profile equations gives \eqref{reflsharp:wide}.
Expanding $(\partial_T\chi_{\rm w})\widetilde H+
[\mathcal L+\mathcal B_T,\chi_{\rm w}]\widetilde H$ gives
\eqref{eq:reflection-wide-forcing}, including the term involving
$(\partial_x \widetilde H)(0)$ because $\chi_{\rm w}=1$ near zero.

The individual bounds $|G|\le C(1+x^2)/T$,
$|{\partial_x G}|\le C(1+|x|)/T$, and $|{\partial_x^2 G}|\le C$ give
$|K_T(x,y)|\le C(1+|x|)/T$ on the cutoff region.
The cutoff derivatives satisfy
$|\partial_x^j\zeta_T|\le C_jT^{-j/2}$.
The anchored Gaussian Hardy estimate and
$\|xv\|_2\le C\|v\|_{\mathcal H_{1/2}}$ bound the primitive and
local terms by $CT^{-1/2}\|v\|_{\mathcal H_{1/2}}$.
The same estimates give $\|\mathbf b_T\|_2\le CT^{-1}$.
This proves \eqref{eq:reflection-operator-smallness}.

For the derivative trace, we use the Mehler representation
\cite{LMP}. In the present normalization, with $s_t:=1-e^{-t}$, we obtain
\[
 e^{t(\mathcal L-1/2)}v(x)
 =\frac{e^{t/2}}{\sqrt{4\pi s_t}}
   \int_{\mathbb R}\exp\!\left(-\frac{(y-e^{-t/2}x)^2}{4s_t}\right)v(y)\,\mathrm{d}y.
\]
Differentiating at $x=0$ and taking its kernel norm in
$L^2(\mathrm{d}\nu)$ gives
$\|D_0e^{t(\mathcal L-1/2)}\|_{\mathcal H\to\mathbb R}
\le Ct^{-3/4}$ for $0<t\le1$.
The fractional resolvent formula gives
\begin{align*}
 \|D_0(3/2-\mathcal L)^{-\sigma}\|_{\mathcal H\to\mathbb R}
 &\le\frac1{\Gamma(\sigma)}\int_0^\infty
       t^{\sigma-1}e^{-t}
       \|D_0e^{t(\mathcal L-1/2)}\|_{\mathcal H\to\mathbb R}\,\mathrm{d}t\\
 &\le C_\sigma\left(\int_0^1t^{\sigma-7/4}\,\mathrm{d}t
                  +\int_1^\infty t^{\sigma-1}e^{-t}\,\mathrm{d}t\right)<\infty
 \quad(\sigma>3/4).
\end{align*}
Here $\Gamma$ is Euler's gamma function; $\sigma<1$ also ensures
$\int_0^1t^{-\sigma}\,\mathrm{d}t<\infty$ for the later smoothing estimate.

For (iii), the central expansion
and the Gaussian bounds in Lemma~\ref{reflsharp:odd-log} give
$b=-(1+o(1))/(2T)$ and $Q\to h_1$ in $\mathcal H_\sigma$.
Gaussian integration
by parts gives $b=\langle\chi_{\rm n}E_G,h_2\rangle$ up to a cutoff
tail, $h_2=(x^2-2)/(2\sqrt2)$. We project the exact even equation onto
$h_2$. Its linear part vanishes. The Gaussian $W^{k,p}$ bounds of
Lemma~\ref{reflsharp:odd-log} bound the quadratic terms by $CT^{-2}$,
the primitive term by $CT^{-3}$, and the odd-origin terms by every inverse
power. Hence $\partial_T b=O(T^{-2})$. The differentiated cutoff tail is still
super-polynomial, since the exact equation bounds ${\partial_T G}$ polynomially on
its support. Also the exact meridian first variation gives
$c\alpha_{\rm tr}(c,0)=-2(\partial_x^2 G)(0)/\Phi(0)+cE_r(c,0)=O(T^{-1})$.
The first-variation equation for $j$ therefore gives
\[
 \left|\frac{\mathrm{d}}{\mathrm{d}T}\log j(e^T)\right|
 =|c\alpha_{\rm tr}(c,0)|\le C/T,
 \qquad
 C^{-1}(T/T_0)^{-C}
 \le\frac{j(e^T)}{j(e^{T_0})}\le C(T/T_0)^C.
\]
The formula for $\lambda$ in \eqref{reflsharp:column-eq} follows.

Let $D_\epsilon(c)$ be a family of normal
trajectories, $\partial_cD_\epsilon=w(c,D_\epsilon)$, with $D_0=0$
and $\partial_\epsilon D_\epsilon|_0=j$. We put
$\delta_\epsilon(T):=e^{-T/2}D_\epsilon(e^T)$ and
$a_0:=e^{-T/2}j$, so that
\[
 \partial_\epsilon\delta_\epsilon|_0=a_0,\qquad
 {\partial_T a_0}=\bigl(c\alpha_{\rm tr}(c,0)-\tfrac12\bigr)a_0.
\]
In the following identities, we use the actual uncut profiles on compact subintervals of $\mathcal I_T^{\rm sym}$, with $\epsilon$ sufficiently small that every translated argument remains in the profile domain in \eqref{eq:reflection-profile-domains}. Changing the reference origin gives
$G^\epsilon(x,T)=G(x+\delta_\epsilon(T),T)$ and the source
\begin{equation}\label{eq:reflection-reference-source}
 S^\epsilon(x,T)=S(x+\delta_\epsilon,T)
 -(\partial_x G)(x+\delta_\epsilon,T)
                    \int_0^{\delta_\epsilon}cE_r(y,T)\,\mathrm{d}y.
\end{equation}
The second term is the change of the lower endpoint in the arclength
gauge. Indeed,
\[
 {\partial_T \delta_\epsilon}=\omega(\delta_\epsilon,T)
                         -\tfrac12\delta_\epsilon,
 \qquad
 {\partial_x \omega}:=-2{\partial_x^2 \Phi}/\Phi+cE_r,
\]
so the translated origin term and this trajectory equation give
${\partial_T G^\epsilon}=-\mathcal LG^\epsilon
-\mathcal N(G^\epsilon)-S^\epsilon$ exactly.
In particular, differentiating \eqref{eq:reflection-reference-source}
at $\epsilon=0$ gives the explicit source correction
\[
 \left.\partial_\epsilon S^\epsilon\right|_{\epsilon=0}
          =a_0\{{\partial_x S}-cE_r(0,T){\partial_x G}\}.
\]

Set $g_t:=(1-t)G(x)+tG(-x)$ on these subintervals. The tangent to
$H^\epsilon=G^\epsilon(-x)-G^\epsilon(x)$ is
$q_{\rm ref}=-2a_0{\partial_x E_G}$. Differentiating its exact difference
equation, including the variation of the path linearization, gives
the following identity, where
$v_t:=(1-t)(\partial_x G)(x)+t(\partial_x G)(-x)$:
\begin{align}
 {\partial_T q_{\rm ref}}+(\mathcal L+\mathcal B_T)q_{\rm ref}
   ={}&a_0\mathcal J_T,\notag\\
 \mathcal J_T(x):={}&(\partial_x S)(x)-(\partial_x S)(-x)-2cE_r(0,T)(\partial_x E_G)(x)\notag\\
 &-\int_0^1\left.\partial_\epsilon\partial_\delta
       \mathcal N(g_t+\epsilon H+\delta v_t)
                    \right|_{\epsilon=\delta=0}\,\mathrm{d}t.
\end{align}
Here $(\partial_x S)(-x)$ means the derivative of $S$ evaluated at $-x$.

Return now to the extended profiles in the statement and define
$q_{\rm ref}:=-2a_0{\partial_x E_G}$ on $\mathbb R$. On the support of
$\chi_{\rm n}$ this agrees with the uncut calculation. Since
$\chi_{\rm n}q_{\rm ref}=\mathfrak rQ$ and
${\partial_T \mathfrak r}=-\lambda\mathfrak r$, the column defect is exactly
\begin{equation}
 \mathfrak e=\frac{1}{\mathfrak r}\left\{
 a_0\chi_{\rm n}\mathcal J_T
 +(\partial_T\chi_{\rm n})q_{\rm ref}
 +[\mathcal L+\mathcal B_T,\chi_{\rm n}]q_{\rm ref}\right\}.
\end{equation}
Every numerator term contains $a_0$. The source and its correction
are exponentially small with polynomial losses. Every term in the
path-operator derivative contains an odd factor that is $O_N(T^{-N})$ for every $N$,
including its origin derivative; the Gaussian primitive
estimate controls its integral terms. The cutoff commutator has a
Gaussian tail, including the wide operator acting outside the narrow
column. Its coefficients and each required derivative have at most
polynomial losses. For every prescribed $M$, these estimates give
\[
 \|a_0\chi_{\rm n}\mathcal J_T
    +(\partial_T\chi_{\rm n})q_{\rm ref}
    +[\mathcal L+\mathcal B_T,\chi_{\rm n}]q_{\rm ref}\|_2
 \le C_M|a_0|T^{-M}.
\]
Since $|\mathfrak r|\asymp|a_0|/T$, division yields
$\|\mathfrak e\|_2\le C_MT^{1-M}$. Taking $M=N+1$ proves the claim.
For (iv), \eqref{eq:reflection-slope-polynomial-bounds}, the spatial
curvature bounds, and the cutoff formulas give the asserted polynomial
$\mathcal H_\sigma$ bounds. The exact profile and column equations then
give local time regularity in $\mathcal H$, as required for mild pairings.
\end{proof}

We isolate the first odd Hermite mode to determine how fast the remaining axial asymmetry decays.

\begin{lem}\label{reflsharp:odd-decay}
Fix $3/4<\sigma<1$. Using \eqref{eq:gaussian-space}, set
\[
\begin{aligned}
 \mathcal H&=L^2_{\rm odd}(\mathbb R,\mathrm{d}\nu),\\
 \mathcal L&=\partial_x^2-\tfrac x2\partial_x+1,\\
 \mathcal H_\sigma&=D((3/2-\mathcal L)^\sigma).
\end{aligned}
\]
Let $\mathcal B_T:\mathcal H_\sigma\to\mathcal H$ be a locally
continuous family with
$\|\mathcal B_T\|_{\mathcal H_\sigma\to\mathcal H}=O(T^{-1/2})$.
Suppose that $\mathfrak r>0$ is $C^1$,
$\lambda:=-\partial_T\log\mathfrak r=1/2+O(T^{-1})$, and that
$Q(T)\in\mathcal H_\sigma$ is locally continuous there and locally
$C^1$ into $\mathcal H$, with
\[
 {\partial_T Q}+(\mathcal L+\mathcal B_T-\lambda)Q=\mathfrak e,\qquad
 Q\longrightarrow h_1:=x/\sqrt2\quad\hbox{in }\mathcal H_\sigma.
\]
Assume that for every $N>0$
$\|\mathfrak e(T)\|_2\le C_NT^{-N}$ at sufficiently late times.
Let $\mathcal W:[T_0,\infty)\to\mathcal H_\sigma$ be a solution of
\[
 {\partial_T \mathcal W}=-(\mathcal L+\mathcal B_T)\mathcal W+F_{\rm tot}(T)
\]
with $\|\mathcal W(T)\|_{\mathcal H_\sigma}\le C(1+T)^M$ for some finite
$M$.
Suppose for fixed $b>0$ and finite $N$ that
$\|F_{\rm tot}(T)\|_{\mathcal H}\le CT^Ne^{-bT}$.
\begin{enumerate}[label=\textup{(\roman*)},ref=\textup{(\roman*)}]
\item If $0<b<1/2$, there are finite $C',N'$ such that
$\|\mathcal W(T)\|_{\mathcal H_\sigma}\le C'T^{N'}e^{-bT}$.
\item If $b>1/2$, there is $C_{\rm odd}\in\mathbb R$ with
$\mathcal W(T)/\mathfrak r(T)\to C_{\rm odd}h_1$ in $\mathcal H_\sigma$.
If $C_{\rm odd}=0$, the same estimate
$\|\mathcal W(T)\|_{\mathcal H_\sigma}\le C'T^{N'}e^{-bT}$ holds for
this forcing rate $b$, including when $b>1$.
\end{enumerate}
The constants and $N'$ may depend on the fixed rate and operator
bounds.
\end{lem}
\begin{proof}
We write $F:=F_{\rm tot}$ in this proof.

We solve the forward mild adjoint
${\partial_T \varpi}=(\mathcal L+\mathcal B_T-\lambda)^*\varpi$ at a sufficiently
late time with initial vector $h_1$. On its orthogonal complement the
semigroup smoothing kernel is bounded by
$C(1+t^{-\sigma})e^{-t/2}$. We write $\varpi:=p h_1+z$ and
$y:=\langle\varpi,Q\rangle$. The exact identity is $\frac{\mathrm{d} y}{\mathrm{d}T}=\langle\varpi,\mathfrak e\rangle$.
Since $\langle h_1,Q\rangle\to1$, we write
\[
 p=\frac{y-\langle z,Q\rangle}{\langle h_1,Q\rangle}.
\]
The mild equation for $z$ has an integrable convolution kernel
$k(s)=C(1+s^{-\sigma})e^{-s/2}$. On a sufficiently late ray,
the norm of $\mathcal B_T:\mathcal H_\sigma\to\mathcal H$ is
arbitrarily small. On a finite interval $[T_0,S]$, put
$H_S:=\sup_{[T_0,S]}|y|$ and $Z_S:=\sup_{[T_0,S]}\|z\|_2$.
The convolution estimate and the identity for $\frac{\mathrm{d}y}{\mathrm{d}T}$ give,
after increasing $T_0$,
\begin{align*}
 Z_S&\le\varepsilon(H_S+Z_S),\\
 \sup_{[T_0,S]}|y-y(T_0)|
 &\le C(H_S+Z_S)\int_{T_0}^S\|\mathfrak e(T)\|_2\,\mathrm{d}T
 \le\varepsilon(H_S+Z_S),\\
 H_S+Z_S&\le|y(T_0)|+2\varepsilon(H_S+Z_S)
 \le2|y(T_0)|\qquad(\varepsilon<1/4).
\end{align*}
Consequently $|y-y(T_0)|\le2\varepsilon|y(T_0)|$ uniformly in $S$.
Letting $S\to\infty$ bounds $y,z$ and keeps $y$ away from zero.
The convolution for $z$ tends to zero because $\mathcal B_T\to0$,
and $y$ has a nonzero limit. We divide the adjoint solution $\varpi$ by the nonzero limit of $y=\langle\varpi,Q\rangle$ to obtain $\varpi\to h_1$. Mild transposition, or
finite Hermite projection followed by the integrable smoothing estimate,
justifies these pairings; no global $H^1$ regularity of the adjoint is
needed.

For $Y=\langle\varpi,\mathcal W\rangle$, the adjoint and profile equations give
\begin{align*}
 \frac{\mathrm{d}Y}{\mathrm{d}T}
 &=\langle(\mathcal L+\mathcal B_T-\lambda)^*\varpi,\mathcal W\rangle
   +\langle\varpi,-(\mathcal L+\mathcal B_T)\mathcal W+F\rangle\\
 &=-\lambda Y+\langle\varpi,F\rangle.
\end{align*} Set
$a:=Y/\langle\varpi,Q\rangle$ and $v:=\mathcal W-aQ$. Writing
$y:=\langle\varpi,Q\rangle$, the exact differentiated equations are
\begin{align}
 \frac{\mathrm{d} y}{\mathrm{d}T}&=\langle\varpi,\mathfrak e\rangle,\qquad
 \frac{\mathrm{d} a}{\mathrm{d}T}+\lambda a=\frac{\langle\varpi,F-a\mathfrak e\rangle}{y},\notag\\
 {\partial_T v}&=-(\mathcal L+\mathcal B_T)v+F-a\mathfrak e
       -\frac{\langle\varpi,F-a\mathfrak e\rangle}{y}Q.
\end{align}
Let $\Pi^\perp$ be the fixed projection orthogonal to $h_1$.
The constraint $\langle\varpi,v\rangle=0$ reconstructs $v$ by
\[
 v=\mathcal T_T\Pi^\perp v,\qquad
 \mathcal T_Tu=u-h_1\frac{\langle\varpi,u\rangle}{\langle\varpi,h_1\rangle}.
\]
The maps $\mathcal T_T$ are uniformly bounded on $\mathcal H_\sigma$ on a
sufficiently late ray. The projected equation is solved backwards
from infinity. Its unperturbed kernel is generated by
$\mathcal L|_{\Pi^\perp\mathcal H}$ and decays at least as
$e^{-s/2}$. Smoothing from $\mathcal H$ to $\mathcal H_\sigma$
adds the integrable factor $1+s^{-\sigma}$. The perturbation is
small because $\|\mathcal B_T\|_{\mathcal H_\sigma\to\mathcal H}\to0$.
The inhomogeneous term in this equation is the projection of
$F-a\mathfrak e$, and its norm is bounded by
\[
 C\bigl(\|F(T)\|_2+|a(T)|\,\|\mathfrak e(T)\|_2\bigr).
\]
For forcing of rate $b$, we use the norm $\sup T^{-N'}e^{bT}\|v(T)\|_{\mathcal H_\sigma}$.
Its kernel is bounded by a constant times
$(1+s^{-\sigma})e^{-(1/2+b)s}$, with polynomial
factors from the weights. For $b>0$ and $3/4<\sigma<1$,
\begin{equation}
 \int_0^\infty(1+s^{-\sigma})e^{-(1/2+b)s}\,\mathrm{d}s
 =\frac1{1/2+b}
  +\frac{\Gamma(1-\sigma)}{(1/2+b)^{1-\sigma}}<\infty.
\end{equation}
Here $\Gamma$ is Euler's gamma function.
Polynomial time weights insert only a fixed factor $(1+s)^{N'}$
into the integrand, which remains integrable. We choose $T_0$ so that
this weighted kernel mass times
$\sup_{T\ge T_0}\|\mathcal B_T\|_{\mathcal H_\sigma\to\mathcal H}$
is less than $1/2$. The complement integral operator is then a
contraction in the stated weighted norm.

To identify this decaying solution with the actual polynomially bounded
one, we use uniqueness in the larger norm
$\sup e^{-\eta T}\|v(T)\|_{\mathcal H_\sigma}$,
$0<\eta<1/2$. In that norm the kernel still decays exponentially
and the same late-time contraction applies. The polynomially bounded terminal
term vanishes when deriving the integral formula.
When $0<b<1/2$, variation of constants in
$\frac{\mathrm{d} Y}{\mathrm{d}T}+\lambda Y=\langle\varpi,F\rangle$ gives
$|Y(T)|\le CT^{N'}e^{-bT}$: the initial homogeneous term has
rate $1/2$, and the forced integral has rate $b$. Since $y\to1$,
$a$ has rate $b$ as well. Hence $a\mathfrak e$ retains that rate,
and the complement estimate gives (i). For (ii), when $b>1/2$, the integral of
$\langle\varpi,F\rangle/\mathfrak r$ converges, so $Y/\mathfrak r\to C_{\rm odd}$ and $a/\mathfrak r$ is bounded.
To obtain the full vector limit, we use the same complement integral equation
with weight $\mathfrak r^{-1}$. For every fixed $\epsilon>0$, on a
sufficiently late ray
\[
 \frac{\mathfrak r(T+s)}{\mathfrak r(T)}
 \le C_\epsilon e^{-(1/2-\epsilon)s}\qquad(s\ge0),
\]
by $\lambda=1/2+O(T^{-1})$.
The normalized complement inhomogeneous term tends to zero:
$F/\mathfrak r\to0$ and $(a/\mathfrak r)\mathfrak e\to0$.
The integrable kernel and its small perturbation therefore give
$v/\mathfrak r\to0$. Since
$\langle\varpi,Q\rangle\to1$ and $Q\to h_1$, this proves
$\mathcal W/\mathfrak r\to C_{\rm odd}h_1$.
If $C_{\rm odd}=0$, then, for $0<\epsilon<b-1/2$,
\begin{align*}
 |Y(T)|
 &=\left|\mathfrak r(T)\int_T^\infty
       \frac{\langle\varpi(s),F(s)\rangle}{\mathfrak r(s)}\,\mathrm{d}s\right|\\
 &\le CT^Ne^{-bT}\int_0^\infty
       (1+u)^N e^{-(b-1/2-\epsilon)u}\,\mathrm{d}u
 \le CT^Ne^{-bT}.
\end{align*}
Since $y\to1$, we obtain
\[
 |a(T)|+\|a(T)\mathfrak e(T)\|_2\le CT^{N'}e^{-bT}.
\]
The complement estimate proves the remaining assertion in (ii).
\end{proof}

For fixed $R,L>0$, we define the norms
\begin{equation}\label{eq:reflection-local-norms}
 \mathfrak n_k(T;R,L):=
 \sup_{\substack{|S-T|\le L\\|x|\le R}}
 \sum_{j=0}^k\bigl(|\partial_x^jH(x,S)|
                    +|\partial_x^j(\partial_S H)(x,S)|\bigr),
\end{equation}
and write $\mathfrak n_k$ when the constants are fixed. We choose $R$ to
contain the central annulus $\mathcal I_{\rm ann}$ from
\eqref{eq:central-annulus}.
For all sufficiently large $T$, we obtain
\[
 [-R,R]\times[T-L,T+L]
 \subset\{(x,S):x\in\mathcal I_S^{\rm sym}\}.
\] Integrating
$\partial_\rho x_\pm=-a_\pm^{-1}$ from a common radius in that
annulus bounds the difference of the two inverse coordinates by its
anchored value plus $C\mathcal Z_{\rm cap}$. The anchored value is
bounded by $CT^N\mathfrak n_1$, since the slopes there are bounded
below by $b/T$. Converting back to equal $x$ and using the polynomial
slope derivative bounds \eqref{eq:reflection-slope-polynomial-bounds}
gives the bound for $H$ and $\partial_x H$ outside the annulus.
On the inner interval we use $\mathfrak n_1$ directly. Choose
$\varepsilon$ small enough that $|x|\le 2\varepsilon\sqrt T$ stays
in the common thick neck. This argument then gives, on the whole
support of the larger cutoff $\zeta_T$,
\begin{equation}\label{reflsharp:anchor}
\begin{aligned}
 |H|+|\partial_x H|&\le CT^N(\mathfrak n_1+\mathcal Z_{\rm cap}),\\
 \mathcal Z_{\rm cap}(T)&:=\sup_{0\le\rho\le\sqrt{2-K/T}}|\mathfrak z(\rho,T)|.
\end{aligned}
\end{equation}
In \eqref{eq:reflection-wide-forcing}, the local cutoff terms vanish
for $|x|\le\varepsilon\sqrt T/2$. On this same interval the primitive
term vanishes since $\chi_{\rm w}(y)=\chi_{\rm w}(x)=1$ between
$0$ and $x$. For larger $|x|$, the primitive only uses
$\widetilde H=\zeta_T H$, so \eqref{reflsharp:anchor} controls the
input, including the part from the inner interval. The trace term
uses $|\partial_x\widetilde H(0,T)|=|\partial_xH(0,T)|\le\mathfrak n_1$.
The coefficients and integration lengths on the output support
are polynomially bounded in $T$, so the Gaussian tail yields
\[
 \|F_{\rm cut}(T)\|_2\le CT^Ne^{-\gamma_0T}
       \bigl(\mathfrak n_1(T;R,L)+\mathcal Z_{\rm cap}(T)\bigr)
\]
for some $\gamma_0>0$. The unsigned level-error estimates give
$\|F_{\rm n}(T)\|_2\le CT^Ne^{-T}$.
Before calibration we only need a strict loss in passing from the
Gaussian rate $d<1/2$ to a chosen central rate $b<d$.
For each time $S$ in the fixed window multiply $H$ by a fixed
smooth cutoff equal to one on $[-R,R]$, supported where the wide
cutoff is one. The resulting function $h$ has ordinary $L^2$ norm
at most $CT^N e^{-dT}$ by Gaussian comparability on that compact
support. For every fixed integer $m$ the unsigned profile bounds
give $\|h\|_{H^m(\mathbb R)}\le C_mT^{N_m}$. Take $l=k+3$ and
$m>l/(1-b/d)$. Fourier interpolation then gives
\[
 \|h\|_{H^l}\le\|h\|_2^{1-l/m}\|h\|_{H^m}^{l/m}
 \le CT^{N'}e^{-bT}.
\]
One-dimensional Sobolev embedding gives all spatial derivatives
through order $k+2$ on the central interval, uniformly in $S$. We put $G^\vee(x,T):=G(-x,T)$.
Since $\tau=-T$, subtracting \eqref{reflsharp:profile} gives
\[
 {\partial_T H}=-\mathcal LH-\bigl(\mathcal N(G^\vee)-\mathcal N(G)\bigr)
                      +S(x,T)-S(-x,T).
\]
Applying $\partial_x^j$ to this identity controls $\partial_x^j{\partial_T H}$
using spatial derivatives of $H$ through order $j+2$ and of the source
difference through order $j$. This gives the same rate for $\mathfrak n_k$. To transfer a central
rate $0<b<1/2$ to the cap, apply the cap estimate
\eqref{reflsharp:cap-estimate}. On the moving strip,
$\mathcal B_{\rm cap}(S)\le CS^N e^{-bS}$ by the central
inverse-radius estimate, and the unsigned bound gives
$\mathfrak F(S)\le CS^Ne^{-S}$. Sending the remote level to
infinity kills its polynomial weighted mass. The remaining
integral is bounded by $CT^{N'}e^{-bT}$ upon putting $S=T+u$ and
integrating $(1+u)^{N'}e^{-bu}$; the short-window term has rate one.
Hence $\mathcal Z_{\rm cap}$ retains the central rate $b$.

Choose $0<\gamma<\min(\gamma_0,1/4)$ and
$a_*=1/2-\gamma/4$. Starting with polynomial bounds (exponent
$a=0$), choose $b=\min(a+\gamma/2,a_*)$ at each stage.
The cutoff forcing has rate $a+\gamma_0>b$, the normal source
has rate one, and $b<1/2$. Apply assertion~(i) of Lemma~\ref{reflsharp:odd-decay}
at any fixed $d$ strictly between $b$ and $\min(1/2,a+\gamma_0)$.
The central interpolation, profile equation and cap transfer therefore
give exponent $b$ at the next stage. Finitely many steps yield,
for each required fixed order $k$ on its retained interval,
\[
 \mathfrak n_k(T)+\mathcal Z_{\rm cap}(T)\le CT^Ne^{-a_*T}.
\]
The total forcing in \eqref{reflsharp:wide} therefore satisfies
\[
 \|F_{\rm cut}(T)+F_{\rm n}(T)\|_2\le CT^Ne^{-b_0T},\qquad
 b_0:=\min\{a_*+\gamma_0,1\}>1/2.
\]
Lemma~\ref{reflsharp:odd-decay} gives the coefficient $C_{\rm odd}$.

We cancel it by changing the reference trajectory. Its old position
$D(c)$ solves $\frac{\mathrm{d}D}{\mathrm{d}c}=w(c,D)$, while $\frac{\mathrm{d}j}{\mathrm{d}c}=(\partial_z w)(c,0)j$.
The central bounds $w(c,0)=0$, $0\le {\partial_z w}=o(c^{-1})$, and
$|{\partial_z^2 w}|\le Cc^{-3/2}$ give
\[
 \left|\frac{\mathrm{d}}{\mathrm{d}c}\log|D/j|\right|
 \le Cc^{-3/2}|D|.
\]
For $D(C_0)=yj(C_0)$ with bounded $y$, a first-exit estimate gives
$|D(c)|\le Cj(C_0)(c/C_0)^\epsilon$ with $0<\epsilon<1/4$.
The total distortion is therefore $O(j(C_0)/\sqrt{C_0})$. The trajectory Jacobian is positive, so,
by increasing $C_0$, any prescribed finite limit $D/j\to\kappa$
can be attained. The new Jacobi scale satisfies
$j_\kappa/j\to s_\kappa\in(0,\infty)$.
With $a:=D/\sqrt c$, we have $|a|+\left|\frac{\mathrm{d}a}{\mathrm{d}T}\right|\le e^{-T/2}T^N$, and
Taylor expansion for $x\in\operatorname{supp}\chi_{\rm n}(\cdot,T)$ gives
\[
 H_\kappa(x):=G(a-x)-G(a+x),\qquad
 H_\kappa-H=-2a{\partial_x E_G}+O(a^2T^N),\qquad
 C_{\rm new}=\frac{C_{\rm odd}+\kappa}{s_\kappa}.
\]
To verify the coefficient transformation using only a fixed central
interval, take a compactly supported smooth odd test function $v$
with $\langle h_1,v\rangle=1$. Both growing cutoffs equal one on
its support for late $T$. There
$G'(-x)-G'(x)=-2\partial_x E_G(x)$, so the first-order translation
term divided by $\mathfrak r=-2e^{-T/2}jb$ pairs with $v$ as
$(D/j)\langle Q,v\rangle\to\kappa$.
The paired Taylor remainder divided by $\mathfrak r$ costs
$O(e^{-T/2}j T^{N+1})=o(1)$ since $D/j$ is bounded and
$j=O(e^{\epsilon T})$ for $\epsilon<1/4$.
Both centers have $b=-(1+o(1))/(2T)$, so the ratio of new to old
column scales tends to $s_\kappa$. The coefficient $C_{\rm odd}$ in
either gauge is detected by the same test $v$, which proves the
displayed transformation independently of cutoff tails.
We choose $\kappa=-C_{\rm odd}$ and use this trajectory henceforth.
The exact translation formula
\eqref{eq:reflection-reference-source} changes the operator and reference
column by $e^{-T/2}T^N$. Their hypotheses and the initial rate $a_*$
are preserved, and the calibrated coefficient is zero.

The calibrated coefficient vanishes, so assertion~(ii) of
Lemma~\ref{reflsharp:odd-decay} gives the forcing decay rate for $\mathcal W$
without a remaining $h_1$ contribution. We next transfer this improvement
to the full metric comparison.

\subsection{Metric reconstruction and sharp exterior comparison}
We use Lemma~\ref{reflsharp:central-reconstruction} to recover the lapse,
arclength drift, and geometric sources from the calibrated profile comparison.
Together with the cap estimates in Lemma~\ref{reflsharp:cap-graph}, this will
prove the full-metric decay in Proposition~\ref{reflsharp:exchange} needed
for the global rigidity criterion of Proposition~\ref{prop:terminal-reflection}.
\begin{lem}\label{reflsharp:central-reconstruction}
We use the profiles of Lemma~\ref{reflsharp:operator-column} and the
coordinates \eqref{reflsharp:coordinates}, let indices $0,1$ denote
the original and reversed coefficients, and set $\delta A:=A_1-A_0$.
For either profile, we put
\begin{equation}\label{eq:central-normal-fields}
 \Lambda:=c\log q,\quad \omega:=\sqrt c\,w,\quad \mathscr U:=F^2,\quad
 \mathfrak v:=D\mathscr U,\quad Z_{R}:=D\mathrm R,\quad
 Z_{\mathfrak v}:=D\mathfrak v,
\end{equation}
\[
 \Pi:=\Phi/2+{\partial_T \Phi}-(x/2){\partial_x \Phi},\quad
 S_1:=\Pi+\omega{\partial_x \Phi},\quad k:=S_1/\Phi,\quad
 \mathcal R:=-4{\partial_x^2 \Phi}/\Phi+2(1-(\partial_x \Phi)^2)/\Phi^2.
\]
We fix $R>0$ and an integer $m\ge0$. There are a larger radius $R'>R$,
 $L_*>\log2$, constants $C,N,\sigma_0>0$, and $T_0$
such that the following hold for every $T\ge T_0$, with $c=e^T$.
All norms below are spatial $C^m([-R,R])$ norms at fixed $T$;
the notation $\mathfrak n_j$ means
$\mathfrak n_j(T;R',L_*)$ from \eqref{eq:reflection-local-norms},
with spatial domain $[-R',R']$ and time interval $[T-L_*,T+L_*]$.
\begin{enumerate}[label=\textup{(\roman*)},ref=\textup{(\roman*)}]
\item The spatial coefficients satisfy
\begin{equation}\label{eq:reflection-central-spatial-bound}
 \|\delta\Lambda\|_{C^m}+\|\delta\omega\|_{C^m}
 \le CT^N\mathfrak n_{m+2},
\end{equation}
\item The normal derivatives satisfy
\begin{equation}\label{eq:reflection-central-normal-bound}
 c^2\|\delta Z_{R}\|_{C^m}
       +c\|\delta Z_{\mathfrak v}\|_{C^m}
 \le CT^N\mathfrak n_{m+6}+Ce^{-\sigma_0c}B_m(T),
\end{equation}
Here $B_m(T)$ is
\begin{align*}
 B_m(T):=\sum_{i=0}^1\Big[&
 (c/2)^2\|Z_{R,i}(\cdot,T-\log2)\|_{C^m([-R',R'])}\\
 &+(c/2)\|Z_{\mathfrak v,i}(\cdot,T-\log2)\|_{C^m([-R',R'])}\Big]
 \le C_m.
\end{align*}
\item The difference of the sources in \eqref{reflsharp:profile} satisfies
\begin{equation}\label{reflsharp:central-source}
 \|\delta S\|_{C^m}\le Ce^{-T}
       \{T^N\mathfrak n_{m+6}+e^{-\sigma_0e^T}B_m(T)\}.
\end{equation}

\end{enumerate}
\end{lem}
\begin{proof}
Put $K=DF/F$ in this calculation, with $D=\partial_c+w\partial_z$.
The meridian and spherical principal curvatures of the level with
outward unit normal $n=X/q$ are $q w_z$ and $qK$, respectively.
The mixed soliton equation gives $\Ric(n,\partial_z)=q_z$.
Contracted Codazzi in the warped level metric therefore reads
\[
 q_z=2(F_z/F)q(w_z-K)-2\partial_z(qK).
\]
Expanding $K$ cancels the two terms involving $KF_z/F$, and
$[\partial_z,D]=w_z\partial_z$ yields
$(1+2K)\partial_z\log q=-2D(F_z)/F$.
To compute $\partial_z w$, substitute
$\Ric(n,n)=\mathrm R-q^2(w_z+2K)$ into scalar Gauss to get
\[
 R_{\gamma}=-\mathrm R+2q^2(w_z+2K)+q^2(4w_zK+2K^2).
\]
Here $cK=k$, $c w_z=\omega_x$, $cR_\gamma=\mathcal R$, and
$DF=c^{-1/2}S_1$. Moreover
$cD(F_z)=\partial_x\Pi+\omega\partial_x^2\Phi$.
These identities give
\begin{align}\label{reflsharp:spatial-system}
 {\partial_x \Lambda}&=-2({\partial_x \Pi}+\omega{\partial_x^2 \Phi})/(\Phi+2c^{-1}S_1),\notag\\
 {\partial_x \omega}&=\frac{c(e^{-2\Lambda/c}-1)+e^{-2\Lambda/c}\mathcal R
                   -4k-2c^{-1}k^2}{2(1+2c^{-1}k)}.
\end{align}
For the original and reversed fields,
$\delta\Lambda(0,T)=\delta\omega(0,T)=0$. On the fixed spatial
interval, the denominators in \eqref{reflsharp:spatial-system} are
bounded away from zero. In particular,
\begin{equation}\label{detail:lapse-exponential-difference}
 \delta\{c(e^{-2\Lambda/c}-1)\}
 =-2\delta\Lambda\int_0^1
        e^{-2((1-t)\Lambda_0+t\Lambda_1)/c}\,\mathrm{d}t.
\end{equation}
Subtracting \eqref{reflsharp:spatial-system} and using
\eqref{detail:lapse-exponential-difference} gives
\begin{align}
 |\delta\Lambda(x)|+|\delta\omega(x)|
 &\le C\int_0^{|x|}
       (|\delta\Lambda|+|\delta\omega|)(\pm y)\,\mathrm{d}y
       +CT^N\mathfrak n_2,\notag\\
 \|\delta\Lambda\|_{C^0}+\|\delta\omega\|_{C^0}
 &\le C_{R'}T^N\mathfrak n_2.
\end{align}
The integral coefficient is independent of $T$, so the Gronwall
factor is bounded on the fixed interval. Spatial differentiation of
\eqref{reflsharp:spatial-system}, followed by induction on the
number of derivatives, proves
\eqref{eq:reflection-central-spatial-bound}.

For (ii), we derive equations for the two normal derivatives that cannot
be recovered by merely differentiating a level asymptotic:
\begin{align}\label{reflsharp:normal-derivative-equations}
 q^2DZ_R+Z_R&=S_R-\tfrac12Z_R^2,\notag\\
 S_R&=-{\partial_z^2 \mathrm R}-(2{\partial_z F}/F-{\partial_z q}/q){\partial_z \mathrm R}-4(\partial_z q)^2-2q^4(\partial_z w)^2-q^4{\mathfrak v}^2/\mathscr U^2,\notag\\
 DZ_{\mathfrak v}+(q^{-2}-2{\mathfrak v}/\mathscr U)Z_{\mathfrak v}&=\mathcal S_{\mathfrak v},\notag\\
 \mathcal S_{\mathfrak v}&=D(q^{-2})(2-{\partial_z^2 \mathscr U}-{\mathfrak v})-q^{-2}\partial_z^2\mathfrak v
 +q^{-2}((\partial_z^2 w){\partial_z \mathscr U}+2(\partial_z w){\partial_z^2 \mathscr U})\notag\\
 &\quad+D({\partial_z q}/q^3){\partial_z \mathscr U}+({\partial_z q}/q^3)(\partial_z\mathfrak v-(\partial_z w){\partial_z \mathscr U})-{\mathfrak v}^3/\mathscr U^2.
\end{align}
Every coefficient on the right is spatially reconstructed, because
\begin{equation}\label{detail:theta-reconstruction}
 {\mathfrak v}=2\Phi S_1,\quad \mathrm R=1-e^{2\Lambda/c},\quad
 \Theta=Dq=q^{-1}-q-q({\partial_z w}+{\mathfrak v}/\mathscr U),
\end{equation}
\[
 D(q^{-2})=-2q^{-3}\Theta,\qquad
 D({\partial_z q}/q^3)=q^{-3}({\partial_z \Theta}-(\partial_z w){\partial_z q})-3q^{-4}\Theta {\partial_z q}.
\]
To track the source weights at fixed $c$, use
$\partial_z=c^{-1/2}\partial_x$, $\mathscr U=c\Phi^2$ and
$w=c^{-1/2}\omega$. The fields
\[
 cR,\quad c(q-1),\quad c\Theta,\quad \mathfrak v,\quad
 \omega,\quad \Phi,\quad \Phi^{-1}
\]
have polynomially bounded spatial norms on the fixed rectangle.
Their signed differences through order $m+2$ are bounded by
$CT^N\mathfrak n_{m+6}$ by the spatial system. For $c(q-1)$
and $cR$ this follows by factoring the difference of exponentials;
for $c\Theta$ use $q^{-1}-q=R/q$ and \eqref{detail:theta-reconstruction}. In $S_R$, the second derivative of $R$ thus costs
$c^{-2}$, the product $(F_z/F)R_z$ costs $c^{-2}$, and
$w_z^2,\mathfrak v^2/\mathscr U^2$ also cost $c^{-2}$.
The terms containing $q_z$ have at least this decay.
In $\mathcal S_{\mathfrak v}$ the factors $D(q^{-2})$,
$\mathfrak v_{zz}$, $w_z\mathscr U_{zz}$ and
$w_{zz}\mathscr U_z$ each cost $c^{-1}$. In particular the last
product has weights $c^{-3/2}$ and $c^{1/2}$; the same weights
apply to $D(q_z/q^3)\mathscr U_z$ by the formula above.
The remaining terms cost at least $c^{-1}$. These counts persist
under spatial $x$ derivatives and subtraction by the product rule.
We subtract \eqref{reflsharp:normal-derivative-equations}, retaining the transport difference,
and integrate the resulting equations with positive zeroth-order coefficients from $c/2$ to $c$. Their
zeroth-order coefficients are $1+O(c^{-1})$. In $(c,x)$ variables, put
$D_i=\partial_c+b_i\partial_x$ with $b_i=c^{-1}(\omega_i-x/2)$.
The required spatial enlargement for backward characteristics can be
chosen before estimating the differences. Indeed $w(c,0)=0$ and
$w_z\ge0$ (normal flow increases the meridian length by its
nonnegative second fundamental form). Hence $x\omega_0(c,x)\ge0$.
Along the characteristic $x(a)$ of $D_0$,
\[
 \frac{\mathrm{d}}{\mathrm{d}a}\bigl(a x(a)^2\bigr)=2x(a)\omega_0(a,x(a))\ge0 .
\]
Thus $|x(a)|\le\sqrt{c/a}\,|x(c)|\le\sqrt2 R$ on $[c/2,c]$
whenever $|x(c)|\le R$. Taking $R'>\sqrt2 R$ excludes first
exit from the spatial input interval, including when $x(c)=0$.
For a normalized damped equation $D_iZ_i+A_iZ_i=F_i$, subtraction gives
\[
 D_0\delta Z+A_0\delta Z
 =\delta F-\delta A\,Z_1-c^{-1}\delta\omega\,\partial_xZ_1.
\]
For $Z_R$, the difference of the quadratic term is moved into the
coefficient of $\delta Z_R$ using $Z_{R,1}^2-Z_{R,0}^2=(Z_{R,1}+Z_{R,0})\delta Z_R$.
The commutator is
\begin{align*}
 [\partial_x^m,D_0]\delta Z
 &=\sum_{j=1}^m\binom mj(\partial_x^jb_0)
                                  \partial_x^{m-j+1}\delta Z\\
 &=mc^{-1}(\partial_x\omega_0-1/2)\partial_x^m\delta Z
    +\sum_{j=2}^m\binom mj(\partial_x^jb_0)
                                  \partial_x^{m-j+1}\delta Z.
\end{align*}
Move the first term into the zeroth-order coefficient. Along a
source characteristic, the commuted differences
$z_j=\partial_x^j\delta Z$, $0\le j\le m$, satisfy the triangular system
\begin{equation}\label{detail:damped-normal-form}
 \frac{\mathrm{d}}{\mathrm{d}a}z_j+\lambda_j(a)z_j
   =g_j(a)+\sum_{k<j}d_{jk}(a)z_k,\qquad \lambda_j\ge\sigma_1>0 .
\end{equation}
Here $d_{jk}$ are uniformly bounded on the fixed normalized
central interval. They include derivatives of the zeroth-order
coefficient and the lower terms from commuting the transport.
The sources $g_j$ retain the endpoint and transport differences
from \eqref{reflsharp:normal-derivative-equations}. They satisfy
$|g_j(a)|\le CT^N a^{-\delta}\mathfrak n_{m+6}$ for all $j\le m$,
with $\delta=2$ for $Z_R$ and $\delta=1$ for $Z_{\mathfrak v}$.

Successive variation of constants in the triangular system bounds
its evolution from $a$ to $c$ by
$C_m(1+c-a)^m e^{-\sigma_1(c-a)}$. For any fixed
$0<\sigma<\sigma_1$, this is bounded by $C_m e^{-\sigma(c-a)}$.
Consequently,
\begin{align}\label{detail:damped-normal-integral}
 |z_m(c)|
 &\le C_m e^{-\sigma c/2}\sum_{j=0}^m |z_j(c/2)|
    +CT^N\mathfrak n_{m+6}
           \int_{c/2}^c e^{-\sigma(c-a)}a^{-\delta}\,\mathrm{d}a\notag\\
 &\le C_m e^{-\sigma c/2}\sum_{j=0}^m |z_j(c/2)|
    +C_\delta c^{-\delta}T^N\mathfrak n_{m+6}.
\end{align}
The enlarged domains in the statement contain these characteristics.
Multiplying \eqref{detail:damped-normal-integral} by $c^\delta$
and decreasing the exponential constant to absorb the fixed
polynomial factors proves \eqref{eq:reflection-central-normal-bound}.
The incoming norms are exactly $B_m(T)$ defined in the statement.
To bound them uniformly, we use the
steady curvature equation: $\nabla_X\Rm$ is a sum of
$-\Delta\Rm$ and quadratic curvature contractions.
Using \eqref{reflgeom:curvature-derivatives}, we obtain, for each fixed $j$,
\begin{align*}
 |\nabla^j\nabla_X\Rm|
 &\le C_j\left(|\nabla^{j+2}\Rm|
       +\sum_{a=0}^j|\nabla^a\Rm|\,|\nabla^{j-a}\Rm|\right)\\
 &\le C_j\mathrm R^{2+j/2}.
\end{align*}
Thus each normal derivative gains a full curvature power. Commuting
finitely many spatial derivatives and using the central bound
$\mathrm R\le C/c$ bounds every weighted mixed derivative in $B_m$,
so $B_m(T)\le C_m$.

For (iii), the orbital normal curvature is exactly
\begin{equation}
\begin{aligned}
 K_{no}&=-\frac{q^2Z_{\mathfrak v}}{2\mathscr U}+\frac{q^2{\mathfrak v}^2}{4\mathscr U^2}
 -\frac{q\Theta {\mathfrak v}}{2\mathscr U}+\frac{(\partial_z q){\partial_z \mathscr U}}{2q\mathscr U},\\
 K_{nz}&=-Z_R/2-2K_{no}.
\end{aligned}
\end{equation}
Gauss then gives
$E_r=K_{nz}+q^{-2}\Ric_{zz}\Ric_{nn}
+q^{-2}\Ric_{zz}^2$ and the analogous orbital expression.
Subtracting before estimating yields
\eqref{reflsharp:central-source}.
\end{proof}

On the caps we compare the two metrics at equal potential and orbit radius, in coordinates that remain regular at the poles.

\begin{lem}\label{reflsharp:cap-graph}
We use the soliton and coordinates of
Proposition~\ref{reflgeom:asymptotics} and
\eqref{reflsharp:coordinates}, with $c=f$. We identify the two
caps at the same $(c,r)$ and angular coordinate, and write their
metrics as $g_0,g_1$ in smooth Cartesian orbit coordinates
$(c,y)$, $r=|y|$. We put
\[
 h:=g_1-g_0,\qquad X_0:=\nabla^{g_0}c .
\]
Fix $0<\vartheta<1$ and sufficiently large $K$. For $x$ with $c(x)=C$ and
$2-r(x)^2/C\ge K/\log C$, we put $T:=\log C$,
$\ell:=\sqrt{C/T}$. \begin{enumerate}[label=\textup{(\roman*)},ref=\textup{(\roman*)}]
\item There are fixed finite $p_*,N,B$ such that,
with $\lambda:=\ell T^{-p_*}$ and $\phi_t$ the flow of $-X_0$, the coordinate
ellipsoid $\mathcal E_x$ and its swept region $\mathcal S_x$
\[
 \mathcal E_x:=\{v:g_{0,\mu\nu}(x)(v-x)^\mu(v-x)^\nu<(B\lambda)^2\},
 \qquad
 \mathcal S_x:=\bigcup_{-B\lambda^2\le t\le0}\phi_t(\mathcal E_x)
\]
satisfy the following inclusion for a fixed constant $B'>0$:
\begin{equation}\label{reflsharp:sweep}
 \mathcal S_x\subset\{2-r^2/c\ge K/(2T),\quad
              C-B'\lambda\le c\le C+B'\lambda+B'\lambda^2\}.
\end{equation}
\item With $M_x:=\sup_{\mathcal S_x}|h|_{g_0}$,
\begin{equation}\label{reflsharp:five-derivatives}
 \sum_{j=0}^5\ell^j|\nabla^jh|(x)\le CT^NM_x^\vartheta.
\end{equation}
\item Let $M_{\rm sw}$ bound these suprema for all centers and
also the corresponding suprema with $g_0,g_1$ interchanged, using
each metric's own sweeps. Then
\begin{equation}\label{reflsharp:cap-gains}
 |\mathcal F_--\mathcal F_+|\le e^{-T}T^NM_{\rm sw}^\vartheta,\qquad
 |h|_{g_0}\le C|\mathfrak z|+e^{-T/2}T^NM_{\rm sw}^\vartheta.
\end{equation}
Here $\mathfrak z$ is the difference in
Lemma~\ref{reflsharp:cap-weighted-integral}, $\mathcal F_\pm$ are
from \eqref{reflsharp:cap-source}, and derivatives use $g_0$.
\end{enumerate}

The conclusions also hold for two caps of different normalized steady
solitons, identified at common $(c,r,\omega)$, with target potential
$c-\beta$ for bounded $\beta$, provided the following endpoint bounds
hold on the enlarged cap, where $a_i:=|\nabla^{\gamma_i}r|$ and
$\gamma_i:=g_i|_{\ker dc}$: $q_i\ge q_*>0$, $b/T\le a_i\le1$,
$r\le A\sqrt C$, $|\nabla^j\Rm_i|\le A_j\ell^{-2-j}$ for the finite
orders used in the proof, polynomial coordinate bounds at scale
$\ell$, and uniform metric comparability. The constants may depend
on these endpoint bounds and the bounded interval of $\beta$.
\end{lem}
\begin{proof}
In the common orbit-radius coordinates, the endpoint equations apply
also to the shifted potential $c-\beta$ because its gradient and
Hessian agree with those of $c$.
The constants are uniform in $x$ and $T$ for fixed $K$ and derivative
orders. The two-soliton assertion assumes the polynomial coordinate
bounds, which we derive below for the caps of the original soliton.

Choose an integer $m_{\rm hi}>5/(1-\vartheta)$.
We choose $p_*$ after the unsigned coordinate bounds of this order.
For either endpoint metric, on $\mathcal S_x$ and a fixed larger
coordinate neighborhood in the region $\mathfrak d\ge K/(4T)$,
we will prove, for each preassigned finite $m_{\rm hi}$,
\begin{equation}\label{eq:cap-coordinate-bounds}
 \sum_{j=0}^{m_{\rm hi}}\ell^j
   \bigl(|\partial^j g_i|+|\partial^jg_i^{-1}|\bigr)\le C T^N,
 \qquad bT^{-2}I\le(g_i^{\mu\nu})\le CI.
\end{equation}
The norms here are Euclidean component norms in $(c,y)$; the scale
$\ell:=\sqrt{C/T}$ is fixed at the center. Both metrics are exact solitons with the same potential and spherical
block $r^2g_{S^2}$. For either one, we denote the quotient metric by $k$,
the orbital Ricci eigenvalue by $\pi_{\rm orb}$, the ambient
orbital sectional curvature by $K_{\rm orb}$ (thus $K_{\rm orb}=K_i$
for the endpoint $g_i$), and put
$\mathcal C:=-r^{-1}\Hess_k r$. In the sign convention
of this paper, $\mathcal C(V_1,V_2)=\Rm(V_1,e,V_2,e)$ for an
orbital unit vector $e$. The inverse Cartesian coefficients are exactly
\begin{equation}\label{reflsharp:inverse}
\begin{aligned}
 g^{cc}&=1-\mathrm R,\\
 g^{ci}&=\pi_{\rm orb}y_i,\\
 g^{ij}&=\delta_{ij}-K_{\rm orb}y_iy_j,\\
 X&=(1-\mathrm R)\partial_c+\pi_{\rm orb}y\cdot\partial_y.
\end{aligned}
\end{equation}
The mixed coefficient follows from
$\langle\nabla c,\nabla r\rangle=Xr=r\pi_{\rm orb}$, the orbital
component of $\Hess c=\Ric$. The identity
$|\nabla r|^2=1-r^2K_{\rm orb}$ gives the radial inverse coefficient.
The quotient metric and its inverse satisfy
\begin{align*}
 k&=q^{-2}\mathrm{d}c^2+a^{-2}
          (\mathrm{d}r-q^{-2}r\pi_{\rm orb}\,\mathrm{d}c)^2,\\
 (k^{ab})&=
 \begin{pmatrix}q^2&r\pi_{\rm orb}\\
 r\pi_{\rm orb}&a^2+q^{-2}r^2\pi_{\rm orb}^2\end{pmatrix},\\
 \det(k^{ab})&=q^2a^2,\qquad
 \operatorname{tr}(k^{ab})\le C,\\
 \lambda_{\min}(k^{ab})
 &=\frac{\det(k^{ab})}{\lambda_{\max}(k^{ab})}
 \ge\frac{q_*^2b^2}{CT^2}.
\end{align*}
The two Cartesian angular eigenvalues are one, which proves the
ellipticity bounds in \eqref{eq:cap-coordinate-bounds}. The slope bounds and
Lemma~\ref{reflsharp:cap-weighted-integral} already give uniform endpoint
comparability. More explicitly the lapse discrepancy is $O(T/C)$,
the radial ratio is smaller than every inverse power of $T$, and the mixed coframe
discrepancy is $O(T^2/\sqrt C)$.

We first establish unsigned coordinate bounds to an arbitrarily
prescribed finite order $m_{\rm hi}$. On $r\le\delta\ell$, tip-scaled smooth convergence in
Proposition~\ref{reflgeom:asymptotics} supplies invariant normal
coordinates about the fixed axis on a fixed multiple of the scale
$\ell$. Let $u$ be axial arclength, $s$ normal geodesic distance, and
$\nu$ the radial unit vector. In a parallel trivialization a Jacobi
field satisfies
\begin{align*}
 J(s)&=J(0)+s\nabla_\nu J(0)
       -\int_0^s(s-v)\Rm(J(v),\nu)\nu\,\mathrm{d}v,\\
 \sup_{0\le s\le\delta\ell}|J(s)-J(0)-s\nabla_\nu J(0)|
 &\le C\ell^{-2}(\delta\ell)^2
                   \sup_{0\le s\le\delta\ell}|J(s)|
 \le C\delta^2\sup|J|.
\end{align*}
We choose $C\delta^2<1/4$. Differentiating this integral equation
finitely many times and using
$|\nabla^j\Rm|\le C_j\ell^{-2-j}$ bounds the scaled coordinate
coefficients and their derivatives. Smooth equivariance gives
$r=s\,b(u,s^2)$, and the same estimates give
\[
 b(u,0)=1,\qquad |b-1|+|s\partial_sb|\le C\delta^2,
 \qquad \partial_sr=b+s\partial_sb\ge\tfrac12.
\]
On the axis $\partial_uf=q\ge q_*$ and $\partial_sf=0$.
After decreasing $\delta$, the Jacobian of $(u,s)\mapsto(c,r)$ satisfies
\[
 \det\frac{\partial(c,r)}{\partial(u,s)}
 =(\partial_uf)(\partial_sr)-(\partial_sf)(\partial_ur)
 \ge q_*/4.
\]
Implicit differentiation, first at order one and then successively,
therefore bounds this coordinate change and its inverse through the
prescribed finite order, with scale weights $\ell^j$ and at most
polynomial losses in $T$. The radial map
$\xi\mapsto b(u,|\xi|^2)\xi$ gives the same estimates in Cartesian
normal coordinates, including $\xi=0$.

On $r\ge\delta\ell$, extract $\pi_{\rm orb}$ and $K$ using unit orbital vectors
parallel along quotient directions; in the warped product such vectors
are obtained by dividing fixed spherical vectors by $r$. Thus a first
quotient derivative of $\pi_{\rm orb}$ or $K$ contracts $\nabla\Rm$
with these vectors and a quotient coordinate vector.
Further quotient derivatives differentiate these first derivative
identities: at order $m$, connection coefficients are differentiated
at most $m-2$ times, so only metric derivatives through $m-1$ occur.
Cartesian derivatives of these invariant scalar functions follow
from radial derivatives, at a cost of powers of $r^{-1}$.
We assume inductively that coordinate derivatives of the metric through order $m-1$ are
bounded. For instance,
\[
 \partial_\mu \pi_{\rm orb}=(\nabla_{\partial_\mu}\Ric)(E,E)
\]
for a unit orbital field $E$ parallel in quotient directions.
Differentiating once more gives
\[
 \partial_\nu\partial_\mu\pi_{\rm orb}
 =(\nabla^2\Ric)(\partial_\nu,\partial_\mu,E,E)
   +\Gamma^\sigma_{\nu\mu}(\nabla_{\partial_\sigma}\Ric)(E,E).
\]
At order $m$, each term contains a covariant curvature derivative
of order at most $m$, quotient coordinate vectors, and connection
derivatives $\partial^a\Gamma$ with $a\le m-2$. Since
\[
 \Gamma^a_{bc}=\tfrac12g^{ad}
    (\partial_bg_{cd}+\partial_cg_{bd}-\partial_dg_{bc}),\qquad
 \ell^{j+1}|\partial^j\Gamma|\le CT^N\quad(j\le m-2),
\]
these terms use metric derivatives only through order $m-1$. Thus, the already controlled
metric derivatives through order $m-1$ give polynomial bounds for the
$m$-th coordinate derivatives of $\mathrm R,\pi_{\rm orb},K$. Differentiating \eqref{reflsharp:inverse} bounds $\partial^mg^{-1}$.
For a multi-index $\alpha$ of length $m$, differentiation of $g^{-1}g=I$ gives
\[
 \partial^\alpha g
 =-g\sum_{\substack{\beta\le\alpha\\|\beta|>0}}
       \binom\alpha\beta(\partial^\beta g^{-1})
                              (\partial^{\alpha-\beta}g).
\]
Thus the order-$m$ inverse-metric bound and the lower-order metric bounds
imply $\ell^m|\partial^mg|\le CT^N$. The eigenvalue lower bound in
\eqref{eq:cap-coordinate-bounds} contributes only powers of $T$.
Induction proves \eqref{eq:cap-coordinate-bounds}. The two regions
overlap and cover every radius, including $\ell\ll r\ll\sqrt C$.
The same induction in \eqref{reflsharp:inverse} bounds the field derivatives
through $m_{\rm hi}-1$.

Let $\phi_t$ be the flow of $-X_0$, $G_i(t):=\phi_t^*g_i$. On its
short interval, the coordinate field has the common leading term
$\partial_c$, while its derivatives are polynomially bounded with
curvature scale weights. Put $\mathfrak d=2-r^2/c$. On a comparable-potential slab,
\begin{align*}
 X_0c&=q_0^2\le1,\qquad X_0r=r\pi_{{\rm orb},0},\\
 |\nabla\mathfrak d|_{g_0}
 &\le\frac{2r}{c}|\nabla r|_{g_0}
                  +\frac{r^2}{c^2}|\nabla c|_{g_0}\le C C^{-1/2},\\
 |X_0\mathfrak d|
 &=\left|-\frac{2r^2\pi_{{\rm orb},0}}c
                      +\frac{r^2q_0^2}{c^2}\right|
 \le C\ell^{-2}.
\end{align*}
We apply these bounds up to a first exit from the larger cap. The
coordinate estimates make $g_0$ uniformly comparable to its center
matrix on $\mathcal E_x$ when $p_*$ is sufficiently large. For
$v\in\mathcal E_x$ and $-B\lambda^2\le t\le0$, integration gives
\begin{align}
 |c(\phi_t(v))-C|&\le C\lambda+B\lambda^2,\notag\\
 |\mathfrak d(\phi_t(v))-\mathfrak d(x)|
 &\le C\lambda C^{-1/2}+CB\lambda^2\ell^{-2}\notag\\
 &=C T^{-p_*-1/2}+CBT^{-2p_*}<K/(2T).
\end{align}
Thus a first exit cannot occur, proving \eqref{reflsharp:sweep}.

At time zero the sweep contains the coordinate ellipsoid $\mathcal E_x$.
By \eqref{eq:cap-coordinate-bounds} it contains a Euclidean ball about $x$
of radius $b=\ell T^{-P}$ for fixed sufficiently large $P$.
On its rescaling to the unit ball, each component of $h$ has supremum
at most $CT^N M_x$ and $C^{m_{\rm hi}}$ norm at most $CT^N$.
Interior interpolation at the center gives, for $0\le j\le5$,
\[
 b^j|\partial^jh(x)|\le CT^N(M_x+M_x^{1-j/m_{\rm hi}})
 \le CT^{N'}M_x^\vartheta .
\]
Here $M_x\le CT^N$ by the unsigned bounds. Replacing $b$ by $\ell$ and
converting coordinate derivatives to covariant derivatives costs powers
of $T$ by \eqref{eq:cap-coordinate-bounds}. This proves
\eqref{reflsharp:five-derivatives}, including at $y=0$ in the Cartesian chart.

We subtract the full-index soliton identity
\[
 \mathfrak R_X:=\Rm(X,\cdot,X,\cdot)
 =-\tfrac12\Hess\mathrm R-\Ric^2
      +\Delta\Ric+2\Rm(\Ric)
\]
before estimating, using the contraction convention of
\eqref{reflgeom:normal-curvature}.
Each summand on the right has total differential order four in the metric.
Taking the difference and applying the product rule once more gives
$|\delta\mathfrak R_X|+\ell|\nabla\delta\mathfrak R_X|
\le T^N\ell^{-4}M_{\rm sw}^\vartheta$. The exact Gauss formula for $E$ then gives
the same bound for its difference and first derivative. Changing the
normal, lapse, or tangential inverse multiplies an unsigned quadratic
error, so it does not lose a curvature power. Inserting this in
\eqref{reflsharp:cap-source}, with $r\le\sqrt{2C}$ and $a^{-1}\le CT$,
gives $|\delta\mathcal F|\le C_0cT^N\ell^{-4}M_{\rm sw}^\vartheta
\le C_1e^{-T}T^{N+2}M_{\rm sw}^\vartheta$.

Finally, set $B_i:=q_i^{-2}r\pi_{{\rm orb},i}$ and use the $g_0$-orthonormal coframe
$\theta_n:=q_0^{-1}\mathrm{d}c$, $\theta_r:=a_0^{-1}(\mathrm{d}r-B_0\mathrm{d}c)$. Then exactly
\[
 g_1|_{\rm quot}=(q_0/q_1)^2\theta_n^2+
 \left[(a_0/a_1)\theta_r+q_0(B_0-B_1)a_1^{-1}\theta_n\right]^2.
\]
Here $a_0/a_1=1-a_0\mathfrak z$. Two signed metric derivatives give
$|\delta \mathrm R|+|\delta \pi_{\rm orb}|\le T^N\ell^{-2}M_{\rm sw}^\vartheta$.
Since $q_i$ are bounded below, $a_i^{-1}\le CT$, and $r\le C\sqrt c$,
\begin{align*}
 |(q_0/q_1)^2-1|
 &\le C|\delta\mathrm R|
 \le CT^N\ell^{-2}M_{\rm sw}^\vartheta
 \le Ce^{-T}T^{N+1}M_{\rm sw}^\vartheta,\\
 |q_0(B_0-B_1)a_1^{-1}|
 &\le CT^Nr\ell^{-2}M_{\rm sw}^\vartheta
 \le Ce^{-T/2}T^{N+1}M_{\rm sw}^\vartheta.
\end{align*}
Together with $a_0/a_1=1-a_0\mathfrak z$, these inequalities prove
\eqref{reflsharp:cap-gains}. Smooth Cartesian extension covers $r=0$.
\end{proof}

We now join the central and cap comparisons to obtain a single map on the exterior.

\begin{lem}
We use the calibrated chart constructed after Lemma~\ref{reflsharp:odd-decay}, the cap comparison of
Lemma~\ref{reflsharp:cap-graph}, and the norms
$\mathfrak n_k$ and $\mathcal Z_{\rm cap}$ in
\eqref{eq:reflection-local-norms} and \eqref{reflsharp:anchor}.
Here $\mathfrak n_6(T)$ means $\mathfrak n_6(T;\mathrm R_*,L_*)$,
where $\mathrm R_*$ contains the transition annuli and the larger central
interval needed in Lemma~\ref{reflsharp:central-reconstruction}, and
$L_*>\max\{1,\log2\}$ is chosen so that $[T-L_*,T+L_*]$
contains the time intervals in that lemma and the sweep range
$|S-T|\le1$. These constants are fixed before $T_0$.
\begin{enumerate}[label=\textup{(\roman*)},ref=\textup{(\roman*)}]
\item There are $c_0>0$ and a smooth involution
\[
 \mathcal P:\{f>c_0\}\longrightarrow\{f>c_0\}
\]
which preserves $f$, commutes with $O(3)$, and exchanges the two tips.
It is $z\mapsto-z$ with the identity angular map on a fixed interval $|x|\le R$, and is the common-radius identification outside fixed transition
annuli. We fix this map, and then choose $K$ sufficiently large that the
sweeps of \eqref{reflsharp:sweep} lie outside those annuli.
We put
\[
 H_{\rm raw}(T):=\sup_{\{f=e^T\}}|\mathcal P^*g-g|_g,
 \qquad B_{\rm abs}(T):=1+B_0(T),
\]
where $B_0$ is the bound of
Lemma~\ref{reflsharp:central-reconstruction}. Let $M_{\rm sw}(T)$
be the two-sided sweep supremum in Lemma~\ref{reflsharp:cap-graph}, and fix $0<\vartheta<1$ in its estimates.
\item There are $C,N,\sigma_0,T_0>0$ such that, for every $T\ge T_0$, it holds
\begin{equation}\label{reflsharp:same-map}
 M_{\rm sw}(T)\le C\sup_{|S-T|\le1}H_{\rm raw}(S),
\end{equation}
\begin{equation}\label{reflsharp:raw}
 H_{\rm raw}(T)\le CT^N
 \{\mathfrak n_6(T)+\mathcal Z_{\rm cap}(T)+e^{-T/2}M_{\rm sw}(T)^\vartheta\},
\end{equation}
\item The quantities $H_{\rm raw}$ and $M_{\rm sw}$ are polynomially bounded,
$B_{\rm abs}$ is bounded, and the initial rate established above gives
\[
 H_{\rm raw}(T)+M_{\rm sw}(T)\le CT^Ne^{-a_*T}.
\]
\item The geometric forcing in \eqref{reflsharp:wide} satisfies
\begin{equation}\label{reflsharp:wide-source}
 \|F_{\rm n}(T)\|_2\le e^{-T}T^N
       (\mathfrak n_6(T)+\mathcal Z_{\rm cap}(T)+M_{\rm sw}(T)^\vartheta)
       +e^{-T-\sigma_0e^T}T^NB_{\rm abs}(T).
\end{equation}
\end{enumerate}
\end{lem}
\begin{proof}
On $|x|\le R$, where $x=z/\sqrt c$ and $R>0$ is fixed in the
calibrated coordinates, we use $z\mapsto-z$ with the identity angular map. On a fixed positive transition annulus, let $-\eta(T,x)$
be the opposite coordinate at the same radius, so $\Phi_1(T,\eta)=\Phi_0(T,x)$. On this annulus, $|\partial_x\Phi_1|\ge b/T$. Implicit differentiation gives
\begin{align*}
 \eta-x
 &=\frac{\Phi_0(T,x)-\Phi_1(T,x)}
       {\int_0^1\partial_x\Phi_1(T,x+s(\eta-x))\,\mathrm{d}s},\\
 \partial_x\eta&=\frac{\partial_x\Phi_0(T,x)}{\partial_x\Phi_1(T,\eta)},\qquad
 \partial_T\eta=\frac{\partial_T\Phi_0(T,x)-\partial_T\Phi_1(T,\eta)}
                         {\partial_x\Phi_1(T,\eta)}.
\end{align*}
The profile differences and the polynomial coefficient bounds therefore give
\[
 |\eta-x|+|{\partial_x \eta}-1|+|{\partial_T \eta}|\le CT^N\mathfrak n_2(T).
\]
We glue $\eta=x$ to this common-radius map with a fixed cutoff on the
positive half; we define the negative half as its inverse. If $\widehat\eta=x+\chi(x)(\eta-x)$ is the glued coordinate, then
\[
 \partial_x\widehat\eta
 =1+\chi(\partial_x\eta-1)+(\partial_x\chi)(\eta-x)
 =1+O_N(T^{-N})\ge\tfrac12.
\]
Thus the glued meridian map is a diffeomorphism. This produces a smooth involution $\mathcal P$
on the late exterior, preserving $c$, commuting with $O(3)$, and
exchanging the two tips. It is smooth through a tip because
there it is exactly the identity in the common Cartesian orbit variables.
With this map fixed, enlarge $K$ so that every domain
$\mathfrak d\ge K/(2T)$ lies beyond its transition annuli.

On every cap sweep in \eqref{reflsharp:sweep}, the map is exactly the
common-radius identification used in Lemma~\ref{reflsharp:cap-graph}.
Both potential faces lie in $[T-1,T+1]$ after taking logarithms. Thus
\eqref{reflsharp:same-map}.
Uniform equivalence and the involution identity give the same assertion
for the reverse sweeps.

For the transition metric, we put $\mathfrak j_\eta:={\partial_x \eta}$ and
$V:=\eta/2+{\partial_T \eta}-(x/2){\partial_x \eta}$. Its pulled-back meridian coframe is
\[
 \mathrm{d}z'-w(c,z')\mathrm{d}c=-\mathfrak j_\eta(\mathrm{d}z-w(c,z)\mathrm{d}c)
 +c^{-1/2}[-V+\omega_1(T,\eta)-\mathfrak j_\eta\omega_0(T,x)]\mathrm{d}c,
 \qquad z'=-\sqrt c\eta.
\]
We use \eqref{reflsharp:spatial-system} and the implicit bounds on $\eta$.
Together with \eqref{reflsharp:cap-gains}, this gives
\eqref{reflsharp:raw}.

Unsigned bounds give $M_{\rm sw}\le CT^{N_0}$. Since $a_*<1/2$,
\eqref{reflsharp:raw} gives
\begin{align*}
 H_{\rm raw}(T)
 &\le CT^N\bigl(\mathfrak n_6(T)+\mathcal Z_{\rm cap}(T)
                       +e^{-T/2}M_{\rm sw}(T)^\vartheta\bigr)\\
 &\le CT^{N'}(e^{-a_*T}+e^{-T/2})
 \le CT^{N'}e^{-a_*T}.
\end{align*}

For the normal source estimate \eqref{reflsharp:wide-source}, on a
fixed interval $|x|\le R$, we use Lemma~\ref{reflsharp:central-reconstruction}. Outside this interval, we pair the
caps at the same orbit radius and use their signed error estimate
from Lemma~\ref{reflsharp:cap-graph}. We return to the reversed-arclength
coordinate by the implicit map: the displacement is bounded by
$CT|H|$ and its derivative discrepancy by $CT^N(|H|+|{\partial_x H}|)$.
Indeed write $H=\Phi_1-\Phi_0$ on the common positive
meridian and $\Phi_1(\eta(x))=\Phi_0(x)$. The two radii at $x$
and every radius between them are on the same decreasing target
branch with $|\Phi_1'|\ge b/T$: the fixed central boundary is
chosen past the inverse-radius annulus, and concavity preserves
the slope bound outwards. The mean value theorem and differentiation
at fixed $T$ give
\[
 |\eta-x|\le CT|H(x)|,\qquad
 \eta'-1=\frac{-H'(x)+\Phi_1'(x)-\Phi_1'(\eta)}
                   {\Phi_1'(\eta)} .
\]
Polynomial bounds for $\Phi_1''$ on the retained thick region
give the asserted derivative discrepancy. The intervening points
remain thick because their radii lie between the two thick endpoint
radii. For a covariant radial component $E_1$, pulling back in
arclength gives $(\eta')^2 E_1(\eta)$. Its discrepancy from
$E_1(x)$ consists of the displacement term plus
$((\eta')^2-1)E_1(\eta)$. The latter is controlled by
$|\eta'-1|$ times a polynomial and the unsigned source bound. The individual source and its spatial
derivative are $e^{-T}$ times powers of $T$, so every such displacement
and frame term has the same homogeneous gain. For the primitive, \eqref{detail:anchored-gaussian-hardy} gives
\[
 \left\|\int_0^x\delta(cE_r)(y,T)\,\mathrm{d}y\right\|_2
 \le\sqrt2\,\|\delta(cE_r)(\cdot,T)\|_2.
\] This gives
\eqref{reflsharp:wide-source}.
Here we take $B_{\rm abs}(T):=1+B_0(T)$ from
Lemma~\ref{reflsharp:central-reconstruction}; it is bounded and retains
the incoming normal face.
\end{proof}

We use this map and the decay of the odd profile to construct an involution exchanging the two ends.

\begin{prop}\label{reflsharp:exchange}
We use the soliton of
Proposition~\ref{reflgeom:asymptotics}, and the calibrated
reference trajectory in \eqref{reflsharp:coordinates}.
There are $c_0,C,N<\infty$, $\epsilon>0$, and a smooth
potential-preserving, $O(3)$-equivariant involution
\[
 \mathcal P:\{f>c_0\}\longrightarrow\{f>c_0\}
\]
which exchanges the two axis ends and satisfies, with $c=e^T$,
\[
 \sup_{\{f=c\}}|\mathcal P^*g-g|_g
 \le CT^Ne^{-(1+\epsilon)T}
 =o((c\log c)^{-1})\qquad(T\to\infty).
\]
\end{prop}
\begin{proof}
We choose the wide cutoff first, then
$0<\gamma<\min(\gamma_0,1/4)$ and $a_*=1/2-\gamma/4$.
Choose the least integer $n$ with $a_*+n\gamma>1$, and fix $\vartheta<1$
so close to one that $(1-\vartheta)(a_*+n\gamma)<1/8$.
The coefficient $C_{\rm odd}$ from Lemma~\ref{reflsharp:odd-decay} is independent of admissible growing cutoffs:
we restrict any two strong Gaussian limits to a fixed interval on which
both cutoffs eventually equal one. Thus, the finite calibration just
constructed is independent of subsequent finite derivative choices.
We fix the calibrated map and its transition annuli, then $K$, then all
finite coefficient orders and time intervals. We choose the short-flow exponent
$p_*$ last. Increasing derivative orders changes neither the map nor the
wide cutoff $\chi_{\rm w}$; each fixed interval $|x|\le R$ eventually lies where $\chi_{\rm w}=1$.

Let $X_k:=\mathfrak n_k+\mathcal Z_{\rm cap}+H_{\rm raw}$ on the fixed spatial and time domains of one induction stage.
Suppose $X_{k+12}\le CT^Ne^{-aT}$, with $k\ge6$ and $a\ge a_*$.
We increase the new late threshold until its two-sided sweeps lie beyond
the old threshold. Then $M_{\rm sw}(T)\le CT^Ne^{-aT}$.
Fixed shifts of $T$ and the retained face $c\mapsto c/2$ only change
constants and the predetermined finite time intervals.
Equations \eqref{reflsharp:same-map} and \eqref{reflsharp:wide-source}
give a normal inhomogeneous term of rate $\vartheta a+1$, plus its faster-than-exponential
incoming face. The cutoff commutator has decay rate $a+\gamma_0$. Set $b:=a+\gamma$.
Choose $d$ strictly between $b$ and $\min(a+\gamma_0,1+\vartheta a)$.
The actual calibrated coefficient is zero and $d>b>1/2$, so
assertion~(ii) of Lemma~\ref{reflsharp:odd-decay} gives
$\|\mathcal W(S)\|_2\le CT^Ne^{-dT}$ on every fixed window
$|S-T|\le L_*$. This also applies at stages with $b\ge1$.
Use the same compactly supported spatial interpolation as before
calibration, with $l=k+3$ and $m>l/(1-b/d)$. On a fixed central
rectangle $\mathcal Q$ whose spatial interval contains zero it gives
\[
 \|H\|_{C_x^{k+2}(\mathcal Q)}\le CT^{N'}e^{-bT}.
\]
The order-$m$ input is only an unsigned derivative bound for the
individual profiles. All such orders can be fixed before the
induction since it has finitely many stages. For the signed source,
\eqref{reflsharp:central-source} through order $k$ uses input
derivatives through $k+6\le k+12$ on the enlarged rectangle. It gives
\[
 \|F_{\rm n}\|_{C_x^k(\mathcal Q)}
 \le CT^Ne^{-(a+1)T}+CT^Ne^{-T-\sigma_0e^T}B_{\rm abs}(T)
 \le CT^{N'}e^{-bT}.
\]
On these rectangles the wide cutoff is one, so
\eqref{reflsharp:wide} gives
\[
 \partial_TH=-\mathcal LH-A_T\partial_xH-C_TH
                 -\mathcal K_T H-\mathbf b_T\partial_xH(0,T)+F_{\rm n}.
\]
Consequently
\[
 \|\partial_TH\|_{C_x^k(\mathcal Q)}
 \le CT^N\left(\|H\|_{C_x^{k+2}(\mathcal Q)}
                           +\|F_{\rm n}\|_{C_x^k(\mathcal Q)}\right)
 \le CT^{N'}e^{-bT}.
\]
Thus $\mathfrak n_k$ has rate $b$, without a time derivative of
$F_{\rm n}$ or a second time derivative of $H$.

The moving cap strip is now bounded by $CT^N\mathfrak n_k$. Its signed raw source
has rate $1+\vartheta a$ by \eqref{reflsharp:cap-gains}. We apply
\eqref{reflsharp:cap-estimate} and send $S\to\infty$; the remote face
vanishes because its weighted integral is polynomially bounded. The remaining
convolution preserves rate $b$, since $b<1+\vartheta a$ and
\[
 \int_T^\infty e^{-\lambda(s-T-\delta_T)_+}s^Ne^{-bs}\,\mathrm{d}s
       \le CT^Ne^{-bT}.
\]
The convolution estimate holds for every $b>0$. The short source face is faster.
Thus $\mathcal Z_{\rm cap}$ has rate $b$, and \eqref{reflsharp:raw} gives the same rate
for $H_{\rm raw}$ because $b=a+\gamma<\vartheta a+1/2$. Thus
\[
 X_{k+12}=O(T^Ne^{-aT})\quad\Longrightarrow\quad
 X_k=O(T^{N'}e^{-(a+\gamma)T}).
\]
We initialize at order $6+12n$. We preselect the finitely many nested spatial and time domains
backwards from the last step, together with all unsigned coefficient
derivative bounds needed for these $n$ stages, before choosing $p_*$.
Fix the final widths $R_n=R$, $L_n=L$ in \eqref{eq:reflection-local-norms}.
Along the characteristics used for the central comparison,
\[
 |x(a)|\le\sqrt{c/a}\,|x(c)|\le\sqrt2 R_j,\qquad
 |\log a-\log c|\le\log2\qquad(c/2\le a\le c).
\]
Choose $R_{j-1}\ge2R_j+2$ and $L_{j-1}\ge L_j+\log2+1$ backwards,
enlarging each input rectangle to include the local cutoff margins.
Since $n$ is finite, these choices precede the late-time threshold.
All these rectangles eventually lie where the same wide cutoff $\chi_{\rm w}$ equals one. The cap sweeps retain the
separate domains in \eqref{reflsharp:sweep}; they are not truncated
at the endpoints of the central intervals $[-R_j,R_j]$. After $n$ steps, for $\epsilon:=a_*+n\gamma-1>0$, we obtain
\[
 X_6(T)\le CT^Ne^{-(1+\epsilon)T},\qquad
 \frac{H_{\rm raw}(T)}{(c\log c)^{-1}}
 \le CT^{N+1}e^{-\epsilon T}\longrightarrow0.
\]
All retained normal faces are at potentials comparable by fixed factors
to $c$ and are multiplied by $e^{-\sigma c}$.
\end{proof}

Together with Lemma~\ref{reflgeom:ricci}, Proposition~\ref{reflsharp:exchange}
will supply the hypotheses of Proposition~\ref{prop:terminal-reflection} which will produce the global axial reflection and the effective
$\mathbb Z_2\times O(3)$ action.

\subsection{Comparison flow and global axial reflection}\label{sec:global-reflection}
For the comparison of two normalized solitons $(M_j^n,g_j,f_j)$,
$j=0,1$, we write
\[
 X_j:=\nabla^{g_j}f_j,\qquad
 \mathrm R_j:=\mathrm R_{g_j},\qquad
 L_1:=\Delta_{g_1}+\nabla_{X_1}.
\]
For a smooth map $\Phi:M_1\to M_0$, let $\nabla^\Phi$ be the
connection on $\Phi^*TM_0$ induced by $g_0$. Its \textbf{tension field} is
\[
\begin{aligned}
 \tau_{g_1,g_0}(\Phi)&:=\operatorname{tr}_{g_1}\nabla\mathrm{d}\Phi,\\
 (\nabla\mathrm{d}\Phi)(U,V)&:=
 \nabla^\Phi_U(\mathrm{d}\Phi(V))-\mathrm{d}\Phi(\nabla^{g_1}_UV).
\end{aligned}
\]
In source coordinates $x^i$ and target coordinates $y^\alpha$, we obtain
\[
 \tau^\alpha=g_1^{ij}\left(
 \partial_i\partial_j\Phi^\alpha
 -\Gamma(g_1)^k_{ij}\partial_k\Phi^\alpha
 +\Gamma(g_0)^\alpha_{\beta\gamma}(\Phi)
             \partial_i\Phi^\beta\partial_j\Phi^\gamma\right).
\]
Here $U,V$ are vector fields on $M_1$, and the Christoffel symbols
belong to the indicated metrics. The adjoint $(\mathrm{d}\Phi)^*$ uses
$g_1$ on the source and $g_0$ on the target. We write
\[
 \lambda_1\ge\cdots\ge\lambda_n\ge0
   \quad\text{for the eigenvalues of }(\mathrm{d}\Phi)^*\mathrm{d}\Phi,
 \qquad
 \mathfrak D:=\mathrm R_0\circ\Phi
              -\operatorname{tr}_{g_1}\Phi^*\Ric_{g_0}.
\]
Thus $\lambda_i$ are the squared singular values and $\mathfrak D$
is the scalar curvature defect. The operator $L_1$ acts on scalar
functions; when applied to tensors, its Laplacian is the rough Laplacian.
On the earlier cap domains, $c=f$, $T=\log c$,
$\rho=r/\sqrt c$, and $\mathfrak d:=2-\rho^2$, with $r$ the orbit radius.

\begin{lem}\label{reflection:lem:two-defect}
Let $T:T_xM_1\to T_yM_0$ be a linear map between $n$-dimensional
inner product spaces, $n\ge3$, and let
$\lambda_1\ge\cdots\ge\lambda_n\ge0$ be its squared singular values.
We choose an orthonormal target frame diagonalizing $TT^*$, with
eigenvalues $\lambda_i$, and put
$K_{ij}:=\sec_0(e_i\wedge e_j)$. The scalar curvature and Ricci
tensor in the formula below are those of this target curvature tensor.
Suppose it has strictly positive sectional curvatures
and $\lambda_1+\lambda_2\le2$. Then
\[
 \mathfrak D_T:=\mathrm R_0(y)-\operatorname{tr}_{g_1}T^*\Ric_0
 =\sum_{i<j}K_{ij}(2-\lambda_i-\lambda_j)\ge0.
\]
Equality holds if and only if $T$ is an isometry.
\end{lem}
\begin{proof}
We choose singular frames, extending the target frame across the kernel.
Then
\begin{align}\label{detail:two-contraction-defect}
 \mathfrak D_T
 &=2\sum_{i<j}K_{ij}-\sum_i\lambda_i\sum_{j\ne i}K_{ij}\notag\\
 &=\sum_{i<j}K_{ij}(2-\lambda_i-\lambda_j)\ge0,
\end{align}
since $\lambda_i+\lambda_j\le\lambda_1+\lambda_2\le2$.
Strict positivity of $K_{ij}$ implies that equality holds precisely
when every pair sum is two. For distinct $i,j,k$,
\[
 2\lambda_i=(\lambda_i+\lambda_j)+(\lambda_i+\lambda_k)
                  -(\lambda_j+\lambda_k)=2+2-2=2.
\]
Thus every $\lambda_i=1$, which is equivalent to $T$ being an isometry.
The converse follows from \eqref{detail:two-contraction-defect}.
\end{proof}

We next construct a comparison flow that preserves the bound on the two largest squared singular values.

\begin{lem}
\label{lem:reflection-comparison-flow}
Let $(M_j^n,g_j,f_j)$, $j=0,1$, be complete normalized steady
gradient solitons with nonnegative sectional curvature. We assume
$f_1\ge0$ is proper, both metrics have positive global injectivity
radius, and their curvature derivatives through order ten are
uniformly bounded. For every smooth map $\Phi_0:M_1\to M_0$ with
$\lambda_1(\mathrm{d}\Phi_0)+\lambda_2(\mathrm{d}\Phi_0)\le2$
there is a solution $\Phi:M_1\times[0,\infty)\to M_0$, smooth for
positive time and with initial value $\Phi_0$, satisfying
\[
 \partial_t\Phi=\tau_{g_1,g_0}(\Phi)+\mathrm{d}\Phi(X_1)-X_0\circ\Phi,
 \qquad
 \lambda_1(\mathrm{d}\Phi_t)+\lambda_2(\mathrm{d}\Phi_t)\le2.
\]
The solution is unique within this class and preserves equivariance
of $\Phi_0$ under any compact group acting by potential-preserving
isometries on the source and target.
\end{lem}
\begin{proof}

Let $\theta_{j,t}$ be the flow of $X_j:=\nabla f_j$; it is complete
because $|X_j|\le1$. Set $\chi_t=\theta_{0,t}\circ\Phi_t\circ\theta_{1,-t}$ and
$g_j(t)=\theta_{j,-t}^*g_j$. Differentiation using
$\Lie_{X_j}g_j=2\Ric_{g_j}$ gives
\begin{align}
 \partial_tg_j(t)&=-2\Ric_{g_j(t)},\label{raw:canonical-metrics}\\
 \partial_t\chi_t
 &=\mathrm{d}\theta_{0,t}
   \big[\partial_t\Phi_t-\mathrm{d}\Phi_t(X_1)+X_0\circ\Phi_t\big]
     \circ\theta_{1,-t}
 =\tau_{g_1(t),g_0(t)}(\chi_t).\label{raw:conjugacy}
\end{align}
The metric families are complete, and the curvature and time metric
derivative bounds follow from the corresponding bounds for $g_j$. The initial map is
$\sqrt2$-Lipschitz. Short-time existence with a bounded Lipschitz constant follows from
\cite[Lemma~A.23]{BK}. Both initial metrics are complete with positive
global injectivity radius. The curvature tensors and the metric time
derivatives have bounded spatial covariant derivatives through order ten,
since the canonical metrics evolve by Ricci flow and are isometric to
the original metrics at each time. In particular the existence interval and
the initial Lipschitz estimate depend only on the uniform geometric
bounds and the initial Lipschitz constant.

We verify the stronger differential inequality which permits
restarting this solution indefinitely. Set
$S:=g_1-\Phi^*g_0$, and let
$A:=\nabla \mathrm{d}\Phi$ be the second fundamental tensor of the map.
For a $g_1$-orthonormal frame $e_i$ put $V_i:=\mathrm{d}\Phi(e_i)$.
The pullback metric evolution and $\Hess f_j=\Ric_{g_j}$ give
\begin{equation}\label{eq:reflection-cone-evolution}
 \begin{split}
 (\partial_t-\Delta_{g_1}-\nabla_{X_1})S_{ij}
   ={}&2\sum_k\langle A(e_i,e_k),A(e_j,e_k)\rangle
       +2\Ric_{g_0}(V_i,V_j)\\
      &-2\sum_k\Rm_{g_0}(V_i,V_k,V_j,V_k).
 \end{split}
\end{equation}
For $H:=\Phi^*g_0$, the source and target drift terms are
\begin{align*}
 (\Lie_{X_1}H)_{ij}
 &=\nabla_{X_1}H_{ij}
      +(\Ric_{g_1})_i{}^kH_{kj}+(\Ric_{g_1})_j{}^kH_{ik},\\
 -\Phi^*(\Lie_{X_0}g_0)_{ij}
 &=-2(\Phi^*\Hess f_0)_{ij}
  =-2\Ric_{g_0}(V_i,V_j).
\end{align*}
The two source Ricci terms cancel their negatives in the ordinary
pullback-metric evolution, giving \eqref{eq:reflection-cone-evolution}.

The \textbf{two-contraction condition} $\lambda_1+\lambda_2\le2$ says that the sum of the two smallest
eigenvalues of $S$ is nonnegative. At a boundary point of this
cone choose a singular frame, so $V_i=\sqrt{\lambda_i}E_i$ and
$\lambda_1+\lambda_2=2$. The trace of the curvature terms in
\eqref{eq:reflection-cone-evolution} on $e_1,e_2$ is
\[
 2K_{12}(\lambda_1+\lambda_2-2\lambda_1\lambda_2)
 +2\sum_{\substack{i=1,2\\ j\ge3}}
       \lambda_iK_{ij}(1-\lambda_j)\ge0.
\]
Indeed, $\lambda_1\lambda_2\le1$, and
$\lambda_j\le\lambda_2\le1$ for $j\ge3$.
The $A$ term also has nonnegative trace.
This is the inward-pointing condition for the closed convex cone.
Its noncompact maximum principle follows by
replacing $S$ with
$S+\varepsilon e^{Ct}(1+f_1)g_1$ on a finite existence interval.
The bounded Lipschitz estimate bounds $S$ there. Properness of
$f_1$ places any first boundary contact in a compact set, and
$L_1f_1=1$. At contact put $h=\varepsilon e^{Ct}(1+f_1)$ and
$\widehat\lambda_i=\lambda_i/(1+h)$. They are nonnegative and
the first two sum to two, even if the differential has a kernel.
Write $Q(\lambda)$ for the displayed curvature trace in the
fixed singular frame. Its linear part is
$2\sum_{i=1,2}\lambda_i\Ric_{g_0}(E_i,E_i)$ and the remaining
part is homogeneous quadratic. Hence
\[
 Q(\lambda)=(1+h)^2 Q(\widehat\lambda)
       -2h\sum_{i=1,2}\lambda_i\Ric_{g_0}(E_i,E_i)
       \ge -4h\sup |\mathrm d\Phi|_{\rm op}^2 ,
\]
using $0\le\Ric_{g_0}\le g_0$ under Hamilton normalization.
The perturbation contributes $2Ch-2\varepsilon e^{Ct}$
to the two-plane trace. The short-time Lipschitz bound thus
allows a choice of $C$ independent of $\varepsilon$ giving
a strictly positive trace at contact. The scalar
minimum test on a locally parallel extension of the minimizing
two-frame excludes contact. Letting $\varepsilon\downarrow0$
proves preservation of the cone.

Thus $|\mathrm{d}\Phi_t|_{\mathrm{op}}\le\sqrt2$ throughout existence.
At each restart, canonical conjugacy again gives the same uniform
metric bounds and initial Lipschitz constant. The short-time
existence interval therefore has a fixed positive lower bound.
We restart at half that interval, so consecutive solutions overlap.
Uniqueness, proved next, identifies them on the overlaps and gives a
smooth solution for all $t\ge0$.

The local drift
estimate in \cite[Lemma A.18]{BK}, applied after canonical
conjugacy, gives a uniform displacement bound
$d_{g_0}(\Phi_{s+t}(x),\Phi_s(x))\le C\sqrt t$ on a short
interval, for any restart time $s$. The same is true for another
cone-preserving solution $\Psi$. When $\Phi_s=\Psi_s$, we shrink
the interval so their images have distance less than half the
target injectivity radius and less than a fixed curvature radius.
The squared distance
$u=\frac12d_{g_0}(\Phi,\Psi)^2$ is then smooth and bounded.
The second variation formula gives
\[
 \Hess\!\left(\tfrac12d^2\right)((v,w),(v,w))
       \ge-Cd^2(|v|^2+|w|^2).
\]
In fact the target drift contributes a nonpositive term. On the
unique minimizing geodesic $\gamma:[0,1]\to M_0$ joining the
two images at constant speed, the first variation formula gives
\[
 d(\tfrac12 d^2)(-X_0(\gamma(0)),-X_0(\gamma(1)))
 =-\int_0^1\Hess f_0(\dot\gamma,\dot\gamma)\,ds\le0.
\] The chain rule and the common Lipschitz bound give
\[
 (\partial_t-L_1)u
 \le Cd_{g_0}(\Phi,\Psi)^2
        (|\mathrm{d}\Phi|^2+|\mathrm{d}\Psi|^2)+Cu
 \le C'u.
\]
For $B>C'+1$, the identity $L_1f_1=1$ gives
\[
 (\partial_t-L_1-C')\bigl[\varepsilon e^{Bt}(1+f_1)\bigr]
 =\varepsilon e^{Bt}\bigl[(B-C')(1+f_1)-1\bigr]>0.
\]
The maximum principle, followed by $\varepsilon\downarrow0$, gives $u=0$. Repetition proves uniqueness on every finite interval;
one can use successively smaller final intervals and continuity
at an endpoint when applying the local drift estimate.
Conjugating the solution by a source and target group element
preserves the equation and initial map. Uniqueness proves
equivariance.
\end{proof}

We use the potential difference along the flow to identify a limiting map as a local isometry.

\begin{lem}
\label{lem:terminal-comparison-rigidity}
Let $(M_j^n,g_j,f_j,p_j)$, $j=0,1$, be complete connected oriented
steady gradient Ricci solitons, $n\ge3$, with strictly positive
sectional curvature and
\[
 \Ric_{g_j}=\Hess_{g_j}f_j,\qquad \mathrm R_{g_j}+|\nabla f_j|^2=1.
\]
Assume that $f_j\ge0$ is proper and has unique zero $p_j$.
Suppose there is a smooth solution on
$M_1\times[0,\infty)$ of
\begin{equation}\label{eq:terminal-comparison-map-flow}
 \partial_t\Phi=\tau_{g_1,g_0}(\Phi)+\mathrm{d}\Phi(X_1)-X_0\circ\Phi
\end{equation}
such that $\Phi_0:M_1\to M_0$ is proper of nonzero degree and
$\lambda_1(\mathrm{d}\Phi_t)+\lambda_2(\mathrm{d}\Phi_t)\le2$ for every $t\ge0$.
Suppose also that
\[
 v_0=f_0\circ\Phi_0-f_1
\]
is bounded and tends uniformly to a constant $\beta$ at infinity.
Then $\beta\le0$. If $\beta=0$, a sequence of maps $\Phi_{t_i}$,
$t_i\to\infty$, converges smoothly on compact sets to a
potential-preserving local isometry
\[
 \Phi_\infty:(M_1,g_1,f_1)\longrightarrow(M_0,g_0,f_0).
\]
This map is a covering, and is an isometry if $M_0$ is simply connected.
Any equivariance possessed by all the maps $\Phi_t$ passes to the limit.
\end{lem}

\begin{proof}
We write $L_1:=\Delta_{g_1}+\nabla_{X_1}$ and
$v(t,x):=f_0(\Phi_t(x))-f_1(x)$. The chain rule, the soliton equation,
and the Hamilton normalization give
\begin{align*}
 (\partial_t-L_1)v
 &=1-|X_0|^2\circ\Phi
      -\operatorname{tr}_{g_1}\Phi^*\Hess_{g_0}f_0\\
 &=\mathrm R_{g_0}\circ\Phi-\operatorname{tr}_{g_1}\Phi^*\Ric_{g_0}
   =:\mathfrak D.
\end{align*}
Lemma~\ref{reflection:lem:two-defect}, applied to
$T=\mathrm{d}\Phi$, gives
\begin{equation}\label{eq:terminal-defect}
 \mathfrak D=\sum_{i<j}K_{ij}(2-\lambda_i-\lambda_j),
 \qquad 0\le\mathfrak D\le \mathrm R_{g_0}\circ\Phi\le1.
\end{equation}

The two-contraction condition gives $|\mathrm{d}\Phi_t|_{\mathrm{op}}\le\sqrt2$.
Strict convexity at $p_1$, followed along minimizing geodesics, gives
$f_1(x)\ge a\,d_{g_1}(p_1,x)-b$ for constants $a>0$ and $b<\infty$:
on a small ball about $p_1$ the Hessian has a positive lower bound,
and its nonnegativity keeps the resulting positive radial derivative
from decreasing outside that ball. Since $|\nabla f_0|\le1$ and
$\{\Phi_t(p_1):0\le t\le T\}$ is compact, it follows that
\begin{equation}\label{detail:finite-time-potential-growth}
 |v(t,x)|\le C_T(1+f_1(x)),\qquad 0\le t\le T.
\end{equation}
Let $m:=\inf v_0$. We have $L_1f_1=1$ and $|\nabla f_1|\le1$, so $L_1(1+f_1)^2\le4(1+f_1)^2$.
We apply the maximum principle to
$v-m+\varepsilon e^{5t}(1+f_1)^2$ on a finite time interval.
By \eqref{detail:finite-time-potential-growth}, the quadratic term dominates $v$ at infinity,
and its strict supersolution inequality excludes a first zero
minimum. Letting $\varepsilon\downarrow0$ proves
\begin{equation}\label{eq:terminal-potential-lower}
 f_0(\Phi_t(x))\ge f_1(x)+m.
\end{equation}
Thus, the flow is a proper homotopy on every finite time interval.
Each $\Phi_t$ has the same nonzero degree as $\Phi_0$, and is onto.
We choose $x_t$ with $\Phi_t(x_t)=p_0$. Equation
\eqref{eq:terminal-potential-lower} implies
\begin{equation}
 x_t\in K_0:=\{f_1\le-m\},
\end{equation}
a fixed compact set; in particular, $m\le0$.

Let $\mathsf H_t$ be the heat semigroup of $L_1$. It preserves constant functions:
let $Y_s$ be its diffusion, started at $x$, and
$\tau_{M_0}=\inf\{s:f_1(Y_s)=M_0\}$. For $M_0>f_1(x)$, the identity
$L_1f_1=1$ and stopping on the compact sublevel give
\[
 M_0\mathbb P_x(\tau_{M_0}\le t)
 \le\mathbb E_x f_1(Y_{t\wedge\tau_{M_0}})
 =f_1(x)+\mathbb E_x(t\wedge\tau_{M_0})\le f_1(x)+t.
\]
Letting $M_0\to\infty$ excludes explosion, so $\mathsf H_t1=1$. Its heat kernel is smooth
and strictly positive at positive time. The bounded-data solution
formula, together with the bound $|v(t,x)|\le C_T(1+f_1(x))$
and uniqueness from the quadratic-barrier argument establishing
\eqref{eq:terminal-potential-lower}, gives
\begin{equation}\label{eq:terminal-heat-integral}
 v(t,x)=\mathsf H_tv_0(x)+\int_0^t \mathsf H_{t-s}\mathfrak D(s,\cdot)(x)\,\mathrm{d}s.
\end{equation}
For $0<a<1$ a direct computation yields
\[
 L_1e^{-af_1}
   =-[a(1-a)+a^2\mathrm R_{g_1}]e^{-af_1}
   \le-a(1-a)e^{-af_1}.
\]
For every $\varepsilon>0$, uniform convergence of $v_0$ at infinity
gives $|v_0-\beta|\le\varepsilon+C_\varepsilon e^{-af_1}$.
Semigroup comparison therefore gives
\[
 \|\mathsf H_tv_0-\beta\|_{L^\infty}
 \le\varepsilon+C_\varepsilon e^{-a(1-a)t},
 \qquad \mathsf H_tv_0\longrightarrow\beta\quad\hbox{uniformly}.
\]
At $\Phi_t(x_t)=p_0$, \eqref{eq:terminal-heat-integral} gives
\begin{equation}
 0\ge-f_1(x_t)
 =\mathsf H_tv_0(x_t)
       +\int_0^t\mathsf H_{t-s}\mathfrak D(s)(x_t)\,\mathrm{d}s
 \ge\mathsf H_tv_0(x_t)\longrightarrow\beta.
\end{equation}
The final convergence is uniform in $x_t$. Thus $\beta\le0$.
When $\beta=0$, it also proves
\begin{equation}
 f_1(x_t)+\int_0^t\mathsf H_{t-s}\mathfrak D(s,\cdot)(x_t)\,\mathrm{d}s
       =-\mathsf H_tv_0(x_t)\longrightarrow0.
\end{equation}
Consequently $x_t\to p_1$. We write $k_\tau(x,y)$ for the kernel of $\mathsf H_\tau$ with
respect to $e^{f_1}\,\mathrm{d}\mu_{g_1}$. For a compact $K$,
positivity and continuity give
\[
 c_K:=\inf_{\substack{x\in K_0,\ y\in K\\1/4\le\tau\le1/2}}
                       k_\tau(x,y)>0.
\]
Consequently \eqref{eq:terminal-heat-integral} gives
\begin{align}\label{eq:terminal-local-defect-integral}
 0\le c_K\int_{t-1/2}^{t-1/4}\int_K\mathfrak D(s,y)
                       e^{f_1(y)}\,\mathrm{d}\mu_{g_1}(y)\,\mathrm{d}s
 &\le\int_0^t\mathsf H_{t-s}\mathfrak D(s)(x_t)\,\mathrm{d}s\notag\\
 &=-\mathsf H_tv_0(x_t)-f_1(x_t)\longrightarrow0.
\end{align}

We fix a compact source set and enlarge it to a compact neighborhood
containing $K_0$. Its images lie in a fixed target compact set because
\[
 d_{g_0}(\Phi_t(y),p_0)
   \le\sqrt2\,d_{g_1}(y,x_t).
\]
On this target compact set let $k_*>0$ be the minimum
sectional curvature over its two-plane bundle. In singular-vector
frames write $d_{ij}=2-\lambda_i-\lambda_j\ge0$. For each $i$
choose two distinct indices $j,k$ different from $i$. Then
\[
 2|1-\lambda_i|=|d_{ij}+d_{ik}-d_{jk}|
 \le \sum_{a<b}d_{ab}\le \mathfrak D/k_* .
\]
Thus $\|\Phi_s^*g_0-g_1\|_{\mathrm{op},g_1}
\le \mathfrak D/(2k_*)$. In particular
\eqref{eq:terminal-local-defect-integral} forces the full metric
strain to vanish in local space-time $L^1$ along these translated
time windows.
All derivatives of the two fixed metrics and potentials are bounded
on suitable compact enlargements. For any restart time $s_0$, let
$\theta_{j,s}$ be the complete flow of $X_j$ and put
\[
 \chi_s:=\theta_{0,s}\circ\Phi_{s_0+s}\circ\theta_{1,-s},
 \qquad g_j(s)=\theta_{j,-s}^*g_j.
\]
Differentiating this identity cancels both drift terms in
\eqref{eq:terminal-comparison-map-flow}. Thus $\chi_s$ solves ordinary
harmonic map heat flow between $g_1(s)$ and $g_0(s)$ and is
$\sqrt2$-Lipschitz. On any short fixed time interval all relevant
points remain in the chosen compact enlargements, since $|X_j|\le1$.

Here we use the local drift and derivative estimates of
\cite[Lemmas A.18 and A.15]{BK}, with compatible scales.
Let $\tau_d,C_d>0$ be the drift constants for Lipschitz bound
$\sqrt2$. We fix a derivative order $k$, choose
$L_d>2\sqrt2+C_d+2$, and then choose $\epsilon>0$ with
$\epsilon^2<\min\{\tau_d,1\}$ and $L_d\epsilon<1/4$.
We choose a uniform outer coordinate radius $\rho>0$ on the compact
enlargements, sufficiently small for the drift hypotheses and the
order-$k$ near-Euclidean coefficient hypotheses. Set
\begin{equation}
 r:=\epsilon\rho,\qquad h:=r^2.
\end{equation}
The flow exists on the full outer interval $[0,\rho^2]$.
The drift estimate at scale $\rho$ bounds the displacement of a
source center's image by $C_d\sqrt{s}$ for $s\le\tau_d\rho^2$.
The Lipschitz bound and uniform equivalence of coordinate and
geometric norms then place the image of the coordinate $r$-ball
in the target coordinate $L_dr$-ball for every $s\in[0,r^2]$.
The derivative estimate consequently applies on that entire
interval, giving all derivatives through parabolic order $k$
on the half ball for $s\in[h/2,h]$.
The metric coefficient bounds used here follow by rescaling fixed
normal coordinates: positive-order spatial derivatives gain powers
of $r$, time derivatives gain powers of $r^2$, and the zeroth-order
metric error tends to zero with $\rho$. Constants are independent
of $s_0$. A finite covering and transformation back through
$\theta_{j,s}$ prove uniform local spacetime derivative bounds for
$\Phi_t$ at all sufficiently late times.

Since $\mathfrak D$ is a smooth expression in $\Phi,\mathrm{d}\Phi$ and target
curvature, these bounds make it uniformly Lipschitz in space and
time on compact cylinders. If $\mathfrak D(t_i-3/8,y_i)\ge\varepsilon>0$ for $y_i\in K$ and
$t_i\to\infty$, uniform Lipschitz bounds give a fixed $r>0$ such that
$r<1/8$ and
\[
 \mathfrak D(s,y)\ge\varepsilon/2
 \quad\text{for }|s-(t_i-3/8)|\le r,\quad d_{g_1}(y,y_i)\le r.
\]
On a fixed compact enlargement $K'\supset K$, this implies
\[
 \int_{t_i-1/2}^{t_i-1/4}\int_{K'}\mathfrak D(s,y)e^{f_1(y)}
                         \,\mathrm{d}\mu_{g_1}(y)\,\mathrm{d}s
 \ge\varepsilon r\inf_{y\in K}
           \int_{B_{g_1}(y,r)}e^{f_1}\,\mathrm{d}\mu_{g_1}>0,
\]
contrary to \eqref{eq:terminal-local-defect-integral} applied to $K'$.
Thus $\mathfrak D\to0$ locally uniformly at late times. The local derivative bounds and
compact image control give a smooth subsequential limit $\Phi_\infty$.
Equation \eqref{eq:terminal-defect} makes this limit a local isometry.
For a target geodesic $\gamma:[0,a]\to M_0$, a local lift
$\widetilde\gamma$ satisfies
\[
 d_{g_1}(\widetilde\gamma(s),\widetilde\gamma(t))
 \le\int_s^t\left|\frac{\mathrm{d}\widetilde\gamma}{\mathrm{d}u}\right|\mathrm{d}u
 =\int_s^t\left|\frac{\mathrm{d}\gamma}{\mathrm{d}u}\right|\mathrm{d}u.
\]
Thus at any finite endpoint the lift is Cauchy, converges by
completeness, and extends by local isometry. Every finite geodesic
therefore lifts, proving surjectivity. On a normal ball about any
target point, lifting radial geodesics from each preimage gives
disjoint inverse branches; uniqueness of local lifting makes these
branches exhaust the preimage. Hence $\Phi_\infty$ is a covering.

Finally, $x_{t_i}\to p_1$ and $\Phi_{t_i}(x_{t_i})=p_0$ imply
$\Phi_\infty(p_1)=p_0$. For $u:=f_0\circ\Phi_\infty-f_1$, local isometry gives
\[
 \Hess_{g_1}u
 =\Phi_\infty^*\Hess_{g_0}f_0-\Hess_{g_1}f_1
 =\Phi_\infty^*\Ric_{g_0}-\Ric_{g_1}=0.
\]
Thus $\nabla u$ is parallel, so $\Ric_{g_1}(\nabla u,\nabla u)=0$.
Positive Ricci curvature and $u(p_1)=0$ imply $\nabla u=0$ and $u=0$.
The assertions about simple connectedness and equivariance follow
from the covering property and local convergence, respectively.
\end{proof}

To start the comparison flow, we modify the initial map along the target soliton flow.

\begin{lem}\label{lem:inward-modification}
Let $(M_j^n,g_j,f_j)$, $j=0,1$, be complete connected oriented
normalized steady gradient Ricci solitons with positive sectional
curvature and proper nonnegative potentials. We put
$\mu(c)=((1+c)\log(2+c))^{-1}$. Assume that the two smallest
Ricci eigenvalues of the target satisfy
$\kappa_{0,1}+\kappa_{0,2}\ge b\mu(f_0)$ outside a compact set.
Suppose a smooth diffeomorphism $P:M_1\to M_0$ satisfies
\[
 |P^*g_0-g_1|_{g_1}=o(\mu(f_1)),\qquad
 f_0\circ P-f_1\longrightarrow\beta\in\mathbb R.
\]
There is a smooth bounded positive function $s(c)$, constant near
$c=0$ and tending to zero as $c\to\infty$, such that
$\widehat\Phi(x)=\theta_{0,-s(f_1(x))}(P(x))$ is proper, properly
homotopic to $P$, and its two largest squared differential singular
values have sum at most two. Its potential displacement is bounded
and tends to $\beta$. If $P$ is equivariant for potential-preserving
isometric actions, so is $\widehat\Phi$.
\end{lem}
\begin{proof}
We write $X_j=\nabla f_j$. The Hamilton normalization gives
$|X_j|\le1$, so their flows are complete.
We write
$\theta_t=\theta_{0,t}$ and $k_t=\theta_{-t}^*g_0$, $t\geq0$.
Since $0\leq\Ric_0\leq g_0$, we obtain
\begin{equation}\label{raw:contract}
 e^{-2t}g_0\leq k_t\leq g_0,
 \qquad\partial_tk_t=-2\theta_{-t}^*\Ric_0.
\end{equation}
For a source orthonormal two-frame $e_1,e_2$, let
$v_i=d\theta_{-t}(dP(e_i))$. For fixed $S<\infty$ and $0\leq t\leq S$,
their Gram matrix is at least $m_S\operatorname{Id}$ on the late end.
Indeed $P^*g_0\to g_1$ and \eqref{raw:contract} applies. The elementary
two-plane trace inequality gives
\[
 \sum_{i=1}^2\Ric_0(v_i,v_i)
 \geq m_S(\kappa_{0,1}+\kappa_{0,2}).
\]
Indeed, write $(v_1,v_2)=EG^{1/2}$ with $E$ an orthonormal two-frame
and $G\ge m_SI$. Then
\[
 \sum_i\Ric_0(v_i,v_i)
 =\operatorname{tr}(G E^*\Ric_0E)
 \ge m_S\operatorname{tr}(E^*\Ric_0E)
 \ge m_S(\kappa_{0,1}+\kappa_{0,2}).
\]
Along these bounded-length flow intervals, $f_0$ differs from $f_1$
by a bounded amount, so their $\mu$ weights are uniformly comparable.
Integration gives, on a sufficiently late end,
\begin{equation}\label{raw:twotrace}
 \sum_{i=1}^2(P^*g_0-P^*k_s)(e_i,e_i)
 \geq c_Ss\mu(f_1),\qquad0\leq s\leq S.
\end{equation}
Taking first $S=1$, the raw little-$o$ estimate shows that
$\theta_{-1}\circ P$ has every two-plane trace at most two outside
one fixed compact set $K$. Further inward flow is nonexpanding, so
this remains true there for all later constant times. On $P(K)$,
all inward trajectories remain in a compact potential sublevel.
Ricci curvature has a positive lower bound on that sublevel, so the
pullback metric contracts exponentially there. We choose a finite
$S\geq1$ such that $\theta_{-S}\circ P$ has the required two-plane
trace bound everywhere.

We write $h_0:=P^*g_0-g_1$ and define a decreasing tail envelope
\[
 E(c):=\sup_{f_1\geq c}\frac{|h_0|_{g_1}}{\mu(f_1)}\longrightarrow0.
\]
For a sufficiently large $C_0$ put
$\rho(c):=\int_{C_0}^c\mu(a)\,\mathrm{d}a$. This tends to infinity.
We choose a smooth positive nonincreasing function $a_{\rm maj}(\rho)\to0$ with
$a_{\rm maj}(\rho(c))\geq\sqrt{E(c)}$ and $a_{\rm maj}<S$. Such a majorant follows by
monotone smoothing of a slightly larger decreasing envelope.
For a smooth $0\leq\chi\leq1$ which vanishes near zero and eventually
equals one, we solve
\[
 \frac{\mathrm{d}s}{\mathrm{d}\rho}=\alpha\chi(\rho)(a_{\rm maj}(\rho)-s),\qquad s(0)=S.
\]
Set $A(\rho)=\alpha\int_0^\rho\chi(t)\,\mathrm{d}t$.
Variation of constants gives
\begin{align}
 s(\rho)
 &=Se^{-A(\rho)}+
       \alpha\int_0^\rho e^{-(A(\rho)-A(t))}
                          \chi(t)a_{\rm maj}(t)\,\mathrm{d}t,\notag\\
 a_{\rm maj}(\rho)
 &\le a_{\rm maj}(\rho)e^{-A(\rho)}
       +\alpha\int_0^\rho e^{-(A(\rho)-A(t))}
                           \chi(t)a_{\rm maj}(t)\,\mathrm{d}t
 \le s(\rho),\notag\\
 -\alpha s\le \frac{\mathrm{d}s}{\mathrm{d}\rho}&=\alpha\chi(a_{\rm maj}-s)\le0,
 \qquad \left|\frac{\mathrm{d}s}{\mathrm{d}c}\right|=\left|\frac{\mathrm{d}s}{\mathrm{d}\rho}\right|\mu(c)\le\alpha s\mu(c).
\end{align}
The second line uses monotonicity of $a_{\rm maj}$ and
$S\ge a_{\rm maj}(0)$. Since $\chi=1$ eventually and
$a_{\rm maj}\to0$, a positive limit of $s$ would give
$\frac{\mathrm{d}s}{\mathrm{d}\rho}\le-\alpha\lim s/2$ at late $\rho$, a contradiction.
Thus $s\to0$.
We extend $s$ constantly below $C_0$.
Set $\widehat\Phi(x):=\theta_{-s(f_1(x))}(P(x))$. Its exact differential is
\[
 d\widehat\Phi=d\theta_{-s}
       \bigl(dP-X_0(P(x))\otimes ds\bigr).
\]
On the taper region the absolute two-plane trace of its variable-time
cross and quadratic terms is at most $C\left|\frac{\mathrm{d} s}{\mathrm{d}c}\right|+C\left|\frac{\mathrm{d} s}{\mathrm{d}c}\right|^2$, because
$|df_1|,|X_0|\leq1$, $k_s\leq g_0$, and $dP$ is uniformly bounded
there. The contraction gain in \eqref{raw:twotrace} is
$c_Ss\mu(c)$, whereas the raw error is at most $2E(c)\mu(c)$ and
\[
 \frac{E(c)}{s(c)}\leq\sqrt{E(c)}\longrightarrow0.
\]
For every source orthonormal two-frame, we therefore have
\begin{align*}
 \sum_{i=1}^2\widehat\Phi^*g_0(e_i,e_i)
 &\le2+2E(c)\mu(c)-c_Ss(c)\mu(c)
       +C\left|\frac{\mathrm{d}s}{\mathrm{d}c}\right|
       +C\left|\frac{\mathrm{d}s}{\mathrm{d}c}\right|^2\\
 &\le2+s(c)\mu(c)
       \left[2\sqrt{E(c)}-c_S+C\alpha+C\alpha^2S\mu(c)\right]
 \le2.
\end{align*}
Here we first choose $\alpha$ with $C\alpha<c_S/4$, then choose $C_0$
so that $2\sqrt{E(c)}+C\alpha^2S\mu(c)<c_S/2$ for $c\ge C_0$;
$S,c_S$ have already been fixed. Its maximum is the sum
of the largest two squared singular values.

The homotopy $\theta_{-t s(f_1)}\circ P$, $0\leq t\leq1$, is uniformly
proper: its target potential is at least $f_1-C-S$ outside a compact
set. Hence $\widehat\Phi$ is proper and has the same nonzero degree as $P$. Moreover,
\[
 0\leq f_0(P(x))-f_0(\widehat\Phi(x))
     \leq s(f_1(x))\longrightarrow0,
\]
so its limiting potential displacement is still $\beta$.
Equivariance follows because the target gradient flow commutes with
potential-preserving isometries and its time depends only on $f_1$.
\end{proof}

Combining the inward modification with the limiting isometry gives a rigidity criterion in terms of the metric error at infinity.

\begin{thm}\label{raw:theorem}
Let $(M_j^n,g_j,f_j,p_j)$, $j=0,1$, be complete connected simply
connected gradient steady Ricci solitons of dimension $n\geq3$, with
\[
 \Ric_{g_j}=\nabla^2 f_j,
 \qquad \mathrm R_{g_j}+|\nabla f_j|^2=1.
\]
Assume that both metrics have strictly positive sectional curvature,
that $f_j\geq0$ is proper with unique zero $p_j$, and that
$\sup_{M_j}|\nabla^m\Rm_{g_j}|<\infty$ for $0\leq m\leq10$.
Set $\mu(c):=((1+c)\log(2+c))^{-1}$. Suppose the two smallest Ricci
eigenvalues of each metric satisfy
\[
 \kappa_{j,1}+\kappa_{j,2}\geq b_j\mu(f_j)
\]
outside a compact set, for some $b_j>0$.
If a smooth diffeomorphism $P:M_1\to M_0$ satisfies, uniformly at infinity,
\[
 |P^*g_0-g_1|_{g_1}=o(\mu(f_1)),\qquad
 f_0\circ P-f_1\longrightarrow\beta\in\mathbb R,
\]
then $\beta=0$ and there is an isometry $I:(M_1,g_1)\to(M_0,g_0)$ with
$f_0\circ I=f_1$ and $I(p_1)=p_0$.
\end{thm}
\begin{proof}
We write $X_j:=\nabla f_j$ and $L_j:=\Delta_{g_j}+\nabla_{X_j}$. The
soliton and Hamilton identities give
\begin{equation}\label{raw:potential-identities}
 |X_j|^2=1-\mathrm R_{g_j}\le1,
 \qquad L_jf_j=\Delta_{g_j}f_j+|X_j|^2
             =\mathrm R_{g_j}+|X_j|^2=1.
\end{equation}
Thus the flows $\theta_{j,t}$ of $X_j$ exist for every $t\in\mathbb R$.

We first let $\Phi_0:M_1\to M_0$ be a smooth proper map of nonzero degree
whose squared differential singular values satisfy
$\lambda_1+\lambda_2\le2$. We consider
\begin{equation}\label{raw:forced}
 \partial_t\Phi=\tau_{g_1,g_0}(\Phi)+\mathrm{d}\Phi(X_1)-X_0\circ\Phi.
\end{equation}
Set
\[
 g_j(t):=\theta_{j,-t}^*g_j,
 \qquad \chi_t:=\theta_{0,t}\circ\Phi_t\circ\theta_{1,-t}.
\]
The conjugacy calculation \eqref{raw:canonical-metrics}--\eqref{raw:conjugacy}
applies with the same choice of $g_j(t)$ and $\chi_t$.
Here $\theta_{j,-t}:(M_j,g_j(t))\to(M_j,g_j)$ is an isometry.
Consequently the singular values of $\mathrm{d}\chi_t$, computed with
$g_1(t),g_0(t)$, equal those of $\mathrm{d}\Phi_t$.

We apply the complete noncompact existence result \cite[Lemma~A.23]{BK}. It applies to smooth Lipschitz initial maps on complete manifolds with uniform curvature and metric time-derivative bounds through order ten. For $0\le m\le10$, canonical pullback
and \eqref{raw:canonical-metrics} give
\begin{align}
 \sup_{M_j}|\nabla_{g_j(t)}^m\Rm_{g_j(t)}|_{g_j(t)}
 &=\sup_{M_j}|\nabla_{g_j}^m\Rm_{g_j}|_{g_j},\notag\\
 \sup_{M_j}|\nabla_{g_j(t)}^m\partial_tg_j(t)|_{g_j(t)}
 &=2\sup_{M_j}|\nabla_{g_j}^m\Ric_{g_j}|_{g_j}
 \le C_n\sup_{M_j}|\nabla_{g_j}^m\Rm_{g_j}|_{g_j}.
 \label{raw:uniform-geometry}
\end{align}
The bounds in \eqref{raw:uniform-geometry} are independent of $t$ and of the restart time.
The initial differential satisfies
\[
 |\mathrm{d}\chi_0|_{\rm op}^2
 =|\mathrm{d}\Phi_0|_{\rm op}^2
 =\lambda_1\le\lambda_1+\lambda_2\le2.
\]
Thus \cite[Lemma~A.23]{BK} supplies a short-time solution, with existence
time and Lipschitz bound depending only on \eqref{raw:uniform-geometry}
and the initial Lipschitz constant.

We apply the cone-preservation argument in the proof of
Lemma~\ref{lem:reflection-comparison-flow} to
$S=g_1-\Phi_t^*g_0$. Its evolution is
\eqref{eq:reflection-cone-evolution}, and its perturbation at infinity
uses only properness of $f_1$ and \eqref{raw:potential-identities}.
It follows that, throughout the existence interval,
\begin{equation}\label{raw:uniform-contraction}
 \lambda_1(\mathrm{d}\Phi_t)+\lambda_2(\mathrm{d}\Phi_t)\le2,
 \qquad |\mathrm{d}\chi_t|_{\rm op}^2
       =|\mathrm{d}\Phi_t|_{\rm op}^2\le2.
\end{equation}
Equations~\eqref{raw:uniform-geometry} and
\eqref{raw:uniform-contraction} allow us to apply
\cite[Lemma~A.23]{BK} with the same positive existence time $\delta$
at every restart. We restart at $t_k=k\delta/2$. The solutions join
smoothly: their spatial data agree at the joining time, and
\eqref{raw:forced}, differentiated successively, determines all time
derivatives there. Since
\[
 \bigcup_{k\ge0}[t_k,t_k+\delta)=[0,\infty),
\]
we obtain a global smooth solution of \eqref{raw:forced} satisfying
\eqref{raw:uniform-contraction}.

If $v_0:=f_0\circ\Phi_0-f_1$ is bounded and tends uniformly to $\beta$
at infinity, Lemma~\ref{lem:terminal-comparison-rigidity} now applies.
Indeed, completeness, positive sectional curvature, proper normalized
potentials, and the nonzero degree are assumed, while
\eqref{raw:uniform-contraction} gives its differential hypothesis.
Simple connectivity implies orientability. Hence
\begin{equation}\label{raw:one-sided-rigidity}
 \beta\le0;\qquad
 \beta=0\ \Longrightarrow\
 I^*g_0=g_1,\quad f_0\circ I=f_1,\quad I(p_1)=p_0.
\end{equation}
For the second implication, the local isometry supplied by
Lemma~\ref{lem:terminal-comparison-rigidity} is a covering and the target
is simply connected.

We apply Lemma~\ref{lem:inward-modification} to the given diffeomorphism
$P$. Its modified map is proper of the same nonzero degree, satisfies
the two-contraction inequality, and has limiting potential displacement
$\beta$. Equation~\eqref{raw:one-sided-rigidity} gives $\beta\le0$.

Set $Q:=P^{-1}$ and $h:=P^*g_0-g_1$. At $y=P(x)$,
\begin{align}
 P^*(Q^*g_1-g_0)&=-h,\notag\\
 |Q^*g_1-g_0|_{g_0}(P(x))
 &=|h|_{P^*g_0}(x)
 \le C|h|_{g_1}(x)=o(\mu(f_1(x))),\notag\\
 (f_1\circ Q-f_0)(P(x))
 &=-(f_0\circ P-f_1)(x)\longrightarrow-\beta,\notag\\
 \frac{\mu(f_0(P(x)))}{\mu(f_1(x))}
 &=\frac{(1+f_1(x))\log(2+f_1(x))}
         {(1+f_0(P(x)))\log(2+f_0(P(x)))}
   \longrightarrow1.\label{raw:inverse-comparison}
\end{align}
The norm inequality uses $P^*g_0=g_1+o(1)$; the last limit uses
$f_0(P(x))-f_1(x)\to\beta$ and properness of $f_1$.
Since $P$ is a diffeomorphism, \eqref{raw:inverse-comparison} gives
\[
 |Q^*g_1-g_0|_{g_0}=o(\mu(f_0)),
 \qquad f_1\circ Q-f_0\longrightarrow-\beta.
\]
We therefore apply Lemma~\ref{lem:inward-modification} and
\eqref{raw:one-sided-rigidity} with source and target reversed to obtain
$-\beta\le0$. Thus
\[
 0\le\beta\le0,\qquad \beta=0.
\]
The zero-displacement conclusion of \eqref{raw:one-sided-rigidity},
applied to the forward modified map, proves the theorem.
\end{proof}

We extend the comparison across the compact core while preserving the
properties required by the comparison flow.

\begin{lem}
\label{lem:reflection-end-extension}
Let $(M^4,g)$ be complete, let $f\ge0$ be proper with
$\Hess f>0$ and $f^{-1}(0)=\{p\}$, and suppose an isometric
$O(3)$ action preserves $f$ and has the standard equivariant
model $\mathbb R\oplus\mathbb R^3$. We fix $c_0>0$. Every smooth $O(3)$-equivariant,
$f$-preserving diffeomorphism
$\sigma:\{f>c_0\}\to\{f>c_0\}$ exchanging the two axis ends extends,
after possibly composing it with the central angular inversion,
to a smooth equivariant, potential-preserving diffeomorphism of
$M$. The extension agrees with $\sigma$ or $\iota\circ\sigma$ on
$\{f>c_1\}$ for some $c_1>c_0$, where $\iota$ is the central
angular inversion.
\end{lem}
\begin{proof}
We construct coordinates which are smooth both at the two poles
of each level and at $p$. In equivariant exponential coordinates
$x$ at $p$, Taylor's formula gives
\[
 f(x)=x^{\mathsf T}B(x)x,\qquad
 B(x)=\int_0^1(1-t)\partial^2f(tx)\,\mathrm{d}t.
\]
Here $B(0)=\frac12\Hess_g f(p)>0$, so $B$ is positive definite
on a small invariant neighborhood. The positive square root is
equivariant, and $y=B(x)^{1/2}x$ is an equivariant local
diffeomorphism with $f=|y|^2$. We write $y=(s,u)\in
\mathbb R\oplus\mathbb R^3$, with the group acting on $u$.
Properness and uniqueness of the zero ensure that a sufficiently
small whole sublevel lies in this chart.

Near $p$ on the punctured chart use the vector field
$V=y/(2|y|^2)$, which satisfies $Vf=1$. Outside a slightly larger
sublevel use $V=\nabla f/|\nabla f|^2$. A cutoff depending only
on $f$ interpolates these fields and retains $Vf=1$.
There are no other critical points: strict positivity of
$\Hess f$ along minimizing geodesics rules them out.
Properness makes the flow exist across every compact interval
of positive potential values. It gives a global equivariant
trivialization by $c=f>0$ and a small round three-sphere. We denote
its latitude and angular coordinates by $(\theta,\omega)$,
$0\le\theta\le\pi$, $\omega\in S^2$. In the small sublevel
they are precisely
\[
 s=\sqrt c\cos\theta,\qquad u=\sqrt c\sin\theta\,\omega.
\]
Thus $(c,\theta,\omega)\mapsto(c,\pi-\theta,\omega)$ is a
global smooth reference flip, equal to $(s,u)\mapsto(-s,u)$
near $p$.

On each principal orbit an equivariant map sends $\omega$ to
$\omega$ or $-\omega$: these are the only fixed points of its
$O(2)$ stabilizer on the target sphere. The sign is constant
on the connected principal region. Compose with the central
angular inversion if needed. The given map then has the form
$(c,\theta,\omega)\mapsto(c,\psi(c,\theta),\omega)$, where
$\psi(c,0)=\pi$, $\psi(c,\pi)=0$, and $\partial_\theta\psi<0$.
Across a fixed compact potential slab, interpolate its meridian
function with the reference flip by
\[
 \psi_{\mathrm{ext}}=(1-\beta(c))(\pi-\theta)
                              +\beta(c)\psi(c,\theta),
\]
where $\beta$ is zero below that slab and one above it.
Indeed,
\[
 \partial_\theta\psi_{\mathrm{ext}}
 =-(1-\beta(c))+\beta(c)\partial_\theta\psi<0.
\] At a pole, we use latitude
distance from the respective pole as the source and target radial
variables $r$ and $r'$. The
adjusted map has $r'=r\,a(c,r^2)$ with $a>0$ smooth, by
equivariance and smoothness. The interpolation replaces $a$
by $1-\beta+\beta a$, still smooth and positive. It is therefore
smooth and locally invertible at both poles as well as in the
principal region. Near $p$ it is the reference linear flip.
This gives a global diffeomorphism; it is proper because it
preserves the proper function $f$. If $A$ is the central angular inversion, then
$(A\circ\sigma)^*g=\sigma^*A^*g=\sigma^*g$.
\end{proof}

We apply the rigidity criterion to the extended end exchange to obtain an isometric reflection.

\begin{prop}
\label{prop:terminal-reflection}
Let $(M^4,g,f,p)$ be complete and simply connected, with positive
sectional curvature and $\kappa$-noncollapsed canonical flow on all scales, and
\[
 \Ric=\Hess f,\qquad \mathrm R+|\nabla f|^2=1,\qquad
 f\ge0,\qquad f^{-1}(0)=\{p\},
\]
and $f$ is proper.
Suppose an effective potential-preserving isometric $O(3)$ action
has equivariant model $\mathbb R\oplus\mathbb R^3$, with fixed
axis $\mathcal A$ and ends $\mathcal A_\pm$.
Let $\sigma:\{f>c_0\}\to\{f>c_0\}$ be a smooth equivariant
$f$-preserving diffeomorphism exchanging these ends. We put
$\mu(c):=[(1+c)\log(2+c)]^{-1}$, and let
$\kappa_1\le\kappa_2$ be the two smallest Ricci eigenvalues.
We assume that, for some $b>0$, on a sufficiently late superlevel,
\begin{equation}\label{eq:reflection-raw-hypotheses}
 \kappa_1+\kappa_2\ge b\mu(f),\qquad
 |\sigma^*g-g|_g=o(\mu(f))
\end{equation}
uniformly as $f\to\infty$.
Then $(M,g,f)$ admits an effective isometric
$\mathbb Z_2\times O(3)$ action extending the given action.
\end{prop}

\begin{proof}
We apply Lemma~\ref{lem:reflection-end-extension} and continue to denote
the global extension by $\sigma$. It satisfies the same raw
estimate on a later superlevel.
Set $g_1:=\sigma^*g$, $g_0:=g$, with common potential $f$.
The identity map $P:(M,g_1)\to(M,g_0)$ satisfies the hypotheses of
Lemma~\ref{lem:inward-modification}: the metrics are equivalent on
the end, their difference is $o(\mu(f))$, and the potential
displacement is zero. The lemma gives an equivariant proper map
$\Phi_0(x)=\theta_{0,-s(f(x))}(x)$ of degree one satisfying the
two-contraction condition and
\[
 -s(f(x))\le f(\Phi_0(x))-f(x)\le0,\qquad s(c)\longrightarrow0.
\]
It preserves each axis component, since an inward gradient trajectory
cannot cross its critical point in finite time.

Nonnegative sectional curvature gives $|\Rm|\le C_4\mathrm R\le C_4$
by the normalization. This bound and Shi's estimates give bounded
curvature derivatives of every fixed order. Noncollapsing at one
uniform bounded-curvature scale and the injectivity estimate
\cite{CGT} give a positive global injectivity radius. These
properties also hold for $g_1$, which is isometric to $g_0$.
Lemma~\ref{lem:reflection-comparison-flow} therefore constructs
the global equivariant two-contracting flow from $\Phi_0$.
Lemma~\ref{lem:terminal-comparison-rigidity} gives a
potential-preserving equivariant isometry
$\Phi_\infty:(M,\sigma^*g)\to(M,g)$.
Properness of $f$ and the standard action
imply $f\to\infty$ along each end of $\mathcal A$. We choose
$x\in\mathcal A_+$ with $f(x)>-m$, where
$m=\inf(f\circ\Phi_0-f)$. By
\eqref{eq:terminal-potential-lower}, we obtain
\[
 f(\Phi_t(x))\ge f(x)+m>0.
\]
Equivariance places $\Phi_t(x)$ on the axis. Its continuous path
therefore never crosses $p$, and its initial label is positive.
The same strict bound holds in the limit. Since $\Phi_\infty$
is an equivariant isometry fixing $p$, this one positive-axis
point shows that it preserves both axis components.

The self-isometry $I=\sigma\circ\Phi_\infty^{-1}$ now exchanges
the axis components, fixes $p$, preserves $f$, and commutes with
$O(3)$. Its differential at $p$ is $-1$ on the axis and
$\varepsilon\,\mathrm{Id}$ on the standard normal three-space,
where $\varepsilon\in\{1,-1\}$. Indeed, these are the orthogonal
maps on the two summands which commute with the standard $O(3)$
representation. If necessary compose $I$ with the central angular
inversion to obtain $\mathscr I$ with
\[
 \mathrm{d}\mathscr I_p=\operatorname{diag}(-1,\mathrm{Id}_{\mathbb R^3}).
\]
An isometry of a connected complete manifold is determined by its
value and differential at one point, as follows by applying the
exponential map to every geodesic from that point. Hence
\[
 \mathscr I^2(p)=p,\qquad
 \mathrm{d}(\mathscr I^2)_p
 =\operatorname{diag}(-1,\Id)^2=\Id,
 \qquad \mathscr I^2=\Id.
\] The involution $\mathscr I$ is not in the angular group,
which fixes the axis pointwise. Since it commutes with that group,
the resulting product action is effective.
\end{proof}

\begin{proof}[Completion of Theorem~\ref{thm:symmetry}]
The four-dimensional Bryant soliton has the required product action
as a subgroup of its full rotation group. In the other branch, we
combine the angular action with the axial involution. \cite[Proposition~7.6]{FangO3}
identifies $M$ equivariantly with $\mathbb R\oplus\mathbb R^3$; in
particular $M$ is simply connected. \cite[Proposition~7.26]{FangO3}
gives the unique critical point and proper potential. We normalize its
minimum to zero. Lemma~\ref{reflgeom:ricci} proves the two-Ricci lower
bound, and Proposition~\ref{reflsharp:exchange} constructs one smooth,
potential-preserving equivariant map exchanging the ends with full-metric
error $o((f\log f)^{-1})$, as required by
\eqref{eq:reflection-raw-hypotheses}. Proposition~\ref{prop:terminal-reflection}
therefore gives an axial isometric involution commuting with $O(3)$.
It fixes the critical point and reverses the two components of the
axis. At $p$ its differential is $\operatorname{diag}(-1,\Id_{\mathbb R^3})$.
The combined tangent action satisfies
\[
 \mathrm{d}(\mathscr I^\varepsilon\circ A)_p
 =\operatorname{diag}((-1)^\varepsilon,A)=\Id
 \quad\Longrightarrow\quad\varepsilon=0,\quad A=\Id,
 \qquad \varepsilon\in\{0,1\},
\]
so the additional $\mathbb Z_2$ factor acts effectively. Equivariant Morse coordinates at $p$, followed by the flow
of $\nabla f/|\nabla f|^2$ on the regular levels, identify the full
product action with its tangent representation
$(\varepsilon,A)\cdot(z,x)=((-1)^\varepsilon z,Ax)$ on
$\mathbb R\oplus\mathbb R^3$.
\end{proof}

\part{Uniqueness of steady solitons}\label{part:uniqueness}

\section{The critical Ricci endpoint and analytic rigidity}\label{sec:endpoint}
In this
section, the soliton convention is
\begin{equation}\label{end:eq:soliton}
 \Ric_g=\Hess_g f.
\end{equation}
We prove the following endpoint theorem. The axial reflection supplied
by \cref{thm:symmetry} is used in the equality case to control the
coefficients of a radially lifted equation for the divided Weyl scalar.

\begin{thm}\label{end:thm:main}
Let $(M^4,g,f)$ be a complete connected nonflat gradient steady Ricci soliton
satisfying \eqref{end:eq:soliton}. Assume that its curvature operator is
nonnegative, its canonical flow is $\kappa$-noncollapsed on all scales,
and $O(3)$ acts effectively and isometrically with connected principal
orbits diffeomorphic to $S^2$.
Suppose that $p$ is a critical point of $f$ on a one-dimensional component
of the common $O(3)$ fixed-point set. We additionally assume an axial
$\mathbb Z_2$-symmetry generated by an isometric involution $\mathscr I$
which commutes with $O(3)$ and satisfies
\begin{equation}\label{end:eq:reflection-hypothesis}
\begin{aligned}
 \mathscr I(p)&=p,\\
 \mathrm{d}\mathscr I_p|_{T_p\Fix(O(3))}&=-\Id,\\
 \mathrm{d}\mathscr I_p|_{(T_p\Fix(O(3)))^\perp}&=\Id.
\end{aligned}
\end{equation}
We normalize
\begin{equation}\label{end:eq:normalization}
f(p)=0,\qquad \mathrm R+|\nabla f|^2=1.
\end{equation}
For a unit tangent vector $v$ to the fixed component at $p$, we put
$\eta:=\Ric_g(v,v)$. Then
\[
0\leq\eta\leq\frac14.
\]
Moreover, $\eta=\tfrac14$ if and only if $(M,g,f,p)$ is isometric,
with its normalized potential and marked point, to the four-dimensional
Bryant steady soliton based at its tip.
\end{thm}

\subsection{Critical-point geometry and the Weyl sign}
We first express the curvature at the fixed point in terms of its axial Ricci eigenvalue.

\begin{lem}\label[lem]{end:lem:axisric}
At the point $p$ in \cref{end:thm:main}, the isotropy representation is
$\R^3_{\mathrm{std}}\oplus\R_{\mathrm{triv}}$. There are numbers $k,k_{\mathrm{nor}}\geq0$
such that axial-normal sectional curvatures equal $k$, normal-normal
sectional curvatures equal $k_{\mathrm{nor}}$, and
\begin{equation}\label{end:eq:tipcurvature}
k=\frac\eta3,\qquad k_{\mathrm{nor}}=\frac{1-2\eta}{6},\qquad
\Ric|_{v^\perp}=\frac{1-\eta}{3}\,g|_{v^\perp}.
\end{equation}
Consequently $0\leq\eta\leq\tfrac12$, and $\eta>0$ implies $\Ric(p)>0$.
\end{lem}

\begin{proof}
An isometry fixing a point and acting trivially on its tangent space is
identically the identity. Thus the isotropy representation at $p$ is
faithful. Its fixed subspace has dimension one. The only nontrivial
real representation of $SO(3)$ of dimension at most four is its standard
three-dimensional representation, up to addition of trivial factors.
The tangent representation is consequently standard plus a line on
restriction to $SO(3)$. The line is fixed by all of $O(3)$ by hypothesis.
Of the two extensions on the three-space, the determinant twist would
make $-I\in O(3)$ act trivially on all of $T_pM$, contradicting
faithfulness. Hence the representation is the stated one.

The two summands of $\Lambda^2T_pM$ are the axial-normal and normal-normal
three-spaces. They are inequivalent irreducible $O(3)$-representations,
so the curvature operator is scalar on each and has no off-diagonal
block. We denote these scalars by $k$ and $k_{\mathrm{nor}}$. The Ricci contractions give
\[
 \eta=3k,\qquad 1=\mathrm R(p)=6(k+k_{\mathrm{nor}}),\qquad
 k=\frac\eta3,\quad k_{\mathrm{nor}}=\frac{1-2\eta}{6},\quad
 k+2k_{\mathrm{nor}}=\frac{1-\eta}{3},
\]
which proves \eqref{end:eq:tipcurvature}.
\end{proof}

We use positivity of the axial eigenvalue to describe the action on the regular potential levels.

\begin{lem}\label[lem]{end:lem:globalaction}
Under the assumptions of \cref{end:thm:main}, suppose $\eta>0$.
Then $\Ric>0$ everywhere, $f$ is invariant under
$\mathbb Z_2\times O(3)$ and proper, and $p$ is its unique critical point.
There is a smooth $(\mathbb Z_2\times O(3))$-equivariant diffeomorphism
\[
 \R^3\oplus\R\longrightarrow M,\qquad
 (\varepsilon,A)\cdot(x,z)=(Ax,\varepsilon z),\quad\varepsilon\in\{1,-1\}.
\]
In particular, $M$ is simply connected. The $O(3)$ fixed set is a
proper, complete, totally geodesic axis, and each $O(3)$ orbit off
this axis is a principal $S^2$. The fixed set of a rotation circle
$SO(2)\subset SO(3)$ is diffeomorphic to $\R^2$.
\end{lem}

\begin{proof}
Lemma~\ref{end:lem:axisric} gives $\Ric(p)>0$. The constant-rank theorem
\cite[Theorem 3.1]{DH} therefore gives $\Ric>0$ on $M$.
For each isometry $B$ in the given product action,
\[
 \Hess(f\circ B-f)=B^*\Ric-\Ric=0.
\]
Its gradient is parallel and lies in the Ricci kernel, hence vanishes.
Since $B(p)=p$, we obtain $f\circ B=f$.
Now $\Hess f=\Ric>0$ and $\nabla f(p)=0$, so
\cite[Lemma 7.25]{FangO3} gives properness and uniqueness of the
critical point.

The equivariant Morse lemma at $p$ gives a radial field with $Vf=1$
on a punctured neighborhood. An invariant interpolation with
$\nabla f/|\nabla f|^2$ retains $Vf=1$ on $M\setminus\{p\}$.
Properness lets its flow extend the Morse coordinates across every
compact regular potential band, giving a global equivariant
diffeomorphism $T_pM\to M$.
Lemma~\ref{end:lem:axisric} and \eqref{end:eq:reflection-hypothesis}
identify its tangent action with $(\varepsilon,A)\cdot(x,z)=(Ax,\varepsilon z)$.
Thus $M\cong\R^4$, the $O(3)$ fixed set is one proper axis, every
other $O(3)$ orbit is a principal $S^2$, and the fixed set of a standard
rotation circle is $\R\oplus\R\cong\R^2$. The axis is closed and
totally geodesic as a fixed locus of isometries, hence complete.
\end{proof}

On the principal region the standard action gives the warped-product
form
\begin{equation}
g=h+u^2g_{S^2},\qquad u>0.
\end{equation}
Here $h$ is a metric on the open half-plane orbit space and $g_{S^2}$
has sectional curvature one.
Set
\begin{equation}\label{end:eq:weyl-scalars}
\begin{gathered}
K:=K_h,\qquad H_u:=-u^{-1}\Hess_hu,\qquad
K_{\mathrm{orb}}:=\frac{1-|\nabla u|_h^2}{u^2},\qquad t:=\tr_hH_u,\\
X:=\nabla^hf,\qquad \omega_u:=\nabla^h\log u,\qquad
S:=H_u-Kh,\qquad \mathsf{W}:=K+K_{\mathrm{orb}}-t,\\
J:=u^3\mathsf{W},\qquad V:=u^2\mathsf{W}.
\end{gathered}
\end{equation}
Let $\mathrm{Weyl}_g$ denote the ambient Weyl tensor. In an adapted
orthonormal frame, with horizontal indices $a,b\in\{0,1\}$ and
orbital indices $i,j\in\{2,3\}$, its independent components are
\begin{equation}\label{end:eq:weyl-components}
\begin{aligned}
 (\mathrm{Weyl}_g)_{0101}&=(\mathrm{Weyl}_g)_{2323}=\mathsf{W}/3,\\
 (\mathrm{Weyl}_g)_{aibj}&=-\tfrac16\mathsf{W}\delta_{ab}\delta_{ij}.
\end{aligned}
\end{equation}
All remaining components follow by curvature symmetries or vanish.
Thus $\mathsf{W}=0$ is equivalent to $\mathrm{Weyl}_g=0$.

The warped-product curvature formulas give the blocks
$K$, $H_u\otimes I_{\R^2}$, and $K_{\mathrm{orb}}$ of the curvature operator. Thus we have
\begin{equation}\label{end:eq:curvature}
K\geq0,\qquad H_u\geq0,\qquad K_{\mathrm{orb}}\geq0,\qquad
|\nabla u|\leq1,\qquad \mathrm R=2K+4t+2K_{\mathrm{orb}}.
\end{equation}
Tracing these blocks and computing the Hessian of an invariant function
yields the soliton equations
\begin{equation}\label{end:eq:quotient}
\Hess_h f=Kh+2H_u,\qquad
u\Delta_hu+|\nabla u|^2+u\langle X,\nabla u\rangle=1.
\end{equation}
In particular, if $r=\langle X,\omega_u\rangle$, then
\begin{equation}\label{end:eq:r}
r=K_{\mathrm{orb}}+t,\qquad \Delta_hu+\langle X,\nabla u\rangle=K_{\mathrm{orb}}u.
\end{equation}

On the orbit space, the soliton equations give a scalar equation for the weighted Weyl curvature.

\begin{lem}\label[lem]{end:lem:weighted}
The following identities hold:
\begin{align}
\mathrm{d}J&=u^3S(X,\cdot),\label{end:eq:flux}\\
\bigl(\Delta_h+\langle X-4\omega_u,\nabla\cdot\rangle\bigr)J
&=(K_{\mathrm{orb}}+2K)J-4u^3\det_hS,\label{end:eq:J}\\
\bigl(\Delta_h+\langle X-2\omega_u,\nabla\cdot\rangle\bigr)V
&=(2K+4|\omega_u|^2)V-4u^2\det_hS.\label{end:eq:V}
\end{align}
If the curvature operator is nonnegative, $V$ has no negative interior
local minimum.
\end{lem}

\begin{proof}
Set $\mathsf T:=K_{\mathrm{orb}}h-H_u$ and $\tau:=\tr_hS=t-2K$. Differentiating the definition
of $K_{\mathrm{orb}}$ and commuting derivatives of $u$ on the quotient surface gives
\begin{align}
\mathrm{d}K_{\mathrm{orb}}&=-2\mathsf T(\omega_u,\cdot),\label{end:eq:dC}\\
\nabla_i(H_u)_{jk}-\nabla_j(H_u)_{ik}
&=-(\omega_u)_iS_{jk}+(\omega_u)_jS_{ik}.\label{end:eq:codazzi}
\end{align}
Commuting derivatives in the first equation of \eqref{end:eq:quotient},
and then using \eqref{end:eq:codazzi}, gives
\begin{equation}\label{end:eq:dK}
\mathrm{d}K+KX^\flat=2(\tau h-S)(\omega_u,\cdot).
\end{equation}
Consequently
\[
\mathrm{d}(K+K_{\mathrm{orb}})=-KX^\flat-2\mathsf{W}\omega_u^\flat.
\]
Also, $\nabla \omega_u=-H_u-\omega_u\otimes \omega_u$ and
$\nabla X=Kh+2H_u$, so differentiation of $r=\langle X,\omega_u\rangle$ gives
\[
\mathrm{d}r=(K-r)\omega_u^\flat+2H_u(\omega_u,\cdot)-H_u(X,\cdot).
\]
Subtracting \eqref{end:eq:dC} and using $r=K_{\mathrm{orb}}+t$ yields
\begin{equation}\label{end:eq:dt}
\mathrm{d}t=\mathsf{W}\omega_u^\flat-H_u(X,\cdot).
\end{equation}
It follows that $\mathrm{d}\mathsf{W}=S(X,\cdot)-3\mathsf{W}\omega_u^\flat$, which proves
\eqref{end:eq:flux}.

Contracting \eqref{end:eq:codazzi} and combining it with
\eqref{end:eq:dK} and \eqref{end:eq:dt} gives
\[
\operatorname{div}_h S=-\mathsf T(\omega_u,\cdot)+2\mathsf{W}\omega_u^\flat-S(X,\cdot).
\]
We take the divergence of \eqref{end:eq:flux}. With $d=K_{\mathrm{orb}}-K$ one obtains
\begin{align*}
u^{-3}\bigl(\Delta_h+\langle X-4\omega_u,\nabla\cdot\rangle\bigr)J
&=(2\mathsf{W}-d)r+3K\tau+2\tr_h(S^2)\\
&=(K_{\mathrm{orb}}+2K)\mathsf{W}-4\det_hS.
\end{align*}
For the last equality use $\tau=d-\mathsf{W}$, $r=3K+2d-\mathsf{W}$ and the
two-dimensional identity $\tr(S^2)=\tau^2-2\det S$.
This proves \eqref{end:eq:J}; the product rule applied to $J=uV$ and
\eqref{end:eq:r} gives \eqref{end:eq:V}.

Suppose $V$ has a negative interior local minimum. At that point
$\mathsf{W}<0$ and, by \eqref{end:eq:flux}, we obtain
\begin{equation}\label{end:eq:minimumflux}
S(X,\cdot)=\mathsf{W}\omega_u^\flat.
\end{equation}
Since $t>K+K_{\mathrm{orb}}$, we have $r=K_{\mathrm{orb}}+t>K+2K_{\mathrm{orb}}\geq0$.
In particular, $q^2=|X|^2>0$. The two-dimensional determinant identity
\[
q^2\det S=\tau S(X,X)-|S(X,\cdot)|^2
\]
therefore implies
\[
\det S=\frac{\mathsf{W}}{q^2}\bigl(\tau r-\mathsf{W}|\omega_u|^2\bigr).
\]
The right side of \eqref{end:eq:V} is $BV$, where
\[
B=2K+4\left(1+\frac{\mathsf{W}}{q^2}\right)|\omega_u|^2-\frac{4\tau r}{q^2}.
\]
Nonnegativity of $H_u$ and \eqref{end:eq:minimumflux} give
\begin{equation}\label{detail:minimum-coefficient-sign}
 0\le H_u(X,X)=Kq^2+\mathsf{W}r,
 \qquad K>0,\qquad
 q^2\ge\frac{(-\mathsf{W})r}{K}>-\mathsf{W}.
\end{equation}
Here $r>K+2K_{\mathrm{orb}}\ge K$ and $\mathsf{W}<0$; if $K=0$, \eqref{detail:minimum-coefficient-sign}
would give $\mathsf{W}r\ge0$, a contradiction. In particular
$1+\mathsf{W}/q^2>0$, so the Cauchy--Schwarz inequality gives
\begin{align}\label{detail:weighted-minimum-chain}
 B
 &=2K+4(1+\mathsf{W}/q^2)|\omega_u|^2-4\tau r/q^2\notag\\
 &\ge2K+\frac{4r}{q^2}\{(1+\mathsf{W}/q^2)r-\tau\}\notag\\
 &=2K+\frac{4r}{q^2}\left(K_{\mathrm{orb}}+2K+\frac{\mathsf{W}r}{q^2}\right)\notag\\
 &\ge2K+\frac{4r(K_{\mathrm{orb}}+K)}{q^2}>0.
\end{align}
The second line uses $r^2=\langle X,\omega_u\rangle^2\le q^2|\omega_u|^2$;
the fourth uses $\mathsf{W}r/q^2\ge-K$ from
\eqref{detail:minimum-coefficient-sign}.
At the minimum the left side of \eqref{end:eq:V} is nonnegative, whereas
$BV<0$, a contradiction. This excludes a negative interior minimum.
\end{proof}

Throughout this argument assume the hypotheses of \cref{end:thm:main} and
$\eta>0$. We have $\Ric>0$ and the standard global action by
\cref{end:lem:globalaction}. We use the following consequences of
\cite[Theorems 1.2, 1.3, 5.2 and Corollary 5.4]{CMZ}:
\begin{enumerate}[label=\textup{(\roman*)}]
\item The tangent flow at infinity is unique and is either
$S^3\times\R$ or $S^2\times\R^2$.
\item In the first case the soliton is the four-dimensional Bryant
soliton up to scaling.
\item In the second case, every sequence $x_i\to\infty$ has a subsequence
for which the scalar-rescaled pointed canonical flows converge smoothly
to either $\Bryn^3\times\R$ or the shrinking $S^2\times\R^2$.
\end{enumerate}
In the remainder of the section we assume
that the tangent flow is $S^2\times\R^2$.

For $b\in\R^3$, let $\mathsf K_b$ be the fundamental Killing field whose angular
part on the unit sphere is $b\times\omega$. The warped-product connection
gives
\begin{align}
|\mathsf K_b|^2&=u^2\bigl(|b|^2-\langle b,\omega\rangle^2\bigr),\label{end:eq:killing0}\\
|\nabla \mathsf K_b|^2
&=2|\nabla u|^2\bigl(|b|^2-\langle b,\omega\rangle^2\bigr)
 +2\langle b,\omega\rangle^2
\leq2|b|^2.\label{end:eq:killing1}
\end{align}
For a horizontal vector $Y$ and an unscaled angular lift
$\mathsf K_b$, we have $\nabla_Y\mathsf K_b=Y(\log u)\mathsf K_b$.
For a vertical unit vector $E=u^{-1}e$, the horizontal component of
$\nabla_E\mathsf K_b$ is $-\langle e,b\times\omega\rangle\nabla u$ and the
vertical component has the norm of $\nabla^{S^2}_e(b\times\omega)$.
Summing the squared norms gives \eqref{end:eq:killing1}.
The estimates extend across the axis by smoothness and remain valid,
with rescaled $u$, under a constant scaling of the metric.

We consider a smooth pointed limit of $(M,g_i,x_i)$, with $g_i=\mathrm R(x_i)g$.
A circle stabilizing $x_i$ has a generator $\mathsf K_i$ with $\mathsf K_i(x_i)=0$;
its derivative at $x_i$ is the weight-one rotation on the orbit plane
and zero on its orthogonal complement. The bound
\eqref{end:eq:killing1} implies uniform bounds for $\mathsf K_i$ on pointed balls.
The Killing-field identity $\nabla^2\mathsf K_i=\mathrm{Rm}*\mathsf K_i$ and smooth
curvature convergence give all higher derivative bounds on smaller
balls. After a diagonal subsequence the fields therefore converge
smoothly. Their flows converge uniformly for bounded flow times on
compact sets, since the fields have at most linear growth. The
$2\pi$-periodicity passes to the limit. This proves convergence of the
circle actions, including the group parameter, and preserves their
weight-one tangent representation at the basepoint.

For the full $SO(3)$-action the same reasoning applies whenever
\begin{equation}\label{end:eq:Ui}
U_i=\sqrt{\mathrm R(x_i)}\,u(x_i)
\end{equation}
is bounded. Indeed, $u_i=\sqrt{\mathrm R(x_i)}u$ is $1$-Lipschitz for $g_i$,
so \eqref{end:eq:killing0} bounds each of three fixed generators on every
pointed ball. Their limits retain the Lie brackets and the periodic
flows and hence integrate to an $SO(3)$-action. The linear growth bound
ensures completeness of the limiting fields. If $U_i\to L>0$, rotate
the orbit coordinates to put each $x_i$ at the same pole. Two generators
then have independent values of length $U_i$, so the limiting orbit
plane has dimension two and is the limit of the original orbit planes.
The horizontal planes converge as their orthogonal complements.

To control the curvature term in this equation at infinity, we estimate the scalar curvature in units of the orbit radius.

\begin{lem}\label{end:lem:orbit-radius-bound}
Under the standing assumptions $\eta>0$ and tangent flow $S^2\times\R^2$ at infinity, there is a constant $C$, independent of the soliton, such that
\begin{equation}
 \mathrm R u^2\le C\qquad\text{on }M.
\end{equation}
\end{lem}

\begin{proof}
The common asymptotic shrinker is $S^2\times\R^2$ by \cite[Corollary~5.4 and
Theorem~5.2]{CMZ}. Its entropy supplies the same lower entropy bound for every
canonical flow \cite[Theorems~1.1 and 1.4]{CMZEntropy}. Thus scalar-scale compactness and the curvature derivative estimates apply uniformly
\cite[Theorem~A.2 and Corollary~A.9]{CMZ}.

If the assertion fails, choose solitons $(M_i,g_i)$ and principal points $p_i$ with $\mathrm R_i(p_i)u_i(p_i)^2\to\infty$, where $\mathrm R_i$ denotes time-zero scalar curvature. Put $l_i=u_i(p_i)/2$ and
maximize $\mathrm{R}_i(y)(l_i-d(p_i,y))^2$ on the closed $l_i$-ball at time zero. At a maximum
$y_i$ put $r_i=l_i-d(p_i,y_i)$ and $Q_i=\mathrm{R}_i(y_i)$. By maximality and $|\nabla u_i|\le1$,
\begin{align}
 Q_i r_i^2&\ge \mathrm{R}_i(p_i)l_i^2
       =\tfrac14\mathrm{R}_i(p_i)u_i(p_i)^2\longrightarrow\infty,\notag\\
 u_i(y_i)&\ge u_i(p_i)-d(p_i,y_i)=l_i+r_i\ge r_i,\notag\\
 \sup_{B(y_i,r_i/2)}\mathrm{R}_i(\cdot,0)
 &\le \frac{Q_i r_i^2}{(r_i/2)^2}=4Q_i .\label{end:eq:selected-ball}
\end{align}
Time monotonicity of scalar curvature and \eqref{end:eq:selected-ball} give
\[
 \sup_{t\le0}\sup_{B_{g_i(0)}(y_i,r_i/2)}\mathrm{R}_{g_i(t)}\le4Q_i .
\]
Set $\widehat g_i(t)=Q_i g_i(t/Q_i)$. Since $\sqrt{Q_i}\,r_i\to\infty$,
scalar-scale compactness gives a subsequence converging smoothly in the
pointed Cheeger--Gromov sense on compact spacetime sets:
\[
 (M_i,\widehat g_i(t),y_i)\longrightarrow(M_\infty,g_\infty(t),y_\infty)
 \quad(-\infty<t\le0).
\]
The limit is complete, ancient, and noncollapsed, with
$\mathrm{R}_{g_\infty(0)}(y_\infty)=1$ and $0\le\mathrm{R}_{g_\infty(t)}\le4$.

Choose two angular generators of orthogonal values at $y_i$, and divide each by
$\sqrt{Q_i}\,u_i(y_i)$. Writing $\widehat K_i$ for either normalized field, we have
\[
 |\widehat K_i(y_i)|_{Q_i g_i}=1,\qquad
 |\nabla\widehat K_i|_{Q_i g_i}
 \le\frac{C}{\sqrt{Q_i}\,u_i(y_i)}
 \le\frac{C}{\sqrt{Q_i}\,r_i}\longrightarrow0
\]
by \eqref{end:eq:killing0}--\eqref{end:eq:killing1}. The bounds apply at other times
since the soliton flow commutes with rotations. Killing transport and local curvature
bounds give smooth convergence. The two limit fields are parallel and independent at
time zero and at each earlier time (the bounded curvature controls equivalence on
finite time intervals). They are the limits of time-independent vector fields in the
canonical flow gauge. The universal cover splits as $N^2\times\R^2$. The factor metric
evolves by Ricci flow: the parallel directions have zero Ricci tensor, and their dual
one-forms are time-independent. The surface flow has bounded curvature, is nonflat and
is noncollapsed, by lifting the ball estimate and applying product volume comparison.
Thus $N$ is a simply connected nonflat two-dimensional $\kappa$-solution, hence a round shrinking sphere by \cite[Corollary~11.3]{Perelman}.

At time zero the stabilizer circles converge to a circle fixing $y_\infty$, as above. Its differential rotates the plane spanned by the two parallel fields and fixes its orthogonal complement. Lift the circle to the universal cover fixing a lift of $y_\infty$. With this lift at $(q,0)\in S^2\times\R^2$, the action is trivial on $S^2$ and is the standard rotation on $\R^2$. Indeed it preserves the Ricci eigenspaces, and its action on the sphere fixes $q$ with identity differential.

Every deck transformation preserves the two lifted parallel fields, so its Euclidean component is a translation. The lifted circle commutes with each deck transformation, since conjugation gives a continuous path in the discrete deck group. The translation vector is therefore fixed by all rotations and equals zero. The deck group acts properly discontinuously on the compact slice $S^2\times\{0\}$ and is finite. The image $\mathcal S$ of this slice is a closed embedded surface fixed pointwise by the limiting circle.

We take a compact neighborhood of
$\mathcal S$ in a pointed convergence chart $\Psi_i$.
For $q\in\mathcal S$ the orbit of $\Psi_i(q)$ has diameter tending
uniformly to zero. Smooth convergence on a slightly larger neighborhood
gives a uniform convexity radius. For large $i$, the orbit measure
therefore has a unique center of mass in this small convex neighborhood,
namely the critical point near $\Psi_i(q)$ of
\[
x\longmapsto\frac12\int_{SO(2)}d_{\widehat g_i(0)}(x,k\Psi_i(q))^2\,\mathrm{d}\mu_{SO(2)}(k).
\]
Here $\mu_{SO(2)}$ is normalized Haar measure. The Hessian of
this energy is uniformly positive there.
Invariance of the orbit measure, and uniqueness of the nearby critical
point, make this center $c_i(q)$ fixed by the circle. The implicit
function theorem and smooth equivariant convergence give
$c_i\to\Psi_i|_{\mathcal S}$ smoothly in convergence coordinates.
Thus $c_i$ is an embedding of $\mathcal S$ for all sufficiently large $i$.
Its image lies in the fixed set of the approximating circle, which is
$\R^2$ by \cref{end:lem:globalaction}. Invariance of domain makes $c_i(\mathcal S)$ open in $\R^2$; compactness
makes it closed. Since $\R^2$ is connected,
\[
 \varnothing\ne c_i(\mathcal S)\subset\R^2\text{ is open and closed}
 \quad\Longrightarrow\quad c_i(\mathcal S)=\R^2,
\]
contradicting compactness. This completes the proof.
\end{proof}

The orbit-radius bound allows us to apply the maximum principle to the weighted Weyl curvature.

\begin{prop}\label[prop]{end:prop:sign}
If the tangent flow at infinity is $S^2\times\R^2$, then $\mathsf{W}\geq0$ on
the principal region.
\end{prop}

\begin{proof}
The curvature formula \eqref{end:eq:curvature} gives
\begin{equation}\label{end:eq:Wbound}
|\mathsf{W}|\leq K+K_{\mathrm{orb}}+t\leq\frac{\mathrm R}{2}.
\end{equation}
We first show that $\liminf_{x\to\infty}V(x)\geq0$.
For any escaping sequence of principal points, we pass to a subsequence
such that the bounded numbers $U_i$ in \eqref{end:eq:Ui} converge to
$L\geq0$. If $L=0$, then
$|V(x_i)|\leq U_i^2/2\to0$.
If $L>0$, dimension reduction and the full $SO(3)$ convergence above
identify the limiting orbit and quotient planes.

On $S^2\times\R^2$ the $SO(3)$-action on the Euclidean factor is
trivial: any nonzero Lie algebra homomorphism
$\mathfrak{so}(3)\to\mathfrak{isom}(\R^2)$ would be injective, whereas
the latter algebra is solvable. The action on the sphere is therefore
standard. It follows that $K_\infty=0$, $H_{u,\infty}=0$, and
$\mathsf{W}_\infty=K_{\mathrm{orb},\infty}>0$.

On $\Bryn^3\times\R$ the action is trivial on the line and standard
on the Bryant factor. Indeed the latter has isometry group $O(3)$:
every isometry fixes its unique scalar-curvature maximum at the tip,
and is determined by its orthogonal derivative there; all such
rotations already act. We write its metric as
$dr^2+b(r)^2g_{S^2}$, and set
\[
\begin{aligned}
 A_0&:=-\frac1b\frac{\mathrm{d}^2b}{\mathrm{d}r^2},\\
 B_0&=\frac{1-\left(\frac{\mathrm{d} b}{\mathrm{d}r}\right)^2}{b^2},\\
 D_0&=B_0-A_0,\\
 q&:=\frac{\mathrm{d} f_{\Bryn^3}}{\mathrm{d}r}(r).
\end{aligned}
\]
The soliton equations and \eqref{end:eq:normalization} give
\begin{equation}\label{detail:bryant-product-odes}
\begin{aligned}
 \frac{\mathrm{d} q}{\mathrm{d}r}&=2A_0,\\
 q\frac1b\frac{\mathrm{d}b}{\mathrm{d}r}&=A_0+B_0,\\
 \frac{\mathrm{d} B_0}{\mathrm{d}r}&=-2\frac1b\frac{\mathrm{d}b}{\mathrm{d}r}D_0,\\
 \frac{\mathrm{d} A_0}{\mathrm{d}r}&=-qA_0+\frac1b\frac{\mathrm{d}b}{\mathrm{d}r}D_0.
\end{aligned}
\end{equation}
Equations~\eqref{detail:bryant-product-odes} give
\begin{align}
 \frac{\mathrm{d} D_0}{\mathrm{d}r}&=\frac{\mathrm{d} B_0}{\mathrm{d}r}-\frac{\mathrm{d} A_0}{\mathrm{d}r}=qA_0-3\left(\frac{\mathrm{d} b}{\mathrm{d}r}/b\right)D_0,\notag\\
 \frac{\mathrm{d}}{\mathrm{d}r}(b^3D_0)&=3b^2\frac{\mathrm{d} b}{\mathrm{d}r}D_0+b^3\{qA_0-3\left(\frac{\mathrm{d} b}{\mathrm{d}r}/b\right)D_0\}
            =b^3qA_0,\notag\\
 b(r)^3D_0(r)&=\int_0^r b(t)^3q(t)A_0(t)\,\mathrm{d}t\ge0.
\end{align}
The boundary term at zero vanishes by smoothness. Thus $D_0\ge0$. The quotient plane in the product is flat and
$H_{u,\infty}$ has eigenvalues $A_0,0$; hence $\mathsf{W}_\infty=B_0-A_0\geq0$.

Curvature scales inversely with the metric, so in either limit
\[
V(x_i)=U_i^2\frac{\mathsf{W}(x_i)}{\mathrm R(x_i)}\longrightarrow L^2\mathsf{W}_\infty\geq0.
\]
Since $V=0$ on the axis, these subsequential limits give
$\liminf_{x\to\infty}V(x)\geq0$.

By \eqref{end:eq:Wbound} and $\mathrm R\leq1$, $V$ extends continuously as zero
on the axis. If $V(x_0)<0$, its closed sublevel set
$\{V\leq V(x_0)/2\}$ is compact,
so $V$ attains a negative global minimum. This is a principal interior
point, contradicting \cref{end:lem:weighted}. Since $u>0$ there, $\mathsf{W}\geq0$.
\end{proof}

\subsection{Axis expansion and reflected endpoint rigidity}

A smooth Ricci soliton metric is real analytic in normal coordinates
by \cite[Corollary 1.3]{Kot}. In the convention of that result take
$Y=-\tfrac12\nabla f$, so that $\Ric+\mathcal L_Yg=0$.
The accompanying elliptic equation for $Y$ makes it analytic; hence
$\mathrm{d}f=-2g(Y,\cdot)$ and $f$ are analytic as well.
Isometries of an analytic Riemannian metric are analytic. The fixed axis
is an analytic totally geodesic submanifold. An analytic parallel normal
frame along it and the normal exponential map therefore supply analytic
Cartesian Fermi coordinates.

Let $s$ be arclength on the axis, $\rho$ normal distance, and
$\omega\in S^2$. In these coordinates, we have
\begin{equation}\label{end:eq:fermi}
g=d\rho^2+a(\rho,s)^2ds^2+u(\rho,s)^2g_{S^2},\qquad u=\rho v(\rho,s),
\end{equation}
where $a,v,f$ are analytic in $(\rho^2,s)$ and $a(0,s)=v(0,s)=1$.
The absence of a $d\rho\,ds$ term follows from the Gauss lemma for
the normal exponential map. Set $\fax(s):=f(0,s)$ and write
\begin{equation}
\begin{aligned}
 a&=1+\sum_{n\geq1}a_n(s)\rho^{2n},\\
 v&=1+\sum_{n\geq1}v_n(s)\rho^{2n},\\
 f&=\fax(s)+\sum_{n\geq1}f_n(s)\rho^{2n}.
\end{aligned}
\end{equation}

\begin{lem}\label[lem]{end:lem:firstjets}
For an invariant soliton in \eqref{end:eq:fermi} with Hamilton constant $H$,
\begin{equation}\label{end:eq:firstjets}
\begin{aligned}
 a_1&=-\frac16\frac{\mathrm{d}^2\fax}{\mathrm{d}s^2},\\
 v_1&=\frac{2\frac{\mathrm{d}^2 \fax}{\mathrm{d}s^2}+\left(\frac{\mathrm{d} \fax}{\mathrm{d}s}\right)^2-H}{36},\\
 f_1&=\frac{H-\left(\frac{\mathrm{d} \fax}{\mathrm{d}s}\right)^2-\frac{\mathrm{d}^2 \fax}{\mathrm{d}s^2}}{6}.
\end{aligned}
\end{equation}
On the axis, the axial-normal curvature, normal-normal curvature and
normal Ricci eigenvalue are respectively
\begin{equation}\label{end:eq:axisvalues}
\begin{aligned}
 k&=\frac13\frac{\mathrm{d}^2\fax}{\mathrm{d}s^2},\\
 k_{\mathrm{nor}}&=\frac{H-\left(\frac{\mathrm{d} \fax}{\mathrm{d}s}\right)^2-2\frac{\mathrm{d}^2 \fax}{\mathrm{d}s^2}}{6},\\
 \lambda&=k+2k_{\mathrm{nor}}=\frac{H-\left(\frac{\mathrm{d} \fax}{\mathrm{d}s}\right)^2-\frac{\mathrm{d}^2 \fax}{\mathrm{d}s^2}}{3}.
\end{aligned}
\end{equation}
\end{lem}

\begin{proof}
Substituting the Fermi expansions into \eqref{end:eq:curvature}
and \eqref{end:eq:quotient} gives
\begin{equation}
\begin{aligned}
 k&=\lim_{\rho\to0}-\frac{\partial_\rho^2a}{a}=-2a_1,\\
 k_{\mathrm{nor}}&=\lim_{\rho\to0}-\frac{\partial_\rho^2u}{u}=-6v_1,\\
 \frac{\mathrm{d}^2\fax}{\mathrm{d}s^2}&=3k,\\
 2f_1&=k+2k_{\mathrm{nor}},\\
 k&=\frac13\frac{\mathrm{d}^2\fax}{\mathrm{d}s^2},\\
 k_{\mathrm{nor}}
 &=\frac{H-\left(\frac{\mathrm{d}\fax}{\mathrm{d}s}\right)^2}{6}-k
  =\frac{H-\left(\frac{\mathrm{d}\fax}{\mathrm{d}s}\right)^2
          -2\frac{\mathrm{d}^2\fax}{\mathrm{d}s^2}}{6},\\
 a_1&=-\frac{k}{2}=-\frac16\frac{\mathrm{d}^2\fax}{\mathrm{d}s^2},\\
 v_1&=-\frac{k_{\mathrm{nor}}}{6}
  =\frac{2\frac{\mathrm{d}^2\fax}{\mathrm{d}s^2}
          +\left(\frac{\mathrm{d}\fax}{\mathrm{d}s}\right)^2-H}{36},\\
 f_1&=\frac{k+2k_{\mathrm{nor}}}{2}
  =\frac{H-\left(\frac{\mathrm{d}\fax}{\mathrm{d}s}\right)^2
          -\frac{\mathrm{d}^2\fax}{\mathrm{d}s^2}}{6}.
\end{aligned}
\end{equation}
The formula for $k_{\mathrm{nor}}$ uses $H=\mathrm R+|\nabla f|^2
=6(k+k_{\mathrm{nor}})+\left(\frac{\mathrm{d} \fax}{\mathrm{d}s}\right)^2$ on the axis. Equations
\eqref{end:eq:firstjets} and \eqref{end:eq:axisvalues} follow.
\end{proof}

We use the analytic Fermi gauge of \eqref{end:eq:fermi} around a point $o$ of
an axis, and take $s(o)=0$.

\begin{lem}\label[lem]{end:lem:divided}
The function $\mathsf{Z}=\mathsf{W}/u^2$, initially defined for $\rho>0$, extends
analytically and evenly across the axis. So does $\det_hS/u^2$.
The extended functions satisfy, for $\rho>0$,
\begin{equation}\label{end:eq:Z}
\bigl(\Delta_h+\langle X+6\omega_u,\nabla\cdot\rangle\bigr)\mathsf{Z}
=(2K-4K_{\mathrm{orb}})\mathsf{Z}-4\frac{\det_hS}{u^2}.
\end{equation}
If $H=1$, let $\qax:=\frac{\mathrm{d} \fax}{\mathrm{d}s}$ be the signed axial derivative, and set $\alpha:=\frac{\mathrm{d}^2 \fax}{\mathrm{d}s^2}$ and
$\beta(s):=\mathsf{Z}(0,s)$. Then
\begin{equation}\label{end:eq:beta}
90\beta=-3\qax\left(\qax\alpha+\frac{\mathrm{d} \alpha}{\mathrm{d}s}\right)
 +(1-\qax^2-\alpha)(1-\qax^2-4\alpha).
\end{equation}
\end{lem}

\begin{proof}
At the axis, $K=k$, $K_{\mathrm{orb}}=k_{\mathrm{nor}}$, and the eigenvalues of $H_u$ are
$k_{\mathrm{nor}},k$. Hence $\mathsf{W}=0$ there. Its analytic even expansion is therefore
divisible by $\rho^2$, and $u^2=\rho^2v^2$ with $v$ an analytic unit.

In the coordinate frame $(\partial_\rho,\partial_s)$, $S_{ss}$ is
even and zero on the axis, while $S_{\rho s}$ is odd. Thus
$S_{ss}$ is divisible by $\rho^2$ and $S_{\rho s}$ by $\rho$.
The formula
\[
\frac{\det_hS}{u^2}
=\frac{S_{\rho\rho}S_{ss}-S_{\rho s}^2}{a^2\rho^2v^2}
\]
is analytic and even.
Put $\mathcal L_0=\Delta_h+\langle X-4\omega_u,\nabla\cdot\rangle$.
Since $(\Delta_h+X)u=K_{\mathrm{orb}}u$ by \eqref{end:eq:r},
\begin{align*}
 u^{-5}\mathcal L_0(u^5)
 &=5u^{-1}(\Delta_h+X)u+(20-20)|\omega_u|^2=5K_{\mathrm{orb}},\\
 u^{-5}\mathcal L_0(u^5\mathsf{Z})
 &=\Delta_h \mathsf{Z}+\langle X+6\omega_u,\nabla \mathsf{Z}\rangle+5K_{\mathrm{orb}}\mathsf{Z}\\
 &=(K_{\mathrm{orb}}+2K)\mathsf{Z}-4\det_hS/u^2.
\end{align*}
Rearranging proves \eqref{end:eq:Z}.

The first coefficients in \cref{end:lem:firstjets} give
\begin{align*}
S_{\rho\rho}&=k_{\mathrm{nor}}-k+O(\rho^2),\\
S_{\rho s}&=\tfrac12\frac{\mathrm{d} k_{\mathrm{nor}}}{\mathrm{d}s}\rho+O(\rho^3),\\
X^\rho&=\lambda\rho+O(\rho^3),\\
X^s&=\qax+O(\rho^2).
\end{align*}
For example, ${\partial_s u}=-\frac{\mathrm{d} k_{\mathrm{nor}}}{\mathrm{d}s}\rho^3/6+O(\rho^5)$ and
${\partial_{\rho}\partial_s u}=-\frac{\mathrm{d} k_{\mathrm{nor}}}{\mathrm{d}s}\rho^2/2+O(\rho^4)$, which give the mixed entry.
Since $J=u^5\mathsf{Z}=\beta\rho^5+O(\rho^7)$, the $\rho$ component of
\eqref{end:eq:flux} yields
\begin{equation}
5\beta=\lambda(k_{\mathrm{nor}}-k)+\frac12\qax\frac{\mathrm{d}k_{\mathrm{nor}}}{\mathrm{d}s}.
\end{equation}
We substitute \eqref{end:eq:axisvalues} with $H=1$ to obtain \eqref{end:eq:beta}.
\end{proof}

Evaluating the axis expansion at the critical point relates the Weyl sign to the axial Ricci eigenvalue.

\begin{cor}\label[cor]{end:cor:bound}
At a normalized critical axis point with axial Ricci curvature $\eta$,
\begin{equation}\label{end:eq:criticalcoefficient}
\mathsf{W}(\rho,0)=\frac{(1-\eta)(1-4\eta)}{90}\rho^2+O(\rho^4).
\end{equation}
If the curvature operator is nonnegative and $\mathsf{W}\geq0$ near the point,
then $\eta\leq\tfrac14$.
\end{cor}

\begin{proof}
At the point in question, $\qax=0$ and $\alpha=\eta$.
Equation \eqref{end:eq:beta}, together with $u^2=\rho^2+O(\rho^4)$,
gives \eqref{end:eq:criticalcoefficient}.
Nonnegative curvature gives $0\leq\eta\leq\tfrac12$ by
\cref{end:lem:axisric}. Thus $1-\eta>0$, and the sign of the leading
coefficient forces $1-4\eta\geq0$.
\end{proof}

By \cite[Theorem~1.2]{CaoChen}, global Weyl vanishing identifies the
complete noncompact nonflat soliton with Bryant. The next local step obtains
that vanishing at equality: reflection bounds the divided coefficients,
and a radial lift turns the axis into an interior set for the strong
minimum principle.

\begin{lem}\label[lem]{end:lem:reflected-endpoint}
In the analytic Fermi coordinates \eqref{end:eq:fermi} near a critical
axis point $p$ with $s(p)=0$, suppose
\[
 f(p)=0,\qquad \mathrm R+|\nabla f|^2=1,\qquad
 \eta=\tfrac14,\qquad \mathsf{W}\ge0.
\]
Assume that an isometric involution acts by
$(\rho,s,\omega)\mapsto(\rho,-s,\omega)$ and preserves $f$.
Then $\mathsf{Z}=\mathsf{W}/u^2$ and the Weyl tensor vanish on a neighborhood of $p$.
\end{lem}

\begin{proof}
Reflection makes $a,v,f$ even in $s$. Smooth rotational invariance
makes them even in $\rho$, while $S_{\rho s}$ is odd in both variables.
Put $d=(\rho^2+s^2)^{1/2}$ and $\tau=\operatorname{tr}_hS$.
At $p$, \eqref{end:eq:tipcurvature} gives $k=k_{\mathrm{nor}}=1/12$ and
$\Hess f=g/4$. The axis values in \eqref{end:eq:axisvalues} and
Lemma~\ref{end:lem:divided}, together with parity, give
\begin{equation}
\begin{aligned}
 S_{\rho\rho}&=O(d^2),\\
 S_{\rho s}&=O(\rho s),\\
 S_{ss}&=O(\rho^2),\\
 \tau&=O(d^2),\\
 q^2:=|X|_h^2&=\tfrac1{16}d^2+O(d^3),\\
 X^\rho&=O(\rho).
\end{aligned}
\end{equation}
In particular, $q^2\asymp d^2$ and $X$ vanishes only at $p$ in a
sufficiently small neighborhood. Since $u=\rho v$, $v(0,s)=1$, and
$\omega_u=\nabla\log u$, we also have
\begin{equation}\label{end:eq:reflected-coefficient-bounds}
 \frac{\tau}{q^2}=O(1),\qquad
 \frac{u^2}{q^2}=O(1),\qquad
 \langle X,\omega_u\rangle=O(1),\qquad |\nabla u|_h\le C.
\end{equation}
For example, $\omega_u^\rho=\rho^{-1}+\partial_\rho v/v$ and
$\omega_u^s=a^{-2}\partial_sv/v$; the apparent pole in $\langle X,\omega_u\rangle$
is canceled by $X^\rho=O(\rho)$.

From \eqref{end:eq:flux} and $J=u^5\mathsf{Z}$, we obtain
\begin{equation}
 S(X,\cdot)=u^{-3}\mathrm{d}(u^5\mathsf{Z})
          =u^2(\mathrm{d}\mathsf{Z}+5\mathsf{Z}\omega_u^\flat).
\end{equation}
The two-dimensional determinant identity therefore gives, for $q>0$,
\begin{align}
 q^2\det_hS
 &=\tau S(X,X)-|S(X,\cdot)|_h^2,\notag\\
 \frac{\det_hS}{u^2}
 &=\frac{\tau}{q^2}\langle X,\nabla \mathsf{Z}+5\mathsf{Z}\omega_u\rangle
                 -\frac{u^2}{q^2}|\nabla \mathsf{Z}+5\mathsf{Z}\omega_u|_h^2.
\end{align}
Substitution into \eqref{end:eq:Z} yields
\begin{equation}\label{end:eq:reflected-Z-equation}
 \mathscr A\mathsf{Z}=c_0\mathsf{Z}+\frac{4u^2}{q^2}|\nabla \mathsf{Z}+5\mathsf{Z}\omega_u|_h^2,
\end{equation}
where
\begin{align*}
 \mathscr A&=\Delta_h+
       \left\langle X+6\omega_u+\frac{4\tau}{q^2}X,\nabla\cdot\right\rangle,\\
 c_0&=2K-4K_{\mathrm{orb}}-\frac{20\tau}{q^2}\langle X,\omega_u\rangle.
\end{align*}
Equation~\eqref{end:eq:reflected-coefficient-bounds} gives $|c_0|\le C$.

We lift $\mathsf{Z}$ to $\widetilde{\mathsf{Z}}(y,s)=\mathsf{Z}(|y|,s)$, $y\in\R^7$.
Lemma~\ref{end:lem:divided} makes $\widetilde{\mathsf{Z}}$ analytic, and
\eqref{end:eq:criticalcoefficient} gives
\[
 \widetilde{\mathsf{Z}}\ge0,\qquad \widetilde{\mathsf{Z}}(0,0)=0,\qquad
 \partial\widetilde{\mathsf{Z}}(0,0)=0,\qquad 0\le\widetilde{\mathsf{Z}}\le Cd^2.
\]
The lifted operator is
\begin{equation}\label{end:eq:reflected-lifted-operator}
 \widetilde{\mathscr A}
 =\Delta_y+a^{-2}\partial_s^2
       +\frac{b_\rho}{\rho}\sum_{i=1}^7y_i\partial_{y_i}
       +b_s\partial_s,
\end{equation}
with coefficients evaluated at $(\rho,s)=(|y|,s)$, where
\begin{align*}
 b_\rho&=\frac{\partial_\rho a}{a}
          +6\frac{\partial_\rho v}{v}
          +\left(1+\frac{4\tau}{q^2}\right)X^\rho=O(\rho),\\
 b_s&=-\frac{\partial_sa}{a^3}
          +6a^{-2}\frac{\partial_sv}{v}
          +\left(1+\frac{4\tau}{q^2}\right)X^s=O(d).
\end{align*}
The term $6\rho^{-1}\partial_\rho$ has become part of $\Delta_y$.
Since $a(0,0)=1$, the principal coefficients in
\eqref{end:eq:reflected-lifted-operator} are smooth and uniformly
elliptic on a small eight-dimensional ball; its drift is bounded.

Choose nested balls $B_\epsilon\Subset B_{2\epsilon}\subset\R^8$ and
$M\ge1+\sup_{B_{2\epsilon}}|\partial^2\widetilde{\mathsf{Z}}|$.
For $\xi\in B_\epsilon$, the vector
$\zeta=-\partial\widetilde{\mathsf{Z}}(\xi)/M$ satisfies $|\zeta|\le\epsilon$, because
$\partial\widetilde{\mathsf{Z}}(0)=0$. Here $\partial\widetilde{\mathsf{Z}}$ and
$\partial^2\widetilde{\mathsf{Z}}$ are the Euclidean gradient and Hessian.
Taylor's formula gives
\begin{align}\label{end:eq:nonnegative-gradient-estimate}
 0\le\widetilde{\mathsf{Z}}(\xi+\zeta)
 \le\widetilde{\mathsf{Z}}(\xi)+\partial\widetilde{\mathsf{Z}}(\xi)\cdot\zeta
                                      +\tfrac M2|\zeta|^2 =\widetilde{\mathsf{Z}}(\xi)-\frac{|\partial\widetilde{\mathsf{Z}}(\xi)|^2}{2M},\qquad
 |\partial\widetilde{\mathsf{Z}}|^2\le2M\widetilde{\mathsf{Z}}.
\end{align}
For a radial function the Euclidean gradient in $\R^8$ and the quotient
gradient are uniformly comparable. Equations
\eqref{end:eq:reflected-coefficient-bounds} and
\eqref{end:eq:nonnegative-gradient-estimate} therefore give
\begin{align}
 \frac{4u^2}{q^2}|\nabla \mathsf{Z}+5\mathsf{Z}\omega_u|_h^2
 &\le\frac{8u^2}{q^2}|\nabla \mathsf{Z}|_h^2
                      +\frac{200\mathsf{Z}^2}{q^2}|\nabla u|_h^2\notag\\
 &\le C\mathsf{Z}+C\frac{\mathsf{Z}^2}{d^2}\le C\mathsf{Z}.
\end{align}
On a sufficiently small $B_\epsilon$, the principal matrix and
the lower coefficients satisfy
\[
 \tfrac12 I_8\le\operatorname{diag}(I_7,a^{-2})\le2I_8,\qquad
 |b_\rho/\rho|+|b_s|+|c_0|\le C,\qquad
 \frac{4u^2}{q^2}|\nabla\mathsf Z+5\mathsf Z\omega_u|_h^2
 \le C\mathsf Z .
\]
The radial quotients are taken off the axis. Thus
\eqref{end:eq:reflected-Z-equation} gives
$(\widetilde{\mathscr A}-C_1)\widetilde{\mathsf Z}\le0$
there for some fixed $C_1\ge0$.
The inequality extends across $y=0$ away from the origin by radial
smoothness. At the origin it follows by taking a limit, since the
drift is bounded and $\partial\widetilde{\mathsf{Z}}(0)=\widetilde{\mathsf{Z}}(0)=0$.
The strong minimum principle now gives $\widetilde{\mathsf{Z}}\equiv0$ on
$B_\epsilon$. Hence $\mathsf{W}=u^2\mathsf{Z}=0$ near $p$, and
\eqref{end:eq:weyl-components} gives $\mathrm{Weyl}_g=0$ there.
\end{proof}

\begin{proof}[Proof of \cref{end:thm:main}]
Lemma~\ref{end:lem:axisric} gives $0\le\eta\le1/2$. If $\eta=0$,
the asserted inequality holds. We therefore suppose $\eta>0$.
Lemma~\ref{end:lem:globalaction} gives $\Ric>0$, a proper invariant
potential, a unique critical point $p$, and $M\cong\R^4$.

If the tangent flow is $S^3\times\R$, \cite[Theorem 5.2]{CMZ} gives
the Bryant soliton up to scaling. We identify its potential and
normalization below. If the tangent flow is $S^2\times\R^2$, Proposition~\ref{end:prop:sign}
gives $\mathsf{W}\ge0$. Corollary~\ref{end:cor:bound} then gives
$\eta\le1/4$.

Suppose $\eta=1/4$ in the second case. The involution in
\eqref{end:eq:reflection-hypothesis} preserves $f$ by
Lemma~\ref{end:lem:globalaction}. Choose an orthonormal normal frame
at $p$ and parallel transport it along the fixed axis. The involution
maps this frame at $s$ to the frame at $-s$ and intertwines the normal
exponential maps. Thus in \eqref{end:eq:fermi},
\[
 \mathscr I(\rho,s,\omega)=(\rho,-s,\omega).
\]
Lemma~\ref{end:lem:reflected-endpoint} gives $\mathrm{Weyl}_g=0$ near
$p$. The metric and its Weyl tensor are analytic on the connected
manifold $M$, so analytic continuation gives
\[
 \mathrm{Weyl}_g\equiv0\quad\text{on }M.
\]
The metric is complete, noncompact, nonflat, and locally conformally
flat. Therefore \cite[Theorem 1.2]{CaoChen} identifies it with the
Bryant soliton up to scaling.

In either Bryant case, let $I:(M,g)\to(B^4,g_B)$ be the resulting
isometry, with $g_B$ at the corresponding scale. For
$\psi=f_B\circ I-f$, the soliton equations give
\[
 \Hess_g\psi=I^*\Ric_{g_B}-\Ric_g=0,
 \qquad \Ric_g(\nabla\psi,\nabla\psi)=0.
\]
Positive Ricci curvature gives $\nabla\psi=0$. Hence $I(p)$ is the
unique critical point of $f_B$, the Bryant tip. Equation
\eqref{end:eq:normalization} gives $\mathrm R_{g_B}(I(p))=1$, fixing
the scale. Choosing $f_B(I(p))=0$ gives $\psi(p)=0$ and therefore
$f_B\circ I=f$. Rotational isotropy then gives
\[
 \Ric(p)=\tfrac14g(p),\qquad\eta=\tfrac14,
\]
which also proves the bound in the $S^3\times\R$ case.

Conversely, the normalized four-dimensional Bryant soliton is complete,
nonflat, and noncollapsed, with positive curvature operator. Its
standard $\mathbb Z_2\times O(3)$ subgroup acts by
$(\varepsilon,A)\cdot(x,z)=(Ax,\varepsilon z)$ in rotational
coordinates, so \eqref{end:eq:reflection-hypothesis} holds.
At the tip, $\Ric=g/4$ and $\eta=1/4$.
\end{proof}

\section{Construction of the asymptotic phase}\label{sec:phase-comparison}
In this section, we establish the weighted neutral estimates and the higher-order profile
expansion, and then prove existence of the phase in \eqref{eq:classification-phase}.
Throughout this section, let $(M^4,g,f,p)$ be a non-Bryant soliton
satisfying the hypotheses of Theorem~\ref{thm:classification}, normalized by \eqref{eq:normalization}.
Theorems~\ref{thm:symmetry} and~\ref{end:thm:main} give a proper
potential with unique critical point $p$, the standard
$\mathbb Z_2\times O(3)$ action, and $0<\eta<1/4$.
On $\{f=c\}$, let $U(c)$ be the radius of the reflection-fixed orbit.

\subsection{Weighted neutral asymptotics}\label{sec:preliminaries}
We transfer the neck and intermediate estimates of Proposition~\ref{reflgeom:asymptotics}
to the reflection-centered profile. Its evenness eliminates the linear Hermite mode.
The slope barrier controls the geometric source on the growing neck, and the
intermediate estimate gives the weighted convergence needed for the neutral projection.

At the initial level $c_1$ of Proposition~\ref{reflgeom:asymptotics}, strict
concavity gives a unique orbit of maximum radius. The axial reflection
of Theorem~\ref{thm:symmetry} exchanges the poles and preserves the
radius, so this orbit is its equator. Since the reflection preserves
$f$, it commutes with the flow of $\nabla f/|\nabla f|^2$. The reference
orbit of Proposition~\ref{reflgeom:asymptotics} is therefore the equator
at every $c\ge c_1$. We use its signed meridian arclength $z$, with
$w(c,0)=0$ in \eqref{reflsharp:coordinates}. At the equator,
\eqref{eq:normalized-maximum-derivative} and
Lemma~\ref{reflgeom:thick} give
$\frac{\mathrm{d}}{\mathrm{d}c}(U^2)=2+o(1)$. Integration and
$\mathrm R U^2\to2$ yield
\begin{equation}
 \frac{U(c)^2}{2c}\longrightarrow1,\qquad
 c\mathrm R\big|_{\rm eq}\longrightarrow1,\qquad
 q\big|_{\rm eq}\longrightarrow1.
\end{equation}

Set $c=f>0$. Equation~\eqref{eq:normalized-maximum-lower-bound}
gives $U(c)^2\ge2c$. In the reflection-centered arclength coordinate,
we write $\gamma_c=\mathrm{d}z^2+F(z,c)^2g_{S^2}$.
Set
\[
 \tau:=-\log c,\quad T:=-\tau,\quad \xi:=z/\sqrt c,\quad
 G(\xi,\tau):=c^{-1/2}F(\sqrt c\xi,c)-\sqrt2.
\]
Thus $G$ is even and strictly concave in $\xi$, and
$G_0(\tau):=G(0,\tau)=\max G\geq0$ tends to zero.
We use $\mathcal L=\partial_\xi^2-\frac\xi2\partial_\xi+1$
and the Gaussian space $\mathcal H_G$ from \eqref{eq:gaussian-space}.

With $y=\sqrt2+G$, $\mathcal E_{\rm rad}=cE_{\rm rad}$, and
$\mathcal E_{\rm orb}=E_{\rm orb}$, the identity
\eqref{reflgeom:rescaled-profile} and $\partial_\xi G(0,\tau)=0$ give
\begin{align}\label{branch:exact}
 \partial_\tau G={}&\mathcal LG-\frac{G^2}{2y}
                  -\frac{(\partial_\xi G)^2}{y}\notag\\
 &-2(\partial_\xi G)(\xi,\tau)
   \int_0^\xi\frac{(\partial_\zeta G)(\zeta,\tau)^2}
                        {y(\zeta,\tau)^2}\,\mathrm{d}\zeta
                  -\frac{\mathcal E_{\rm orb}}{y}\notag\\
 &+(\partial_\xi G)(\xi,\tau)
      \int_0^\xi\mathcal E_{\rm rad}(\zeta,\tau)\,\mathrm{d}\zeta.
\end{align}
At the center, concavity and $E_{\rm orb}\ge0$ imply
\[
 \frac{\mathrm{d}G_0}{\mathrm{d}\tau}
 =(\partial_\xi^2G)(0,\tau)+G_0
       -\frac{G_0^2}{2y(0,\tau)}
       -\frac{\mathcal E_{\rm orb}(0,\tau)}{y(0,\tau)}\le G_0.
\]

We use the equatorial value of the profile to choose a neck on which the geometric error can be estimated.

\begin{lem}\label{branch:neck}
Define
\[
 h:=e^{\tau/4}+G_0,\quad
 \rho(\tau):=\sup_{\sigma\leq\tau}h(\sigma),\quad
 m(\tau):=\sup_{\sigma\leq\tau}G_0(\sigma),\quad \delta=\rho+m.
\]
Then $\rho\leq\delta\leq2\rho$, $\delta\geq e^{\tau/4}$,
$\delta\to0$, and $0\leq\frac{\mathrm{d}\delta}{\mathrm{d}\tau}\leq\delta$ almost everywhere.
On $|\xi|\leq\delta^{-1/100}$, for sufficiently negative $\tau$,
\begin{equation}\label{branch:neck-estimates}
 |G|\leq C\delta^{1/4},\quad |{\partial_{\xi} G}|\leq C\delta^{1/2},\quad
 |{\partial_{\xi}^2 G}|\leq C\delta^{1/8},\quad
 |\partial_\xi^jG|\leq C_j\quad(j\geq3).
\end{equation}
For each fixed $j\geq0$, the rescaled sources and their $j$th spatial
derivatives are bounded by $C_je^\tau$ there.
\end{lem}
\begin{proof}
The assertions about running suprema follow from $G_0\geq0$,
$\frac{\mathrm{d} G_0}{\mathrm{d}\tau}\leq G_0$, and $\frac{\mathrm{d} h}{\mathrm{d}\tau}\leq h$.
Apply the slope comparison from the proof of Lemma~\ref{reflgeom:power-improvement}
with zero translation. On either half-level it bounds $v=(\partial_z F)^2$ by
$\psi_a(F/\sqrt{2c})$ on the barrier domain as long as $c\ge Da^3$ and
$U/\sqrt{2c}\le1+a^{-2}/100$. Here $D$ is independent of $a$ by
\eqref{reflgeom:barrier-size}--\eqref{reflgeom:barrier-defect} and the
error estimate following them.

We fix a target time $\tau$ and choose $a=\rho(\tau)^{-1/2}/10$.
For all $\sigma\leq\tau$, both conditions hold: the upper-radius
condition follows from $G_0\leq\rho$, and
$Da^3\leq C e^{-3\tau/8}\leq e^{-\tau}$.
The barrier therefore bounds $(\partial_{\xi} G)^2\leq C\rho$ wherever
$G\geq-1$. If $G(\xi_*,\sigma)=-1$ were the first such drop within
$|\xi_*|\le2\delta^{-1/100}$, then
\[
 1\le G(0,\sigma)-G(\xi_*,\sigma)
 \le\int_0^{|\xi_*|}|\partial_\xi G(\pm s,\sigma)|\,\mathrm{d}s
 \le C\rho^{1/2}\delta^{-1/100}=o(1),
\]
a contradiction. This proves the
slope estimate and, by integration, the bound for $G$ on the enlarged
neck. It is a fixed thick band. Smooth scalar-scale convergence gives
uniform bounds for every fixed spatial derivative there. Interpolation
between the $G$ and fourth-derivative bounds gives the stated second
derivative bound on the smaller neck.

The normal-curvature identity used in
Lemma~\ref{reflgeom:thick}, differentiated any fixed number of
times, gives $|\nabla^jE|\leq C_j\mathrm R^{2+j/2}$ on the exterior.
On this fixed thick band $F\asymp\sqrt c$; the derivative bounds for
the level radius convert this to
$|\partial_z^j E_{\rm rad}|\leq C_jc^{-2-j/2}$ and
$|\partial_z^j E_{\rm orb}|\leq C_jc^{-1-j/2}$.
Rescaling completes the source estimates.
\end{proof}

We pass from the local expansion in Proposition~\ref{reflgeom:asymptotics} to the Gaussian norm used for the neutral projection.
Let $h_2(\xi)=(\xi^2-2)/(2\sqrt2)$ and $G_T(\xi)=G(\xi,-T)$.
Equation \eqref{reflgeom:zero-eigenvalue-profile} in the equatorial coordinate gives
\[
 TG_T\longrightarrow-\tfrac12 h_2\quad\text{in }C^1_{\rm loc},\qquad
 G_0(-T)\sim(2\sqrt2\,T)^{-1},\qquad \delta(-T)\asymp T^{-1},
\]
where the last estimate follows by taking the suprema over $T'\ge T$ in Lemma~\ref{branch:neck}.

Fix $0<\theta<1/2$ and then fix $M\ge M_0(\theta)$ in \eqref{reflgeom:intermediate}.
The rescaled distances to the poles are $(2+o(1))\sqrt T$ by \eqref{reflgeom:tip-asymptotics}.
On $|\xi|\le M+2$, the local expansion gives $F>\theta\sqrt{2c}$ for large $T$.
At a first crossing of $F=\theta\sqrt{2c}$ on either side with $|\xi|\le 2T^{1/200}+2$,
\eqref{reflgeom:intermediate} would give
\[
 2\theta^2=F^2/c\ge2-C(1+\xi^2)/T=2-o(1).
\]
Thus the intermediate bounds apply beyond the fixed central interval throughout this region.
Together with the local expansion they give
\[
 T|G_T(\xi)|=T\frac{|F^2/c-2|}{F/\sqrt c+\sqrt2}\le C(1+\xi^2).
\]
For $|\xi|\le 2T^{1/200}$, concavity gives
\[
 G_T(\xi+1)-G_T(\xi)\le\partial_\xi G_T(\xi)
 \le G_T(\xi)-G_T(\xi-1),
 \qquad T|\partial_\xi G_T(\xi)|\le C(1+\xi^2).
\]
For a fixed smooth cutoff $\chi$ supported in $(-1,1)$ and equal to one near zero, put $Y=\chi(T^{-1/200}\xi)G_T$.
Then $T(|Y|+|\partial_\xi Y|)\le C(1+\xi^2)$ on $\R$.
Dominated convergence with respect to \eqref{eq:gaussian-space} yields
\begin{equation}\label{branch:weighted-leading}
 \int_{\R}(1+|\xi|)^4\left(
 \left|TY+\tfrac12 h_2\right|^2+
 \left|T\partial_\xi Y+\tfrac12\partial_\xi h_2\right|^2
 \right)\,\mathrm{d}\nu\longrightarrow0.
\end{equation}

\subsection{Higher-order expansion and existence of the phase}
We refine the neutral expansion of \cite[Section~5]{ABDS} and
\cite[Section~5.1]{MMS} to cubic order in the projected evolution
and quadratic order in the equatorial radius. Set $T=\log c$.

\begin{prop}\label[prop]{prop:phase}
Suppose a negative $C^1$ function $a(T)$ and a positive radius $U(c)$
satisfy, as $T\to\infty$,
\begin{align}
 a(T)&=-\frac{1+o(1)}{2T},\\
 \frac{\mathrm{d}a}{\mathrm{d}T}&=2a^2-6a^3+O(a^4),\label{eq:a-ode}\\
 \frac{U(c)}{\sqrt c}-\sqrt2
 &=-\frac{a(T)}{\sqrt2}+\frac{3a(T)^2}{4\sqrt2}
       +O(|a(T)|^3).\label{eq:trace}
\end{align}
Then \eqref{eq:classification-phase} exists. More precisely, with $b=-1/(2a)$ there
is a constant $C_N$ such that
\begin{equation}\label{eq:bexp}
 b=T+\frac32\log T+C_N+O\left(\frac{\log T}{T}\right),
 \qquad \Deq=C_N-\frac12.
\end{equation}
\end{prop}
\begin{proof}
Since $\frac{\mathrm{d}b}{\mathrm{d}T}=\frac{\mathrm{d}a}{\mathrm{d}T}/(2a^2)$, \eqref{eq:a-ode} gives
\begin{equation}
 \frac{\mathrm{d}b}{\mathrm{d}T}=1+\frac{3}{2b}+O(b^{-2}).
\end{equation}
Since $b\sim T$, integration gives $|b-T|\le C\log T$.
Set $d(T)=b(T)-T-\frac32\log T$. Then
\begin{align}\label{detail:phase-integrable-tail}
 \left|\frac{\mathrm{d}d}{\mathrm{d}T}\right|
 &=\left|\tfrac32(b^{-1}-T^{-1})+O(T^{-2})\right|\notag\\
 &\le C\frac{|b-T|}{bT}+CT^{-2}
 \le C\frac{\log T}{T^2},\notag\\
 |d(T)-C_N|
 &\le C\int_T^\infty\frac{\log s}{s^2}\,\mathrm{d}s
 =C\frac{\log T+1}{T}.
\end{align}
Here $C_N=\lim_{T\to\infty}d(T)$.
Squaring \eqref{eq:trace} gives
\[
 \frac{U(c)^2-2c}{c}
 =-2a+2a^2+O(|a|^3)
 =\frac1b+\frac1{2b^2}+O(b^{-3})>0
\]
for large $c$. Hence
\[
 \frac{c}{U(c)^2-2c}-T-\frac32\log T
 =b-T-\frac32\log T-\frac12+O(b^{-1})
 \longrightarrow C_N-\frac12.
\]
\end{proof}

We now verify the coefficient equation and the equatorial radius expansion for the soliton profile.

\begin{lem}\label{lem:neutral-phase-data}
Under the standing assumptions of Section~\ref{sec:phase-comparison}, use the
reflection-centered profile $G$ and equatorial radius $U$ of
Subsection~\ref{sec:preliminaries}. Fix an even smooth cutoff
$\chi$, equal to one near zero and supported in $(-1,1)$, and put
\[
 \begin{gathered}
 T=\log c,\qquad Y(\xi,T)=\chi(T^{-1/200}\xi)G(\xi,-T),\\
 h_2(\xi)=\frac{\xi^2-2}{2\sqrt2},\qquad
 a(T)=\int_{\mathbb R}Y(\xi,T)h_2(\xi)\,\mathrm{d}\nu(\xi).
 \end{gathered}
\]
For all sufficiently large $T$, the function $a$ is negative and $C^1$,
and $a,U$ satisfy the hypotheses of Proposition~\ref{prop:phase}.
\end{lem}
\begin{proof}
Since $\delta(-T)\asymp T^{-1}$, the cutoff lies in the neck of Lemma~\ref{branch:neck}. The smooth profile and cutoff give $a\in C^1$.

In this normalization, set
\[
 \psi(\xi)=\frac{-\xi^4+12\xi^2+12}{16\sqrt2}.
\]
Let $P_0$ be the orthogonal projection onto $\operatorname{span}\{h_2\}$
in $\mathcal H_G$ and set $P_0^\perp=\Id-P_0$. Since $\|h_2\|_{\mathcal H_G}=1$, \eqref{branch:weighted-leading} gives
\[
 a=\langle Y,h_2\rangle=-\frac{1+o(1)}{2T},\qquad
 \|Y\|_{L^2}=O(T^{-1}),
\]
and the cutoff radius grows like a small positive power of $T$.

Set $\mathcal L_G:=\partial_\xi^2-(\xi/2)\partial_\xi$, so that
$\mathcal L_G+1=\mathcal L$ in Subsection~\ref{sec:preliminaries}.
In backward logarithmic time $\tau=-T$, the exact radius equation on
the cutoff neck is
\begin{align}\label{eq:radius-profile}
 {\partial_\tau Y}&=(\mathcal L_G+1)Y+\mathcal N_r(Y)+\mathcal R,\\
 \mathcal N_r(v)&=-\frac{v^2}{2(\sqrt2+v)}
 -\frac{(\partial_{\xi} v)^2}{\sqrt2+v}
 -2(\partial_{\xi} v)\int_0^\xi\frac{(\partial_x v)(x)^2}{(\sqrt2+v(x))^2}\,\mathrm{d}x.
 \nonumber
\end{align}
By Lemma~\ref{branch:neck}, all fixed spatial derivatives of the
normal errors are exponentially small uniformly on the growing cutoff
neck. The cutoff errors occur at Gaussian distance a positive power of $T$.
Thus all fixed Gaussian Sobolev norms of $\mathcal R$ are smaller
than every inverse power of $T$.

The profile $G$ is even in the coordinates of Lemma~\ref{reflsharp:odd-log}.
For large $T$, $T^{1/200}<a_0T^{1/100}/2$, where $a_0$ is the fixed
width constant of its cutoff $\chi_T$. Thus $Y=\chi(T^{-1/200}\xi)\chi_TG$.
The even-profile estimate in that lemma and the product rule give
\begin{equation}\label{eq:gaussiansob}
 \|Y\|_{W^{k,p}(\ddnu)}\le C_{k,p}T^{-1}
 \quad(k<\infty, 2\le p<\infty).
\end{equation}
The nonlocal products are controlled, for example, by
\[
 \left\|u\int_0^\xi v(x)w(x)\,\mathrm{d}x\right\|_{L^2(\ddnu)}
 \le C\|u\|_{L^8(\ddnu)}\|v\|_{L^{16}(\ddnu)}\|w\|_{L^{16}(\ddnu)}.
\]

Taylor expansion gives
\[
 \mathcal N_r(Y)=Q_2(Y)+C_3(Y)+O_{W^{k,p}}(T^{-4}),
\]
where
\[
\begin{aligned}
 Q_2(v)&:=-\frac{v^2}{2\sqrt2}-\frac{(\partial_{\xi} v)^2}{\sqrt2},\\
 C_3(v)&:=\frac{v^3}{4}+\frac{v(\partial_{\xi} v)^2}{2}
                    -(\partial_{\xi} v)\int_0^\xi (\partial_x v)(x)^2\,\mathrm{d}x.
\end{aligned}
\]
Set $B:=Y-ah_2$ and $L:=\mathcal L_G+1$.
Equations~\eqref{eq:gaussiansob} and \eqref{eq:radius-profile} give
${\partial_{\tau} B}=LB+P_0^\perp\mathcal N_r(Y)+P_0^\perp\mathcal R$,
with forcing $O_{W^{k,p}}(T^{-2})$. On the negative spectrum
we integrate from $\tau=-\infty$; on the constant eigenspace we integrate
backward from a fixed $\tau_0=-T_0$. The exponential kernels give
\begin{align}\label{detail:neutral-complement-integral}
 \|B(T)\|_{W^{k,p}}
 &\le C e^{-(T-T_0)}
       +C\int_{T_0}^T e^{-(T-s)}s^{-2}\,\mathrm{d}s
       +C\int_T^\infty e^{-(s-T)}s^{-2}\,\mathrm{d}s\notag\\
 &\le C_{k,p}T^{-2}.
\end{align}
For the negative spectrum the same-exponent semigroup is bounded
on short intervals; on longer intervals use the $L^2$ spectral gap
and a fixed hypercontractive interval from
\eqref{detail:hypercontractive-norm}. Increasing $k,p$ by a finite
amount before this estimate controls every required product.

We choose $\psi\perp h_2$ with
$L\psi=-P_0^\perp Q_2(h_2)$. Since ${\partial_{\tau} a}=O(T^{-2})$, we know
\begin{align}
 (\partial_\tau-L)(B-a^2\psi)
 &=P_0^\perp\{\mathcal N_r(Y)-a^2Q_2(h_2)\}
       +P_0^\perp\mathcal R-2a(\partial_{\tau} a)\psi,\notag\\
 \|P_0^\perp\{\mathcal N_r(Y)-a^2Q_2(h_2)\}
       +P_0^\perp\mathcal R-2a(\partial_{\tau} a)\psi\|_{W^{k,p}}
 &\le C_{k,p}T^{-3}.
\end{align}
We apply the two integrals in
\eqref{detail:neutral-complement-integral} with $s^{-3}$ in place of
$s^{-2}$. This gives
\begin{equation}\label{eq:second-slaving}
 Y=ah_2+a^2\psi+O_{W^{k,p}}(T^{-3}),\qquad
 \psi=\frac{-\xi^4+12\xi^2+12}{16\sqrt2}.
\end{equation}
The polynomials in \eqref{eq:second-slaving} give
\begin{align}
 Q_2(h_2)&=-\frac{\xi^4+4\xi^2+4}{16\sqrt2},\notag\\
 \left.\partial_\epsilon Q_2(h_2+\epsilon\psi)\right|_{\epsilon=0}&=\frac{\xi^6+2\xi^4-84\xi^2+24}{64\sqrt2},\notag\\
 C_3(h_2)&=\frac{\xi^6-\frac{26}3\xi^4-4\xi^2-8}{64\sqrt2}.
\end{align}
For the last line,
$\frac{\mathrm{d} h_2}{\mathrm{d}\xi}=\xi/\sqrt2$ and
$\int_0^\xi\left(\frac{\mathrm{d} h_2}{\mathrm{d}x}(x)\right)^2\,\mathrm{d}x=\xi^3/6$.
Writing $\mu_{2j}:=\int_{\mathbb R}\xi^{2j}\,\mathrm{d}\nu=(2j)!/j!$, we obtain
\begin{align}\label{detail:neutral-projection-moments}
 \langle Q_2(h_2),h_2\rangle
 &=-\frac{\mu_6+2\mu_4-4\mu_2-8}{64}=-2,\notag\\
 \langle \left.\partial_\epsilon Q_2(h_2+\epsilon\psi)\right|_{\epsilon=0},h_2\rangle
 &=\frac{\mu_8-88\mu_4+192\mu_2-48}{256}=\frac{15}4,\notag\\
 \langle C_3(h_2),h_2\rangle
 &=\frac{\mu_8-\frac{32}3\mu_6+\frac{40}3\mu_4+16}{256}
 =\frac94.
\end{align}
Equations~\eqref{eq:radius-profile}, \eqref{eq:second-slaving}, and
\eqref{detail:neutral-projection-moments} therefore imply
${\partial_{\tau} a}=-2a^2+6a^3+O(a^4)$, equivalently \eqref{eq:a-ode}.
By Gaussian Sobolev embedding, \eqref{eq:second-slaving} holds at $\xi=0$. Since
$h_2(0)=-1/\sqrt2$ and $\psi(0)=3/(4\sqrt2)$, we obtain
\[
 \frac{U(c)}{\sqrt c}-\sqrt2
 =a(T)h_2(0)+a(T)^2\psi(0)+O(T^{-3})
 =-\frac{a(T)}{\sqrt2}+\frac{3a(T)^2}{4\sqrt2}+O(|a(T)|^3).
\]
Together with \eqref{branch:weighted-leading}, this proves
\eqref{eq:trace} and the hypotheses of Proposition~\ref{prop:phase}.
\end{proof}

\begin{cor}\label{cor:phase-existence}
Under the standing assumptions of Section~\ref{sec:phase-comparison},
the denominator
$U(c)^2-2c$ is positive for all sufficiently large $c$, and the finite
limit $\Deq$ in \eqref{eq:classification-phase} exists.
\end{cor}
\begin{proof}
This follows directly from applying Proposition~\ref{prop:phase} to the coefficient and equatorial
radius supplied by Lemma~\ref{lem:neutral-phase-data}.
\end{proof}

\section{Uniqueness and classification}\label{sec:global-rigidity}
For Subsections~\ref{sec:argument-5}--\ref{sec:assembly}, fix
two normalized non-Bryant solitons $(M_i,g_i,f_i,p_i)$, $i=0,1$,
satisfying the hypotheses of Theorem~\ref{thm:classification}, with
$\Deq(g_0)=\Deq(g_1)$. Both potentials satisfy
$f_i(p_i)=0$ and $\mathrm R_{g_i}+|\nabla f_i|_{g_i}^2=1$.
On each native potential level $\{f_i=s\}$, define the orbit-radius
profile $F_i$ by
\begin{equation}\label{eq:phase-comparison-setting}
 \gamma_{i,s}:=g_i|_{T\{f_i=s\}}
 =\mathrm{d}z_i^2+F_i(z_i,s)^2g_{S^2},\qquad
 F_i(0,s)=U_i(s),
\end{equation}
where $z_i$ is signed meridian arclength from that soliton's
reflection-fixed equator. The two arclength coordinates are chosen
separately. Let $G_i$ be the corresponding normalized profiles of
Subsection~\ref{sec:preliminaries}, with the Gaussian measure
in \eqref{eq:gaussian-space}.
For shifted comparisons, put $c=e^T$ and compare $\{f_0=c\}$ with
$\{f_1=c-\beta\}$. The parameter $\beta$ ranges over a fixed bounded
interval, and estimates involving it are uniform on that interval
for sufficiently large $c$.

\subsection{Equal-phase initialization and central comparison}\label{sec:argument-5}
We derive the Gaussian comparison equation and reconstruct the lapse,
shift, and geometric sources from the profile difference. The comparison
splitting of \cite[Sections~6, 8--10]{BDS} motivates the central and
cap estimates; the adjoint argument is given in
Subsection~\ref{sec:assembly}.

\begin{lem}\label{lem:equal-phase-initialization}
For the equal-phase pair in \eqref{eq:phase-comparison-setting}, set
\[
 Z_i(\xi,T):=\chi(T^{-1/200}\xi)G_i(\xi,-T),\qquad T=\log c,
\]
with the common cutoff $\chi$ of Lemma~\ref{lem:neutral-phase-data}.
For every $N>0$, integer $k\ge0$, and $2\le p<\infty$,
\begin{equation}\label{eq:alllogcentral}
 \|Z_1-Z_0\|_{W^{k,p}(\mathrm{d}\nu)}\le C_{N,k,p}T^{-N}
 \qquad(T\text{ sufficiently large}).
\end{equation}
For every fixed $R<\infty$, the first logarithmic-time derivative also
satisfies
\[
 \left\|\partial_T\bigl(G_1(\cdot,-T)-G_0(\cdot,-T)\bigr)
       \right\|_{C^k([-R,R])}\le C_{N,k,R}T^{-N}.
\]
\end{lem}
\begin{proof}
By the cutoff estimate in Lemma~\ref{lem:neutral-phase-data},
\eqref{eq:radius-profile} holds for both $Z_i$ with the same
nonlinearity and errors that are $O_N(T^{-N})$ in every fixed Gaussian
Sobolev norm.
For fixed $k,p$, the weighted H\"older inequality and \eqref{eq:gaussiansob} imply
\begin{equation}\label{eq:tame}
 \|\mathcal N_r(Z_1)-\mathcal N_r(Z_0)\|_{W^{k,p}}
 \le CT^{-1}\|Z_1-Z_0\|_{W^{k+1,P}}
\end{equation}
with, for example, $P=(k+4)p$. To verify this choice, put
$If(\xi)=\int_0^\xi f(y)\,\mathrm{d}y$. On either half-line,
conjugation by the $L^q(\nu)$ density factor gives an integral
kernel bounded in absolute value by
$\exp(-(|\xi|-|y|)^2/(4q))$ on $|y|\le|\xi|$.
Young's inequality gives $\|If\|_q\le C_q\|f\|_q$ for every
fixed finite $q\ge1$. Interpolate the two inputs by
$v_t=Z_0+t(Z_1-Z_0)$, whose denominator stays uniformly
positive. Differentiate the expression in \eqref{eq:radius-profile}
once in $t$ and at most $k$ times in space. Each term has one
difference factor and at least one further profile factor,
possibly inside $I$; their orders are at most $k+1$.
The smooth reciprocal coefficients are bounded, and differentiating
them creates at most one new factor per derivative. Thus each term
has at most $k+4$ factors, counting those in the primitive.
Apply H\"older first inside $I$, then the primitive bound and
H\"older outside; if a spatial derivative hits $I$, use
$\partial_\xi(If)=f$. Since $\nu$ is a probability measure, the exponent
$P$ controls all products with fewer factors as well. The
individual profile norms are $O(T^{-1})$, giving the gain
in \eqref{eq:tame} after integration in $t$.

Set $a_i:=\langle Z_i,h_2\rangle$, $a:=a_1-a_0$, and
$W:=Z_1-Z_0=ah_2+V$, with $V\perp h_2$. Suppose
$\|W(T)\|_{W^{k+1,P}}\le CT^{-m}\log T$. Subtracting
\eqref{eq:radius-profile}, projecting onto $h_2^\perp$, and using
\eqref{eq:tame} gives
\begin{align}\label{eq:phase-complement-forcing}
 (\partial_\tau-\mathcal L)V
 &=P_0^\perp\bigl(\mathcal N_r(Z_1)-\mathcal N_r(Z_0)
                         +\mathcal R_1-\mathcal R_0\bigr)=:\mathcal G,\notag\\
 \|\mathcal G(T)\|_{W^{k,p}}
 &\le CT^{-1}\|W(T)\|_{W^{k+1,P}}+C_NT^{-N}\notag\\
 &\le CT^{-m-1}\log T+C_NT^{-N}.
\end{align}
The semigroup bounds used in \eqref{detail:neutral-complement-integral}
and \eqref{detail:hypercontractive-norm} give an integrable kernel
$K(t)=C(1+t^{-1/2})e^{-\lambda t}$, for a fixed $\lambda>0$.
We apply \eqref{detail:neutral-complement-integral} to
\eqref{eq:phase-complement-forcing} and take $N>m+2$ to obtain
\begin{align}\label{eq:phase-complement-improvement}
 \|V(T)\|_{W^{k,p}}
 &\le Ce^{-\lambda(T-T_0)}+C_NT^{-N}\notag\\
 &\quad+C\int_{T_0}^T K(T-s)s^{-m-1}\log s\,\mathrm{d}s
       +C\int_T^\infty K(s-T)s^{-m-1}\log s\,\mathrm{d}s\notag\\
 &\le CT^{-m-1}\log T.
\end{align}
To obtain \eqref{eq:phase-complement-improvement}, split the first integral at $T/2$.
The contribution from $s\le T/2$ is exponentially small. On the
remaining domains $s\ge T/2$, the bound follows from $K\in L^1(0,\infty)$.

Set $b_i=-1/(2a_i)$ and $d=b_1-b_0$. Projection of the
difference equation gives
\begin{equation}\label{detail:neutral-phase-difference}
 \left|\frac{\mathrm{d}d}{\mathrm{d}T}\right|\le CT^{-2}|d|+CT\|V\|_{W^{1,P}}+C_NT^{-N}.
\end{equation}
To justify subtraction after division by the two different neutral
amplitudes, interpolate $Z_t=(1-t)Z_0+tZ_1=A_t h_2+B_t$,
$0\le t\le1$, with $B_t\perp h_2$. Both endpoint amplitudes are
negative and comparable in magnitude to $T^{-1}$, so the same
bounds hold for $A_t$. The denominator $\sqrt2+Z_t$ stays
uniformly positive by convexity. Second-order slaving gives
$B_t=O(T^{-2})$ in the fixed product norms. Write
\[
 R_t=\langle\mathcal N_r(Z_t),h_2\rangle
             -A_t^2\langle Q_2(h_2),h_2\rangle .
\]
Then $R_t=O(T^{-3})$. In $\partial_t R_t$ the quadratic cross term
with $B_t$ contributes at most
$C(T^{-2}|a|+T^{-1}\|V\|_{W^{1,P}})$, by bilinearity. The
derivative of the cubic and higher remainder has the same bound
by the Gaussian product estimates, since every term retains at
least two profile factors. Hence differentiating $R_t/A_t^2$
costs at most $C(|a|+T\|V\|_{W^{1,P}})$: the derivative of the
denominator costs $O(T^3|a|)$ times $O(T^{-3})$. The subtracted
pure quadratic term divided by $A_t^2$ is constant. Integrating
in $t$, using $a=2a_0a_1d$, and absorbing the polynomial loss
on the arbitrarily small cutoff errors proves \eqref{detail:neutral-phase-difference}.
Equal phase and \cref{prop:phase} imply $d(T)\to0$.
For every $m>1$ the tail integral below converges. Backward Gronwall, using the terminal value $d(\infty)=0$
and the integrability of $CT^{-2}$, gives explicitly
\begin{equation}\label{eq:neutral-difference-tail}
 |d(T)|\leq C\int_T^\infty
 \exp\left(\int_T^s C r^{-2}\,\mathrm{d}r\right)
 \left(s\|V(s)\|_{W^{1,P}}+C_Ns^{-N}\right)\,\mathrm{d}s
 \leq CT^{-m+1}\log T.
\end{equation}
Consequently $|a|\leq CT^{-m-1}\log T$.

To start the induction it suffices to take $m=2$. Indeed,
$d=o(1)$ and $a=2a_0a_1d=o(T^{-2})$, while the individual
second-order slaving estimates give
$Z_i-a_i h_2=O_{W^{k,p}}(T^{-2})$ in each prescribed finite norm.
Thus $W=O_{W^{k,p}}(T^{-2})$. At this first step the integrand in
\eqref{eq:neutral-difference-tail} is $O(s^{-2}\log s)$,
so the same improvement already gives $W=O(T^{-3}\log T)$.
For a desired number of improvements, first choose a finite increasing
hierarchy of Sobolev orders and integrability exponents. We apply the
implication obtained from \eqref{eq:tame} and
\eqref{eq:neutral-difference-tail} successively down that hierarchy. This finite
triangular induction proves \eqref{eq:alllogcentral}. On each fixed
interval $|\xi|\le R$, the cutoff is eventually one. Subtracting
\eqref{eq:radius-profile} and using \eqref{eq:tame}, the source bounds,
and Sobolev embedding on a slightly larger fixed interval gives the
asserted estimate for the first logarithmic-time derivative.
\end{proof}

For the shifted comparison, set
\[
 V_0(\xi,T):=c^{-1}F_0(\sqrt c\xi,c)^2,\qquad
 V_{1,\beta}(\xi,T):=c^{-1}F_1(\sqrt c\xi,c-\beta)^2.
\]
Here both profiles are expressed in their own meridian arclength;
identifying their $\xi$ coordinates is different from identifying
unrescaled orbit radii. Set $W_\beta:=V_{1,\beta}-V_0$ and
$\mathcal W_\beta:=\chi_TW_\beta$, where $\chi_T$ is even, is one on
$|\xi|\le\epsilon\sqrt T$, and vanishes for
$|\xi|\ge2\epsilon\sqrt T$.

Using the Gaussian measure in \eqref{eq:gaussian-space}, set
$\He:=L^2_{\rm even}(\mathbb R,\mathrm{d}\nu)$ and
$\mathcal V:=H^1_{\rm even}(\mathbb R,\mathrm{d}\nu)$.
Thus $\He$ is the even subspace of $\mathcal H_G$, and $\|1\|_{\He}=1$.
The Gaussian operator is
\[
 \mathcal L_G=\partial_\xi^2-\frac\xi2\partial_\xi.
\]
On $\He$, its eigenvalues are $0,-1,-2,\ldots$.
For Gaussian functions, we use
\[
 \langle u,v\rangle_{\He}
 :=\int_{\mathbb R}u(\xi)v(\xi)\,\mathrm{d}\nu(\xi),\qquad
 \|u\|_2:=\|u\|_{\He}.
\]
Pairings between $\mathcal V^*$ and $\mathcal V$ are written with
these spaces as subscripts when needed.

The intrinsic squared-profile nonlinearity is
\[
 \mathcal N_{\rm sq}(V):=-\frac{(\partial_{\xi} V)^2}{V}
 -\frac12(\partial_{\xi} V)\int_0^\xi\frac{(\partial_x V)(x,T)^2}{V(x,T)^2}\,\mathrm{d}x.
\]
For two positive profiles $V_0,V_1$, ordinary subtraction gives
\begin{equation}\label{eq:Ndiff}
\begin{aligned}
 \mathcal N_{\rm sq}(V_1)-\mathcal N_{\rm sq}(V_0)
 &=a_1\partial_\xi W+a_0W
 -\frac12(\partial_\xi V_0)\int_0^\xi(b\partial_x W+aW)(x,T)\,\mathrm{d}x,\\
 a_1&=-\frac{\partial_\xi V_1+\partial_\xi V_0}{V_1}
       -\frac12\int_0^\xi\frac{(\partial_x V_1)(x,T)^2}{V_1(x,T)^2}\,\mathrm{d}x,\\
 a_0&=\frac{(\partial_\xi V_0)^2}{V_1V_0},\\
 b&=\frac{\partial_\xi V_1+\partial_\xi V_0}{V_1^2},\\
 a&=-\frac{(\partial_\xi V_0)^2(V_1+V_0)}{V_1^2V_0^2}.
\end{aligned}
\end{equation}
Choose $\eta_T(\xi)=\eta(\xi/\sqrt T)$ with $\eta$ smooth and even,
equal to one on $[-2\epsilon,2\epsilon]$ and supported in a larger
interval within the common neck. Multiply the coefficients of
\eqref{eq:Ndiff} by $\eta_T(\xi)$ and insert $\eta_T(x)$ in the
Volterra integral. Denote the resulting operator by $\calB_T$. On each interval where $1\le V_i\le3$ and $|{\partial_\xi V_i}|\le C|\xi|/T$, its coefficients satisfy
\[
 |a_1|+|b|\le C|\xi|/T,\qquad |a_0|+|a|\le C\xi^2/T^2.
\]
The signed cutoff equation, with all cutoff commutators and normal
geometric errors included in $\mathcal F_\beta$, is
\begin{equation}\label{eq:gaussian}
 {\partial_T \mathcal W_\beta}=-(\mathcal L_G+1)\mathcal W_\beta
                  -\calB_{T,\beta}\mathcal W_\beta+\mathcal F_\beta.
\end{equation}

Let $P_{\mathrm{rad},\beta}$ identify the
same side of each reflected level and preserve $F_i/U_i$, with target
level $c-\beta$. Set
\[
 \alpha_\beta(c):=U_1(c-\beta)/U_0(c),\qquad
 h_\beta=P_{\mathrm{rad},\beta}^*g_1-g_0.
\]
For a geometric field $A$, define its shifted difference at equal own
arclength by
\[
 (\delta_\beta A)(z,s):=A_1(z,s-\beta)-A_0(z,s).
\]
For tensors, we first use the identification specified in the corresponding
formula. In normalized differences such as $\delta_\beta(F/\sqrt c)$,
the factor $c^{-1/2}$ is common to both terms.
Fix a large own-arclength width $L_{\rm cen}$ and define
\begin{align}\label{eq:mnorm}
 m_\beta(T):={}&\sup_{f_0=e^T}|h_\beta|_{g_0}
   +|\alpha_\beta(e^T)-1|+e^T\left|\frac{\mathrm{d} \alpha_\beta}{\mathrm{d}c}(e^T)\right|+J_\beta(T),\\
 J_\beta(T):={}&\sup_{e^T/2\le s\le e^T,\ |\xi|\le L_{\rm cen}}
 \left\{|\delta_\beta \log F|+|\delta_\beta \log q|+\sqrt s\,|\delta_\beta w|\right\}.
 \nonumber
\end{align}
The symbol $w$ in $\delta_\beta w$ denotes the geometric shift in
$g=q^{-2}dc^2+(dz-wdc)^2+F^2g_{S^2}$, whereas $\mathcal W_\beta$ is the cutoff profile.
Let $\calP_\beta(T)$ be the norm of $\delta_\beta (F/\sqrt c)$ and its first $\log c$ derivative through six $\xi$ derivatives on $\{(c,\xi):e^T/4\le c\le e^T,\ |\xi|\le L_{\rm cen}+1\}$.
Fix $A>3$ large enough to reserve the time margins for the outer central rectangles and their frame comparisons below, and set
$\overline m_\beta(T):=\sup_{|S-T|\le A}m_\beta(S)$.

We first estimate the perturbation of the Gaussian operator in the norm used for the adjoint equation.

\begin{lem}
The cutoff operator $\calB_{T,\beta}:\mathcal V\to\mathcal V^*$
satisfies, uniformly for bounded $\beta$,
\begin{equation}\label{eq:form}
 |\langle\calB_{T,\beta}u,v\rangle|\le\frac CT\|u\|_{\mathcal V}\|v\|_{\mathcal V},
 \qquad \|\calB_{T,\beta}1\|_{\He}\le\frac C{T^2}.
\end{equation}
\end{lem}
\begin{proof}
Fix $\beta$ and write $\calB_T=\calB_{T,\beta}$.
For $u\in C_c^\infty(\R)$, Gaussian integration by parts gives
\begin{align}\label{detail:gaussian-coordinate-multiplier}
 \|\xi u\|_2^2
 &=2\|u\|_2^2+4\int_{\mathbb R}\xi u {\partial_{\xi} u}\,\mathrm{d}\nu\notag\\
 &\le2\|u\|_2^2+\tfrac12\|\xi u\|_2^2+8\|{\partial_{\xi} u}\|_2^2,\notag\\
 \|\xi u\|_2^2&\le4\|u\|_2^2+16\|{\partial_{\xi} u}\|_2^2.
\end{align}
By density, \eqref{detail:gaussian-coordinate-multiplier} extends to
$H^1(\mathbb R,\mathrm{d}\nu)$. This controls the local coefficients in
\eqref{eq:Ndiff} as a form on $\mathcal V$. For its integral term
\[
 -\frac12\eta_T(\xi)(\partial_\xi V_0)(\xi)
       \int_0^\xi\eta_T(x)\bigl(b(x)\partial_xu(x)+a(x)u(x)\bigr)
                       \,\mathrm{d}x,
\]
the required weighted primitive estimate is
\begin{equation}\label{detail:gaussian-weighted-primitive}
 \left\|\int_0^\xi x f(x)\,\mathrm{d}x\right\|_2\le C\|f\|_2.
\end{equation}
Indeed, after conjugating by $e^{-\xi^2/8}$ on the positive half-line,
the kernel is $x e^{-(\xi^2-x^2)/8}\mathbf1_{0<x<\xi}$, and
\[
 \sup_{\xi>0}\int_0^\xi x e^{-(\xi^2-x^2)/8}\,\mathrm{d}x\le4,
 \qquad
 \sup_{x>0}x\int_x^\infty e^{-(\xi^2-x^2)/8}\,\mathrm{d}\xi\le C.
\]
Schur's estimate proves \eqref{detail:gaussian-weighted-primitive};
reflection gives the negative half-line. Since
$|b(x)|\le C|x|/T$ and $|a(x)|\le Cx^2/T^2$, it follows that
\[
 \left\|\int_0^\xi\eta_T(x)
       (b\partial_xu+au)(x)\,\mathrm{d}x\right\|_2
 \le\frac CT\|\partial_\xi u\|_2+\frac C{T^2}\|\xi u\|_2.
\]
Pairing with $\eta_T\partial_\xi V_0\,v$, whose norm is at most
$CT^{-1}\|\xi v\|_2$, bounds the integral term by
$CT^{-2}\|u\|_{\mathcal V}\|v\|_{\mathcal V}$.
On constants, the
derivative terms vanish and the exact expression is
\[
 \calB_T1=\eta_Ta_0-\frac12\eta_T(\partial_\xi V_0)
                       \int_0^\xi\eta_Ta\,\mathrm{d}x.
\]
The bound $|\calB_T1|\le C(\xi^2/T^2+\xi^4/T^3)$ and the Gaussian
moments give the second estimate in \eqref{eq:form}.
\end{proof}
For the central estimates, we retain the standing comparison setting of
\eqref{eq:phase-comparison-setting}. Fix a bounded interval of shifts
$\beta$, a central width $L$, and a large reference level $C$.
Set $T=\log C$, $\varepsilon=C^{-1}$, $s=(c-C)/C$, and $x=z/\sqrt C$.
We use nested rectangles centered at the equator in $c\asymp C$,
$|z|\le L\sqrt C$; their spatial half-widths in $x$ are bounded above
and below, and their potential half-widths in $s$ are comparable to
$T^{-A_0}$ for a fixed $A_0\ge0$. Write $\Omega_{\rm out}$ for the outermost rectangle and set
\begin{equation}\label{central:outer-amplitude}
 M_C:=\sup_{\Omega_{\rm out}}
 (|\delta_\beta k|+|\delta_\beta l|+\sqrt C|\delta_\beta w|),
 \qquad k=\log F,\quad l=\log q.
\end{equation}
All constants below are uniform for bounded $\beta$; finite derivative
orders and fixed rectangle parameters may affect them.

For each background, put
\[
\begin{gathered}
 k:=\log F,\qquad l:=\log q,\qquad Q:=q^2,\qquad m:={\partial_z k},\\
 D:=\partial_c+w\partial_z,\qquad A:=Dk,\qquad B:={\partial_z w},\qquad d:=1+2A.
\end{gathered}
\]

Before taking differences, we bound each metric in the rescaled central coordinates.

\begin{lem}\label[lem]{lem:central-unsigned}
For each integer $j\ge0$ and fixed central width $L$, each background satisfies
\begin{equation}\label{central:coordinate-reserve}
 \left\|k-\tfrac12\log C\right\|_{C^j_{s,x}}
 +\|Cl\|_{C^j_{s,x}}+\left\|\sqrt Cw\right\|_{C^j_{s,x}}
 +\|CA\|_{C^j_{s,x}}+\|CB\|_{C^j_{s,x}}\leq C_{j,L}.
\end{equation}
Moreover $\sqrt C\,\partial_zk=O(T^{-1})$ and
$\sqrt Cw=O(T^{-1})$. The mixed curvature bounds are
\eqref{detail:mixed-curvature-derivatives}.
\end{lem}
\begin{proof}
Lemma~\ref{reflgeom:thick} and
\eqref{reflgeom:curvature-derivatives} give
\begin{equation}
 \mathrm R\leq C_L C^{-1},\qquad
 |\nabla^b\Rm|\leq C_{b,L}C^{-1-b/2}.
\end{equation}
For $X=\nabla f$, the steady curvature equation, the soliton equation,
and Codazzi give, schematically,
\begin{equation}\label{detail:soliton-normal-identities}
\begin{aligned}
 \nabla_X\Rm&=-\Delta\Rm+\Rm*\Rm,\\
 \nabla X&=\Ric,\\
 \Rm(X,\cdot,\cdot,\cdot)&=\nabla\Ric-\nabla\Ric.
\end{aligned}
\end{equation}
The curvature contraction in \eqref{detail:soliton-normal-identities} denotes the alternating covariant derivatives,
with sign determined by the curvature convention.
The first normal derivative has the bound
\begin{align}\label{detail:first-normal-curvature-gain}
 |\nabla_X\nabla^b\Rm|
 &\le C_b\left(|\nabla^{b+2}\Rm|
       +\sum_{j=0}^b|\nabla^j\Rm|\,|\nabla^{b-j}\Rm|\right)\notag\\
 &\le C_b\left(\mathrm R^{2+b/2}
       +\sum_{j=0}^b\mathrm R^{1+j/2}\mathrm R^{1+(b-j)/2}\right)
 \le C_b'\mathrm R^{2+b/2}.
\end{align}
To obtain the first line, we commute $\nabla_X$ through $\nabla^b$
in \eqref{detail:soliton-normal-identities}. The commutators contain
$\nabla^{j+1}X=\nabla^j\Ric$ and derivatives of
$\Rm(X,\cdot,\cdot,\cdot)$; we replace the latter by derivatives of
$\Ric$ using Codazzi before estimating.

Assign weight $1+j/2$ to $\nabla^j\Rm$.
The Laplacian and every product in
\eqref{detail:first-normal-curvature-gain} increase the weight by
one. Repeated use of the same commutator identities expresses
$\nabla_X^a\nabla^b\Rm$ as a finite sum of spatial curvature
monomials of weight $1+a+b/2$. By
\eqref{reflgeom:curvature-derivatives},
\begin{equation}\label{detail:mixed-curvature-derivatives}
 |\nabla_X^a\nabla^b\Rm|
 \le C_{a,b}\mathrm R^{1+a+b/2}.
\end{equation}

The unit meridian
and orbital frame has spatial connection coefficients $O(C^{-1/2})$;
its derivatives in the $X$ direction have coefficients $O(C^{-1})$.
These assertions follow from $\nabla X=\Ric$, $q^2=1-\mathrm R$, and the
warped-product connection formulas. In particular,
\[
 A=Q^{-1}\Ric(e,e),\qquad B=Q^{-1}\Ric(T_z,T_z),\qquad
 w(c,z)=\int_0^z B(c,t)\,\mathrm{d}t,\qquad
 \partial_c=Q^{-1}X-w\partial_z.
\]
These identities give the coordinate derivative bounds inductively: at the
next potential order, differentiating the integral for $w$ uses only
already controlled derivatives of $w$ in the expression for
$\partial_cB$. The equations ${\partial_c k}=A-w{\partial_z k}$ and
\[
 {\partial_z({\partial_z k})}=-\Rm(T_z,e,T_z,e)-QAB-(\partial_z k)^2
\]
give the remaining derivatives of $k$. Thus, for every fixed $j$,
with $s=(c-C)/C$, $x=z/\sqrt C$, and $\varepsilon=C^{-1}$, we obtain
\eqref{central:coordinate-reserve}.
The neutral expansion and the normal-curvature identity also give
$\sqrt C{\partial_z k}=O(T^{-1})$ and $\sqrt Cw=O(T^{-1})$.
\end{proof}

We rewrite the soliton equations in these coordinates to separate the radius equation from the constraints.

\begin{lem}
In reflection-centered coordinates, the soliton equations imply
\eqref{eq:constraints}, \eqref{eq:primitive}, and \eqref{eq:reduced}.
The primitive difference satisfies \eqref{eq:deltaI-low}, whose
contribution to the rescaled scalar equation is $O(T^{-1})$ on
$(\partial_su,\partial_xu,u,V,W)$, where
$u=\delta_\beta k$, $V=C\delta_\beta l$, and $W=\sqrt C\delta_\beta w$.
\end{lem}
\begin{proof}
The scalar curvature of the level is
$S=-4{\partial_z^2 k}+2e^{-2k}-6m^2$. The tangential, mixed, and normal soliton
identities give
\begin{align}\label{eq:constraints}
Dl&=G:=\frac{Q^{-1}(1+4A-S)-1-4A-6A^2}{2d},\\
 {\partial_z w}&=H:=\frac{Q^{-1}(1+S)-1-4A-2A^2}{2d},\nonumber\\
 d\,{\partial_z l}&=-2({\partial_c\partial_z k}+w{\partial_z^2 k}+Am),\nonumber\\
 0&=QD^2k+{\partial_z^2 k}+Dk+2m^2-m{\partial_z l}-e^{-2k}.\nonumber
\end{align}
The tangential Ricci eigenvalues are $QA,QA,QB$, and
$\Ric(n_f,n_f)=QDl$. Taking the ambient Ricci trace and contracting
the Gauss equation give, respectively,
\[
 1-Q=Q(Dl+2A+B),\qquad
 1-Q=S+2QDl-Q(2A^2+4AB).
\]
Solving for $Dl$ and $B$ gives the first two identities in
\eqref{eq:constraints}. In particular $d=1+2A\ge1$ because the angular
Ricci curvature is nonnegative. All derivatives of $G,H$ below refer
to their algebraic arguments $(l,A,S)$.

The derivatives of $H$ and $G$ in \eqref{eq:constraints} satisfy
\begin{equation}
\begin{aligned}
 {\partial_S H}&=\frac1{2Qd},\\
 {\partial_S G}&=-{\partial_S H},\\
 {\partial_l H}&=-\frac{1+S}{Qd},\\
 {\partial_A H}&=-\frac{2(1+A+H)}d.
\end{aligned}
\end{equation}
Since $A=Dk$, $m={\partial_z k}$, $B={\partial_z w}$, and
$S=-4{\partial_z^2 k}+2e^{-2k}-6m^2$, \eqref{eq:constraints} gives
\begin{align}\label{detail:primitive-derivation}
 {\partial_z({\partial_c w})}
 &=(\partial_l H)(G-w{\partial_z l})+(\partial_A H)(DA-w{\partial_z A})+(\partial_S H){\partial_c S},\notag\\
 DA&=Q^{-1}(-{\partial_z^2 k}-A-2m^2+m{\partial_z l}+e^{-2k}),\notag\\
 {\partial_z A}&={\partial_c\partial_z k}+w{\partial_z^2 k}+Bm,\qquad
 {\partial_c S}=-4{\partial_c\partial_z^2 k}-4e^{-2k}{\partial_c k}-12m{\partial_c\partial_z k},\notag\\
 {\partial_z({\partial_c w})}
 &=-4(\partial_S H){\partial_c\partial_z^2 k}+(-(\partial_A H)w-12(\partial_S H)m){\partial_c\partial_z k}
      +(-(\partial_A H)w^2-{\partial_A H}/Q){\partial_z^2 k}\notag\\
 &\quad +((\partial_A H)m/Q-(\partial_l H)w){\partial_z l}+(\partial_l H)G-(\partial_A H)wBm\notag\\
 &\quad +({\partial_A H}/Q)(-A-2m^2+e^{-2k})-4(\partial_S H)e^{-2k}{\partial_c k}.
\end{align}
We substitute ${\partial_z l}=-2d^{-1}({\partial_c\partial_z k}+w{\partial_z^2 k}+Am)$ and
$G=-4(\partial_S G){\partial_z^2 k}+\overline G$ into
\eqref{detail:primitive-derivation}. With
$N=-4{\partial_S H}=-2/(Qd)$, we use
$N{\partial_c\partial_z^2 k}=\partial_z(N{\partial_c\partial_z k})-(\partial_z N){\partial_c\partial_z k}$ and integrate from zero.
Reflection gives $(\partial_c w)(c,0)=(\partial_c\partial_z k)(c,0)=0$, hence it follows
\begin{equation}\label{eq:primitive}
\begin{aligned}
 {\partial_c w}&=N{\partial_c\partial_z k}+I,\\
 N&:=-\frac2{Qd},\\
 I(c,z)&:=\int_0^z\{p_*{\partial_c\partial_z k}+q_*{\partial_z^2 k}+r_*\}(c,y)\,\mathrm{d}y.
\end{aligned}
\end{equation}
Write
$G=-4(\partial_S G){\partial_z^2 k}+\overline G$ and $M_0=-2/d$. Then
\begin{align*}
 p_*={}&-(\partial_A H)w-12(\partial_S H)m-{\partial_z N}+((\partial_A H)m/Q-(\partial_l H)w)M_0,\\
 q_*={}&-(\partial_A H)w^2-{\partial_A H}/Q+((\partial_A H)m/Q-(\partial_l H)w)M_0w+4(\partial_l H){\partial_S H},\\
 r_*={}&-(\partial_A H)wBm+({\partial_A H}/Q)(-A-2m^2+e^{-2k})\\
 &+(\partial_l H)\overline G+((\partial_A H)m/Q-(\partial_l H)w)M_0Am-4(\partial_S H)e^{-2k}{\partial_c k}.
\end{align*}
In this formula ${\partial_z N}={\partial_A N}({\partial_c\partial_z k}+w{\partial_z^2 k}+(\partial_z w)m)+(\partial_l N){\partial_z l}$.
Substitution back into the last equation in \eqref{eq:constraints}
produces the scalar equation
\begin{align}\label{eq:reduced}
 0={}&Q{\partial_c^2 k}+2Qw{\partial_c\partial_z k}
 +(1+Qw^2+2mw/d){\partial_z^2 k}+{\partial_c k}+QmI\\
 &+QmwH+wm+2m^2+2Am^2/d-e^{-2k}.\nonumber
\end{align}

For the endpoint differences put $u:=k_1-k_0$, $v:=l_1-l_0$, and
$b:=w_1-w_0$.
Treat $\mathfrak F=p_*{\partial_c\partial_z k}+q_*{\partial_z^2 k}+r_*$ as a smooth
function of the independent jet variables
$(k,l,w,{\partial_c k},{\partial_z k},{\partial_c\partial_z k},{\partial_z^2 k},{\partial_z l},{\partial_z w})$, using the formula for ${\partial_z N}$
just stated. The ordinary fundamental theorem of calculus gives
\begin{equation}
 \delta_\beta \mathfrak F=A_{cz}{\partial_c\partial_z u}+A_{zz}{\partial_z^2 u}+A_c{\partial_c u}+A_z{\partial_z u}+A_0u
                 +B_0v+B_z{\partial_z v}+C_0b+C_z{\partial_z b},
\end{equation}
where each coefficient is the integral of the corresponding partial
jet derivative along the affine segment. With bars
denoting affine averages, the mixed constraint gives
\begin{align*}
 {\partial_z v}&=j_1{\partial_c\partial_z u}+j_2{\partial_z^2 u}+j_3{\partial_c u}+j_4{\partial_z u}+j_5b,\\
 (j_1,j_2,j_3,j_4,j_5)
 &=-\frac2{\overline d}
 (1,\overline w,\overline{{\partial_z l}+m},
   \overline{w{\partial_z l}+wm+A},\overline{m{\partial_z l}+{\partial_z^2 k}+m^2}).
\end{align*}
Likewise the shift constraint gives
\[
 {\partial_z b}=h_0v+h_c{\partial_c u}+h_z{\partial_z u}+h_{zz}{\partial_z^2 u}+h_uu+h_bb,
\]
where
\[
 (h_0,h_c,h_z,h_{zz},h_u,h_b)
 =\left(\overline{{\partial_l H}},\overline{{\partial_A H}},
 \overline{(\partial_A H)w-12(\partial_S H)m},-4\overline{{\partial_S H}},
 -4\overline{(\partial_S H)e^{-2k}},\overline{(\partial_A H)m}\right).
\]
Consequently
\begin{equation}\label{eq:deltaI}
 \delta_\beta I=\int_0^z
 (P{\partial_c\partial_z u}+Q_*{\partial_z^2 u}+L_c{\partial_c u}+L_z{\partial_z u}+L_0u+L_vv+L_bb)\,\mathrm{d}y,
\end{equation}
with
\begin{align*}
 P&=A_{cz}+B_zj_1,\\
 Q_*&=A_{zz}+B_zj_2+C_zh_{zz},\\
 L_c&=A_c+B_zj_3+C_zh_c,\\
 L_z&=A_z+B_zj_4+C_zh_z,\\
 L_0&=A_0+C_zh_u,\\
 L_v&=B_0+C_zh_0,\\
 L_b&=C_0+B_zj_5+C_zh_b.
\end{align*}
Integrating the first two terms in \eqref{eq:deltaI} by parts gives
\begin{align}\label{eq:deltaI-low}
 \delta_\beta I={}&P(z)(\partial_c u)(z)+Q_*(z)(\partial_z u)(z)\\
 &+\int_0^z\{(L_c-{\partial_z P}){\partial_c u}+(L_z-{\partial_z(Q_*)}){\partial_z u}
                      +L_0u+L_vv+L_bb\}\,\mathrm{d}y.\nonumber
\end{align}
The lower endpoint vanishes: $P$ is odd and $(\partial_z u)(c,0)=0$.
The endpoint factorization is
\[
 \delta_\beta (QmI)=Q_1m_1\delta_\beta I+I_0\delta_\beta (Qm).
\]
On a fixed interval $|z|\le L\sqrt C$, $c\sim C$, $T=\log C$,
Lemma~\ref{lem:central-unsigned} gives
\begin{align*}
 P&=O(C^{-1/2}T^{-1}+C^{-3/2}),\\
 Q_*&=O(C^{-1}),\\
 {\partial_z P}&=O(C^{-1}T^{-1}+C^{-2}),\\
 {\partial_z(Q_*)}&=O(C^{-3/2}),\\
 (L_c,L_z,L_0,L_v,L_b)&=
   (O(1),O(C^{-1/2}),O(C^{-1}),O(1),O(C^{-1/2})).
\end{align*}
For example $B_z=O(C^{-3/2})$ and $C_z=O(C^{-1}T^{-2})$.
With $V=Cv$, $W=\sqrt Cb$ and $x=z/\sqrt C$, the normalized
integrand of $\sqrt C\,\delta_\beta I$ in \eqref{eq:deltaI-low}
has coefficients
\[
 L_c-\partial_z P,\quad
 \sqrt C(L_z-\partial_z Q_*),\quad CL_0,\quad L_v,\quad\sqrt C L_b
\]
on $\partial_s u,\partial_x u,u,V,W$, respectively. These coefficients
and the endpoint multipliers $P/\sqrt C$ and $Q_*$ are uniformly
bounded. The factor $\sqrt C\,Q_1m_1=O(T^{-1})$ then bounds the operator
$C Q_1m_1\delta_\beta I$ by $O(T^{-1})$ on the fixed interval.
For the other term, \eqref{eq:primitive} and
\eqref{central:coordinate-reserve} give $I_0=O(C^{-3/2})$.
Since $\delta_\beta(Qm)=Q_1 C^{-1/2}\partial_xu+m_0\delta_\beta Q$
and $\delta_\beta Q=O(C^{-1})V$, its contribution is also small.
\end{proof}

The constraints recover the lapse and shift differences from the radius difference and its equatorial data.

\begin{lem}\label[lem]{lem:central-reconstruction}
Set $u=\delta_\beta k$, $V=C\delta_\beta l$,
$W=\sqrt C\delta_\beta w$, $y=q^2(1+2Dk)^2$, and
$Y=\delta_\beta((y-1)/(2\varepsilon))$.
Set $Y_0(s)=Y(s,0)$. Then $V,W$ satisfy
\eqref{central:reconstruct} and \eqref{central:lapse-reconstruct},
with uniformly bounded kernels and coefficients.
Set $u_0(s)=u(s,0)$. For nested potential intervals $I\Subset I'$
with margin $d_s$ and each fixed $m\ge0$,
\begin{equation}\label{central:trace-estimate}
 \|Y_0\|_{H^m(I)}
 \leq C_m\sum_{j\leq m}\|\partial_s^ju_0\|_{L^2(I')}
       +C_m d_s^{-q_m}M_C.
\end{equation}
The coefficient of the highest trace norm is independent of $d_s$.
\end{lem}
\begin{proof}
Set
\[
 y:=Q(1+2A)^2=Qd^2.
\]
Since ${\partial_z A}={\partial_c\partial_z k}+w{\partial_z^2 k}+Bm$, the mixed constraint gives
$d {\partial_z l}=-2({\partial_z A}+(A-B)m)$. Consequently the mixed second derivative
cancels exactly:
\begin{equation}\label{central:modified-spatial}
 {\partial_z y}=4Qd(B-A)m
     =2m\{1+S-Q(1+6A+6A^2)\}.
\end{equation}
At the equator put $\mu:=(\partial_c k)(c,0)$, so $A=\mu$ there. The radius
and lapse equations in \eqref{eq:constraints} give
\begin{equation}\label{central:modified-equator}
 {\partial_c y}+K(\mu)y=(1+2\mu)(1+2e^{-2k(c,0)}),\qquad
 K(\mu)=1+2\mu+\frac{2\mu^2}{1+2\mu}\geq1.
\end{equation}
Indeed $Q{\partial_c^2 k}=-{\partial_z^2 k}-\mu+e^{-2k}$ at $z=0$; substitution in
${\partial_c y}=2QGd^2+4Qd {\partial_c^2 k}$ proves the formula, including its sign.

Put $b_i=(1+2\mu_i)(1+2/U_i^2)$ and
$\widetilde K_1(s)=K(\mu_1(s-\beta))$. Subtracting
\eqref{central:modified-equator} and integrating from $c_*<c$ gives
\begin{equation}\label{central:equatorial-propagation}
\begin{aligned}
 \delta_\beta y(c,0)
 &=e^{-\int_{c_*}^c\widetilde K_1(s)\,\mathrm{d}s}\delta_\beta y(c_*,0)\\
 &\quad+\int_{c_*}^c e^{-\int_s^c\widetilde K_1(t)\,\mathrm{d}t}
       [\delta_\beta b-(\delta_\beta K)y_0](s,0)\,\mathrm{d}s.
\end{aligned}
\end{equation}

For the spatial reconstruction, set at either endpoint
\[
\begin{aligned}
 \widehat k&:=k-\tfrac12\log C,& p&:=\partial_x\widehat k,\\
 \zeta&:=\sqrt Cw,& h&:=\partial_s\widehat k+\zeta p,\\
 \rho_{\rm lap}&:=\frac{y-1}{2\varepsilon},&
 \widehat S&:=-4\partial_x^2\widehat k+2e^{-2\widehat k}-6p^2.
\end{aligned}
\]
Then $A=\varepsilon h$, $S=\varepsilon\widehat S$, and
$Q=(1+2\varepsilon\rho_{\rm lap})/(1+2\varepsilon h)^2$.
Equations \eqref{eq:constraints} and
\eqref{central:modified-spatial} become
\begin{align}\label{central:spatial-system}
 {\partial_x \zeta}&=\mathcal B_\varepsilon
 :=\frac{Q^{-1}(1+\varepsilon\widehat S)-1-4\varepsilon h
                    -2\varepsilon^2h^2}{2\varepsilon(1+2\varepsilon h)},\\
 {\partial_x \rho_{\rm lap}}&=\mathcal R_\varepsilon
 :=\frac p\varepsilon
 \{1+\varepsilon\widehat S-Q(1+6\varepsilon h+6\varepsilon^2h^2)\}.
 \nonumber
\end{align}
Both quotients extend smoothly to $\varepsilon=0$, with
\[
 \mathcal B_0=\tfrac12\widehat S-\rho_{\rm lap},\qquad
 \mathcal R_0=p(\widehat S-2h-2\rho_{\rm lap}).
\]
Their coefficients and every required finite derivative are uniformly
bounded by \eqref{central:coordinate-reserve}.

We write $u:=\delta_\beta k$, $V:=C\delta_\beta l$, $W:=\sqrt C\delta_\beta w$, and
$Y:=\delta_\beta \rho_{\rm lap}$. We subtract the smooth formulas in independent variables
\eqref{central:spatial-system} by the fundamental theorem of calculus
in the independent variables
$(\widehat k,p,{\partial_x^2 \widehat k},{\partial_s \widehat k},\rho_{\rm lap},\zeta)$.
This gives an ordinary differential system in $x$,
\begin{equation}\label{central:linear-spatial}
\begin{aligned}
 \partial_x\binom YW
 &=\mathsf A\binom YW+E_2{\partial_x^2 u}+E_s {\partial_s u}+E_1{\partial_x u}+E_0u,\\
 (Y,W)(s,0)&=(Y_0(s),0).
\end{aligned}
\end{equation}
Here $\binom YW$ denotes the column $(Y,W)^{\mathsf t}$.
The coefficient derivatives are uniformly bounded, and
\[
 E_2=\binom{-4p}{-2}+O(\varepsilon),\qquad
 E_s=\binom{-2p}{0}+O(\varepsilon)
\]
in the sense of affine endpoint averages, so $|E_s|\leq C/T$.
Let $\mathsf T(s;x,t)$ be the fundamental matrix of $\mathsf A$.
Integration by parts of the ${\partial_x^2 u}$ term gives the exact formula
\begin{align}\label{central:reconstruct}
 \binom YW(s,x)={}&\mathsf T(s;x,0)\binom{Y_0(s)}0+E_2(s,x)(\partial_x u)(s,x)\\
 &+\int_0^x\!\big\{[\mathsf T E_1-\partial_t(\mathsf T E_2)]{\partial_x u}
                  +\mathsf T E_s {\partial_s u}+\mathsf T E_0u\big\}(s,t)\,\mathrm{d}t.
 \nonumber
\end{align}
The endpoint term at zero is absent because $(\partial_x u)(s,0)=0$.
All kernels in this formula have bounded finite derivatives on the
fixed spatial interval. Finally the algebraic formula for $Q$ gives
\begin{equation}\label{central:lapse-reconstruct}
 V=a_Y Y+a_s{\partial_s u}+a_x{\partial_x u}+a_WW,
\end{equation}
where the averaged coefficients can be written explicitly as
\[
 a_Y:=\overline{(1+2\varepsilon\rho_{\rm lap})^{-1}},\quad
 a_s=-2\overline{(1+2\varepsilon h)^{-1}},\quad
 a_x=-2\overline{\zeta(1+2\varepsilon h)^{-1}},\quad
 a_W:=-2\overline{p(1+2\varepsilon h)^{-1}}.
\]
These averages use the same independent variables as
\eqref{central:linear-spatial}. At $\varepsilon=0$, $a_Y=1$ and
$a_s=-2$.

Set $u_0(s):=u(s,0)$, $\mu_i:={\partial_c k_i}(c,0)$, and let bars
in the next display denote affine averages in $(k,\mu)$. Subtracting
\eqref{central:modified-equator} gives exactly
\begin{equation}
 \varepsilon {\partial_s Y_0}+aY_0=f_0u_0+\varepsilon b_0{\partial_s u_0},
\end{equation}
where
\[
\begin{aligned}
 a&:=K(\mu_1),\\
 f_0&:=-2C\,\overline{(1+2\mu)e^{-2k}},\\
 \varepsilon b_0&:=\overline{1+2e^{-2k}}
                         -\tfrac12y_0\,\overline{\frac{\mathrm{d} K}{\mathrm{d}\mu}(\mu)}.
\end{aligned}
\]
Here $y_0=y_0(s,0)$ is the modified lapse of the unshifted background.
The cancellation in the derivative forcing can also be seen without
dividing a difference of order-one coefficients by $\varepsilon$.
Indeed $K'(\mu)=3-(1+2\mu)^{-2}$ and hence
\[
 b_0=2\overline{C e^{-2k}}-C(y_0-1)
 -2y_0\overline{\frac{(C\mu)(1+\mu)}{(1+2\mu)^2}}.
\]
Every factor is regular in the rescaled variables: at the center
$C\mu=\partial_s\widehat k$, $C e^{-2k}=e^{-2\widehat k}$
and $C(y_0-1)=2\rho_{{\rm lap},0}$. Thus rectangular-window
differentiation of $b_0$ incurs no power of $C$ beyond the
available coefficient bounds. Since $\mu_i=O(\varepsilon)$,
$y_i=1+O(\varepsilon)$, and $\frac{\mathrm{d} K}{\mathrm{d}\mu}(0)=2$, the coefficients
$a,f_0,b_0$ have bounded finite $s$ derivatives, and $a\geq1$.
Set $\widehat Y_0:=Y_0-b_0u_0$. Then
\begin{equation}
 \varepsilon {\partial_s \widehat Y_0}+a\widehat Y_0=f_*u_0,\qquad f_*:=f_0-ab_0-\varepsilon{\partial_s b_0}.
\end{equation}

At $x=0$
the defining identity for $y$ implies
\begin{equation}\label{central:trace-distribution}
 Y_0=\overline{Qd^2}\,V(s,0)+2\overline{Qd}\,{\partial_s u_0}.
\end{equation}
Here the bars denote affine averages in $(l,\mu)$. By \eqref{central:outer-amplitude}, $|u_0|\leq M_C$ and $|V(s,0)|\leq\varepsilon^{-1}M_C$.
Consequently \eqref{central:trace-distribution} controls the incoming
$\widehat Y_0$ as a distribution of order one, with bound $C\varepsilon^{-1}M_C$;
no derivative of the difference at a potential face is prescribed.
We choose a cutoff which rises from zero to one before the smaller
potential interval. We apply the causal kernel
\[
 \mathcal K(s,t):=\varepsilon^{-1}
  \exp\left(-\varepsilon^{-1}\int_t^s a(\tau)\,\mathrm{d}\tau\right)
  \boldsymbol 1_{t<s}
\]
to the equation for the cut-off $\widehat Y_0$. For the term supported where the
cutoff changes, we substitute \eqref{central:trace-distribution} and
integrate the derivative of $u_0$ by parts. At distance $d_s>0$
from this support, every fixed $s$ derivative of that term is bounded
by a finite sum of
\[
 C d_s^{-j}\varepsilon^{-n}e^{-d_s/(2\varepsilon)}M_C
 \leq C_{j,n}d_s^{-j-n}M_C.
\]
Since $a\ge1$, the causal kernel satisfies
\begin{align}\label{detail:causal-kernel-masses}
 \sup_s\int_{t<s}\mathcal K(s,t)\,\mathrm{d}t
 &\le\int_0^\infty\varepsilon^{-1}e^{-r/\varepsilon}\,\mathrm{d}r=1,\notag\\
 \sup_t\int_{s>t}\mathcal K(s,t)\,\mathrm{d}s&\le1,\notag\\
 \sup_s\int_{t<s}\frac{|s-t|^j}{\varepsilon^j}
                  \mathcal K(s,t)\,\mathrm{d}t
 &\le\int_0^\infty r^je^{-r}\,\mathrm{d}r=j!.
\end{align}
The moment estimate in \eqref{detail:causal-kernel-masses} also holds with the roles of $s,t$ interchanged.
Thus the source away from the incoming face is controlled by
Schur's $L^2$ kernel estimate.
To commute without a factor $\varepsilon^{-1}$, we use
\[
 (\partial_s+\partial_t)\mathcal K(s,t)
   =-\frac{a(s)-a(t)}{\varepsilon}\mathcal K(s,t).
\]
The derivative of the indicator cancels in this sum. Each difference $\partial_s^ja(s)-\partial_t^ja(t)$ is bounded by $C_j|s-t|$.
Consequently every fixed iterate of $\partial_s+\partial_t$ applied
to the kernel has bounded row and column $L^1$ masses, by the
exponential moment integrals. We transfer $\partial_t$ to the source
by integration by parts and apply the $L^2$ kernel bound. Boundary
terms lie in the cutoff region and are estimated as above.
More explicitly, a differentiated cutoff on the source can produce
$\chi^{(i)}\partial_t^j u_0$ with $i\ge1$. This term is separated
from $I$ by at least $d_s/2$ if the transition is taken in the
outer half of the incoming margin. Integrate all $j$ derivatives
back onto the kernel and the compactly supported coefficient.
Their cost is at most a fixed polynomial in $d_s^{-1}$ and
$\varepsilon^{-1}$ times $e^{-d_s/(2\varepsilon)}M_C$.
The terms with no cutoff derivative retain the uniform Schur
constant, in particular for $\partial_s^m u_0$.
Thus, on nested potential intervals $I\Subset I'$, we obtain
\eqref{central:trace-estimate}.
\end{proof}

We combine the reconstruction with the radius equation to estimate derivatives on a smaller central rectangle.

\begin{prop}\label[prop]{prop:central-jets}
For every integer $m\ge0$, on each fixed smaller central rectangle,
\begin{equation}\label{eq:jets}
 \max_{2a+b\leq m}\left\{
 C^{a+b/2}|\partial_c^a\partial_z^b\delta_\beta k|
 +C^{1+a+b/2}|\partial_c^a\partial_z^b\delta_\beta l|
 +C^{1/2+a+b/2}|\partial_c^a\partial_z^b\delta_\beta w|\right\}
 \leq C_mT^{P_m}M_C.
\end{equation}
\end{prop}
\begin{proof}
The principal scalar operator is
$P_\varepsilon=\varepsilon\partial_s^2+\partial_s+\partial_x^2$.
For real $u\in C_c^\infty(\mathbb R^2)$, integration by parts gives
\begin{align}\label{detail:graph-cross-terms}
 \langle {\partial_s^2 u},{\partial_s u}\rangle
 &=\tfrac12\int_{\mathbb R^2}\partial_s((\partial_s u)^2)\,\mathrm{d}x\,\mathrm{d}s=0,\notag\\
 \langle {\partial_s u},{\partial_x^2 u}\rangle
 &=-\tfrac12\int_{\mathbb R^2}\partial_s((\partial_x u)^2)\,\mathrm{d}x\,\mathrm{d}s=0,\notag\\
 \langle {\partial_s^2 u},{\partial_x^2 u}\rangle
 &=-\int_{\mathbb R^2}(\partial_s u){\partial_s\partial_x^2 u}\,\mathrm{d}x\,\mathrm{d}s=\|{\partial_s\partial_x u}\|_2^2.
\end{align}
Expanding the square and using \eqref{detail:graph-cross-terms},
\begin{equation}\label{eq:graphid}
 \|P_\varepsilon u\|_2^2
 =\varepsilon^2\|{\partial_s^2 u}\|_2^2+\|{\partial_s u}\|_2^2+\|{\partial_x^2 u}\|_2^2
                  +2\varepsilon\|{\partial_s\partial_x u}\|_2^2.
\end{equation}
We define
\begin{equation}
\begin{gathered}
 \mathfrak G_\varepsilon(u;\Omega)
 :=\|u\|_2+\|{\partial_x u}\|_2+\|{\partial_s u}\|_2+\|{\partial_x^2 u}\|_2
       +\sqrt\varepsilon\|{\partial_s\partial_x u}\|_2+\varepsilon\|{\partial_s^2 u}\|_2,
 \\
 N_m(r):=\sum_{|\alpha|\leq m}
           \mathfrak G_\varepsilon(\partial^\alpha u;\Omega_r).
\end{gathered}
\end{equation}
The rectangles $\Omega_r$ are centered at the equator; their spatial
half-widths lie in a fixed interval $[L_-,L_+]$ with $L_->0$.
Their potential half-widths are comparable to
$h=T^{-A_0}$, where $A_0$ is fixed. Thus inverse potential margins
are bounded by $T^{A_0}$ times inverse differences of the rectangle
parameters.

The one-dimensional trace inequality on these spatial intervals is
\begin{equation}
 \|v(s,0)\|_{L^2_s}
       \leq\eta\|{\partial_x^2 v}\|_{L^2_{s,x}}+C_\eta\|v\|_{L^2_{s,x}}.
\end{equation}
For a direct bound uniform in the potential width, choose
$0<\ell<L_-$ and average Taylor's formula for $v(s,x)$ about zero
over $[-\ell,\ell]$. The linear term integrates to zero. The
integral remainder at $x$ is bounded by
$|x|^{3/2}\|v_{xx}(s,\cdot)\|_2/\sqrt{3}$ by the Cauchy--Schwarz inequality.
Consequently the trace norm is at most
$(2\ell)^{-1/2}\|v\|_2+
2\ell^{3/2}\|v_{xx}\|_2/(5\sqrt{3})$ after integration in $s$.
Choosing $\ell$ in terms of $\eta,L_-$ gives the stated inequality.
We apply it to $v=\partial_s^ju$ in
\eqref{central:trace-estimate}. We differentiate
\eqref{central:reconstruct} and use
\eqref{central:linear-spatial} for ${\partial_x W}$.
A derivative hitting a kernel leaves a derivative of $u$ of lower
base order; a derivative hitting ${\partial_s u}$, ${\partial_x u}$, or ${\partial_x^2 u}$ is covered
by the graph norm at the same base order. Formula
\eqref{central:lapse-reconstruct} has the same property. Hence, for
$r<r'$,
\begin{equation}\label{central:reconstruction-estimate}
 \sum_{|\alpha|\leq m}
 (\|\partial^\alpha V\|_{2,\Omega_r}
  +\|\partial^\alpha W\|_{2,\Omega_r}
  +\|\partial_x\partial^\alpha W\|_{2,\Omega_r})
 \leq C_m N_m(r')
       +C_mT^{q_m}(r'-r)^{-q_m}M_C.
\end{equation}
The coefficient of $N_m(r')$ is independent of the margins.

Write $A_{xx}:=1+Qw^2+2mw/d$ and
$\mathcal J:=QmwH+wm+2m^2+2Am^2/d-e^{-2k}$ in
\eqref{eq:reduced}. Subtract at equal source coordinates, multiply
by $C$ and retain the second derivatives of $u$ together. This gives
\begin{align}
0={}&P_\varepsilon u
 +(Q_1-1)\varepsilon\partial_s^2u
 +(2Q_1w_1)\sqrt\varepsilon\partial_s\partial_xu
 +(A_{xx,1}-1)\partial_x^2u\notag\\
 &+C\delta_\beta(QmI)+C\delta_\beta\mathcal J
   +C(\delta_\beta Q)\partial_c^2 k_0
   +2C\delta_\beta(Qw)\partial_c\partial_z k_0
   +C(\delta_\beta A_{xx})\partial_z^2 k_0 .
\label{detail:central-perturbations}
\end{align}
The three principal perturbation coefficients are, respectively,
$O(\varepsilon)$, $O(\sqrt\varepsilon/T)$, and $O(\varepsilon)$.
For the last three terms the background derivatives have sizes
$O(C^{-2})$, $O(C^{-3/2})$, and $O(C^{-1})$, respectively.
Here $\delta_\beta Q$ is a bounded coefficient times $V/C$,
$\delta_\beta w=W/\sqrt C$, and
\[
 \delta_\beta m=C^{-1/2}\partial_xu,\qquad
 \delta_\beta A=C^{-1}(\partial_su+\sqrt Cw_1\partial_xu+\sqrt Cm_0 W).
\]
In particular the three background-derivative terms in \eqref{detail:central-perturbations} are small operators on the
first derivatives and on $V,W$.
For $C\delta_\beta\mathcal J$, use the shift constraint to write
$H=\partial_z w$ and $\delta_\beta H=C^{-1}\partial_xW$.
The coefficient on $\partial_x W$ is $Q_1m_1w_1=O(C^{-1}T^{-2})$,
up to replacing a factor by its other endpoint value.
The terms $C\delta_\beta(wm+2m^2)$ have coefficients $O(T^{-1})$
on $\partial_x u,W$, and $-C\delta_\beta e^{-2k}$ is a bounded
zeroth-order term on $u$. The other products in $\mathcal J$ have
small coefficients by \eqref{central:coordinate-reserve}.
Finally, the bound following \eqref{eq:deltaI-low} controls
$C\delta_\beta(QmI)$ by an $O(T^{-1})$ operator on
$(\partial_su,\partial_xu,u,V,W)$. Thus all terms containing
highest-order derivatives in \eqref{detail:central-perturbations}
are controlled by the graph norm and
\eqref{central:reconstruction-estimate}, with small coefficients
independent of the rectangle margins. After commuting
$\partial^\alpha$, a derivative on a coefficient leaves a term
of strictly lower base order, with bounds from
\eqref{central:coordinate-reserve}.

To localize the scalar identity, we apply \eqref{eq:graphid} to
$\theta\partial^\alpha u$. Its commutator is exactly
\[
 [P_\varepsilon,\theta]v
 =2\varepsilon(\partial_s \theta) {\partial_s v}+2(\partial_x \theta){\partial_x v}
       +(\varepsilon{\partial_s^2 \theta}+{\partial_s \theta}+{\partial_x^2 \theta})v.
\]
If $d_s,d_x$ denote the margins, one-dimensional interpolation gives
\begin{equation}\label{detail:margin-interpolation}
\begin{aligned}
 \varepsilon d_s^{-1}\|{\partial_s v}\|_2
 &\leq\eta\varepsilon\|{\partial_s^2 v}\|_2
                  +C_\eta\varepsilon d_s^{-2}\|v\|_2,\\
 d_x^{-1}\|{\partial_x v}\|_2
 &\leq\eta\|{\partial_x^2 v}\|_2+C_\eta d_x^{-2}\|v\|_2.
\end{aligned}
\end{equation}
For either coordinate $y=s,x$, take a translation length
$h_y=\eta d_y$ inside the larger rectangle, with $0<\eta<1$.
Taylor's integral formula gives
\[
 v_y(y)=\frac{v(y+h_y)-v(y)}{h_y}
 -\frac1{h_y}\int_0^{h_y}(h_y-t)v_{yy}(y+t)\,dt .
\]
Translation in the $L^2$ norm followed by integration bounds the
right hand side by $2h_y^{-1}\|v\|_2+
(h_y/2)\|v_{yy}\|_2$ on the larger rectangle. Multiplication by
$\varepsilon/d_s$ or $1/d_x$ gives \eqref{detail:margin-interpolation},
with the coefficient of the weighted second derivative independent
of both rectangle widths and of $\varepsilon$.
No cutoff is applied to the spatial reconstruction equations:
\eqref{central:reconstruction-estimate} is used on an intermediate
rectangle. The integral reconstruction in \eqref{eq:deltaI-low}
therefore introduces no additional cutoff terms.

We use three intermediate rectangles with equal fractions of the
available margins. Equations \eqref{central:reconstruction-estimate}
and \eqref{eq:graphid} give a coefficient $C_m/T+C_m\eta$ on the
outer highest graph norm, independently of those margins. We choose
$\eta$ first and then $T$ large. For $m\geq1$, the undifferentiated
$L^2$ norm of $\partial^\alpha u$ in the cutoff commutator is
controlled by $N_{m-1}$: remove one $s$ or $x$ derivative and use
that derivative in its graph norm. At $m=0$ it is bounded by $CM_C$.
Thus
\begin{equation}
 N_m(r)\leq\eta N_m(r')+
 C_{m,\eta}T^{q_m}(r'-r)^{-q_m}
       \left(M_C+\sum_{j<m}N_j(r')\right),\qquad r<r'.
\end{equation}
We choose geometric margins and $\eta$ smaller than their inverse
polynomial growth factor. We keep the limiting outer rectangle strictly
inside the original smooth rectangle. The remainder tends to zero,
since its actual smooth norm is finite for each fixed $C$.
We induct on $m$, reserving a slightly larger rectangle for the already
estimated lower orders. This proves
$N_m(r_*)\leq C_mT^{P_m}M_C$ at every fixed interior $r_*<1$.
The reconstruction estimate gives the same bound for the required
$l,w$ derivatives.

Finally, we use ordinary two-dimensional Sobolev embedding on one more
smaller rectangle compactly contained in the controlled domain, using two additional derivatives. Its constants
lose only powers of $h^{-1}=T^{A_0}$. Returning to $(c,z)$ proves,
for every fixed finite order $m$,
\eqref{eq:jets}.
\end{proof}

Restricting the central estimates to the overlap with the caps gives the boundary data for the cap comparison.

\begin{cor}
Suppose $\|\mathcal W_\beta(T)\|_{\He}\le CT^N e^{-qT}$ for some $q>0$.
For each fixed $0<d<q$,
\begin{equation}\label{eq:tracebound}
 \calP_\beta(T)\le C_d T^{P_d}e^{-dT}.
\end{equation}
The estimate is uniform on bounded intervals of shifts on which the Gaussian bound is uniform.
\end{cor}
\begin{proof}
In $(S,\xi)=(\log c,z/\sqrt c)$ choose fixed margins about the translated
trace rectangle $[T-\log4,T]\times[-L_{\rm cen}-1,L_{\rm cen}+1]$.
On the larger rectangle the Gaussian density is bounded below, the cutoff
is one, and the two scaled radii are bounded below. Since $W_\beta$ is
the difference of their squares, $v=\delta_\beta(F/\sqrt c)$ satisfies
$\|v\|_{L^2(\mathrm dS\,\mathrm d\xi)}\le CT^Ne^{-qT}$ there.
Lemma~\ref{lem:central-unsigned} gives uniform $C^k$ bounds for both
scaled radii for each fixed $k$: exponentiate $k_i=\log F_i$ after
subtracting $\tfrac12\log c$, and use $c-\beta\asymp c$ for bounded shifts.
Multiply $v$ by a smooth cutoff supported in the larger rectangle and
equal to one on the trace slab. For the resulting function $v_*$,
Sobolev embedding in two dimensions and interpolation give, for $m>9$,
\[
 \calP_\beta(T)\le C\|v_*\|_{H^9}
 \le C\|v_*\|_{L^2}^{1-9/m}\|v_*\|_{H^m}^{9/m}
 \le C_m T^{N_m}e^{-q(1-9/m)T}.
\]
Choosing $m$ with $q(1-9/m)>d$ proves \eqref{eq:tracebound}.
This completes the proof.
\end{proof}

We also need to estimate the geometric source in the profile equation from the central metric difference.

\begin{lem}\label[lem]{lem:central-source}
Fix $R>0$ and $R'>\sqrt2 R+2$, and put
\[
 M_{\rm nor}(c):=\sup_{\substack{c/4\le s\le 2c\\ |z|\le R'\sqrt s}}
 (|\delta_\beta k|+|\delta_\beta l|+\sqrt s\,|\delta_\beta w|)(z,s).
\]
On $|z|\le R\sqrt c$, the geometric source differences satisfy
\begin{equation}\label{central:source-gain}
 |\delta_\beta E_{\rm orb}|+c|\delta_\beta E_{\rm rad}|
 \le c^{-1}CT^PM_{\rm nor}(c)+c^{-1}Ce^{-\sigma c}I_{\rm face}.
\end{equation}
For the fixed spatial derivative order $m$ used below, set
$s_i=c/2-i\beta$ and define
\begin{equation}
\begin{aligned}
 I_{\rm face}(c):=1+\sum_{i=0}^1\bigl(&c^2
   \left\|Z_{R,i}(\sqrt{s_i}\,\cdot,s_i)\right\|_{C^m([-R',R'])}\\
 &+c\left\|Z_{\mathfrak v,i}(\sqrt{s_i}\,\cdot,s_i)\right\|_{C^m([-R',R'])}\bigr).
\end{aligned}
\end{equation}
Here $Z_{R,i},Z_{\mathfrak v,i}$ are the normal fields in
\eqref{eq:central-normal-fields}. The individual derivative bounds
imply that $I_{\rm face}(c)$ is bounded by a fixed polynomial in $c,T$;
we suppress its argument below.
\end{lem}
\begin{proof}
We use the fields $\mathscr U$, $\mathfrak v$, $Z_R$, and
$Z_{\mathfrak v}$ defined in \eqref{eq:central-normal-fields}.
To obtain the extra factor $c^{-1}$ in the geometric source,
we apply their normal evolution equations.
For an orbit-invariant scalar $h$, the normal and tangential
decomposition of the drift Laplacian is
\[
 (\Delta_g+X)h=q^2D^2h+Dh+h_{zz}
       +(2F_z/F-q_z/q)h_z .
\]
The coefficient of $Dh$ is $(\Delta_g+X)c=1$ by normalization;
the tangential first-order terms come from the level volume and
the acceleration of its unit normal. If $k$ denotes the quotient
metric, the angular soliton equation reads
$F(\Delta_k+X)F=1-|\nabla F|_k^2$. Consequently
$(\Delta_k+X)\mathscr U=2$, while lifting to the full warped metric
adds $|\nabla\mathscr U|^2/\mathscr U$. In the displayed scalar
operator the term $2F_z\mathscr U_z/F$ cancels
$\mathscr U_z^2/\mathscr U$ exactly. Solving for the remaining
normal derivative therefore gives
\[
 Z_{\mathfrak v}=q^{-2}(2-\mathscr U_{zz}-\mathfrak v)
       +(q_z/q^3)\mathscr U_z+\mathfrak v^2/\mathscr U .
\]
Differentiating with $D$ and using
$[D,\partial_z^2]=-2w_z\partial_z^2-w_{zz}\partial_z$
produces the radius equation below, including the contribution
$2\mathfrak v Z_{\mathfrak v}/\mathscr U$ to its damping coefficient.
The scalar soliton equation and the warped-radius equation give
\begin{equation}
\begin{gathered}
 q^2DZ_R+Z_R=S_R-\tfrac12Z_R^2,\\[2pt]
 DZ_{\mathfrak v}+\left(q^{-2}-\frac{2\mathfrak v}{\mathscr U}\right)
 Z_{\mathfrak v}=\mathcal S_{\mathfrak v},\\[2pt]
 S_R=-\partial_z^2\mathrm R
 -\left(\frac{2\partial_zF}{F}-\frac{\partial_zq}{q}\right)\partial_z\mathrm R
 -4(\partial_zq)^2-2q^4(\partial_zw)^2-\frac{q^4\mathfrak v^2}{\mathscr U^2}.
\end{gathered}
\end{equation}
Set
$P_q:=q^{-2}$, $Q_q:={\partial_z q}/q^3$, and
$\Theta=Dq=q^{-1}-q-q({\partial_z w}+\mathfrak v/\mathscr U)$. Then
\begin{align*}
 \mathcal S_{\mathfrak v}
 &=(DP_q)(2-\partial_z^2\mathscr U-\mathfrak v)
       -P_q\partial_z^2\mathfrak v\\
 &\quad+P_q\bigl((\partial_z^2w)\partial_z\mathscr U
                +2(\partial_zw)\partial_z^2\mathscr U\bigr)\\
 &\quad+(DQ_q)\partial_z\mathscr U
       +Q_q\bigl(\partial_z\mathfrak v-(\partial_zw)\partial_z\mathscr U\bigr)
       -\frac{\mathfrak v^3}{\mathscr U^2},\\
 DP_q&=-2q^{-3}\Theta,\\
 DQ_q&=q^{-3}\bigl(\partial_z\Theta-(\partial_zw)\partial_zq\bigr)
       -3q^{-4}\Theta\partial_zq.
\end{align*}
In $\xi=z/\sqrt s$ the normal characteristic for the reference
endpoint satisfies $s\,\mathrm{d}\xi/\mathrm{d}s=\sqrt s\,w_0-\xi/2$.
Integrating up to a first exit, using $\sqrt s\,w_0=O(T^{-1})$ on
fixed central intervals, puts the backward characteristic from
$|\xi|\le R$ inside $|\xi|\le\sqrt2 R+1$ on $[c/2,c]$.
At each level of this interval, the local rectangles of
Proposition~\ref{prop:central-jets} fit inside the domain defining
$M_{\rm nor}(c)$ with positive spatial and potential margins.
That proposition bounds the required scaled derivatives of the slow
fields by $CT^P M_{\rm nor}(c)$ throughout the characteristic segment.

Subtract the endpoints at equal source coordinates, retaining the
transport terms $(w_1-w_0)\partial_z Z_{*,1}$ and the differences of
the zeroth-order coefficients as in \eqref{detail:damped-normal-form}.
For the source bounds, assign sizes $s$, $1$, and $s^{-1}$
to $\mathscr U$, $\mathfrak v=2\mathscr U A$, and
$\mathrm R=1-q^2$, respectively. Each $\partial_z$ costs $s^{-1/2}$.
Lemma~\ref{lem:central-unsigned} gives these unsigned sizes, and
Proposition~\ref{prop:central-jets} gives the same sizes times
$T^PM_{\rm nor}(c)$ for their differences. The formulas above give
the sizes $s^{-1}$ for $DP_q$ and $s^{-3/2}$ for $DQ_q$ and their
differences with the same factor. Thus $\partial_z^2\mathrm R$ and
the Ricci-square terms have size at most $s^{-2}$, while
$\partial_z^2\mathfrak v$ and $(DQ_q)\partial_z\mathscr U$ have
size at most $s^{-1}$. The remaining products have the same bounds.
The transport and damping differences obey these bounds as well,
since $Z_R$ and $Z_{\mathfrak v}$ have unsigned sizes $s^{-2}$ and
$s^{-1}$ by the normal derivative bounds. This gives source estimates
$Cs^{-2}T^PM_{\rm nor}(c)$ and $Cs^{-1}T^PM_{\rm nor}(c)$, respectively,
also after fixed normalized spatial derivatives.
To track the initial data after commutation, write either signed
equation in the form $(D_0+b)Z=G$ and put $j_0=2$ for the
scalar curvature field and $j_0=1$ for the radius field. Division
of the first equation by $q^2$ and absorption of the signed
quadratic term into $b$ give $b\ge b_*>0$ for large $c$ in
both equations. For $Y_j=s^{j_0+j/2}\partial_z^j Z$, the
commutator $[D_0,\partial_z]=-(\partial_z w_0)\partial_z$
gives diagonal damping
$b+j\partial_z w_0-(j_0+j/2)/s\ge b_*/2$. The other terms
contain only $Y_k$, $k<j$, with polynomially bounded coefficients
in $T$: derivatives of $b$ cost $s^{-1/2}$ and each term with two
or more derivatives on $w_0$ has an additional factor $s^{-1}$.
The scaled forcing is bounded by $CT^P M_{\rm nor}(c)$.
Iterating the scalar variation formula along the same characteristic
at most $m+1$ times produces kernels bounded by
$CT^{P_m}(1+u^m)e^{-b_*u/2}$ at elapsed potential time $u$.
Their integrals cost only $CT^{P_m}$, while at $u=c/2$ the
polynomial prefactor is absorbed by decreasing the fixed positive
exponential rate. The strict spatial margin also contains the
target incoming point in its native normalization
$z/\sqrt{c/2-\beta}$ for every bounded shift at large $c$.
This gives
\[
 c^2\|\delta_\beta Z_R\|_{C^m}+c\|\delta_\beta Z_{\mathfrak v}\|_{C^m}
 \le C\left(T^P M_{\rm nor}(c)+e^{-\sigma c}I_{\rm face}\right).
\]

Indeed, if $K_{no}=\Rm(n_f,e,n_f,e)$ and
$K_{nz}=\Rm(n_f,T_z,n_f,T_z)$, exact identities give
\begin{align*}
 K_{no}={}&-q^2Z_{\mathfrak v}/(2\mathscr U)+q^2\mathfrak v^2/(4\mathscr U^2)
 -q\Theta\mathfrak v/(2\mathscr U)+({\partial_z q}/q){\partial_z \mathscr U}/(2\mathscr U),\\
 K_{nz}={}&-Z_R/2-2K_{no}.
\end{align*}
To verify the normal orbital identity, the warped-product curvature
formula gives $K_{no}=-\Hess F(n_f,n_f)/F$ on the quotient.
Here $n_f=qD$, and the soliton potential levels have acceleration
$\nabla_{n_f}n_f=(\partial_z q/q)T_z$, as follows by pairing
$\nabla_{n_f}(\nabla f/q)$ with $T_z$ and using the symmetry of
$\Hess f$. Thus
\[
 K_{no}=-q^2D^2F/F-q(Dq)DF/F
             +(\partial_z q/q)\partial_z F/F.
\]
Inserting $DF/F=\mathfrak v/(2\mathscr U)$ and
$D^2F/F=Z_{\mathfrak v}/(2\mathscr U)
             -\mathfrak v^2/(4\mathscr U^2)$ gives the first
formula. The scalar soliton identity
$D\mathrm R=-2\Ric(n_f,n_f)$ and the two equal orbital
sectional curvatures give the second.
With $r_z=q^2{\partial_z w}$, $r_o=q^2\mathfrak v/(2\mathscr U)$,
$r_n=-Z_R/2$, the level-error components are
\[
 E_{\rm rad}=K_{nz}+q^{-2}r_zr_n+q^{-2}r_z^2,\qquad
 E_{\rm orb}=\mathscr U(K_{no}+q^{-2}r_or_n+q^{-2}r_o^2).
\]
The normal-curvature difference estimate completes the proof of
\eqref{central:source-gain}.
\end{proof}

\subsection{Cap comparison and ambient metric reconstruction}\label{sec:argument-6}
Following \cite[Sections~5, 7 and~9]{BDS}, we apply the weighted
cap estimate and metric reconstruction of
Lemmas~\ref{reflsharp:cap-weighted-integral} and~\ref{reflsharp:cap-graph}
to two reflected solitons with a bounded potential shift.

For each background put $T=\log c$, $\ell=\sqrt{c/T}$, and let
$y_{\rm mer}$ be arclength from its tip. The overlap estimate used to
derive \eqref{reflsharp:product} gives, for every fixed $\varepsilon>0$,
\begin{equation}\label{eq:cap-overlap-slope}
 \left|F\partial_{y_{\rm mer}}F/\ell-1\right|\le\varepsilon
 \quad\text{on }L\ell\le F\le\theta\sqrt{2c},
\end{equation}
after choosing $L$ large, then $\theta$ small, then $c$ large.
This applies separately to both backgrounds and uniformly for bounded
potential shifts, since $(c-\beta)/c\to1$.

We retain the standing setting of Subsection~\ref{sec:argument-5},
with $c=f_0=f_1+\beta$. On corresponding half-caps use the common
orbit-radius coordinates
$(c,y)$, with $r=|y|$ and $y=r\omega$. Thus
\[
g_i=k_i+r^2g_{S^2},\qquad h=g_1-g_0,\qquad
X_i=\nabla^{g_i}c,\qquad q_i^2=1-\mathrm R_i,
\]
The common-radius identification is denoted by $P_{\rm phys}$;
in these coordinates we identify $g_1$ with $P_{\rm phys}^*g_1$ and
write $h=h_{\rm phys}:=P_{\rm phys}^*g_1-g_0$.
We write $\gamma_i:=g_i|_{\ker dc}$,
$a_i=|\nabla^{\gamma_i}r|$, and
\[
C_i=-r^{-1}\Hess_{k_i}r,\qquad
K_i=\frac{1-|dr|_{k_i}^2}{r^2},\qquad
P_i=\Ric_{g_i}(e,e),\qquad Z=y(K_1-K_0),
\]
with $e$ an orbital unit vector. The symbols $K_i$ and $C_i$ in this
subsection denote ambient spherical and mixed curvatures, respectively.
At a terminal level $c=C$ put $T:=\log C$ and $\ell:=\sqrt{C/T}$.

We use the individual neutral-profile and cap estimates in the following
explicit form. On the larger cap
$\mathfrak d=2-r^2/c\geq K/(2T)$, we have
\begin{equation}\label{cap:unsigned}
q_i\geq q_*>0,\qquad b/T\leq a_i\leq1,\qquad
r\leq A\sqrt C,\qquad
|\nabla^j\Rm_i|\leq A_j\ell^{-2-j}.
\end{equation}
The unsigned coordinate construction in the proof of
Lemma~\ref{reflsharp:cap-graph} applies separately to each endpoint,
using \eqref{cap:unsigned}. It gives
\eqref{eq:cap-coordinate-bounds} to each prescribed finite order.

We apply Lemma~\ref{reflsharp:cap-graph}(i),(ii) to the two caps at equal orbit radius.
The endpoint bounds follow from \eqref{cap:unsigned} and \eqref{eq:cap-coordinate-bounds},
and metric comparability from the central and Bryant estimates and \eqref{eq:cap-overlap-slope}.
The shift $c\mapsto c-\beta$ preserves the differential and Hessian of the potential.
For fixed sufficiently large $A,B$, put $\lambda:=\ell T^{-A}$. For each $x\in\{c=C\}$ with
$\mathfrak d(C,r(x))\geq K/T$, let $L_x$ be the positive square root of
the target inverse principal matrix at $x$. Let $\mathcal S_x$ be the
sweep of
$\{x+\lambda L_x\xi:|\xi|<B\}$ under the flow of $-X_0$ for
$-B\lambda^2\leq t\leq0$, and put
$M_x:=\sup_{\mathcal S_x}|h|_{g_0}$.
The time-zero ellipsoid contains a common coordinate ball of radius
$\ell T^{-P}$ for sufficiently large $P$, by metric comparability.
Moreover, \eqref{reflsharp:sweep} gives $\mathfrak d\ge K/(2T)$ on $\mathcal S_x$ and, for a fixed constant $B'>0$,
\begin{equation}\label{cap:faces}
C-B'\lambda\leq c\leq C+B'\lambda+B'\lambda^2.
\end{equation}
By \eqref{reflsharp:five-derivatives}, at $x$, including the pole,
\begin{equation}\label{cap:graphestimate}
\sum_{j=0}^5\ell^j|\nabla^jh|\le CT^N M_x^\vartheta,\qquad 0<\vartheta<1.
\end{equation}

For $E_i=q_i^{-2}\Ric_i|_{\ker dc}-\Ric_{\gamma_i}$, write
$J_i=\Rm_i(X_i,\cdot,X_i,\cdot)$. Equation
\eqref{cap:graphestimate} and the full-index identity
\eqref{reflgeom:normal-curvature} give
\[
 |J_1-J_0|+\ell|\nabla(J_1-J_0)|
 \le CT^N\ell^{-4}M_x^\vartheta.
\]
The exact Gauss formula \eqref{eq:reflection-positive-level-error}
then gives, in the common level bundle,
\begin{equation}\label{cap:Eestimate}
 |E_1-E_0|+\ell|\nabla^{\gamma_0}(E_1-E_0)|
 \le CT^N\ell^{-4}M_x^\vartheta.
\end{equation}
Connection conversion contributes a signed first metric derivative
times an unsigned quadratic-curvature error, so it preserves this scale.

We use \eqref{reflsharp:cap-source} for each endpoint, writing $v_i=a_i^2$
and $e_i$ for the orbital unit eigenvalue of $E_i$. To see the
subtraction at the pole as well as on the open cap, fix a Cartesian
radial ray $y=r\omega$ on the common level and a transverse
Euclidean unit vector perpendicular to $\omega$. The two fixed
directions give the radial and angular eigenvalues by dividing
the corresponding tensor entries by their level-metric entries.
Along the ray $v_i=|dr|_{\gamma_i}^2$ is the contraction of the
inverse level metric with the fixed covector $\omega\cdot dy$ twice.
Consequently inverse-matrix subtraction, the metric graph estimate,
and the unsigned coordinate bounds give
\[
 |\delta v|+\ell|\partial_r\delta v|\le CT^N M_x^\vartheta.
\]
Likewise \eqref{cap:Eestimate} gives
$|\delta E_r|+|\delta e|+\ell|\partial_r\delta e|
\le CT^N\ell^{-4}M_x^\vartheta$: a differentiated denominator, frame,
or connection is paired with the unsigned $O(T^N\ell^{-4})$
level error, or with its signed difference. Fixed-ray differentiation
introduces no derivative of $\omega$. These bounds extend to the
ray endpoint by smoothness. Since $a_i^{-1}\le CT$, subtraction
of the prefactor $a^{-3}=v^{-3/2}$ costs only a power of $T$.
In the two product derivatives $r\partial_r v$ and
$r\partial_r e$ the factor $r/\ell\le C\sqrt T$ absorbs the
spatial derivative scale. Applying the product rule for differences
to \eqref{reflsharp:cap-source} thus gives
\begin{equation}\label{cap:forcing}
 |\mathcal F_1-\mathcal F_0|
 \le CcT^N\ell^{-4}M_x^\vartheta
 =Ce^{-T}T^{N+2}M_x^\vartheta.
\end{equation}
The individual slopes satisfy \eqref{reflsharp:slope-equation},
including the smooth pole interpretation and divisibility of their
sources by $\rho^2$ established in
Lemma~\ref{reflsharp:cap-weighted-integral}. All these bounds also hold
with $M_x$ replaced by a complete common swept amplitude.

We write $\mathfrak z:=a_0^{-1}-a_1^{-1}$, $d:=a_0a_1$ and
$\mathcal F_{\rm diff}:=\mathcal F_1-\mathcal F_0$. Equations~\eqref{reflsharp:product},
\eqref{eq:reflection-slope-polynomial-bounds}, and
\eqref{cap:unsigned}, applied to each endpoint, give fixed $\kappa>0$, a small $\theta>0$, and $K$ large
such that, with $S=-\tau$ and $\mathfrak d=2-\rho^2$,
\begin{equation}\label{cap:productbounds}
\begin{gathered}
 1-d\geq\frac{\kappa S\rho^2}{1+S\rho^2}
       \qquad(0\leq\rho\leq\theta),\\
 d\leq\frac{C_\theta\mathfrak d}{S\rho^2}
       \qquad(\rho\geq\theta),\\
 bS^{-2}\leq d\leq1,\\
 |\partial_\rho d|+|\partial_\rho^2d|+|\partial_\tau d|
 +\left|\frac{\partial_\rho d}{\rho}\right|
 +\left|\frac{1-d}{\rho^2}\right|\leq CS^P.
\end{gathered}
\end{equation}
All bounds are on $\mathfrak d\geq K/S$, with smooth pole quotients.

Put
\[
\begin{aligned}
 B(S)&:=\sup_{K/S\le\mathfrak d\le3K/S}|\mathfrak z(\rho,-S)|,\\
 C_{\rm cap}(T)&:=\sup_{\mathfrak d\ge K/T}|\mathfrak z(\rho,-T)|,\\
 \mathfrak F(S)&:=\sup_{\mathfrak d\ge K/S}
                         |\mathcal F_{\rm diff}(\rho,-S)|.
\end{aligned}
\]
We use assertions~(i) and~(iii) of
Lemma~\ref{reflsharp:cap-weighted-integral}, with
$a_+=a_0$, $a_-=a_1$, and
$\mathcal F_--\mathcal F_+=\mathcal F_{\rm diff}$.
Equation~\eqref{reflsharp:slope-equation} is its slope equation;
\eqref{cap:productbounds} and the coordinate bounds in
\eqref{cap:unsigned} give its coefficient hypotheses.
For its fixed weight $\rho^2/(2-\rho^2)$, assertion~(i) gives
$\mathcal E(S)\le CS\log(2+S)$. The remote term in
\eqref{reflsharp:cap-estimate} therefore satisfies, for fixed $T$,
\[
 e^{-\lambda(S-T-\delta_T)}\mathcal E(S)
 \le CS\log(2+S)e^{-\lambda(S-T-\delta_T)}\longrightarrow0.
\]
Letting $S\to\infty$ in \eqref{reflsharp:cap-estimate} and using monotone convergence for the nonnegative integrand gives, for fixed $A,L$, $\lambda_0>0$, and $\delta_T=C_\delta T^{2-2L}$ with $C_\delta$ sufficiently large,
\begin{align}\label{cap:recurrenceformula}
C_{\rm cap}(T)\leq CT^A\bigg\{B(T)
+\int_T^\infty e^{-\lambda_0(S-T-\delta_T)_+}S^A
   [B(S)+\mathfrak F(S)]\,\mathrm{d}S +\delta_T\sup_{T\leq S\leq T+\delta_T}\mathfrak F(S)\bigg\}.
\end{align}

Let $M_{\rm sweep}(T)$ be the complete metric supremum in orbit-radius coordinates on
an outer domain containing every swept cylinder $\mathcal S_x$ in \eqref{cap:faces}
at the terminal level $e^T$. Its potential range is exactly of the form
\eqref{cap:faces}. All such ranges satisfy $|\log c-T|\le A_{\rm time}$ for a fixed constant $A_{\rm time}$.

We translate the cap recurrence into decay rates for the metric comparison.

\begin{prop}
Suppose, for $a\geq0$ and $d>0$,
\[
M_{\rm sweep}(T)\leq CT^Ne^{-aT},\qquad B(T)\leq CT^Ne^{-dT}.
\]
For each fixed $0<\vartheta<1$,
\begin{equation}\label{cap:rateconclusions}
\begin{aligned}
 C_{\rm cap}(T)&\leq CT^{N'}e^{-\min\{d,\vartheta a+1\}T},\\
 \sup_{\mathfrak d\geq K/T}|h|_{g_0}
&\leq CT^{N'}e^{-\min\{d,\vartheta a+1/2\}T}.
\end{aligned}
\end{equation}
\end{prop}

\begin{proof}
Equation~\eqref{cap:forcing} gives
$\mathfrak F(S)\leq Ce^{-S}S^{N'}M_{\rm sweep}(S)^\vartheta$.
For every $e>0$, we put $S=T+r$ and use
$(T+r)^N\le T^N(1+r)^N$ for $T\ge1$. Then
\begin{align}\label{detail:cap-convolution-rate}
 \int_T^\infty e^{-\lambda_0(S-T-\delta_T)_+}S^Ne^{-eS}\,\mathrm{d}S
 &=e^{-eT}\int_0^\infty
      e^{-\lambda_0(r-\delta_T)_+}(T+r)^Ne^{-er}\,\mathrm{d}r\notag\\
 &\le T^Ne^{-eT}\int_0^\infty(1+r)^Ne^{-er}\,\mathrm{d}r
 \le C_{e,N}T^Ne^{-eT}.
\end{align}
Estimate \eqref{detail:cap-convolution-rate} is uniform in the nonnegative delay $\delta_T$.
We apply this with $e=d$ and $e=\vartheta a+1$ in
\eqref{cap:recurrenceformula}. The short-time source has exponent $\vartheta a+1$, proving the bound for $C_{\rm cap}$ in \eqref{cap:rateconclusions}.

For the full metric, the two-jet graph bound gives
\[
|\mathrm R_1-\mathrm R_0|+|P_1-P_0|\leq CT^N\ell^{-2}M_{\rm sweep}(T)^\vartheta.
\]
Let $N_0=X_0/q_0$ and let $E_0$ be the unit level-meridian vector
oriented towards increasing unrescaled orbit radius. Solving the exact equations
$X_i(c)=1-\mathrm R_i$, $X_i(r)=rP_i$ gives
\[
X_1-X_0=-\frac{\mathrm R_1-\mathrm R_0}{q_0}N_0
 +\frac{r(P_1-P_0)+rP_0(\mathrm R_1-\mathrm R_0)/q_0^2}{a_0}E_0.
\]
Since $r\leq C\sqrt c$ and $a_0\geq b/T$, we obtain
\[
|X_1-X_0|+|h(X_0,\cdot)|
\leq CT^Nc^{-1/2}M_{\rm sweep}(T)^\vartheta,
\]
where $h(X_0,\cdot)=-g_1(X_1-X_0,\cdot)$ was used.
On a common potential level the angular blocks cancel, and
\[
h(E_0,E_0)=a_0^2/a_1^2-1=-2a_0\mathfrak z+a_0^2\mathfrak z^2.
\]
The slope lower bound bounds this by $CT|\mathfrak z|$. Splitting into the normal
and tangential blocks therefore gives
\begin{equation}\label{cap:metricreconstruction}
\sup_{\mathfrak d\geq K/T}|h|
\leq CT^N\bigl[C_{\rm cap}(T)+e^{-T/2}M_{\rm sweep}(T)^\vartheta\bigr].
\end{equation}
Smooth Cartesian extension gives the second rate at the pole. This finishes the proof.
\end{proof}

Write $\alpha=\alpha_\beta$, $P_{\rm rad}=P_{\mathrm{rad},\beta}$,
and $h_{\rm rad}=h_\beta$, with the notation of \eqref{eq:mnorm}. On the larger cap $\mathfrak d\ge K/(2T)$, define
$\Theta(c,r,\omega):=(c,r/\alpha(c),\omega)$. Then we have
\begin{equation}
P_{\rm phys}=P_{\rm rad}\circ\Theta,\qquad
h_{\rm phys}=\Theta^*h_{\rm rad}+(\Theta^*g_0-g_0).
\end{equation}
Let $\mathcal U_T$ be a common outer domain containing the sweeps
$\mathcal S_x$ in \eqref{cap:faces} and their images under
the coordinate corrections $\Theta^{\pm1}$, with potential range
\eqref{cap:faces}. Set
\[
 M_{\rm rad}(T):=\sup_{\mathcal U_T}|h_{\rm rad}|_{g_0}.
\]
The notation $\sup_{\rm sweep}$ in \eqref{cap:forwardconversion}
denotes the supremum over $\mathcal U_T$.
Since $d(r/\alpha)=\alpha^{-1}dr-r\alpha^{-1}d\log\alpha$,
the individual coefficient bounds on $\mathcal U_T$ give
\begin{equation}\label{cap:forwardconversion}
M_{\rm sweep}(T)\leq CT^N\left[M_{\rm rad}(T)
 +\sup_{\rm sweep}\left(|\alpha-1|+c\left|\frac{\mathrm{d} \alpha}{\mathrm{d}c}\right|\right)\right].
\end{equation}
Initialization to every inverse logarithmic order ensures that these corrections stay
inside the larger region $\mathfrak d\ge K/(2T)$.

Conversely, $P_{\rm rad}=P_{\rm phys}\circ\Theta^{-1}$, with
$\Theta^{-1}(c,r,\omega)=(c,\alpha(c)r,\omega)$. It sends
$\mathfrak d\geq4K/T$ into $\mathfrak d\geq2K/T$ for late $T$.
Using the profile norm $\calP_\beta(T)$ defined after \eqref{eq:mnorm}, set $\Phi_0(\xi,T):=c^{-1/2}F_0(\sqrt c\xi,c)$ and
$\Phi_1(\xi,T)=c^{-1/2}F_1(\sqrt c\xi,c-\beta)$.
Then the exact equatorial identities
\[
\begin{aligned}
 \alpha&=\frac{\Phi_1(0,T)}{\Phi_0(0,T)},\\
 \frac{c}{\alpha}\frac{\mathrm{d}\alpha}{\mathrm{d}c}
&=\frac{\partial_T\Phi_1(0,T)}{\Phi_1(0,T)}
 -\frac{\partial_T\Phi_0(0,T)}{\Phi_0(0,T)}
\end{aligned}
\]
give $|\alpha-1|+c\left|\frac{\mathrm{d} \alpha}{\mathrm{d}c}\right|\leq C\calP_\beta(T)$.
Pulling back \eqref{cap:metricreconstruction} by $\Theta^{-1}$ gives
\begin{equation}\label{cap:reverseconversion}
\sup_{\mathfrak d\geq4K/T}|h_{\rm rad}|
\leq CT^N\bigl[C_{\rm cap}(T)+\calP_\beta(T)
 +e^{-T/2}M_{\rm sweep}(T)^\vartheta\bigr].
\end{equation}
The central fixed-width comparison covers the complementary region.
Both maps are smooth at the pole since their radial corrections are
the Cartesian dilations $y\mapsto\alpha(c)y$ and $y\mapsto y/\alpha(c)$.
Finally, every swept range used above is contained, after one enlargement,
in $|\log c-T|\leq A_{\rm time}$ for one fixed $A_{\rm time}$.

To combine the cap and central estimates, we compare the equal-radius and normalized-radius identifications.

\begin{lem}\label[lem]{lem:assembly-frames}
The normalized-radius map satisfies \eqref{eq:coframe}.
If $m_\beta(T)=O_N(T^{-N})$ for every $N$, its correction to equal
unrescaled orbit radius satisfies, where $P_{\rm phys}$ is defined,
\begin{equation}\label{assembly:frame-bounds}
\begin{aligned}
 M_{\rm sweep}(T)&\le CT^P\overline m_\beta(T),\\
 |z_1\circ P_{\rm phys}-z_0|&\le C\sqrt c\,T^P\overline m_\beta(T)
 \quad\text{on }\operatorname{supp}\chi_T.
\end{aligned}
\end{equation}
\end{lem}
\begin{proof}
On each half-level, we use
unrescaled orbit radius $r=F$ and write $a:=\partial_yF>0$, where $y$ is
arclength from the pole toward the equator. In these coordinates
\begin{equation}
 g=q^{-2}dc^2+a^{-2}(dr-B\,dc)^2+r^2g_{S^2},\qquad
 B=q^{-2}P_or,\quad P_o=\Ric(e,e).
\end{equation}
The normalized-radius map has $r_1=\alpha_\beta(c)r_0$.
With the source orthonormal quotient coframe
$\theta_0=q_0^{-1}dc$ and $\theta_1=a_0^{-1}(dr_0-B_0dc)$,
its target meridian coframe is exactly
\begin{equation}\label{eq:coframe}
\begin{aligned}
 a_1^{-1}(dr_1-B_1dc)&=A\theta_1+C\theta_0,\\
 A&=\alpha_\beta a_0/a_1,\quad
 C=q_0\left(\alpha_\beta B_0+\frac{\mathrm{d} \alpha_\beta}{\mathrm{d}c}r_0-B_1\right)/a_1.
\end{aligned}
\end{equation}
The normal block is $(q_0/q_1)^2\theta_0^2$ and the spherical block
is multiplied by $\alpha_\beta^2$.

To reach equal unrescaled orbit radius, we precompose the normalized map
with the source correction $F_0(\theta(c,z),c)=F_0(z,c)/\alpha_\beta(c)$.
Its pullback satisfies the exact identity
\[
 h_{\rm phys}=\Theta^*h_{\rm rad}+(\Theta^*g_0-g_0).
\]
The slope lower bound $a\ge b_K/T$ on $2-r^2/c\ge K/T$, the central bound
on $|\alpha_\beta-1|+c\left|\frac{\mathrm{d} \alpha_\beta}{\mathrm{d}c}\right|$, and the whole-level raw metric
norm show that its full swept amplitude is at most $CT^P\overline m_\beta$.
The own-arclength position correction is at most
$C\sqrt cT^P\overline m_\beta$ on $\operatorname{supp}\chi_T$.
Decay to every inverse logarithmic order is used only to keep these positions within
the larger cap with deficit at least $K/(2T)$.

This completes the proof.
\end{proof}

We now extend the equal-phase decay of the central profiles to the full metric difference.

\begin{lem}\label[lem]{lem:assembly-initialization}
For the equal-phase pair in \eqref{eq:phase-comparison-setting},
\[
 m_\beta(T)=O_N(T^{-N})\qquad\text{for every }N>0,
\]
uniformly for bounded $\beta$.
\end{lem}
\begin{proof}
Lemma~\ref{lem:equal-phase-initialization} gives \eqref{eq:alllogcentral}. To initialize the cap, first compare the two slopes at a common
physical radius in the moving strip. It lies in a fixed compact
own-arclength interval on each side, where $\left|\partial_\xi(F_i/\sqrt c)\right|
\ge b_K/T$ by the neutral expansion. The mean value theorem bounds
the difference of inverse positions by $CT$ times the central
profile difference. Evaluating the slopes at those positions costs
only the unsigned second derivative there. Taking reciprocals costs
at most $CT^2$, so $B(S)=O_N(S^{-N})$ for every $N$. For a bounded
potential shift the individual scaled time derivative bounds give
the same conclusion, since the change of log potential is $O(e^{-S})$.
Use the absolute bound $\mathfrak F(S)\le CS^P e^{-S}$ from the two
individual cap equations in \eqref{cap:recurrenceformula}.
For $S\ge T$, choosing $N$ larger than the desired order plus both
polynomial losses makes the strip integral smaller than that order:
the delayed exponential kernel has total mass
$\delta_T+1/\lambda_0=O(1)$. The short-window source also has
exponential decay. Thus $C_{\rm cap}(T)=O_N(T^{-N})$ without using
a previously established signed metric bound. Since
$a_0/a_1-1=-a_0\mathfrak z$ and $a_0\le1$, the same estimate
holds for the slope ratio. The equatorial profile gives
$\alpha-1=O_N(T^{-N})$ and $\frac{\mathrm{d} \alpha}{\mathrm{d}c}=c^{-1}O_N(T^{-N})$.
Since $|r\partial_r\log a_i|\le CT^2$ on the larger cap $2-r^2/c\ge K/(2T)$,
integrating from $r$ to $\alpha r$ preserves the slope comparison.
In \eqref{eq:coframe}, $q_0/q_1-1=O(T/c)$ and
$|C|\le CT^2/\sqrt c$ individually. Consequently, on the cap,
\begin{align*}
 \sup|h_\beta|_{g_0}
 &\le C\left(\sup|a_0/a_1-1|+|\alpha_\beta-1|
       +c|\partial_c\alpha_\beta|+T/c+T^2/\sqrt c\right)\\
 &\le C_NT^{-N}\qquad\text{for every }N>0.
\end{align*}

Before spatial reconstruction, apply
\eqref{central:equatorial-propagation} with $c_*=c/4$. The equatorial
profile and its potential derivative from
Lemma~\ref{lem:equal-phase-initialization}, together with the unsigned
bounds in Lemma~\ref{lem:central-unsigned} for bounded shifts, give
$\delta_\beta(U/\sqrt s),s\delta_\beta\mu=O_N(T^{-N})$ on $[c/4,c]$.
Hence $|\delta_\beta b|+|\delta_\beta K|\le c^{-1}O_N(T^{-N})$
on that interval. Since $\widetilde K_1\ge1$ and the initial modified
lapses are bounded, $c|\delta_\beta y(c,0)|=O_N(T^{-N})$.

At the equator, we use the smooth odd fold coordinate
\[
 \chi_i=\sqrt T\,\operatorname{sgn}(z_i)
           \sqrt{1-F_i(z_i,c)^2/U_i(c)^2}.
\]
Evenness factors its radicand as $z_i^2$ times a positive smooth
function. Its derivative in $\xi=z_i/\sqrt c$ is bounded below on
each interval $|\xi|\le R$ with fixed $R$. The inverse-logarithmic profile and time
comparison therefore gives the same comparison of the inverse fold
maps, including their potential derivatives. Formula
\eqref{eq:coframe}, or its own-arclength version, controls the mixed
coefficient through the fold. At either pole the Cartesian orbit
map is $y_1=\alpha(c)y_0$, so these estimates extend smoothly there.
Lemma~\ref{lem:central-reconstruction}, through
\eqref{central:reconstruct} and \eqref{central:lapse-reconstruct},
gives the lapse and shift bounds in $J_\beta$ of \eqref{eq:mnorm}.
The individual derivative bounds in both charts bound the effect
of a bounded potential shift by $CT^Pc^{-1/2}$.
\end{proof}

With this initial decay, we estimate the forcing in the Gaussian comparison equation.

\begin{prop}\label[prop]{prop:assembly-forcing}
Suppose $m_\beta(T)=O_N(T^{-N})$ for every $N$.
Fix $0<\vartheta<1$. There are $P,\sigma,\gamma_0>0$ such that \eqref{eq:component-source} holds and
\begin{equation}\label{eq:forcingbound}
 \|\mathcal F_\beta(T)\|\le CT^P\bigl(e^{-T}\overline m_\beta(T)^\vartheta+e^{-\gamma_0T}\overline m_\beta(T)\bigr)+C e^{PT-\sigma e^T}.
\end{equation}
The estimates are uniform for bounded $\beta$.
\end{prop}
\begin{proof}
Set $V_1:=V_{1,\beta}$ and $e_i:=E_{{\rm orb},i}/F_i^2$.
Lemma~\ref{lem:assembly-frames}
and \eqref{cap:Eestimate} give, at equal unrescaled orbit radius,
\[
 |P_{\rm phys}^*E_1-E_0|+\sqrt{c/T}\,|\nabla(P_{\rm phys}^*E_1-E_0)|
 \le c^{-2}CT^P\overline m_\beta^\vartheta.
\]
On each monotone half-cap, write the common-radius map as
\begin{equation}
 P_{\rm phys}(z,c,\omega)
   =(\psi_{\rm phys}(z,c),c-\beta,\omega),\qquad
 F_1(\psi_{\rm phys}(z,c),c-\beta)=F_0(z,c),
\end{equation}
where $\omega\in S^2$. Its meridian Jacobian satisfies
\[
 \partial_z\psi_{\rm phys}
 =\frac{\partial_zF_0(z,c)}
        {\partial_zF_1(\psi_{\rm phys}(z,c),c-\beta)}.
\]
For the radial component, all target quantities below are evaluated
at $P_{\rm phys}(z,c,\omega)$. Thus
\[
 E_{{\rm rad},1}-E_{{\rm rad},0}
 =\bigl((\partial_z\psi_{\rm phys})^2E_{{\rm rad},1}
             -E_{{\rm rad},0}\bigr)
  -\bigl((\partial_z\psi_{\rm phys})^2-1\bigr)E_{{\rm rad},1}.
\]
The meridian metric estimate and $|E_i|\le c^{-2}CT^P$
control the second term by $c^{-2}CT^P\overline m_\beta$. For its orbital component, we compare $e_i$ first,
then use
\[
 \delta_\beta E_{\rm orb}=F_1^2\delta_\beta e+(F_1^2-F_0^2)e_0.
\]
Moving to equal own arclength uses
$|\nabla E_i|\le c^{-5/2}CT^P$ and \eqref{assembly:frame-bounds}.
Choose $R$ so that the fixed central interval $|\xi|\le R$ overlaps
the common-radius cap charts. Reserve $L_{\rm cen}>R'$ in the definition
of the comparison norms, where $R'$ is the larger width in
Lemma~\ref{lem:central-source}. Its swept amplitude is then bounded
by $\overline m_\beta(T)$ directly from the slice suprema in $J_\beta$,
since $|\log s-T|\le\log4<A$. Applying the lemma on the central
interval and combining with the cap bounds gives
\begin{equation}\label{eq:component-source}
 |\delta_\beta E_{\rm orb}|+c|\delta_\beta E_{\rm rad}|
 \le c^{-1}CT^P\overline m_\beta^\vartheta+c^{-1}CT^Pe^{-\sigma c}I_{\rm face}
\end{equation}
on $|\xi|\le3\epsilon\sqrt T$.

The exact squared-profile normal source is
\[
 \mathcal S_{\rm sq}:=-2E_{\rm orb}
                +(\partial_{\xi} V)(\xi,T)\int_0^\xi cE_{\rm rad}(x,T)\,\mathrm{d}x.
\]
We subtract this identity before estimating. In particular its difference
contains both
\[
 \delta_\beta (\partial_\xi V)(\xi,T)
       \int_0^\xi cE_{{\rm rad},0}(x,T)\,\mathrm{d}x,
 \qquad
 (\partial_\xi V_1)(\xi,T)
       \int_0^\xi c\delta_\beta E_{\rm rad}(x,T)\,\mathrm{d}x.
\]
Equation \eqref{eq:component-source}, the bound $|\operatorname{supp}\chi_T|=O(\sqrt T)$,
and the unsigned bounds give its Gaussian norm at most
$c^{-1}CT^P\overline m_\beta^\vartheta$ plus the exponentially decaying initial terms.
For the cutoff terms one needs a signed bound even on the interval
inside the cutoff transition, since the integral in \eqref{eq:Ndiff}
is anchored at zero. Write $W=V_1-V_0$ before cutoff. In scaled
own arclength let $\psi$ denote the meridian part of $P_{\rm rad,\beta}$
on this level. Its level metric gives $|\psi'-1|\le Cm_\beta$ and
$\psi(0)=0$, hence $|\psi(\xi)-\xi|\le C|\xi|m_\beta$.
The identity $V_1(\psi)=\alpha_\beta^2 V_0$ and its first derivative,
followed by the mean value theorem with the unsigned first and
second profile bounds on the enlarged neck, give
$|W|+|W'|\le CT^P m_\beta$ throughout the support of $\chi_T$.
In the nonlocal commutator the only input integrals involve either
$\chi_T(\xi)(bW'+aW)$ or $b(\chi_T W)'+a\chi_T W$,
with the indicated coefficient cutoffs. Their integration length
is $O(\sqrt T)$ and all coefficients are polynomially bounded.
For $|\xi|\le\epsilon\sqrt T$ the cutoffs along the entire integration
segment equal one and these terms cancel. Outside the support of
$\chi_T$, the second integral can persist out to the outer coefficient
cutoff; its input still uses only the signed bound just proved.
The differential commutators involve at most $W,W'$ and the same
polynomial factors. Thus all cutoff errors have pointwise bound
$CT^P m_\beta$ on an interval of length $O(\sqrt T)$ where
$|\xi|\ge\epsilon\sqrt T$. Taking the square root of the Gaussian
mass gives their norm bound $CT^Pe^{-\epsilon^2 T/8}\overline m_\beta$.
The individual incoming-face amplitudes grow at most polynomially in
$c,T$, so their contribution after multiplication by the exponential factor is $Ce^{PT-\sigma e^T}$.
This gives \eqref{eq:forcingbound}.
\end{proof}

We next transfer the improved decay of the central trace to the metric on the caps.

\begin{prop}\label[prop]{prop:assembly-transfer}
Suppose $m_\beta(T)=O_N(T^{-N})$ for every $N$.
Choose $L_{\rm cen}$ so that $T(2-\rho^2)\le4K$ lies in $|\xi|<L_{\rm cen}$,
and let $B_\beta$ be the slope-difference
amplitude on $K\le T(2-\rho^2)\le3K$ in \eqref{cap:recurrenceformula}. Then, with $c=e^T$,
\begin{equation}\label{eq:central-output}
 J_\beta+|\alpha_\beta-1|+c\left|\frac{\mathrm{d} \alpha_\beta}{\mathrm{d}c}\right|
 +\sup_{|\xi|\le L_{\rm cen}}|h_\beta|_{g_0}+B_\beta
 \le CT^P\mathcal P_\beta+Ce^{PT-\sigma e^T}.
\end{equation}
If $\overline m_\beta(T)\le CT^Ne^{-aT}$ and
$\calP_\beta(T)\le CT^Ne^{-dT}$, where $a\ge0$ and $d>0$, then for $0<\vartheta<1$,
\begin{equation}\label{eq:captransfer}
 m_\beta(T)\le CT^{N'}e^{-\min(d,\vartheta a+1/2)T}.
\end{equation}
\end{prop}
\begin{proof}
We choose $L_{\rm cen}$ in the definition of $\mathcal P_\beta$ large enough that the moving cap strip $K\le T(2-\rho^2)\le3K$ lies in $|\xi|<L_{\rm cen}$ at a fixed positive distance from $\xi=\pm L_{\rm cen}$. Indeed write $y=F/\sqrt c$ and $D_T(\xi)=T(2-y^2)$.
On each fixed interval the twice differentiable neutral expansion
and $a=-1/(2T)+O(\log T/T^2)$ give
\[
 D_T(\xi)=\tfrac12(\xi^2-2)+O(\log T/T),
 \qquad D_T'(\xi)=\xi+O(\log T/T).
\]
These estimates are uniform for bounded potential shifts since their
effect on the normalization is $O(T^P/c)$ on fixed intervals.
Choose $L_{\rm cen}>\sqrt{2+8K}+1$, increasing it to accommodate the fixed central rectangles. Then $D_T(L_{\rm cen}-1)>4K$ for large $T$, so monotonicity and reflection give the required coverage.
On the positive meridian the two strip faces tend to
$\sqrt{2+2K}$ and $\sqrt{2+6K}$; reflection gives the other half.
To localize the whole strip one first chooses fixed test points
strictly bracketing these limiting faces, then uses radial
monotonicity beyond those points. On a fixed neighborhood of the
positive strip $|y_\xi|=|D_T'|/(2Ty)\ge c_K/T$.
In particular the inverse for the variable $D_T$ has uniformly
bounded first derivative there. For two such strip charts the
mean value theorem bounds their inverse displacement at a common
$D_T$ value by $C_K\sup|D_{T,1}-D_{T,0}|$ on that neighborhood;
the corresponding inverse displacement at a common radius costs
at most $C_K T\sup|y_1-y_0|$.
Evaluation at the equator controls $\alpha_\beta$ and its
potential derivative. The input width $L_{\rm cen}+1$ in $\calP_\beta$
contains the target points of the normalized-radius map for
$|\xi|\le L_{\rm cen}$ at late levels, by the inverse-logarithmic
agreement and the smooth fold coordinates. Evenness and the strict neutral
second derivative allow smooth inversion of the odd fold coordinate
in the proof of Lemma~\ref{lem:assembly-initialization}, with polynomial losses in $T$. This reconstructs the
central ambient metric, including its mixed term. On the moving strip
the slope lower bound permits ordinary radius inversion and controls
$B_\beta$. All these operations use only the finite profile and
potential derivatives included in $\mathcal P_\beta$.
Apply \eqref{central:equatorial-propagation} with $c_*=C/4$ for
output levels in $[C/2,C]$. The profile and its potential derivative
on $[C/4,C]$ bound the integral, and $\widetilde K_1\ge1$ damps the
incoming term exponentially.
The identities \eqref{central:reconstruct} and
\eqref{central:lapse-reconstruct}, together with the equatorial
identities preceding \eqref{cap:reverseconversion}, yield
\eqref{eq:central-output}.
Now \eqref{cap:rateconclusions} and \eqref{cap:reverseconversion} give
\begin{align*}
 m_\beta(T)
 &\le CT^P\bigl(\mathcal P_\beta(T)+C_{\rm cap}(T)
                 +e^{-T/2}M_{\rm sweep}(T)^\vartheta\bigr)
       +Ce^{PT-\sigma e^T}\\
 &\le CT^{N'}\bigl(e^{-dT}+e^{-\min(d,\vartheta a+1)T}
                         +e^{-(\vartheta a+1/2)T}\bigr)
       +Ce^{PT-\sigma e^T}\\
 &\le CT^{N''}e^{-\min(d,\vartheta a+1/2)T},
\end{align*}
which proves \eqref{eq:captransfer}.
\end{proof}

\subsection{Gaussian comparison and cancellation of the potential shift}\label{sec:assembly}
The geometric estimates in Subsections~\ref{sec:argument-5}
and~\ref{sec:argument-6} supply the inputs for the decay iteration.
A forward Gaussian adjoint isolates the coefficient of potential
translation. We cancel this coefficient and obtain the metric decay
required by Theorem~\ref{raw:theorem}.

In Lemma~\ref{lem:adjoint} and Corollary~\ref{cor:gaussian-decay}, fix
$\beta$ and suppress it in the notation:
\[
 \mathcal W:=\mathcal W_\beta,\qquad
 \calB_T:=\calB_{T,\beta},\qquad
 \mathcal F:=\mathcal F_\beta.
\]
\begin{lem}\label[lem]{lem:adjoint}
Suppose the family $\calB_T:\mathcal V\to\mathcal V^*$ is measurable
in $T$ and satisfies \eqref{eq:form}.
For a sufficiently large $T_0$, there is a weak solution with
\begin{equation}\label{eq:adjoint-solution-spaces}
\begin{aligned}
 \varpi&\in C([T_0,\infty);\He)\cap L^\infty((T_0,\infty);\He)
                 \cap L^2_{\mathrm{loc}}([T_0,\infty);\mathcal V),\\
 \partial_T\varpi&\in L^2_{\mathrm{loc}}([T_0,\infty);\mathcal V^*),
\end{aligned}
\end{equation}
satisfying
\begin{equation}\label{eq:forward-adjoint}
 \partial_T\varpi=\mathcal L_G\varpi+\calB_T^*\varpi
                         \quad\text{in }\mathcal V^*,
\end{equation}
and
\[
 p(T):=\langle\varpi(T),1\rangle_{\He}=1+O(T^{-1}),\qquad
 \|\varpi(T)-p(T)\|_{\He}=O(T^{-1}).
\]
Here $\mathcal V^*$ is the dual of $\mathcal V$ under the $\He$
pairing, and $\calB_T^*$ denotes the transpose in this duality.
If $\mathcal W$ solves \eqref{eq:gaussian} with
$\mathcal W\in C([T_0,\infty);\He)\cap L^2_{\mathrm{loc}}([T_0,\infty);\mathcal V)$,
$\partial_T\mathcal W\in L^2_{\mathrm{loc}}([T_0,\infty);\mathcal V^*)$, and
$\mathcal F\in L^2_{\mathrm{loc}}([T_0,\infty);\He)$, then
$y=\langle\varpi,\mathcal W\rangle_{\He}$ is locally absolutely continuous and
\begin{equation}\label{eq:adjointode}
 \frac{\mathrm{d} y}{\mathrm{d}T}=-y+\langle\varpi,\mathcal F\rangle.
\end{equation}
If $\mathcal W=O_N(T^{-N})$ in $\He$ for every $N$ and $\mathcal F$ decays
exponentially, then, for some $K$,
\begin{equation}\label{eq:complement}
 \left\|\mathcal W-\frac yp\right\|_{\He}^2
 \le CT^{-K}\int_T^\infty s^{K+1}
 \left(\|\mathcal F(s)\|_{\He}^2+s^{-4}|y(s)/p(s)|^2\right)\mathrm{d}s.
\end{equation}
\end{lem}
\begin{proof}
We start the adjoint at $1$ at a large time and use finite Hermite
projections. We write $\varpi=p+\varpi_{\perp}$ with $\langle \varpi_{\perp},1\rangle=0$.
On the even mean-zero subspace,
$\|\varpi_{\perp}\|_2^2\le\|{\partial_{\xi} \varpi_{\perp}}\|_2^2$ and
$\|\varpi_{\perp}\|_{\mathcal V}\le\sqrt2\|{\partial_{\xi} \varpi_{\perp}}\|_2$.
Using \eqref{eq:form}, at each finite Hermite truncation, we obtain
\begin{align}\label{detail:adjoint-energy}
 \tfrac12\frac{\mathrm{d}}{\mathrm{d}T}(\|\varpi_{\perp}\|_2^2)
 &=-\|{\partial_{\xi} \varpi_{\perp}}\|_2^2+\langle p+\varpi_{\perp},\calB_T\varpi_{\perp}\rangle\notag\\
 &\le-\|{\partial_{\xi} \varpi_{\perp}}\|_2^2
       +CT^{-1}(|p|+\|\varpi_{\perp}\|_{\mathcal V})\|\varpi_{\perp}\|_{\mathcal V}\notag\\
 &\le-\tfrac12\|{\partial_{\xi} \varpi_{\perp}}\|_2^2+CT^{-2}p^2,\notag\\
 \tfrac12\frac{\mathrm{d}}{\mathrm{d}T}(\|\varpi\|_2^2)
 &=-\|{\partial_{\xi} \varpi_{\perp}}\|_2^2+\langle p+\varpi_{\perp},\calB_T(p+\varpi_{\perp})\rangle\notag\\
 &\le-\tfrac14\|{\partial_{\xi} \varpi_{\perp}}\|_2^2+CT^{-2}p^2
 \le CT^{-2}\|\varpi\|_2^2,\notag\\
 \left|\frac{\mathrm{d} p}{\mathrm{d}T}\right|&=|\langle\varpi,\calB_T1\rangle|
       \le CT^{-2}\|\varpi\|_2.
\end{align}
In the fourth line, the terms containing $\calB_T1$ use its
$O(T^{-2})$ bound in \eqref{eq:form}; the term
$p\langle1,\calB_T\varpi_{\perp}\rangle$ uses the form bound and Young's
inequality. The bounds are uniform in the truncation. Integrating \eqref{detail:adjoint-energy} from $T_0$, with
$\varpi_{\perp}(T_0)=0$, gives
\begin{align}\label{detail:adjoint-mean-limit}
 \sup_{T\ge T_0}\|\varpi(T)\|_2^2
 &\le\|\varpi(T_0)\|_2^2
           \exp\!\left(C\int_{T_0}^\infty s^{-2}\,\mathrm{d}s\right)
 \le e^{C/T_0},\notag\\
 |p(T)-p(T_0)|&\le C\int_{T_0}^T s^{-2}\,\mathrm{d}s
                 \le C/T_0,\notag\\
 \|\varpi_{\perp}(T)\|_2^2&\le C\int_{T_0}^T e^{-k(T-s)}s^{-2}\,\mathrm{d}s
                 \le C T^{-2}.
\end{align}
For the $\varpi_\perp$ estimate in \eqref{detail:adjoint-mean-limit}, split the integral at $T/2$; on the earlier
part the exponential dominates $T^{-2}$, and on the later part
$s^{-2}\le4T^{-2}$. Thus $p(\infty)>0$ when $T_0$ is large.
We divide $\varpi$ by $p(\infty)$.
For the finite Hermite solutions $\varpi_M$, the same energy and form
bounds give, on every compact time interval $I$,
\[
 \sup_M\left(\|\varpi_M\|_{L^\infty(I;\He)}
     +\|\varpi_M\|_{L^2(I;\mathcal V)}
     +\|\partial_T\varpi_M\|_{L^2(I;\mathcal V^*)}\right)<\infty.
\]
For each fixed finite Hermite polynomial $\phi$, the coefficients are
equicontinuous and satisfy, once $M$ contains its modes,
\[
 \langle\varpi_M(T),\phi\rangle-\langle\varpi_M(T_0),\phi\rangle
 =\int_{T_0}^T\langle\varpi_M(s),(\mathcal L_G+\calB_s)\phi\rangle\,\mathrm{d}s.
\]
Weak compactness, a diagonal subsequence on the Hermite coefficients,
and density pass this identity to the limit and retain the energy
bounds. The limit belongs to $L^\infty_T\He\cap L^2_{T,\mathrm{loc}}\mathcal V$,
and \eqref{eq:forward-adjoint} gives its time derivative in
$L^2_{T,\mathrm{loc}}\mathcal V^*$. Time regularization in the Hilbert
triple $\mathcal V\subset\He\subset\mathcal V^*$ gives its strong
$\He$ continuity, proving \eqref{eq:adjoint-solution-spaces}.

For $u,v\in\mathcal V$, Gaussian integration by parts and the
definition of the transpose give
\begin{align}\label{eq:adjoint-duality-identities}
 \langle\mathcal L_Gu,v\rangle_{\mathcal V^*,\mathcal V}
 &=-\int_{\mathbb R}(\partial_\xi u)(\partial_\xi v)\,\mathrm{d}\nu
   =\langle\mathcal L_Gv,u\rangle_{\mathcal V^*,\mathcal V},\notag\\
 \langle\calB_T^*u,v\rangle_{\mathcal V^*,\mathcal V}
 &=\langle\calB_Tv,u\rangle_{\mathcal V^*,\mathcal V}.
\end{align}
The regularity in \eqref{eq:adjoint-solution-spaces} and the stated
regularity of $\mathcal W$ justify the product rule by time regularization.
For almost every $T$, equations \eqref{eq:gaussian},
\eqref{eq:forward-adjoint}, and \eqref{eq:adjoint-duality-identities}
therefore give
\begin{align}
 \frac{\mathrm{d}}{\mathrm{d}T}\langle\varpi,\mathcal W\rangle_{\He}
 &=\langle\partial_T\varpi,\mathcal W\rangle_{\mathcal V^*,\mathcal V}
       +\langle\partial_T\mathcal W,\varpi\rangle_{\mathcal V^*,\mathcal V}\notag\\
 &=\langle\mathcal L_G\varpi+\calB_T^*\varpi,\mathcal W\rangle_{\mathcal V^*,\mathcal V}
       -\langle\mathcal L_G\mathcal W+\calB_T\mathcal W,\varpi\rangle_{\mathcal V^*,\mathcal V}
       \notag\\
 &\quad-\langle \mathcal W,\varpi\rangle_{\He}
       +\langle\mathcal F,\varpi\rangle_{\He}\notag\\
 &=-\langle\varpi,\mathcal W\rangle_{\He}+\langle\varpi,\mathcal F\rangle_{\He}
  =-y+\langle\varpi,\mathcal F\rangle_{\He}.
\end{align}

Set $a_+:=y/p$ and $v=\mathcal W-a_+$. Then $\langle\varpi,v\rangle=0$ and
\[
\begin{aligned}
 {\partial_T v}&=-(\mathcal L_G+1)v-\calB_Tv+\mathcal F_{\perp},\\
 \mathcal F_{\perp}&=\mathcal F-\frac{\langle\varpi,\mathcal F\rangle}{p}
        +a_+\left(\frac1p\frac{\mathrm{d}p}{\mathrm{d}T}-\calB_T1\right).
\end{aligned}
\]
Thus $\|\mathcal F_{\perp}\|\le C\|\mathcal F\|+CT^{-2}|a_+|$.
Moreover, $|\langle v,1\rangle|\le CT^{-1}\|v\|$.
The operator $-(\mathcal L_G+1)$ is zero on the quadratic Hermite
mode and at least one on the higher even modes. Its constant-mode contribution is bounded by $CT^{-2}\|v\|^2$. Absorbing \eqref{eq:form}
on the higher modes, and applying Young's inequality to $\mathcal F_{\perp}$,
yields
\begin{equation}\label{detail:complement-energy}
 \frac{\mathrm{d}}{\mathrm{d}T}(\|v\|_2^2)+KT^{-1}\|v\|_2^2
 \ge-CT\|\mathcal F_{\perp}\|_2^2.
\end{equation}
By \eqref{eq:adjointode}, $a_+$ is exponentially small up to a
polynomial factor. The hypothesis on $\mathcal W$ therefore gives
$S^K\|v(S)\|_2^2\to0$. Multiplication of
\eqref{detail:complement-energy} by $T^K$ gives, for $S>T$,
\begin{equation}\label{detail:complement-finite-terminal}
 T^K\|v(T)\|_2^2
 \le S^K\|v(S)\|_2^2
          +C\int_T^S s^{K+1}\|\mathcal F_{\perp}(s)\|_2^2\,\mathrm{d}s.
\end{equation}
Let $S\to\infty$ in \eqref{detail:complement-finite-terminal}.
Since $S^K\|v(S)\|_2^2\to0$,
\begin{align}
 T^K\|v(T)\|_2^2
 &\le C\int_T^\infty s^{K+1}\|\mathcal F_{\perp}(s)\|_2^2\,\mathrm{d}s\notag\\
 &\le C\int_T^\infty s^{K+1}
      (\|\mathcal F(s)\|_2^2+s^{-4}|a_+(s)|^2)\,\mathrm{d}s.
\end{align}
\end{proof}

The adjoint pairing separates the translation term from the faster-decaying part of the profile difference.

\begin{cor}\label[cor]{cor:gaussian-decay}
Under the regularity and equation hypotheses of \cref{lem:adjoint},
suppose $\|\mathcal W(T)\|_{\He}=O_N(T^{-N})$ for every $N>0$ and
$\|\mathcal F(T)\|_{\He}\le CT^N e^{-bT}$ with $b>0$.
Then
\begin{equation}\label{eq:gaussian-decay-general}
 \|\mathcal W(T)\|\le CT^{N'}e^{-\min(b,1)T}.
\end{equation}
If $b>1$, the coefficient
\begin{equation}\label{eq:L}
 L=\lim_{T\to\infty}e^T\langle\varpi(T),\mathcal W(T)\rangle
\end{equation}
exists. If $L=0$, then
\begin{equation}\label{eq:gaussian-decay-zero-coefficient}
 \|\mathcal W(T)\|\le CT^{N'}e^{-bT}.
\end{equation}
\end{cor}
\begin{proof}
Set $y=\langle\varpi,\mathcal W\rangle$ and $p=\langle\varpi,1\rangle$.
Equation~\eqref{eq:adjointode} gives
\begin{align*}
 \frac{\mathrm{d}}{\mathrm{d}T}(e^Ty)
 &=e^T\langle\varpi,\mathcal F\rangle,\\
 |y(T)|
 &\le e^{-(T-T_0)}|y(T_0)|
       +Ce^{-T}\int_{T_0}^T s^Ne^{(1-b)s}\,\mathrm{d}s\\
 &\le CT^{N'}e^{-\min(b,1)T}.
\end{align*}
When $b=1$, the integral is $O(T^{N+1})$. When $b>1$,
\[
 \int_{T_0}^\infty e^s|\langle\varpi,\mathcal F\rangle|\,\mathrm{d}s
 \le C\int_{T_0}^\infty s^Ne^{-(b-1)s}\,\mathrm{d}s<\infty,
\]
so the limit \eqref{eq:L} exists. If $L=0$, integration from $T$ to
infinity yields
\[
 |y(T)|
 =\left|e^{-T}\int_T^\infty e^s\langle\varpi(s),\mathcal F(s)\rangle\,\mathrm{d}s\right|
 \le CT^{N'}e^{-bT}.
\]
For $q=\min(b,1)$, or $q=b$ when $L=0$, the estimate for $p$ in
Lemma~\ref{lem:adjoint} and \eqref{eq:complement} imply
\begin{align*}
 \|\mathcal W(T)\|_2^2
 &\le C|y(T)/p(T)|^2
   +CT^{-K}\int_T^\infty s^{K+1}
       \left(\|\mathcal F(s)\|_2^2+s^{-4}|y(s)/p(s)|^2\right)\,\mathrm{d}s\\
 &\le CT^{N''}e^{-2qT}.
\end{align*} Taking square roots gives \eqref{eq:gaussian-decay-general} and \eqref{eq:gaussian-decay-zero-coefficient}, respectively.

The decay estimates also hold under the weaker hypothesis
$\|\mathcal F\|_{L^2([S,S+1];\He)}\le C S^N e^{-bS}$ for
every sufficiently large $S$. On each unit interval starting at
$S$, the Cauchy--Schwarz inequality bounds the integrating-factor integral by
$C S^N e^{(1-b)S}$. Summing forward to $T$ when $b\le1$, or
on the tail from $T$ when $b>1$ and $L=0$, gives the preceding
scalar rates, including the extra polynomial power at $b=1$.
For $b>1$ the same sum proves absolute convergence defining $L$.
The complementary energy estimate uses only the squared integral:
its forcing term on $[T+j,T+j+1]$ is bounded by
$C(T+j+1)^{K+1+2N}e^{-2b(T+j)}$. The sum has exponent $2b$.
Thus both decay and integrated central trace estimates hold with unit-interval forcing bounds throughout the iteration.

At the borderline rate there is a more precise criterion: existence
of $L$ is equivalent to convergence of the scalar improper integral
$\int_{T_0}^\infty e^s\langle\varpi(s),\mathcal F(s)\rangle\,ds$.
This follows directly from the integrating factor, allowing conditional
convergence. For example if $\|\mathcal F\|\le Ce^{-T}T^{-q}$
with $q>1$ and $L=0$, tail integration gives
$|y/p|\le Ce^{-T}T^{1-q}$, and the complementary estimate gives
\[
 \|\mathcal W-y/p\|_2\le Ce^{-T}T^{1/2-q}.
\]
Indeed the forcing term in the squared estimate is bounded by
$CT^{-K}\int_T^\infty s^{K+1-2q}e^{-2s}\,ds$, while the scalar
term has two fewer powers of $s$. The loss of one power of $T$
in the scalar component can occur already for $\calB_T=0$ and
constant spatial forcing $e^{-T}T^{-q}1$: the zero-limit solution
is $-(q-1)^{-1}e^{-T}T^{1-q}1$. For $q=1$ this forcing instead
produces a logarithm in $e^Ty$. Thus cancellation of the translation
coefficient at the borderline alone does not provide a strict
exponential gain.
\end{proof}

We compute how a constant shift of the potential changes the translation coefficient.

\begin{lem}\label[lem]{lem:assembly-translation}
For every bounded shift $\beta$,
\begin{equation}\label{eq:translation-pairing-input}
 e^T(\mathcal W_\beta-\mathcal W_0)\longrightarrow-2\beta\,1
 \quad\text{in }\He .
\end{equation}
If the forcing for a shift $\beta$ has bound
$\|\mathcal F_\beta(T)\|_{\He}\le CT^Pe^{-bT}$ for some $b>1$,
then $e^T\mathcal W_\beta(T)\to L_\beta1$ in $\He$.
In particular, if both shifts $0$ and $\beta$ have forcing of
exponent greater than one, then $L_\beta=L_0-2\beta$.
\end{lem}
\begin{proof}
At fixed own arclength, the exact profile equation and
Lemma~\ref{branch:neck} give
\begin{equation}\label{detail:translation-radius-speed}
 \partial_c(F^2)(\sqrt c\xi,c)\longrightarrow2
 \quad\hbox{uniformly for }|\xi|\le c_0T^{1/100},
\end{equation}
where $c_0>0$ is fixed sufficiently small. Indeed the profile, first and
second derivative bounds in \eqref{branch:neck-estimates} make all
nonconstant terms in \eqref{branch:exact} tend uniformly to zero for $|\xi|\le c_0T^{1/100}$; the integrated arclength term is bounded by the same slope
estimates. On the remaining cutoff support, put $z=\sqrt c\,\xi$ and
let $s$ lie between $c$ and $c-\beta$. The radius is comparable
to $\sqrt c$ along the meridian segment from $0$ to $z$.
By Lemma~\ref{reflgeom:thick}, $\mathrm R\le C/c$ there. The identities
$A=q^{-2}\Ric(e,e)$ and $B=q^{-2}\Ric(T_z,T_z)$ give
$|A|+|B|\le C/c$. In these coordinates,
\[
 \partial_s F_1^2=2F_1^2A-w\,\partial_z F_1^2,\qquad
 w(z,s)=\int_0^z B(t,s)\,\mathrm{d}t .
\]
Since $|z|\le C\sqrt{cT}$, $|\partial_z F_1|\le1$ and
$F_1\le C\sqrt c$, this bounds $|\partial_s F_1^2|$ by
$C(1+\sqrt T)$ on the growing neck. Moreover,
\[
 e^T(\mathcal W_\beta-\mathcal W_0)
 =\chi_T(\xi)\int_c^{c-\beta}\partial_s F_1^2(\sqrt c\,\xi,s)\,
                       \mathrm{d}s.
\]
On a slightly smaller interval $|\xi|\le (c_0/2)T^{1/100}$,
\eqref{detail:translation-radius-speed} applies uniformly along the
bounded shift and $\chi_T=1$ there for large $T$. On its complement
the polynomial radius-speed bound times the Gaussian tail tends to
zero in $\He$. This proves \eqref{eq:translation-pairing-input}.

If $b>1$, set $y_\beta=\langle\varpi_\beta,\mathcal W_\beta\rangle$
and $p_\beta=\langle\varpi_\beta,1\rangle$. By
\eqref{eq:L}, \eqref{eq:complement}, and $p_\beta\to1$,
\[
 e^Ty_\beta\longrightarrow L_\beta,\qquad
 e^{2T}\left\|\mathcal W_\beta-\frac{y_\beta}{p_\beta}\right\|^2
 \le CT^{P_1}e^{-2(b-1)T}+CT^{-3}\longrightarrow0.
\]
Thus $e^T\mathcal W_\beta\to L_\beta1$ strongly. If the two
forcings both have exponent greater than one, subtract their
strong limits and use \eqref{eq:translation-pairing-input} to get
$L_\beta-L_0=-2\beta$. The strong limit also shows that the
coefficient is independent of the starting slice for the adjoint
and of the auxiliary cutoff, since any two admissible cutoffs
eventually agree on each fixed interval. More concretely, fix a smooth compactly supported test function
$\varphi$ with $\int\varphi\,d\nu=1$. For an ordered unshifted pair
write its coefficient as $L_{01}$. The strong limit gives
\[
 L_{01}=\lim_{c\to\infty}\int\varphi(\xi)
 [F_1^2(\sqrt c\,\xi,c)-F_0^2(\sqrt c\,\xi,c)]\,d\nu(\xi).
\]
This localized formula determines its change under independent
choices of the potential zero. If $f_i$ is replaced by $f_i+d_i$,
the profile at common numerical level $c$ is evaluated at native
level $c-d_i$, still at arclength $\sqrt c\,\xi$. Integration
of \eqref{detail:translation-radius-speed} over each bounded
level increment gives a change $2(d_0-d_1)$ in the displayed
limit. In particular a common translation preserves the limit.
For three comparisons admitting the strong limit, the same fixed
test function gives $L_{02}=L_{01}+L_{12}$ by cancellation before
passing to infinity. These identities concern averages at fixed
rescaled arclength and need no pointwise convergence at the equator.
\end{proof}

We choose the shift to cancel this coefficient and iterate the central and cap estimates.

\begin{prop}\label[prop]{prop:bootstrap}
Suppose that for every bounded interval of $\beta$ the following
properties hold uniformly for sufficiently large $T$, with $\vartheta=15/16$ in the cap estimates.
\begin{enumerate}[label=\textnormal{(\roman*)}]
\item $m_\beta(T)+\|\mathcal W_\beta(T)\|_{\He}=O_N(T^{-N})$
for every $N>0$, and \eqref{eq:gaussian} satisfies \eqref{eq:form}.
\item For some fixed $\gamma_0>0$ and finite $P,\sigma>0$,
\eqref{eq:forcingbound} holds.
\item The trace estimate \eqref{eq:tracebound} holds.
\item Whenever $\overline m_\beta\le CT^Ne^{-aT}$ and
$\calP_\beta\le CT^Ne^{-dT}$, with $a\ge0,d>0$, \eqref{eq:captransfer} holds.
\item Whenever the forcings at shifts $0$ and $\beta$ both have
exponent greater than one, their coefficients \eqref{eq:L} obey
$L_\beta=L_0-2\beta$.
\end{enumerate}
Then some finite $\beta$ and $\delta>0$ satisfy
\[
 \sup_{f_0=c}|P_{\mathrm{rad},\beta}^*g_1-g_0|_{g_0}
 \le C(\log c)^N c^{-1-\delta}
 =o\bigl((c\log c)^{-1}\bigr).
\]
\end{prop}
\begin{proof}
We fix $0<\gamma<\min(\gamma_0,1/4)$.
We assume first that $m_\beta\le CT^Ne^{-aT}$ with $0\le a<1$.
The same bound holds for $\overline m_\beta$, since $|S-T|\le A$. By \eqref{eq:forcingbound},
$\mathcal F_\beta$ has exponent $b=a+\gamma$, since $1+\vartheta a>a+\gamma$ for $0\le a<1$.
By \cref{cor:gaussian-decay} the Gaussian norm of $\mathcal W_\beta$ decays with exponent
$q=\min(1,a+\gamma)$. Formula \eqref{eq:tracebound} gives exponent
$d=(a+q)/2<q$, and \eqref{eq:captransfer} returns precisely this exponent
in the original augmented norm, because
\[
 \frac{a+\min(1,a+\gamma)}2\le a+\frac\gamma2<\vartheta a+\frac12.
\]
Thus one application of these estimates gives
\begin{equation}
 a\longmapsto\mathscr R_\gamma(a)
       :=\frac{a+\min(1,a+\gamma)}2.
\end{equation}
Starting with $a_0=0$ from (i), set $a_{j+1}=\mathscr R_\gamma(a_j)$.
The recurrence satisfies
\[
 a_{j+1}=a_j+\gamma/2\quad(a_j+\gamma\le1),
 \qquad
 1-a_{j+1}=\tfrac12(1-a_j)\quad(a_j+\gamma>1).
\]
Thus finitely many steps reach $a_j\ge A_*:=1-\gamma/4$. Weakening a faster bound if necessary,
we may use this exact exponent.

The full forcing now has exponent
$b_*=A_*+\gamma=1+3\gamma/4>1$.
By \cref{cor:gaussian-decay}, $L_0$ exists. We choose $\beta=L_0/2$ and rerun
the finite argument on a bounded interval containing this shift.
Both forcings now have exponent $b_*>1$, so property (v) gives
$L_\beta=L_0-2\beta=0$. The Gaussian norm of $\mathcal W_\beta$ therefore decays with exponent $b_*$. The trace exponent is now
\[
 d_*=(A_*+b_*)/2=1+\gamma/4.
\]
Here $d_*<b_*$, as required in \eqref{eq:tracebound}, and $\vartheta A_*+1/2>d_*$ in \eqref{eq:captransfer}.
Thus $m_\beta\le CT^Ne^{-(1+\gamma/4)T}$.
\end{proof}

The resulting decay gives the exterior comparison required by the global rigidity theorem.

\begin{cor}\label[cor]{cor:assembly-comparison}
There are a bounded potential shift $\beta$, constants $C,N<\infty$,
and $\delta>0$ such that the normalized-radius comparison satisfies
\[
 f_1\circ P_{\mathrm{rad},\beta}=f_0-\beta,\qquad
 \sup_{f_0=c}|P_{\mathrm{rad},\beta}^*g_1-g_0|_{g_0}
 \le C(\log c)^Nc^{-1-\delta}.
\]
\end{cor}
\begin{proof}
Lemma~\ref{lem:assembly-initialization} gives the bound for $m_\beta$.
On the central cutoff of \eqref{eq:alllogcentral}, squaring the
radius profiles preserves their agreement to every inverse logarithmic
order, since the scaled radii are uniformly bounded there. The
remaining part of the wide cutoff has Gaussian norm smaller than
every inverse power of $T$. Thus $\|\mathcal W_0\|_{\He}=O_N(T^{-N})$
for every $N>0$. The bounded-shift estimate in the proof of
Lemma~\ref{lem:assembly-translation} gives
$\|\mathcal W_\beta-\mathcal W_0\|_{\He}=O(e^{-T})$
uniformly on bounded shift intervals. Together with \eqref{eq:form},
these bounds verify assertion~\textup{(i)} of Proposition~\ref{prop:bootstrap}.
Proposition~\ref{prop:assembly-forcing},
the trace estimate \eqref{eq:tracebound},
Proposition~\ref{prop:assembly-transfer}, and
Lemma~\ref{lem:assembly-translation} give its remaining four hypotheses.
\end{proof}

The shift in Corollary~\ref{cor:assembly-comparison} can also be
recovered from two scalar functions of the level. Indeed the comparison
identifies equatorial orbits equivariantly. On a unit orbit tangent
vector the metric error is exactly
$|U_1(c-\beta)^2/U_0(c)^2-1|$. Since $U_0(c)^2/c\to2$, we obtain
\[
 U_1(c-\beta)^2-U_0(c)^2=O((\log c)^N c^{-\delta}).
\]
At the equator \eqref{detail:translation-radius-speed} gives
$\partial_c U_1^2\to2$. Integration over the bounded level increment
therefore gives the pointwise formula
\[
 \beta=\tfrac12\lim_{c\to\infty}\bigl(U_1(c)^2-U_0(c)^2\bigr).
\]
In particular there is at most one shift for which the relative
equatorial orbit metric error is $o(c^{-1})$. If $C_i(s)$ denotes
the late potential level with equatorial squared radius $s$, the
same estimate and $\partial_c U_1^2\ge1$ on late levels give
$C_0(s)-C_1(s)=\beta+O((\log s)^N s^{-\delta})$ by the mean value
theorem. These pointwise conclusions use the orbit metric estimate
after the shift has been selected.

\subsection{Global rigidity and classification}\label{sec:completion}
\begin{proof}[Proof of Theorem~\ref{thm:classification}]
By \cite[Theorem~1.1, Lemma~7.25 and Proposition~7.26]{FangO3}, the potential is proper and has a unique critical point. Theorem~\ref{thm:symmetry} supplies the axial reflection extending the standard angular action. After Hamilton
normalization, its $O(3)$ factor and axial involution satisfy
\eqref{end:eq:reflection-hypothesis}.
All hypotheses of \cref{end:thm:main} hold: positive curvature operator
implies nonnegative curvature operator, the canonical flow is
noncollapsed by assumption, the principal orbits are connected
$S^2$'s, and $p$ is on the one-dimensional common fixed set.
The endpoint theorem gives $\eta\le1/4$, while positive Ricci
curvature gives $\eta>0$. Equation~\eqref{end:eq:tipcurvature} gives the Ricci spectrum in
part~(i). Equality characterizes the normalized Bryant soliton,
including its potential and marked critical point.

Suppose the soliton is non-Bryant. Then $0<\eta<1/4$, and
Corollary~\ref{cor:phase-existence} gives eventual positivity of
$U(c)^2-2c$ and existence of the finite phase \eqref{eq:classification-phase}.
The normalized potential is intrinsic, since the difference
of two soliton potentials has parallel gradient and positive Ricci
curvature forces that gradient to vanish. At its critical point, the
axial involution has differential $-\Id$ on the simple Ricci eigenspace
and $+\Id$ on its orthogonal complement. Its value and differential
determine it uniquely. Thus an isometry preserves the equatorial area $4\pi U(c)^2$ and the phase \eqref{eq:classification-phase}.

For two normalized non-Bryant solitons with equal phase,
Corollary~\ref{cor:assembly-comparison} gives
an exterior comparison with
\[
 f_1\circ P_{\mathrm{rad},\beta}=f_0-\beta,\qquad
 |P_{\mathrm{rad},\beta}^*g_1-g_0|_{g_0}=o((f_0\log f_0)^{-1}).
\]

On each meridian half, strict
concavity makes $F/U$ strictly monotone. At the equator,
$1-F/U=z^2a(c,z^2)$ with $a>0$, so the normalized-radius comparison
has the smooth odd form $z_1=z_0b(c,z_0^2)$, $b>0$.
At the pole, $F=r+O(r^3)$ in tip distance, and the comparison has the
smooth radial form $r_1=r_0b_p(c,r_0^2)$, $b_p>0$.
We choose an exterior boundary with $c>\beta$ and equivariant Morse-ball
identifications of the compact cores. We first extend the level change by
\[
\begin{aligned}
 \widetilde c(c)&=c-\beta\chi(c/A),\\
 \frac{\mathrm{d}\widetilde c}{\mathrm{d}c}
 &=1-\frac\beta A\frac{\mathrm{d}\chi}{\mathrm{d}s}(c/A)
 \ge1-\frac{|\beta|}{A}\left\|\frac{\mathrm{d}\chi}{\mathrm{d}s}\right\|_\infty>0,
\end{aligned}
\]
where $\chi$ is zero near the core and one on the late exterior,
and $A>|\beta|\left\|\frac{\mathrm{d}\chi}{\mathrm{d}s}\right\|_\infty$ is sufficiently large.
In smooth normalized meridian coordinates, let $\psi_0$ be the Morse
identification and $\psi_1$ the exterior meridian map. On a product
collar we use
\[
 \psi(c,\theta)=(1-\zeta(c))\psi_0(\theta)+\zeta(c)\psi_1(c,\theta),
 \qquad
 \partial_\theta\psi
 =(1-\zeta)\partial_\theta\psi_0+\zeta\partial_\theta\psi_1>0,
\]
with $\zeta=0$ near the inner boundary and $\zeta=1$ near the outer
boundary. The positive convex combinations of the radial coefficients
$b,b_p$ retain the odd equatorial and smooth pole forms. Thus the map
is smooth and invertible on the collar, agrees with the Morse
identification on the inner ball, and equals the exterior map beyond
the outer boundary.

Lemma~\ref{reflgeom:ricci} gives the two-Ricci estimate for both solitons. Their curvature derivatives are globally bounded because
the canonical flows have bounded curvature and fixed-time local
derivative estimates. The standard action in
Theorem~\ref{thm:symmetry} makes each manifold simply connected. Both metrics have positive curvature operator by hypothesis; their potentials are proper with unique
critical points by Lemma~\ref{end:lem:globalaction}.
For the extended map $P$,
\[
 |P^*g_1-g_0|_{g_0}=o(\mu(f_0)),\qquad
 f_1\circ P-f_0\longrightarrow-\beta,
 \qquad \mu(c)=\frac1{(1+c)\log(2+c)}.
\]
All hypotheses of Theorem~\ref{raw:theorem} therefore hold. It gives
$\beta=0$ and a global isometry $I$ satisfying
\[
 I^*g_1=g_0,\qquad f_1\circ I=f_0,\qquad I(p_0)=p_1.
\]

Finally, for Hamilton constant $H$ and $\lambda>0$,
\[
 H_{\lambda g}=\mathrm R_{\lambda g}+|\nabla f|_{\lambda g}^2
 =\lambda^{-1}(\mathrm R_g+|\nabla f|_g^2)=\lambda^{-1}H,
 \qquad H_{\lambda g}(\lambda g)=Hg.
\]
Thus homothetic metrics have the same Hamilton normalization. Fixing
$f(p)=0$ fixes the potential's additive constant, and the normalized
isometry classification therefore gives the classification up to homothety.
\end{proof}

\begin{rem}\label{rem:lai-phase}
For each $\alpha\in(0,1)$, we choose a four-dimensional example from
\cite[Theorem~1.1]{Lai}, multiply its metric by its Hamilton constant,
and normalize $f(p)=0$. We denote the resulting metric by $g_\alpha$
and its phase by $D_\alpha:=\Deq(g_\alpha)$. The curvature and symmetry
properties in \cite[Theorem~1.1 and Definition~2.1]{Lai}, together with
\cite[Corollary~3.5]{Lai}, show that $g_\alpha$ satisfies the hypotheses of
Theorem~\ref{thm:classification}.
Indeed, the spatial noncollapsing estimate applies to the terminal
ball of every parabolic curvature ball, and Hamilton normalization gives
\begin{equation}\label{eq:eta}
\begin{aligned}
 \operatorname{spec}(\Ric_{g_\alpha}^{\sharp})_{p_\alpha}
 =\frac{1}{\alpha+3}(\alpha,1,1,1),\quad
 \eta_\alpha=\frac{\alpha}{\alpha+3},\quad
 \alpha=\frac{3\eta_\alpha}{1-\eta_\alpha}.
\end{aligned}
\end{equation}
If $D_{\alpha_0}=D_{\alpha_1}$, Theorem~\ref{thm:classification} gives an
isometry, so the critical Ricci spectra and hence the parameters
$\alpha_0,\alpha_1$ agree by \eqref{eq:eta}. Thus every choice of one
example for each $\alpha$ has an injective phase map
$\alpha\mapsto D_\alpha$.
\end{rem}

\section{Range of the asymptotic phase}\label{sec:phase-range}
Let $p$ be the tip and
$\mathrm{R}=\mathrm{R}_g$ the ambient scalar curvature. Recall the normalization
and the potential-level notation of Lemma~\ref{reflgeom:thick}:
\[
 \Ric_g=\nabla^2 f,\qquad f(p)=0,\qquad X=\nabla f,\qquad
 q=|X|_g,\qquad \mathrm{R}+q^2=1,\qquad \Sigma_c=\{f=c\}.
\]
The ambient $O(3)$-orbit radius is $u$; its restriction to $\Sigma_c$ is
$F(z,c)$, where $z$ is signed meridian arclength from the reflection equator.
With $U(c)=F(0,c)$, the level metric and its error tensor are
\[
 \gamma_c=\mathrm{d}z^2+F^2g_{S^2},\qquad
 E=q^{-2}\Ric_g|_{T\Sigma_c}-\Ric_{\gamma_c}
   =E_{\rm rad}\,\mathrm{d}z^2+E_{\rm orb}\,g_{S^2}.
\]
We use $x=U(c)^2/2$ and $s=\log x$ for the equatorial area variables.

For large $F=u$, Lemma~\ref{end:lem:orbit-radius-bound} gives
$q^2=1-\mathrm{R}\ge1-C/F^2\ge1/2$. The uniform curvature derivative bounds in the proof of Lemma~\ref{end:lem:orbit-radius-bound} and the calculation in Lemma~\ref{reflgeom:thick}(iii) give \eqref{reflgeom:error-components} with common constants:
\begin{equation}\label{range:eq:uniform-level-error}
 F^{4+j}|\partial_z^jE_{\rm rad}|+F^{2+j}|\partial_z^jE_{\rm orb}|\le C_j
 \qquad(j\ge0).
\end{equation}
On $U/2\le F\le U$, the Gauss equation and the curvature derivative estimates
give $|\partial_z^j k_{\rm rad}|\le C_jU^{-2-j}$. Differentiating
$\partial_z^2F=-k_{\rm rad}F$ and using $|\partial_zF|\le1$, we obtain
\begin{equation}\label{range:eq:scaled-radius-derivatives}
 U^{j-1}|\partial_z^jF|\le C_j
 \qquad(j\ge0,\ U/2\le F\le U,\ U\text{ sufficiently large}).
\end{equation}

Set $\tau=-s$, $y=z/\sqrt{x}$, and define the normalized profile
$\Psi(y,s)=F(z,c)^2/(2x)-1$. At the equator $\partial_z F(0,c)=0$, so
the ratio of the radial to the orbital sectional curvature of $\gamma_c$ is
\[
 n=\frac{-\partial_z^2 F(0,c)/U}{1/U^2}
   =-U\partial_z^2 F(0,c)=-\partial_y^2\Psi(0,s),
 \qquad \Psi(0,s)=\partial_y\Psi(0,s)=0.
\]
Write $e=E_{\rm orb}(0,c)$ and $A=\frac{\mathrm{d}x}{\mathrm{d}c}$.
By \eqref{eq:normalized-maximum-derivative}, $A=1+n+e\ge1$.
Since $U(c)\to0$ as $c\downarrow0$, the area coordinate ranges over $(0,\infty)$.
Below, evaluation at $y=0$ suppresses the second argument.

Let $I v(y)=\int_0^y v(b)\,\mathrm{d}b$, $P=1+\Psi$, and
\[
 L_0 \Psi=\partial_y^2 \Psi-\tfrac12 y\partial_y \Psi+\Psi-\partial_y^2 \Psi(0).
\]
From \eqref{reflgeom:profile} one obtains
\begin{align}
 \partial_\tau \Psi={}&L_0\Psi+(A^{-1}-1)(\partial_y^2 \Psi-\partial_y^2 \Psi(0)) \nonumber\\
 &-A^{-1}\left\{\frac{(\partial_y \Psi)^2}{P}+\frac12 \partial_y \Psi I\!\left(\frac{(\partial_y \Psi)^2}{P^2}\right)
            +E_{\rm orb}-e-\partial_y \Psi I(xE_{\rm rad})\right\}.\label{range:eq:evolution}
\end{align}
Here the origin-slope term in \eqref{reflgeom:profile} vanishes by reflection.
Differentiating \eqref{range:eq:evolution} twice at $y=0$ gives the
exact identity
\begin{equation}\label{range:eq:evoln}
 A \frac{\mathrm{d}n}{\mathrm{d}s}=\partial_y^4 \Psi(0)-2n^2-\partial_y^2 E_{\rm orb}(0)-2xnE_{\rm rad}(0).
\end{equation}
The profile and equator equations also apply to a rotational, reflection-symmetric ancient
three-dimensional Ricci flow on $S^3$, with $c=-t$ measured from extinction and $E=0$.

To estimate the fourth derivative in the equator equation, we use the even Hermite expansion on a tail where the curvature ratio is small.

\begin{lem}\label{range:lem:tail}
Fix $S$ large and put $h=\sup_{s\ge S}n(s)+e^{-S/100}$. There are absolute $h_0>0$, $C<\infty$ such that if $h\le h_0$, then
\begin{equation}\label{range:eq:tail}
 \left|\frac{\mathrm{d}n}{\mathrm{d}s}(S)+2n(S)^2+6n(S)^3\right|\le Ch^4.
\end{equation}
The same assertion holds on the three-dimensional Perelman oval, with $E=0$.
\end{lem}
\begin{proof}
\noindent\textbf{Step 1. The slope bound and the Gaussian cutoff.}
By \eqref{eq:reflection-positive-level-error} and \eqref{range:eq:uniform-level-error} at $F=U$, $0\le e\le C/U^2\le C/x$. Put $c_S=c(e^S)$, where $c(x)$ denotes the inverse area coordinate, and set $d=e^S-c_S$. For $c\ge c_S$,
\[
 1\le\frac{\mathrm{d}x}{\mathrm{d}c}=1+n+e\le1+Ch,\qquad
 c-c_S\le x(c)-e^S\le(1+Ch)(c-c_S).
\]
Adding $e^S$ and dividing by $c+d$ gives $1\le x(c)/(c+d)\le1+Ch$.
Fix $a=\epsilon h^{-1/2}$, with $\epsilon>0$ a sufficiently small absolute constant. Then
\begin{equation}\label{range:eq:barrier-domain}
 U/\sqrt{2(c+d)}\le1+a^{-2}/100,\qquad c+d\ge e^S\gg a^3 .
\end{equation} The translated barrier comparison in the proof of
Lemma~\ref{reflgeom:power-improvement} applies with $2d$ in place of $d_a$.
The conditions in \eqref{range:eq:barrier-domain} put the equator inside the barrier domain
and ensure that the defect in \eqref{reflgeom:barrier-defect} dominates the
level error, with a common threshold by \eqref{range:eq:uniform-level-error}.
For each fixed soliton and $a$, Lemma~\ref{reflgeom:thick}(ii) initializes
the comparison at infinity; for the oval use \cite{ABDS} and $E=0$.
Thus \eqref{reflgeom:barrier-size} gives $|\partial_z F|\le C\sqrt h$
where $F\ge U/2$.

Choose $L=h^{-1/100}$. If $y_*$ is the first point on either side of the equator where $F=U/2$, then the bound on $|\partial_z F|$ gives
\[
 \frac U2=|F(0,c)-F(\sqrt{x}\,y_*,c)|
 \le C\sqrt{hx}\,|y_*|,
 \qquad |y_*|\ge c_0 h^{-1/2}>4L,
\]
since $U=\sqrt{2x}$. Thus $F\ge U/2$ throughout $|y|\le4L$. Here $|\Psi|\le C\sqrt h\,(1+|y|)$, and all fixed higher derivatives
in $y$ are uniformly bounded by \eqref{range:eq:scaled-radius-derivatives}. On the oval, $\mathrm{R}F^2\le C$: otherwise point selection as in \eqref{end:eq:selected-ball} and the two normalized angular fields in the proof of Lemma~\ref{end:lem:orbit-radius-bound} would give a nonflat three-dimensional limit whose universal cover splits off $\R^2$. Its one-dimensional factor is flat, a contradiction. The curvature derivative estimates for an ancient $\kappa$-solution then give \eqref{range:eq:scaled-radius-derivatives} on $U/2\le F\le U$. Write $Z=\chi\Psi$, where $\chi(y)=\chi_0(y/L)$ for a fixed even smooth cutoff $\chi_0$ equal to one on $[-1,1]$ and zero outside $[-2,2]$. For
$\mathrm{d}\nu=(4\pi)^{-1/2}e^{-y^2/4}\mathrm{d}y$ this gives
\[
 \|Z\|_{W^{k,p}(\mathrm{d}\nu)}\le C_{k,p}h^{1/8}
 \quad(k<\infty,\ 2\le p<\infty).
\]
For each $k$ this follows by interior interpolation with derivatives of order $2k+2$
and the displayed $C^0$ bound on the enlarged neck. These estimates hold for $s\ge S$.
Cutoff errors, including the error from subtracting a value at zero on the entire
line, are $O_{k,p,N}(h^N)$ by Gaussian tails. The geometric sources and their nested
primitives in the cutoff equation are $O_{k,p}(e^{-S})$ by \eqref{range:eq:uniform-level-error},
hence $O_{k,p}(h^{100})$.

\medskip
\noindent\textbf{Step 2. The Hermite decomposition and the Gaussian bounds.}
On the Gaussian space \eqref{eq:gaussian-space}, set $\mathcal L=\partial_y^2-(y/2)\partial_y+1$ and let $P_-$ denote the Gaussian orthogonal projection onto even Hermite degrees
$4,6,\ldots$. Write $V=P_-Z$. By evenness, $Z-V=\alpha+b(y^2-2)$. Evaluating at zero gives
$\alpha=2b-V(0)$. Since $Z=\Psi$ near zero, we obtain
\begin{equation}\label{range:eq:decomp}
 Z=b y^2+V-V(0),\qquad n=-2b-\partial_y^2 V(0).
\end{equation}
Projection of \eqref{range:eq:evolution} yields $\partial_\tau V=\mathcal LV+P_-N$, where $N$ includes
the nonlinear terms and the cutoff and geometric errors. The rank-one term
$-\partial_y^2 Z(0)$ is annihilated. On $P_-$ the largest eigenvalue is $-1$. For $r>0$,
\[
 V(\tau)=e^{r\mathcal L}V(\tau-r)
 +\int_0^r e^{t\mathcal L}P_-N(\tau-t)\,\mathrm{d}t.
\]
Since $V$ is bounded, the semigroup estimate used in
\eqref{detail:neutral-complement-integral} gives $e^{r\mathcal L}V(\tau-r)\to0$ as $r\to\infty$. Hence
\begin{align}
 V(\tau)&=\int_0^\infty e^{t\mathcal L}P_-N(\tau-t)\,\mathrm{d}t,\label{range:eq:projected-integral}\\
 \sup_{\tau\le-S}\|V(\tau)\|_{W^{k,p}(\mathrm{d}\nu)}
 &\le C_{k,p}\sup_{\tau\le-S}\|P_-N(\tau)\|_{W^{k,p}(\mathrm{d}\nu)}.\label{range:eq:projected-bound}
\end{align}

Hereafter $O(h^j)$ for profiles means in every fixed $W^{k,p}(\mathrm{d}\nu)$, allowing larger
finite orders and exponents on the input. Put $w_p(y)=e^{-y^2/(4p)}$. For $yb\ge0$ and $|b|\le |y|$, we have
\[
 \frac{w_p(y)}{w_p(b)}=e^{-(y^2-b^2)/(4p)}\le e^{-(y-b)^2/(4p)}=:K_p(y-b).
\]
Thus $w_p|Iv|\le K_p*(w_p|v|)$ and Young's inequality gives
\[
 \|Iv\|_{L^p(\mathrm{d}\nu)}
 =(4\pi)^{-1/(2p)}\|w_p Iv\|_{L^p(\mathrm{d}y)}
 \le \|K_p\|_{L^1(\mathrm{d}y)}\|v\|_{L^p(\mathrm{d}\nu)}.
\]
Point values of fixed derivatives are
bounded by local Sobolev embedding. Reciprocals of $1+Z$ are uniformly regular on the
cutoff range. If $Z=O(h^j)$ for
$0<j\le1$, \eqref{range:eq:evolution} gives $N=O(h^{2j}+h^{1+j})$, including the term
with two derivatives and coefficient $A^{-1}-1=O(h)$. By \eqref{range:eq:projected-bound} and \eqref{range:eq:decomp},
\[
 V=O(h^{2j}+h^{1+j}),\qquad
 b=-\tfrac12\bigl(n+\partial_y^2 V(0)\bigr)=O(h+h^{2j}),\qquad
 Z=O(h+h^{2j}).
\]
Starting at $j=1/8$, the successive exponents for $Z$ are $1/4$, $1/2$,
and $1$. Substitution at $j=1$ gives $V=O(h^2)$.

\medskip
\noindent\textbf{Step 3. The cubic forcing in the fourth Hermite mode.}
Write $H_2=y^2-2$,
$H_4=y^4-12y^2+12$. With $Z=by^2+O(h^2)$, the quadratic terms in $N$ give
$-4b^2y^2+O(h^3)$. In particular $P_-N=O(h^3)$, so $V=O(h^3)$ and $n=-2b+O(h^3)$.
On the cutoff profile, $Z=by^2+O(h^3)$ and $A^{-1}=1+2b+O(h^2)$. Hence
\begin{align*}
 \frac{(\partial_y Z)^2}{1+Z}&=4b^2y^2-4b^3y^4+O(h^4),\\
 \tfrac12\partial_y Z\,I\!\left(\frac{(\partial_y Z)^2}{(1+Z)^2}\right)
 &=\tfrac12(2by)\bigl(\tfrac43 b^2y^3\bigr)+O(h^4)
 =\tfrac43 b^3y^4+O(h^4),\\
 (A^{-1}-1)(\partial_y^2Z-\partial_y^2Z(0))&=O(h^4).
\end{align*}
Substitution in \eqref{range:eq:evolution} gives
\begin{equation}\label{range:eq:forcing}
 N=-(1+2b)(4b^2y^2-\tfrac83 b^3y^4)+O(h^4)
 =-4b^2y^2+b^3(\tfrac83y^4-8y^2)+O(h^4).
\end{equation}
Projecting onto $H_2$ gives $\frac{\mathrm{d}b}{\mathrm{d}\tau}=O(h^2)$,
since $\mathcal L H_2=0$ and $N=O(h^2)$. It follows
\begin{equation}\label{range:eq:cubic-derivative}
 \left|\frac{\mathrm{d}}{\mathrm{d}\tau}(b^3)\right|
 =3|b|^2\left|\frac{\mathrm{d}b}{\mathrm{d}\tau}\right|\le Ch^4.
\end{equation}

\medskip
\noindent\textbf{Step 4. The fourth derivative at the equator and the evolution of $n$.}
Since $P_-(y^4)=H_4$ and $\mathcal LH_4=-H_4$, substituting \eqref{range:eq:forcing} in \eqref{range:eq:projected-integral} gives
\[
 V(\tau)=\tfrac83 H_4\int_0^\infty e^{-r}b(\tau-r)^3\,\mathrm{d}r+O(h^4).
\]
By \eqref{range:eq:cubic-derivative},
\[
 \left|\int_0^\infty e^{-r}b(\tau-r)^3\,\mathrm{d}r-b(\tau)^3\right|
 \le Ch^4\int_0^\infty re^{-r}\,\mathrm{d}r=Ch^4.
\]
Thus $V=\tfrac83 b^3 H_4+O(h^4)$. Since $\partial_y^4H_4=24$,
\eqref{range:eq:decomp} gives
\[
 \partial_y^4 \Psi(0)=64b^3+O(h^4)=-8n^3+O(h^4).
\]
Substituting in \eqref{range:eq:evoln} and using $n=O(h)$ gives
\begin{align*}
 (1+n+O(h^{100}))\frac{\mathrm{d}n}{\mathrm{d}s}
   &=-2n^2-8n^3+O(h^4),\\
 \frac{\mathrm{d}n}{\mathrm{d}s}
   &=(1-n+O(h^2))(-2n^2-8n^3+O(h^4))
     =-2n^2-6n^3+O(h^4).
\end{align*}
Evaluation at $s=S$ proves \eqref{range:eq:tail}. On the oval $E=0$, so $A=1+n$. This completes the proof.
\end{proof}

We next replace the supremum over the tail by the value of the curvature ratio at a single level.

\begin{lem}\label{range:lem:one}
There are $S_0,C<\infty$ such that for every normalized non-Bryant soliton and every $s\ge S_0$ with $1/3\le sn(s)\le3/4$,
\begin{equation}\label{range:eq:one}
 \left|\frac{\mathrm{d}n}{\mathrm{d}s}+2n^2+6n^3\right|\le Cn^4 .
\end{equation}
\end{lem}
\begin{proof}
Set $h(s)=\sup_{v\ge s}n(v)+e^{-s/100}$. Let $h_0,C_0$ be the constants of Lemma~\ref{range:lem:tail} and fix $0<h_1\le h_0$ with $16C_0h_1^2\le1$.
Suppose $h(s)\le h_1$. Since $n(s)>0$ and $n(v)\to0$ by \eqref{eq:second-slaving}, there is $v_*\ge s$ with $m=n(v_*)=\max_{v\ge s}n(v)$.
If $v_*>s$ and $m\ge e^{-s/100}$, then $h(v_*)\le h(s)\le h_0$ and
\[
 h(v_*)=m+e^{-v_*/100}\le2m,\qquad
 0=\frac{\mathrm{d}n}{\mathrm{d}s}(v_*)
 \overset{\eqref{range:eq:tail}}{\le}-2m^2-6m^3+16C_0m^4\le-m^2<0.
\]
Thus $m\le\max\{n(s),e^{-s/100}\}$, which gives
\begin{equation}\label{range:eq:sup}
 \sup_{v\ge s}n(v)+e^{-s/100}\le n(s)+2e^{-s/100}.
\end{equation}

Fix one normalization of the oval. The central $C^2$ asymptotics of \cite{ABDS} give $n(s)\sim1/(2s)$.
Thus $h(s)\to0$, and the oval assertion of Lemma~\ref{range:lem:tail} gives \eqref{range:eq:sup} by the same maximum argument. Choose $s_*$ sufficiently large that for $s\ge s_*$,
\[
 e^{-s/100}\le n(s),\qquad h(s)\overset{\eqref{range:eq:sup}}{\le}3n(s),
 \qquad 81C_0 n(s)^2\le1.
\]
It follows from \eqref{range:eq:tail} that
\[
 \frac{\mathrm{d}n}{\mathrm{d}s}
 \le-2n^2-6n^3+C_0h(s)^4\le-2n^2+81C_0n^4\le-n^2.
\]
Positive sectional curvature gives $n(s)>0$ at every finite $s$, and convergence to roundness at extinction gives $\lim_{s\to-\infty}n(s)=1$. Hence $m_*:=\inf_{s\le s_*}n(s)>0$. Fix $0<\delta<\min\{m_*,h_1/2,1\}$. Every oval crossing of $n=\delta$ then satisfies
\[
 s>s_*,\qquad \frac{\mathrm{d}n}{\mathrm{d}s}\le-\delta^2.
\]
Under rescaling by $\lambda>0$, $\tilde x=\lambda x$, $\tilde s=s+\log\lambda$, and $\tilde n(\tilde s)=n(s)$. The crossing sign is therefore independent of the normalization.

Suppose there are equatorial points $p_i$ at levels $s_i\to\infty$ with
$n=\delta$ and $\frac{\mathrm{d}n}{\mathrm{d}s}\ge0$. Put $x_i=e^{s_i}$ and scale the canonical flows by
$x_i^{-1}$ in space-metric units and $x_i$ in time. At the equator, reflection gives $\nabla u\parallel X$.
Since $Xu=u\Ric_{\rm orb}$ and $u^2=2x_i$, Lemma~\ref{end:lem:orbit-radius-bound} gives
\[
 |\nabla u|=\frac{u\Ric_{\rm orb}}q
 \le\frac{u\mathrm{R}}q\le \frac C u,\qquad
 1-o(1)\le 1-|\nabla u|^2
   =2x_i K_{\rm orb}\le x_i\mathrm{R}\le C.
\]
Here $K_{\rm orb}$ is the ambient sectional curvature of the orbit plane;
the lower scalar bound uses nonnegative sectional curvature.
Scalar-scale compactness gives a complete noncollapsed ancient limit. For the canonical potentials $f_t$, set
\[
 \phi_i=x_i^{-1/2}\big(f_{x_i t}-f_0(p_i)+x_i t\big)
\]
on $g_i(t)=x_i^{-1}g(x_it)$. On compact convergence charts, $|\Rm_{g_i(t)}|\le C$, so the soliton identities give
\begin{align*}
 |\nabla\phi_i|_{g_i(t)}^2
 &=1-x_i^{-1}\mathrm{R}_{g_i(t)}\longrightarrow1,\\
 |\nabla^2\phi_i|_{g_i(t)}
 &=x_i^{-1/2}|\Ric_{g_i(t)}|_{g_i(t)}\longrightarrow0,\\
 |\partial_t\phi_i|&=x_i^{-1/2}\mathrm{R}_{g_i(t)}\longrightarrow0.
\end{align*}
Since $\phi_i(p_i,0)=0$, the limit $\phi_\infty$ is a time-independent affine function with unit gradient. Its gradient flow identifies the limit with $\R\times N$, where $N=\{\phi_\infty=0\}$ carries the three-dimensional ancient flow. At time zero the marked potential levels $\{\phi_i=0\}$ converge smoothly to $N$ by the implicit function theorem.

The marked rotations and reflection survive: at base radius $U_i/\sqrt{x_i}=\sqrt2$
angular generators are uniformly bounded on compact sets, and converge by Killing
transport. Their values span a two-plane. The reflection fixes the orbit, reverses the
remaining direction in the limiting three-dimensional level, and fixes its normal
potential direction. Write $F_\infty$ for its radius in signed meridian arclength $z$. At the marked orbit,
\[
 F_\infty(0)=\sqrt2,\qquad \partial_z F_\infty(0)=0,\qquad
 \partial_z^2F_\infty(0)=-\delta/\sqrt2.
\]
Along either meridian oriented outwards from the equator,
$\partial_z^2F_\infty=-k_{\rm rad}F_\infty\le0$. Choose $a>0$ so small that
$\partial_z^2F_\infty\le-\delta/(2\sqrt2)$ on $[0,a]$.
With $\gamma=a\delta/(2\sqrt2)$, integration gives
\[
 \partial_zF_\infty(z)\le\partial_zF_\infty(a)\le-\gamma,\qquad
 0<F_\infty(z)\le F_\infty(a)-\gamma(z-a)
 \quad(z\ge a)
\]
as long as the orbit is regular. Thus each half of the orbit interval has length at most $a+F_\infty(a)/\gamma$.
Completeness closes the
interval at singular or exceptional orbits; the compact group and compact orbit
interval give compactness. At the equator,
\[
 k_{\rm rad}=-\frac{\partial_z^2F_\infty}{F_\infty}=\frac\delta2,
 \qquad k_{\rm orb}=\frac{1-(\partial_zF_\infty)^2}{F_\infty^2}=\frac12.
\] The ancient strong maximum principle gives positive Ricci curvature on
the compact factor, with finite fundamental group. Its universal cover is a compact
ancient three-dimensional $\kappa$-solution on $S^3$ (noncollapsing follows by product
ball comparison and lifting). By \cite{BDS}, it is round or the Perelman oval. The
round case has $n=1$. In the oval the reflected noncollapsed orbit is its central
equator: on nonround slices the connected angular group has the usual orbits. On a
band where a radial curvature invariant has nonzero derivative, the identity component
of the isometry group preserves each standard orbit sphere and its unit normal. An
isometry fixing one such sphere pointwise and preserving its normal has identity first
jet. Thus the identity component has dimension at most three. It contains the standard
rotations, and the limiting rotation action is also three-dimensional since its
two-dimensional orbit has weight-one circle isotropy. Both actions therefore have the
same connected image. Reflection fixes the unique radius maximum. Thus the limiting
equator with $n=\delta$ is among the oval points just considered.

Write $n_i$ for the ratio on the $i$th soliton and $n_\infty$ for that on the
limiting oval. Rescaling translates log area from $s$ to $s-s_i$.
At the marked equator $n_i(s_i)=n_\infty(0)=\delta$. By
\eqref{range:eq:uniform-level-error}, $\partial_y^2=x_i\partial_z^2$, and $U_i^2=2x_i$,
\[
 |e_i|+|\partial_y^2 E_{{\rm orb},i}(0)|+x_i|E_{{\rm rad},i}(0)|
 \le C\bigl(U_i^{-2}+x_iU_i^{-4}\bigr)\le Cx_i^{-1}.
\]
Smooth convergence of the fourth spatial jets in \eqref{range:eq:evoln} gives
\[
 0\le\lim_{i\to\infty}\frac{\mathrm{d}n_i}{\mathrm{d}s}(s_i)
 =\frac{\partial_y^4\Psi_\infty(0,0)-2\delta^2}{1+\delta}
 =\frac{\mathrm{d}n_\infty}{\mathrm{d}s}(0)<0.
\]
Thus there is $S_\delta$ such that every soliton crossing of $n=\delta$ at $s\ge S_\delta$ has negative derivative.

Choose $S_0\ge S_\delta$ so large that $e^{-s/100}\le1/(3s)$ and $3/(4s)<\delta$ for $s\ge S_0$.
If $n(s)<\delta$ and a later level reaches $\delta$, let $v_0$ be the first such level. Then
\[
 n(v_0)=\delta,\qquad
 \frac{\mathrm{d}n}{\mathrm{d}s}(v_0)
 =\lim_{r\downarrow0}\frac{\delta-n(v_0-r)}{r}\ge0,
\]
contrary to the strict negativity of the derivative at every such crossing. Hence $h(s)\le\delta+e^{-s/100}<2\delta\le h_1$.
For $1/3\le sn(s)\le3/4$ and sufficiently large $s$,
\[
 e^{-s/100}\le\frac1{3s}\le n(s)\le\frac3{4s}<\delta,\qquad
 \sup_{v\ge s}n(v)+e^{-s/100}
 \overset{\eqref{range:eq:sup}}{\le} n(s)+2e^{-s/100}\le3n(s).
\]
Lemma~\ref{range:lem:tail} now gives \eqref{range:eq:one}, with error at most
$C(3n(s))^4$. This completes the proof.
\end{proof}

\begin{proof}[Proof of Proposition~\ref{prop:phase-range}]
\noindent\textbf{Step 1. A connected family of steady limits.}
Take the expander paths in \cite[proof of Theorem~1.1]{Lai}, normalized by $\mathrm{R}(p)=1$. Write $\alpha$ for the ratio of the axial to the angular Ricci eigenvalue at the tip.
Trim the paths to connected subpaths crossing bands $[a_i,b_i]\subset(0,1)$ from one
face to the other while remaining inside, where $a_i\downarrow0$ and $b_i\uparrow1$
slowly enough to be straddled by the path endpoints. Indeed, parameterize the oriented paths by $t\in[0,1]$ and denote their ratios by $\alpha_i(t)$. Set
\[
 t_i^+=\min\{t:\alpha_i(t)=b_i\},\qquad
 t_i^-=\max\{t\le t_i^+:\alpha_i(t)=a_i\}.
\]
Continuity gives $a_i\le\alpha_i(t)\le b_i$ for $t_i^-\le t\le t_i^+$. The uniform
decay of asymptotic volume ratio along the expander paths and \cite[Lemma~2.3]{Lai}
give pointed smooth precompactness for all choices from the paths with indices tending
to infinity. Their images as compact connected sets thus have a subsequential
Hausdorff limit $\mathcal K$ in the compact closure of their union, with the standard
actions and normalized potentials retained. The axial data are intrinsic on the non-Bryant interior. The image of $\mathcal K$ in pointed unmarked isometry classes, still denoted by $\mathcal K$, is a compact
connected set of steady limits meeting the levels $\alpha=0$ and $\alpha=1$.

For $0\le\alpha\le1$, \eqref{eq:eta} and \eqref{end:eq:tipcurvature} give
the following tip curvatures:
\[
 \alpha=\frac{3\eta}{1-\eta},\qquad
 k=\frac{\alpha}{3(3+\alpha)},\qquad
 k_{\mathrm{nor}}=\frac{3-\alpha}{6(3+\alpha)}.
\]
Both are positive for $0<\alpha\le1$. The strong maximum principle then gives
positive curvature operator throughout. Noncollapsing is \cite[Corollary~3.5]{Lai}. At
ratio one the same reasoning and Theorem~\ref{thm:classification}(i) give $\Bryn^4$.
At ratio zero the Ricci kernel is a parallel line by the strong maximum principle. The
standard-action limit in \cite[Definition~2.1 and Lemma~2.3]{Lai} is simply connected,
and splits as $\Bryn^3\times\R$ since its transverse factor is rotationally symmetric
with critical tip. Its potential is constant along the flat line by criticality of the
basepoint.

\medskip
\noindent\textbf{Step 2. Continuity at fixed equatorial area.}
At any fixed area $x>0$, $n$ is continuous on $\mathcal K$. Along an equatorial radial
geodesic the orbit at that area is transverse: $\frac{\mathrm{d}x}{\mathrm{d}c}\ge1$ and the potential increases
strictly in equatorial radial distance. The same holds on the marked equator of the
two endpoints. Smooth pointed convergence and the implicit function theorem give the
claimed continuity. The endpoint values are $0$ for the product and $1$ for Bryant,
since the levels are respectively round spheres times a line and round three-spheres.

\medskip
\noindent\textbf{Step 3. The invariant band and the phase estimate.}
Put $M=1/(2n)$, $k=3/2$, and
$\mathcal E=\frac{\mathrm{d}n}{\mathrm{d}s}+2n^2+6n^3$.
On the face $sn=\sigma$, Lemma~\ref{range:lem:one} gives
\[
 \frac{\mathrm{d}}{\mathrm{d}s}(sn)
 =n+s(-2n^2-6n^3+\mathcal E)
 =\frac{\sigma(1-2\sigma)}s+O(s^{-2}).
\]
The leading coefficients at $\sigma=1/3$ and $\sigma=3/4$ are $1/9$ and
$-3/8$. For all sufficiently large $S$ the derivative is strictly positive on the lower face and strictly negative on the upper face, uniformly for $s\ge S$. At a first contact from the interior the left derivative would be nonpositive on the lower face or nonnegative on the upper face. Hence
\[
 1/3<S n(S)<3/4\quad\Longrightarrow\quad
 1/3<sn(s)<3/4\qquad(s\ge S).
\]
A solution starting on either face enters the interior by the same signs.
There $|\mathcal E|\le Cn^4$, and
\[
 \frac{\mathrm{d}M}{\mathrm{d}s}
 =-\frac1{2n^2}\frac{\mathrm{d}n}{\mathrm{d}s}
 =1+3n-\frac{\mathcal E}{2n^2},\qquad
 \frac{M}{M+k}=\frac1{1+3n}.
\]
Consequently
\begin{equation}\label{range:eq:rect}
 \frac{\mathrm{d}}{\mathrm{d}s}\big[M-k\log(M+k)-s\big]=-
 \frac{\mathcal E}{2n^2(1+3n)}=O(s^{-2})
\end{equation}
with a common constant. Write $a$ for the Hermite
coefficient of Lemma~\ref{lem:neutral-phase-data}, $b_*=-1/(2a)$ and $T=\log c$. The
expansion \eqref{eq:second-slaving}, evaluated at $\xi=0$, gives
\[
 n=-(\sqrt2+Y(0,T))\partial_\xi^2Y(0,T)
 =-\left(\sqrt2-\frac{a}{\sqrt2}+O_g(a^2)\right)
   \left(\frac{a}{\sqrt2}+\frac{3a^2}{2\sqrt2}+O_g(a^3)\right)
 =-a-a^2+O_g(a^3).
\]
Hence
$M=b_*+1/2+O_g(b_*^{-1})$, and $s=T+O_g(b_*^{-1})$. Since $b_*/T\to1$, \eqref{eq:bexp} gives
\begin{align*}
 M-k\log(M+k)-s
 &= b_*-T-k\log T+\tfrac12
    -k\log\!\left(\frac{M+k}{T}\right)+o_g(1)\\
 &\longrightarrow C_N+\tfrac12=\Deq(g)+1 .
\end{align*}
By \eqref{range:eq:rect}, the error at $s$ is at most
$\int_s^\infty Cv^{-2}\,\mathrm{d}v=C/s$ on every tail contained in the band. Thus, for every sufficiently large $S$ with $1/3\le Sn_g(S)\le3/4$,
\begin{equation}\label{range:eq:phase}
 \left|\Deq(g)+1-\{M_g(s)-k\log(M_g(s)+k)-s\}\right|\le C/s
 \qquad(s\ge S).
\end{equation}
\medskip
\noindent\textbf{Step 4. Continuity at finite phase.}
Let $g_i\to g$ be an interior pointed smooth limit and write
$\Phi(M)=M-k\log(M+k)$. Since $s n_g(s)\to1/2$, every sufficiently large
fixed $S$ satisfies $1/3<Sn_g(S)<3/4$. Fixed-area convergence gives the
same strict inequalities for $g_i$ for all sufficiently large $i$.
Applying \eqref{range:eq:phase} at $S$ gives
\[
 \limsup_{i\to\infty}|\Deq(g_i)-\Deq(g)|
 \le \frac{2C}{S}
    +\limsup_{i\to\infty}|\Phi(M_{g_i}(S))-\Phi(M_g(S))|
 =\frac{2C}{S}\longrightarrow0
 \qquad(S\to\infty).
\]

\medskip
\noindent\textbf{Step 5. Continuity at the two boundary models.}
For any interior soliton starting outside the band at a sufficiently large $S$, the individual limit $sn(s)\to1/2$ gives a first entrance $s_*\ge S$. The inward signs keep the solution in the band for $s\ge s_*$. Integrating \eqref{range:eq:rect} from $s_*$ to infinity and setting $\sigma=s_*n(s_*)$ gives
\begin{align}
 \Deq(g)
 &=\left(\frac1{2\sigma}-1\right)s_*
 -k\log\!\left(\frac{s_*}{2\sigma}+k\right)-1+O(s_*^{-1})
 \label{range:eq:entrance-phase}\\
 &=\begin{cases}
 s_*/2+O(\log s_*),&\sigma=1/3,\\
 -s_*/3+O(\log s_*),&\sigma=3/4.
 \end{cases}\nonumber
\end{align}
The constants are independent of $g$.
For an interior sequence converging to the product, $Sn_{g_i}(S)\to0$ at each fixed large $S$. Its first entrance is therefore through the lower face. At Bryant, $Sn_{g_i}(S)\to S$, so the entrance is through the upper face. By \eqref{range:eq:entrance-phase}, increasing $S$ if necessary, we have respectively
\[
 \Deq(g_i)\ge s_{*,i}/4\ge S/4,\qquad
 \Deq(g_i)\le-s_{*,i}/6\le-S/6
\]
for all sufficiently large $i$. Letting $S\to\infty$ gives the respective limits $+\infty$ and $-\infty$.

\medskip
\noindent\textbf{Step 6. Realization and uniqueness of each phase.}
Extend $\Deq$ to $\mathcal K$ by setting
\[
 \overline D(\Bryn^4)=-\infty,\qquad
 \overline D(g)=\Deq(g)\quad(0<\alpha<1),\qquad
 \overline D(\Bryn^3\times\R)=+\infty .
\]
By Steps~4 and~5, $\overline D$ is continuous. Its image is connected
and contains both endpoints of $[-\infty,+\infty]$, hence equals that interval.
Theorem~\ref{thm:classification}(iii) gives injectivity on the finite phases,
and Step~1 identifies the two boundary classes. Thus $\overline D$ is a
continuous bijection from the compact space $\mathcal K$ to the Hausdorff
space $[-\infty,+\infty]$, hence a homeomorphism.

For every $d\in\R$, the class $g_d=\overline D^{-1}(d)$ belongs to $\mathcal K$
and so is a pointed smooth limit along Lai's expander paths. Every normalized
non-Bryant soliton of phase $d$ is isometric to $g_d$ by
Theorem~\ref{thm:classification}(iii). Restriction to the finite phases
gives the asserted parametrization, with
\[
 g_d\longrightarrow\Bryn^4\quad(d\to-\infty),\qquad
 g_d\longrightarrow\Bryn^3\times\R\quad(d\to+\infty).
\]
This completes the proof.
\end{proof}

\vskip10pt
\noindent Hanbing Fang, Department of Mathematics, The Chinese University
of Hong Kong, Shatin, N.T., Hong Kong.\\
E-mail: \href{mailto:hanbingfang@cuhk.edu.hk}{hanbingfang@cuhk.edu.hk}.
\end{document}